\documentclass[12pt,letterpaper]{amsart}
\usepackage[T1]{fontenc}
\usepackage[usenames,dvipsnames]{color}
\usepackage{amsthm,amsfonts,amssymb,amsmath,amsxtra}
\usepackage[all]{xy}
\SelectTips{cm}{}
\usepackage{xr-hyper}
\usepackage[colorlinks=true,
   citecolor=black,
   linkcolor=red,
   urlcolor=blue]{hyperref}
\usepackage{verbatim}
\usepackage{caption}

\usepackage[margin=1.25in]{geometry}
\usepackage{mathrsfs}

\usepackage{stmaryrd}
\usepackage{tikz}
\usepackage{tikz-cd}

\usepackage[backend=biber,isbn=false,url=false,style=math-numeric,giveninits=true]{biblatex}

\AtEveryBibitem{
    \clearfield{urlyear}
    \clearfield{urlmonth}
}

\RequirePackage{xspace}
\RequirePackage{etoolbox}
\RequirePackage{varwidth}
\RequirePackage{enumitem}
\RequirePackage{tensor}
\RequirePackage{mathtools}
\RequirePackage{longtable}
\RequirePackage{multirow}

\tikzset{,no line/.style={,draw=none
        ,commutative diagrams/every label/.append style={/tikz/auto=false}
    }
}

\def\ge{\geqslant}
\def\le{\leqslant}
\def\a{\alpha}

\def\e{\epsilon}

\def\t{\tau}
\def\th{\theta}

\def\l{\lambda}

\def\i{^{-1}}

\def\<{\langle}
\def\>{\rangle}

\newcommand{\sA}{\ensuremath{\mathscr{A}}\xspace}
\newcommand{\sB}{\ensuremath{\mathscr{B}}\xspace}

\newcommand{\sU}{\ensuremath{\mathscr{U}}\xspace}

\newcommand{\sX}{\ensuremath{\mathscr{X}}\xspace}
\newcommand{\sY}{\ensuremath{\mathscr{Y}}\xspace}
\newcommand{\sZ}{\ensuremath{\mathscr{Z}}\xspace}

\newcommand{\fka}{\ensuremath{\mathfrak{a}}\xspace}

\newcommand{\fkf}{\ensuremath{\mathfrak{f}}\xspace}

\newcommand{\fkm}{\ensuremath{\mathfrak{m}}\xspace}

\newcommand{\bA}{\mathbf A}

\newcommand{\BB}{\ensuremath{\mathbb {B}}\xspace}
\newcommand{\BC}{\ensuremath{\mathbb {C}}\xspace}
\newcommand{\BD}{\ensuremath{\mathbb {D}}\xspace}

\newcommand{\BF}{\ensuremath{\mathbb {F}}\xspace}
\newcommand{{\BG}}{\ensuremath{\mathbb {G}}\xspace}

\newcommand{{\BK}}{\ensuremath{\mathbb {K}}\xspace}

\newcommand{\BN}{\ensuremath{\mathbb {N}}\xspace}

\newcommand{\BQ}{\ensuremath{\mathbb {Q}}\xspace}

\newcommand{\BS}{\ensuremath{\mathbb {S}}\xspace}

\newcommand{\BZ}{\ensuremath{\mathbb {Z}}\xspace}

\newcommand{\CA}{\ensuremath{\mathcal {A}}\xspace}
\newcommand{\CB}{\ensuremath{\mathcal {B}}\xspace}
\newcommand{\CC}{\ensuremath{\mathcal {C}}\xspace}
\newcommand{\CD}{\ensuremath{\mathcal {D}}\xspace}
\newcommand{\CE}{\ensuremath{\mathcal {E}}\xspace}
\newcommand{\CF}{\ensuremath{\mathcal {F}}\xspace}
\newcommand{\CG}{\ensuremath{\mathcal {G}}\xspace}
\newcommand{\CH}{\ensuremath{\mathcal {H}}\xspace}
\newcommand{\CI}{\ensuremath{\mathcal {I}}\xspace}

\newcommand{\CK}{\ensuremath{\mathcal {K}}\xspace}
\newcommand{\CL}{\ensuremath{\mathcal {L}}\xspace}
\newcommand{\CM}{\ensuremath{\mathcal {M}}\xspace}

\newcommand{\CO}{\ensuremath{\mathcal {O}}\xspace}
\newcommand{\CP}{\ensuremath{\mathcal {P}}\xspace}
\newcommand{\CQ}{\ensuremath{\mathcal {Q}}\xspace}

\newcommand{\CS}{\ensuremath{\mathcal {S}}\xspace}
\newcommand{\CT}{\ensuremath{\mathcal {T}}\xspace}
\newcommand{\CU}{\ensuremath{\mathcal {U}}\xspace}

\newcommand{\CX}{\ensuremath{\mathcal {X}}\xspace}

\newcommand{\CZ}{\ensuremath{\mathcal {Z}}\xspace}

\newcommand{\RC}{\ensuremath{\mathrm {C}}\xspace}

\newcommand{\RS}{\ensuremath{\mathrm {S}}\xspace}

\newcommand{\Ad}{{\mathrm{Ad}}}
\newcommand{\ad}{{\mathrm{ad}}}
\newcommand{\al}{\alpha}

\DeclareMathOperator{\Aut}{Aut}
\DeclareMathOperator{\Av}{Av}

\DeclareMathOperator{\BBar}{Bar}

\newcommand{\can}{\mathrm{can}}

\newcommand{\Ch}{{\mathrm{Ch}}}

\DeclareMathOperator{\charac}{char}

\newcommand{\cind}{{\mathrm{c}\Ind}}

\newcommand{\Cl}{{\mathrm{Cl}}}

\newcommand{\Dc}{D_{\rm c}}

\newcommand{\Dfg}{D_{\mathrm{Ind}\text{-}\mathrm{fg}}}

\newcommand{\Dmon}{D_{\rm mon}}

\DeclareMathOperator{\End}{End}

\newcommand{\eq}{\mathrm{eq}}

\newcommand{\Fl}{{\mathrm{Fl}}}

\DeclareMathOperator{\Fun}{Fun}

\newcommand{\Gm}{\mathbb{G}_{m}}

\DeclareMathOperator{\Hom}{Hom}

\newcommand{\HekStk}{\mathrm{Hk}}

\newcommand{\id}{\ensuremath{\mathrm{id}}\xspace}
\newcommand{\ifg}{\mathrm{Ind}\text{-}\mathrm{fg}}
\newcommand{\fg}{\rm fg}
\let\Im\relax
\DeclareMathOperator{\Im}{Im}

\newcommand{\Ind}{{\mathrm{Ind}}}

\newcommand{\iw}{\mathrm{Iw}}

\DeclareMathOperator{\Ker}{Ker}

\newcommand{\loc}{\ensuremath{\mathrm{loc}}\xspace}
\newcommand{\Loc}{\ensuremath{\mathrm{Loc}}\xspace}

\newcommand{\mon}{\mathrm{mon}}

\newcommand{\Mod}{\mathrm{Mod}}

\newcommand{\Perv}{\mathrm{Perv}}

\newcommand{\pr}{\mathrm{pr}}
\newcommand{\pt}{\mathrm{pt}}

\newcommand{\red}{\ensuremath{\mathrm{red}}\xspace}

\newcommand{\res}{{\mathrm{res}}}
\newcommand{\RGamma}{\mathrm{R}\Gamma}

\DeclareMathOperator{\Spec}{Spec}

\DeclareMathOperator{\Tot}{\mathrm{Tot}}
\DeclareMathOperator{\tr}{tr}
\DeclareMathOperator{\Tr}{Tr}

\newcommand{\tens}[1]{\mathbin{\mathop{\otimes}\limits_{#1}}}

\newcommand{\verd}{\BD}

\newcommand{\ov}{\overline}

\newcommand{\bu}{\bullet}

\DeclareMathOperator{\supp}{supp}

\newcommand{\Aff}{\mathrm{CAlg}}
\newcommand{\Affop}{\Aff^{\rm op}}

\newcommand{\Affperf}{\Aff^{\rm perf}}
\newcommand{\Affperfop}{\Aff^{\rm perf, op}}
\newcommand{\AlgSpc}{\mathrm{AlgSpc}}
\newcommand{\AlgSpcft}{\mathrm{AlgSpc}_{\rm ft}}
\newcommand{\AlgSpcperf}{\mathrm{AlgSpc}^{\rm perf}}

\newcommand{\AlgSpcpl}{\mathrm{AlgSpc}_{\rm pl}}
\newcommand{\Catst}{\mathrm{Lincat}^{\rm perf}_E}
\newcommand{\Lincatperf}{\mathrm{Lincat}^{\rm perf}_E}

\newcommand{\IndStkpl}{\mathrm{IndStk}_{\rm pl}}

\newcommand{\PrCatstc}{\mathrm{Lincat}_E}
\newcommand{\Lincat}{\mathrm{Lincat}_E}

\newcommand{\ProCatstrL}{\mathrm{Lincat}^{\rm cg}_E}
\newcommand{\Lincatcg}{\mathrm{Lincat}^{\rm cg}_E}

\newcommand{\PStk}{\mathrm{PStk}}

\newcommand{\Spc}{\mathrm{Spc}}
\newcommand{\Sch}{\mathrm{Sch}}
\newcommand{\Schperf}{\mathrm{Sch}^{\rm perf}}

\newcommand{\Schft}{\mathrm{Sch}_{\rm ft}}

\newcommand{\Schpl}{\mathrm{Sch}_{\rm pl}}

\newcommand{\sIndStkpl}{\mathrm{sIndStk}_{\rm pl}}

\newcommand{\Stkpl}{\mathrm{Stk}_{\rm pl}}

\newcommand{\adjCDFG}[4]{\begin{tikzcd}[ampersand replacement = \&]
    #3: #1 \ar[r,yshift=3pt] \& \ar[l,yshift=-3pt] #2: #4
\end{tikzcd}}

\newcommand{\simpobjtwo}[2]{\begin{tikzcd}[ampersand replacement = \&] \cdots  \ar[r,yshift=6pt] \ar[r] \ar[r,yshift=-6pt] \& #1 \ar[r,yshift=3pt] \ar[r,yshift=-3pt] \& #2 \end{tikzcd}}

\newcommand{\ra}{\to}
\newcommand{\hra}{\hookrightarrow}

\newcommand{\Corr}{\mathrm{Corr}}

\newcommand{\la}{\leftarrow}

\newcommand{\Qlbar}{\overline{\mathbb{Q}_{\ell}}}

\newcommand{\PrL}{\mathrm{Pr}^{\rm L}}

\newcommand{\SP}{\mathsf{P}}

 \DeclareMathOperator*{\colim}{colim}
\let\lim\relax
\DeclareMathOperator*{\lim}{lim}

\newtheorem{theorem}{Theorem}
\newtheorem{proposition}[theorem]{Proposition}
\newtheorem{lemma}[theorem]{Lemma}

\newtheorem{corollary}[theorem]{Corollary}

\theoremstyle{definition}
\newtheorem{definition}[theorem]{Definition}
\newtheorem{definition-proposition}[theorem]{Definition-Proposition}
\newtheorem{assumption}[theorem]{Assumption}
\newtheorem{example}[theorem]{Example}

\newtheorem{notation}[theorem]{Notation}

\newtheorem{remark}[theorem]{Remark}

\numberwithin{equation}{section}
\numberwithin{theorem}{section}

\setitemize[0]{leftmargin=*,itemsep=\the\smallskipamount}
\setenumerate[0]{leftmargin=*,itemsep=\the\smallskipamount}

\renewcommand{\to}{\ifbool{@display}{\longrightarrow}{\rightarrow}}
\let\shortmapsto\mapsto
\renewcommand{\mapsto}{\ifbool{@display}{\longmapsto}{\shortmapsto}}
\newlength{\olen}
\newlength{\ulen}
\newlength{\xlen}
\newcommand{\xra}[2][]{\ifbool{@display}{\settowidth{\olen}{$\overset{#2}{\longrightarrow}$}\settowidth{\ulen}{$\underset{#1}{\longrightarrow}$}\settowidth{\xlen}{$\xrightarrow[#1]{#2}$}\ifdimgreater{\olen}{\xlen}{\underset{#1}{\overset{#2}{\longrightarrow}}}{\ifdimgreater{\ulen}{\xlen}{\underset{#1}{\overset{#2}{\longrightarrow}}}
             {\xrightarrow[#1]{#2}}}}{\xrightarrow[#1]{#2}}
   }
\makeatother
\newcommand{\xyra}[2][]{\settowidth{\xlen}{$\xrightarrow[#1]{#2}$}\ifbool{@display}{\settowidth{\olen}{$\overset{#2}{\longrightarrow}$}\settowidth{\ulen}{$\underset{#1}{\longrightarrow}$}\ifdimgreater{\olen}{\xlen}{\mathrel{\xymatrix@M=.12ex@C=3.2ex{\ar[r]^-{#2}_-{#1} &}}}{\ifdimgreater{\ulen}{\xlen}{\mathrel{\xymatrix@M=.12ex@C=3.2ex{\ar[r]^-{#2}_-{#1} &}}}
             {\mathrel{\xymatrix@M=.12ex@C=\the\xlen{\ar[r]^-{#2}_-{#1} &}}}}}{\mathrel{\xymatrix@M=.12ex@C=\the\xlen{\ar[r]^-{#2}_-{#1} &}}}}
\makeatletter
\newcommand{\xla}[2][]{\ifbool{@display}{\settowidth{\olen}{$\overset{#2}{\longleftarrow}$}\settowidth{\ulen}{$\underset{#1}{\longleftarrow}$}\settowidth{\xlen}{$\xleftarrow[#1]{#2}$}\ifdimgreater{\olen}{\xlen}{\underset{#1}{\overset{#2}{\longleftarrow}}}{\ifdimgreater{\ulen}{\xlen}{\underset{#1}{\overset{#2}{\longleftarrow}}}
             {\xleftarrow[#1]{#2}}}}{\xleftarrow[#1]{#2}}
   }
\newcommand{\isoarrow}{\ifbool{@display}{\overset{\sim}{\longrightarrow}}{\xrightarrow\sim}}
\newcommand{\risoarrow}{\ifbool{@display}{\overset{\sim}{\longleftarrow}}{\xleftarrow\sim}}

\bibliography{refs-no-arxiv-link}

\begin{document}

\title[Tame character sheaves on loop groups]{TAME CHARACTER SHEAVES AND NEWTON STRATIFICATION ON LOOP GROUPS}

\author[Xuhua He]{Xuhua He}
\address{Department of Mathematics and New Cornerstone Science Laboratory, The University of Hong Kong, Pokfulam, Hong Kong, Hong Kong SAR, China}
\email{xuhuahe@hku.hk}

\author[Aron Heleodoro]{Aron Heleodoro}
\address{Shanghai Institute for Mathematics and Interdisciplinary Sciences, Shanghai, China}
\email{aronah@simis.cn}

\author[Xinwen Zhu]{Xinwen Zhu}
\address{Department of Mathematics, Stanford University, Stanford, California, USA}
\email{zhuxw@stanford.edu}

\thanks{}

\keywords{Loop groups, categorical cocenter, character sheaves, affine Hecke category, Newton decomposition}
\subjclass[2020]{22E67, 20C08, 14F08}

\date{\today}

\begin{abstract}
In this paper, we initiate our study of character sheaves on loop groups. We work uniformly in equal and mixed characteristics by considering an appropriately defined category $D(\frac{LG}{\Ad_\th LG})$ of $\ell$-adic sheaves on the quotient stack of a loop group $LG$ under $\th$-twisted conjugation. The geometric results establish a Newton stratification of $\frac{LG}{\Ad_\th LG}$ into locally closed, finitely presented substacks and Hodge--Newton decomposition roughly identifying $\frac{LG_{\CO}}{\Ad_{\th} LG}$ with the unit Newton stratum $\frac{LM_{\{1\}}}{\Ad_{\th'}LM}$ of an associated Levi subgroup $M$ and a modify twist $\th'$.

Then we provide two constructions of tame character sheaves on loop groups: a global construction, realized via the affine horocycle transform, and a local construction, via Hodge--Newton reduction to the unit stratum on $LM$. On the unit stratum character sheaves are defined via parahoric induction from character sheaves on (finite type) Levi quotients of parahorics. For those, we prove a block decomposition into parahoric cuspidal data for which we also classify the simple objects.

Lastly, the geometric Newton stratification gives a semi-orthogonal decomposition of tame character sheaves. This allows us to prove an affine analogue of Lusztig's ``character sheaves = admissible complexes'' theorem. We also have unipotent variants of the results above, which together with endoscopy of affine Hecke categories gives a Jordan decomposition of tame character sheaves.
\end{abstract}

\maketitle

\setcounter{tocdepth}{2}
\tableofcontents

\section{Introduction}

\subsection{Lusztig's Theory of Character Sheaves}\label{sec:finite} 

Let $G$ be a connected reductive group over an algebraic closure $k$ of a finite field. In his fundamental work \cite{Lus-CS} Lusztig defined a collection of $G$-equivariant $\ell$-adic sheaves on $G$ called character sheaves. Let $F$ be a Frobenius endomorphism
of $G$. By taking the trace of Frobenius on the $F$-stable character sheaves, Lusztig produced a basis of class function on the finite group of Lie type $G^F$. In conjunction with Deligne--Lusztig theory, character sheaves were then extensively used in the study of their representation theory. In addition, since the character sheaves on $G$ are defined independently of $F$, one can study the characters of the various finite groups $G^F$ in a uniform way.

%Lusztig introduced character sheaves in his study of the irreducible characters of finite groups of Lie type. Let $G$ be a connected reductive group over an algebraic closure $k$ of a finite field. For each Frobenius endomorphism $F$ of $G$, the space of class functions on $G^F$ has two distinguished bases. One consists of the irreducible characters of $G^F$ and the other of the characteristic functions of $F$-stable character sheaves on $G$. The comparison of these two bases gives a geometric approach to determining the character table of $G^F$. 

%When $k = \overline{\BF}_{q}$ for $q$ a prime power, one can relate character sheaves on $G$ to characters on the group $G(\BF_q)$ via Grothendieck's sheaf-function dictionary. Lusztig proved in \cite[Theorem 21.21]{Lus-disconnected-CS} that all the class functions of $G(\BF_q)$ can be obtained in this way. \xinwen{We already have the first paragraph so this paragraph can be omitted or maybe merged into the first paragraph in some way.} \aron{Yes, I agree.}

Let us review Lusztig's first construction \cite{Lus-CS}. Let $B$ be a Borel subgroup of $G$ and $T \subset B$ be a maximal torus. Let $U$ be the unipotent radical of $B$. There is the following correspondence of algebraic stacks:
$$\xymatrix{\frac{U \backslash G/U}{T} & \frac{G}{\Ad\, B} \ar[l]_-{\delta} \ar[r]^-{p} & \frac{G}{\Ad\, G},}
$$
where $\Ad(-)$ denotes the conjugation action. In modern terminology, Lusztig defined the category $\RC\RS_{\fg}(G)$ of character sheaves of $G$ as the idempotent-complete full stable subcategory of $D_c\bigl(\frac{G}{\Ad G}\bigr)$ generated by the essential image of the horocycle transform (also known as the character functor)
$$CH:=p_* \delta^!: D_{c,\mon}\bigl(\frac{U \backslash G/U}{T}\bigr) \to D_c \bigl(\frac{G}{\Ad\, G}\bigr),$$
where $D_{c,\mon}\bigl(\frac{U \backslash G/U}{T}\bigr)$ denotes the subcategory of constructible sheaves which are monodromic for the remaining $T$ action by multiplication.

In recent years, this construction has been recast in terms of the categorical (co)cen\-ter, also referred to as categorical trace or Hochschild (co)homology, of the Hecke category. See Ben-Zvi-Nadler \cite{BZN-character}, Bezrukavnikov-Finkelberg-Ostrik \cite{BFO}, Lusztig \cite{Lus, Lus-center}, Ho-Li \cite{HL-graded-character}, Eteve \cite{Eteve-free-monodromic}, Gaitsgory-Rozenblyum-Varshavsky \cite{GRV-Higher-Trace-II} for a(n incomplete) list of references. We will also review this construction for twisted character sheaves in Section \ref{subsec: CS via affine horocycle} below.

Another construction of character sheaves is given by admissible complexes \cite{Lus-IC, Lus-CS, Lus-disconnected-CS}. Let $P=L U_P$ be a standard parabolic subgroup of $G$. Consider the following correspondence of algebraic stacks: 
\[
\xymatrix{\frac{L}{\Ad\, L} & \frac{P}{\Ad\, P} \ar[l]_-{q} \ar[r]^-{r} & \frac{G}{\Ad\, G}.}
\]
The category of admissible complexes is the idempotent-complete full stable subcategory of $D_c(\frac{G}{\Ad G})$ generated by the essential image of $r_* q^!\mathcal K$, where $\mathcal K$ is the intermediate extension of an irreducible cuspidal local system on an isolated stratum of $L$.
We review this construction in Section \ref{subsec:adm-complexes}. Lusztig showed in \cite[Theorem 30.6, \S 46]{Lus-disconnected-CS} and \cite[Theorem 1.2]{Lus-clean} that the category of character sheaves coincides with the category of admissible complexes.

% When $k = \overline{\BF}_{q}$ for $q$ a prime power, one can relate character sheaves on $G$ to characters on the group $G(\BF_q)$ via Grothendieck's sheaf-function dictionary. Lusztig proved in \cite[Theorem 21.21]{Lus-disconnected-CS} that all the class functions of $G(\BF_q)$ can be obtained in this way. \xinwen{We already have the first paragraph so this paragraph can be omitted or maybe merged into the first paragraph in some way.} \aron{Yes, I agree.}

For a long time, there has been significant interest in generalizing Lusztig's theory of character sheaves to loop groups. In \cite{lusztigUnipotentAlmostCharacters2015,lusztigUnipotentAlmostCharacters2014}, Lusztig established a relation between two different descriptions of the affine Weyl group to formulate conjectures on how to realize characters of $G(\BF_{q}((t)))$ on the cohomology of families of affine Springer fibers. More recently, Bezrukavnikov-Chan \cite{Bez-Chan} defined character sheaves for truncated arc groups, Bouthier-Kazhdan-Varshavsky \cite{BKV-group} defined and studied some examples of character sheaves on $G(\overline{\BF}_{q}((t)))$, Li-Nadler-Yun \cite{LNY} studied some global model of character sheaves of $G(\BC((t)))$, and Bouthier-Kazhdan-Varshavsky \cite{BKV-affine-Springer} and Ng\^o-Yun \cite{Ngo-Yun} obtained results in the Lie algebra case.

Note that much of the work cited above focuses on character sheaves supported inside the compact part of the loop group (or loop Lie algebra). On the other hand, the affine analog of the character functor naturally produces character sheaves supported outside the compact locus. In this paper, we define and study tame (and unipotent) character sheaves for the whole loop group. The key geometric ingredient is the (schematic) Newton stratification. We also identify the tame character sheaves as the categorical trace (cocenter) of different versions of affine Hecke categories.

\subsection{Newton stratifications}To study character sheaves on loop groups, we first need to understand the geometry of the adjoint quotient of the loop group or its Lie algebra.

Let $k$ be a perfect field, and let $F$ be a discretely valued local field with residue field $k$. Namely, $F$ is either $k((\e))$ or, when $k$ is of characteristic $p$, a finite extension of $W(k)[1/p]$. Let $G$ be a connected reductive group over $F$ and $LG$ be the loop group ind-scheme of $G$ over $k$, whose set of $k$-points is given by $G(F)$. This is actually an ind-perfect scheme in the mixed characteristic case, but we will ignore this point in the introduction.

Let $\theta:LG \to LG$ be an endomorphism of $LG$ satisfying the hypotheses of \eqref{eq: theta automorphism}, and let $\frac{LG}{\Ad_{\theta}LG}$ denote the \'etale quotient stack by the $\theta$-twisted conjugation action, i.e.,\ $(g,h) \mapsto gh\theta(g)^{-1}$. We will be mainly interested in the case when $\th$ is the identity map. But as we shall see in Section \ref{SS: Basic Newton strata}, even in this case it will be convenient to work with more general $\th$ from the beginning.

When $k$ is the algebraic closure of a finite field and $\theta$ is the Frobenius endomorphism, this quotient is the stack of $G$-isocrystals, denoted $\mathrm{Isoc}_G$. Its $k$-points $B(G)$ are the $\sigma$-conjugacy classes of $G(F)$ classified by Kottwitz in \cite{Ko1, Ko2}, and the underlying algebro-geometric structure has been studied by arithmetic geometers for a long time.
The stack of $G$-isocrystals $\mathrm{Isoc}_G$ admits a stratification called the Newton stratification. For each $b\in B(G)$, there is a (perfectly) finitely presented locally closed stratum $i_b:\mathrm{Isoc}_{G,b}\subset \mathrm{Isoc}_G$, whose underlying set of $k$-points consists exactly of $b$. Moreover, the closure of a stratum is a finite union of strata, and each stratum is isomorphic to the pro-\'etale classifying stack of a $p$-adic group arising from a Levi subgroup of $G$. We refer to \cite{Zhu-tame} for a detailed discussion of these facts and relevant references.

The case when $\theta$ is the identity map is much more complicated. The set of $k$-points of $\frac{LG}{\Ad LG}$ is the set of conjugacy classes of $G(F)$, which lacks a simple combinatorial description, and the inclusion relation of the $k$-points does not provide a well-behaved stratification. Nevertheless, our main geometric result shows that $\frac{LG}{\Ad LG}$ still admits a stratification with properties similar to the Newton stratification of $\mathrm{Isoc}_G$.

To state this result, notice that $\th$ induces an action on the Iwahori--Weyl group $\breve W$. We assume that this action is of finite order. This is the case when $\th=\id$ or $\th$ is the Frobenius.
We denote by $\breve W \sslash_{\th} \breve W$ the set of straight $\th$-twisted conjugacy classes of $\breve W$ (see Section \ref{sec:minimal-length} for a review of this notion). When $\th$ is the Frobenius endomorphism, a canonical bijection
\begin{equation}
    \label{eq:Kottwitz-set-straight-conj-classes}
    B(G)\;\simeq\; \breve W\sslash_{\theta}\breve W,
\end{equation}
was established by the first author in \cite{He-Ann}, where the left-hand side is the Kottwitz set. In general, one can define a partially ordered set of Newton points $B(G,\th)$, and the first author and S.\ Nie proved in \cite{HN2} that there is a bijection
\begin{equation}
    \label{eq:Newton-set-straight-conj-classes}
    B(G,\th) \simeq \breve W\sslash_{\theta}\breve W   
\end{equation}
between Newton points and straight $\th$-twisted conjugacy classes as partially ordered sets. See Section \ref{sec:minimal-length} below for the precise definitions.

The bijections (\ref{eq:Kottwitz-set-straight-conj-classes}) and (\ref{eq:Newton-set-straight-conj-classes}) were later extended in \cite{He-Newton, HN-Newton} to a decomposition of $p$-adic groups into Newton strata, which are admissible subsets of the $p$-adic groups stable under the conjugation action.

Our main geometric result generalizes the decomposition from \cite{HN-Newton} and lifts it from a set-theoretic statement to an algebro-geometric result.

\begin{theorem} (Theorem \ref{thm:Newton-stratum} and Theorem \ref{thm: NH decomposition}) \label{thm:announcement-Newton-decomposition}
Let $\CO \in B(G,\th)$ be a Newton point.
\begin{enumerate}
    \item There is a finitely presented, locally closed embedding
    \[
        \imath_{\mathcal{O}}:\frac{LG_{\mathcal{O}}}{\Ad_{\theta}LG}\longrightarrow\frac{LG}{\Ad_{\theta}LG}.
    \]
    \item The closure of $\frac{LG_{\mathcal{O}}}{\Ad_{\theta}LG}$ in $\frac{LG}{\Ad_{\theta}LG}$ is a finite union of $\frac{LG_{\mathcal{O}^{\prime}}}{\Ad_{\theta}LG}$ for $\CO'$ smaller than $\CO$.\item \label{item:thm-announcement-HN} There is a canonical isomorphism between the $h$-sheafifications:
    \begin{equation}
        \label{eq:HN-iso-intro}
        \left(\frac{LM_{\{1\}}}{\Ad_{\theta'}LM}\right)_h \cong \left(\frac{LG_{\mathcal{O}}}{\Ad_{\theta}LG}\right)_h,
    \end{equation}
    where $M$ is a standard Levi subgroup of $G$ and $\theta'$ is a twisted automorphism on $LM$, both determined by the Newton point $\mathcal{O}$. Here, $\frac{LM_{\{1\}}}{\Ad_{\theta'}LM}$ denotes the unit Newton stratum of $LM$ with respect to the $\theta'$-twisted action.
\end{enumerate}
\end{theorem}

Let $LG_{\CO}$ be the preimage of $\frac{LG_{\CO}}{\Ad_\th LG}$ under the map $LG\to \frac{LG}{\Ad_\th LG}$. The morphism of ind-schemes $LG_{\CO}\subset LG$ is a finitely presented locally closed embedding. We will call each $\frac{LG_{\CO}}{\Ad_\th LG}$ (resp. $LG_{\CO}$) a Newton stratum of $\frac{LG}{\Ad_\th LG}$ (resp. $LG$). It will be clear from the construction that the set of $k$-valued points $LG_{\CO}(k)$ of the Newton stratum equals the corresponding Newton stratum of $G(F)$ considered in \cite{He-Newton, HN-Newton}.
Thus the isomorphism \eqref{eq:HN-iso-intro} encodes the classical (set-theoretical) Hodge--Newton decomposition, first established for Frobenius morphisms in \cite{GHKR10} and \cite{GHN}, and later for group automorphisms in \cite{He-ALV}. The classical Hodge--Newton decomposition has found important applications in the study of affine Deligne--Lusztig varieties, generalizations of affine Springer fibers, and the special fiber of Shimura varieties. The schematic Hodge--Newton decomposition is the main ingredient in our local definition of affine character sheaves, allowing us to transport character sheaves obtained by parahoric induction, which are always supported on the Newton stratum of the identity, to an arbitrary Newton stratum.

Note that  unlike the Frobenius case studied in \cite{Zhu-tame}, a Newton stratum $\frac{LG_{\CO}}{\Ad_\th LG}$ for the ordinary conjugation action may consist of infinitely many points, and its geometric structure could be very complicated. 
For the ordinary conjugation, when $G$ is semisimple and simply connected, the unit Newton stratum is the compact locus. In \cite{BKV-affine-Springer, BKV-group}, the authors stratified the regular semisimple part of the compact locus and used it to study the affine Springer sheaf, which is an example of an object in the category of character sheaves we define.

Let us sketch how to define the Newton strata as algebro-geometric objects. As mentioned above, $LG_\CO(k)\subset LG(k)=G(F)$ should be the corresponding Newton stratum of $G(F)$ considered in \cite{He-Newton}. However, this does not suggest how to directly put a reasonable algebro-geometric structure on it. Instead, we first define a finitely presented (fp) closed sub-ind-scheme $LG_{\overline{\CO}}\subset LG$, which will be the Zariski closure of $LG_{\CO}$. The definition of $LG_{\overline{\CO}}$ roughly goes as follows: we pick a suitable representative $w_{\CO}$ of $\CO$ and study the conjugation action of a truncation of $LG$ on the Schubert variety corresponding to $w_{\CO}$. Using the Deligne--Lusztig reduction method of \cite{He-Ann}, we can reduce the analysis to the case where $w_{\CO}$ is a straight element in $\breve W$. In this case, the conjugation action can be ``locally'' factored through an fp quotient of the Iwahori subgroup, and the schematic image stabilizes when passing from local subspaces of $LG$ to the whole $LG$, which leads to the definition of $LG_{\overline{\CO}}$ as an fp closed sub-ind-scheme of $LG$. We define $LG_{\CO}$ as the complement of the smaller closed strata. Finally, we check that $LG_{\CO}$ does not depend on the choice of $w_{\CO}$, which implies that $LG_{\overline{\CO}}$ is also independent of $w_{\CO}$.

\subsection{Tame character sheaves on loop groups}
One of the main reasons to study the geometry of the quotient stack $\frac{LG}{\Ad_\th LG}$ is to understand the category of $\ell$-adic sheaves on it, in particular the subcategory of ``affine character sheaves''.

Let us first briefly explain the notion of $\ell$-adic sheaves on $\frac{LG}{\Ad_\th LG}$. The sheaf theory as developed in \cite[\S 10]{Zhu-tame} associates to every geometric object $X$ studied in algebraic geometry, including $\frac{LG}{\Ad_\th LG}$ or a Newton stratum, a category $D(X)$ of $\ell$-adic sheaves of $X$. In this generality, one cannot say much about $D(X)$. However, $\frac{LG}{\Ad_\th LG}$ is an example of a so-called sifted ind-placid stack (introduced in \cite[\S 10]{Zhu-tame} and reviewed in the Appendix \ref{subsubsec:sheaves-on-sind-placid-stacks}). This allows us to access $D\bigl(\frac{LG}{\Ad_\th LG}\bigr)$ via multiple steps. First we can understand $D\bigl(\frac{LG}{\Ad_\th LG}\bigr)$ by the ind-fp-proper cover $\frac{LG}{\Ad_{\th} \iw}\to \frac{LG}{\Ad_\th LG}$, where $\iw$ is an Iwahori subgroup. In turn, sheaves on $\frac{LG}{\Ad_{\th} \iw}$ can be accessed as the colimit of sheaves on $\frac{LG_{\le w}}{\Ad_\th \iw}$, where $LG_{\le w}$ is the inverse image of a Schubert variety in the affine flag variety. Next, sheaves on $\frac{LG_{\le w}}{\Ad_\th \iw}$ can be defined using sheaves on $LG_{\le w}$ via (cohomologically pro-)smooth descent, and finally $LG_{\le w}$ is an inverse limit of schemes of finite type with transition maps (cohomologically) smooth and therefore sheaves on $LG_{\le w}$ can be built from the category of sheaves on these finite dimensional objects via pullbacks. Putting all these steps together allows us to understand $D\bigl(\frac{LG}{\Ad_\th LG}\bigr)$. By Theorem \ref{thm:announcement-Newton-decomposition}, Newton strata are also sifted ind-placid and the category of $\ell$-adic sheaves on them can be understood similarly. In addition, using the crucial fact that the morphism $\imath_{\CO}$ is finitely presented, we have two pairs of adjoint functors $((\imath_{\CO})^*,(\imath_{\CO})_*)$ and $((\imath_{\CO})_!,(\imath_{\CO})^!)$ between the categories of sheaves, giving a semi-orthogonal decomposition of $D\bigl(\frac{LG}{\Ad_\th LG}\bigr)$ by $D\bigl(\frac{LG_{\CO}}{\Ad_\th LG}\bigr)$ (see Proposition \ref{prop:semi-orthogonal-LG}).

We should also mention that, since $\frac{LG}{\Ad_\th LG}$ is a sifted ind-placid stack, there is another category $D_{\fg}\bigl(\frac{LG}{\Ad_{\th}LG}\bigr)$ attached to it, playing a similar role as the category of constructible sheaves does for usual algebraic stacks of finite presentation, with the caveat that the natural functor $D_{\fg}\bigl(\frac{LG}{\Ad_{\th}LG}\bigr)\to D\bigl(\frac{LG}{\Ad_\th LG}\bigr)$ may not be fully faithful. This category will play some important technical roles in our theory. We refer to Section \ref{subsubsec: Dfg of LG} and, in particular, Example \ref{ex: difference fgshv and shv} for discussions.

It may seem from the discussion above that the theory of $\ell$-adic sheaves on $\frac{LG}{\Ad_\th LG}$ and the Newton strata is complicated. This is indeed the case. Nevertheless, this formalism allows us to define tame affine character sheaves and to establish affine analogues of several of Lusztig’s results for reductive groups.

In fact, we propose two constructions of tame character sheaves: a local construction via the Newton decomposition (an affine analogue of admissible complexes) and a global construction via the horocycle transform and the categorical cocenter of the affine Hecke category. For the local construction and the comparison we take $E=\overline{\BQ}_\ell$ and assume that $\th$ satisfies the hypotheses of Sections~\ref{sec:parahoric-ind} and~\ref{subsec:CS-on-arbitrary-Newton-stratum}. 

We begin on the unit Newton stratum $LG_{\{1\}}$. Let $L^+\CP$ be a $\th$-stable parahoric subgroup of $LG$, and let $L_{\CP}$ be its Levi quotient. Note that $L_{\CP}$ is a connected reductive group over $k$, equipped with the automorphism induced by $\th$, which we still denote by $\th$. Consider the following ``parahoric induction'' diagram:
\begin{equation} \label{eq:parahoric-induction}
    \frac{L_{\CP}}{\Ad_\th L_{\CP}} \xleftarrow{\; q_{\CP} \;} \frac{L^+\CP}{\Ad_\th L^+\CP} \xrightarrow{\; r_{\CP} \;} \frac{LG}{\Ad_\th LG}.
\end{equation}
The map $\frac{L^+\CP}{\Ad_\th L^+\CP} \to \frac{LG}{\Ad_\th LG}$ factors through the unit Newton stratum $\frac{LG_{\{1\}}}{\Ad_\th LG}$, followed by the closed embedding $\frac{LG_{\{1\}}}{\Ad_\th LG} \hookrightarrow \frac{LG}{\Ad_\th LG}$.

We define the category $\RC\RS_{\fg}^{\mathrm{tame}}(LG_{\{1\}},\th)$ as the idempotent-complete stable subcategory of $D\left(\frac{LG_{\{1\}}}{\Ad_\th LG}\right)$\footnote{In fact, we will first define $\RC\RS_{\fg}^{\mathrm{tame}}(LG_{\{1\}},\th)$ as the idempotent-complete stable subcategory of $D_{\fg}\bigl(\frac{LG_{\{1\}}}{\Ad_\th LG}\bigr)$ and show that it maps fully faithfully into $D\bigl(\frac{LG_{\{1\}}}{\Ad_\th LG}\bigr)$.} generated under finite colimits by objects of the form $(r_{\CP})_* (q_{\CP})^{!} \CF$, where $L^+\CP$ ranges over all $\th$-stable parahoric subgroups, and $\CF \in \RC\RS_{\fg}(L_{\CP},\th)$ is a character sheaf on the finite-dimensional quotient $\frac{L_{\CP}}{\Ad_\th L_{\CP}}$. We then define the category $\RC\RS^{\mathrm{tame}}(LG_{\{1\}},\th)$ of \emph{tame character sheaves} on the unit Newton stratum to be the presentable stable subcategory of $D\bigl(\frac{LG_{\{1\}}}{\Ad_\th LG}\bigr)$ generated by $\RC\RS_{\fg}^{\mathrm{tame}}(LG_{\{1\}},\th)$.

We establish the following block decomposition of tame character sheaves on $LG_{\{1\}}$, indexed by the equivalence classes of parahoric cuspidal pairs $(\CP, \CK)$. See Section \ref{sec:parahoric-ind} for the definition of the notions in the statement.

\begin{theorem} 
\label{thm:announcement-block-and-simples}
\begin{enumerate}
    \item \label{item:cuspidal-decomp-announcement} (Theorem \ref{thm:block}) We have the block decomposition
    \[
    \RC\RS^{\mathrm{tame}}(LG_{\{1\}},\th) \cong \bigoplus_{(\CP, \CK)/\approx_\th} \RC\RS^{\mathrm{tame}}(LG_{\{1\}},\th)_{(\CP, \CK)},
    \]
    where $\RC\RS^{\mathrm{tame}}(LG_{\{1\}},\th)_{(\CP, \CK)}$ is the subcategory generated by objects as above where $\CK$ is a cuspidal character sheaf. 
    \item \label{item:simple-classification-annoucement} (Theorem \ref{thm:parahoric-block-cohomology-simples}) The category $\RC\RS^{\mathrm{tame}}(LG_{\{1\}},\th)$ (and therefore each block) has a natural $t$-structure. Up to isomorphism, simple objects in the heart $ \RC\RS^{\mathrm{tame}}(LG_{\{1\}},\th)_{(\CP, \CK)}^{\heartsuit}$ are in bijection with (finite dimensional) simple modules over a twisted group algebra $E^{\alpha_{\CK}}[\Gamma_{\CK}]$.
\end{enumerate}
\end{theorem}

Part \eqref{item:cuspidal-decomp-announcement} is the affine analogue of Lusztig's cuspidal decomposition result for (finite) character sheaves \cite[II, \S 7]{Lus-CS} (\cite[VI, Theorem 30.6; IV \S 21.18]{Lus-disconnected-CS} in the disconnected case). Part \eqref{item:simple-classification-annoucement} is the analogue of Lusztig's classification of simple character sheaves as modules for a semisimple twisted group algebra \cite[II, \S 10.1-10.2]{Lus-CS} (\cite[II, \S 7; IV \S 21.6]{Lus-disconnected-CS} in the disconnected case). We notice that in many cases $E^{\alpha_{\CK}}[\Gamma_{\CK}]$ is the ordinary group algebra of a(n extended) affine Weyl group. But in the affine case it is not semisimple; thus the proof of Part \eqref{item:simple-classification-annoucement} is more involved than in the finite case.

For a general Newton stratum $\frac{LG_{\CO}}{\Ad_\th LG}$, the isomorphism from Theorem \ref{thm:announcement-Newton-decomposition}~\eqref{item:thm-announcement-HN} induces an equivalence on the categories of sheaves
\begin{equation}
    \label{eq:Hodge-Newton-categorical-eq-intro}
    D\bigl(\frac{LM_{\{1\}}}{\Ad_{\theta'}LM}\bigr) \cong D\bigl(\frac{LG_{\mathcal{O}}}{\Ad_{\theta}LG}\bigr).
\end{equation}
This allows us to transport the construction from the unit stratum of the associated Levi subgroup directly to the $\CO$-stratum of $LG$. We denote by $\RC\RS^{\mathrm{tame}}(LG_{\CO},\th)$ the essential image of $\RC\RS^{\mathrm{tame}}(LM_{\{1\}},\th')$ under \eqref{eq:Hodge-Newton-categorical-eq-intro}. We refer to this as the local construction of character sheaves.

As mentioned in the beginning, the original definition of character sheaves by Lusztig is via the horocycle transform and character functor. A parallel conceptual global construction also applies to loop groups.

Let $\iw$ be an Iwahori subgroup of $LG$ and $\iw^u$ its pro-unipotent radical. The quotient $\CS_k:=\iw / \iw^u$ is a torus. Consider the correspondence:
\[
\xymatrix{\frac{\iw^u \backslash LG / \iw^u}{\Ad_{\th} \CS_k} & \frac{LG}{\Ad_{\th} \iw} \ar[l]_-{\delta^u} \ar[r]^-{p} & \frac{LG}{\Ad_{\th} LG}.}
\]
The character functor
\begin{equation}
    \label{eq:eq-affine-character-functor-2}
    CH^{\mon}:= p_* (\delta^u)^! : \Dmon\bigl(\frac{\iw^u \backslash LG /\iw^u}{\Ad_{\th} \CS_k}\bigr) \longrightarrow D\bigl(\frac{LG}{\Ad_{\th} LG}\bigr)
\end{equation}
is the restriction of pull-push to monodromic sheaves in $D\bigl(\frac{\iw^u \backslash LG /\iw^u}{\Ad_{\th} \CS_k}\bigr)$ for the remaining action of $\CS_k$ (see Section \ref{sec:tame-character-sheaves-on-loop-groups} for the details).

Then we define the category of \emph{tame affine character sheaves} to be the presentable stable full subcategory of $D\bigl(\frac{LG}{\Ad_{\th} LG}\bigr)$ generated by the image of $CH^{\mon}$.

Our final main result shows that the local construction and the global construction of tame character sheaves coincide. This result can be understood as an analog of Lusztig's ``character sheaves=admissible complexes'' theorem from reductive groups to loop groups.

\begin{theorem}[Theorem \ref{thm:defn-of-CO-characters}]
\label{thm:announcement-eq-defns-CS}
    The following stable subcategories of $D\bigl(\frac{LG}{\Ad_{\th} LG}\bigr)$ agree:
    \begin{enumerate}
        \item the subcategory generated, under colimits, by the $!$- (equivalently $*$)-pushforwards of $\RC\RS^{\mathrm{tame}}(LG_{\CO},\th)$ for all $\CO \in B(G,\th)$;
        \item the subcategory of objects whose $!$-pullbacks to $\frac{LG_{\CO}}{\Ad_\th LG}$ belong to $\RC\RS^{\mathrm{tame}}(LG_{\CO},\th)$ for all $\CO \in B(G,\th)$;
        \item \label{item:trace-description-announcement} the subcategory generated by colimits of the essential image of
        \eqref{eq:eq-affine-character-functor-2};
        \item (Theorem \ref{thm:mon-trace-computation}) the categorical trace of the monodromic affine Hecke category $\Dmon\bigl(\iw^u \backslash LG /\iw^u\bigr)$ (see Section \ref{subsec:equivariant-affine-Hecke-category} for the definition).
    \end{enumerate}
\end{theorem}

We also prove that the semi-orthogonal decomposition of $D\bigl(\frac{LG}{\Ad_\th LG}\bigr)$ mentioned above restricts to a semi-orthogonal decomposition of $\RC\RS^{\rm tame}(LG,\th)$ (Proposition \ref{prop:recollement-of-big-trace}). This is a categorification of the Newton decomposition $$\bar H=\bigoplus_{\CO \in \breve W \sslash \breve W} \bar H_{\CO}$$ on the cocenter of the affine Hecke algebra $H$, established in \cite{HN2}. It is also a refinement of the decomposition obtained in the Betti setting by Li-Nadler-Yun in \cite{LNY}.

There are similar results describing the small category versions, see Theorem \ref{thm:defn-of-CO-characters}~\eqref{item:main-thm-small-cats-version} below.

Finally, there are analogs of Theorems \ref{thm:announcement-block-and-simples} and \ref{thm:announcement-eq-defns-CS} for \emph{unipotent character sheaves}. These are the categories obtained by using only unipotent character sheaves on the finite reductive quotient as input for the parahoric induction and sheaves with unipotent monodromy as inputs for the character functor.

The category of unipotent character sheaves on the basic Newton strata of $LG$ is closely related to Lusztig's unipotent almost characters of $p$-adic groups \cite{lusztigUnipotentAlmostCharacters2015,lusztigUnipotentAlmostCharacters2014}. Lusztig anticipated extending this theory to arbitrary depth-zero representations \cite[\S 0.1]{lusztigUnipotentAlmostCharacters2015} and subsequent work made progress in this direction \cite{bezrukavnikovAffineSpringerFibers2021}. In certain cases, results on endoscopy of affine Hecke categories \cite{dhillonEndoscopyMetaplecticAffine2025} allow us to reduce the study of tame character sheaves to that of unipotent character sheaves on a collection of endoscopic groups (see Section \ref{subsec:Jordan-decomposition}).

\subsection{Organization of the paper}
The paper is structured as follows. 

In \textbf{Section \ref{sec:2}}, we review affine Weyl groups, Newton points and the reduction theory for straight elements.

In \textbf{Section \ref{sec:Newton-strata-and-D-LG-decomposition}}, we construct the schematic Newton stratification of $\frac{LG}{\Ad_\th LG}$ into finitely presented substacks and prove the Hodge--Newton decomposition, which allows us to study a general Newton stratum of $G$ in terms of a basic stratum for an associated Levi subgroup.

In \textbf{Section \ref{sec:tame-character-sheaves-on-loop-groups}}, we develop the global construction of tame character sheaves via the affine horocycle transform and categorical trace. We also formally deduce the Jordan decomposition from endoscopic results.

In \textbf{Section \ref{sec:depth-0-CS}}, we provide a local construction of tame character sheaves on Newton strata via parahoric induction. It is analogous to Lusztig's definition of admissible complexes. This description allows us to endow tame character sheaves with a $t$-structure, to establish a cuspidal block decomposition on the unit stratum, and to classify its simple objects.

In \textbf{Section \ref{sec: local-global compatibility}}, we describe the resulting Newton decomposition of the categorical trace and prove that the global and local constructions agree.

\textbf{Appendix \ref{sec:sheaf}} reviews sifted ind-placid stacks, perfect geometry, and the sheaf theories used throughout the paper.

\smallskip

{\bf Acknowledgment:} XH is partially supported by the New Cornerstone Science Foundation through the New Cornerstone Investigator Program and the Xplorer Prize. XZ is supported by NSF grant under DMS-2200940.

\section{Combinatorics of Newton points}\label{sec:2}

In this section we review some combinatorial results parametrizing Newton strata in terms of straight elements in the affine Weyl group or extra data involving spherical parahoric subgroups. These will be relevant to formulate and prove the results in Section \ref{sec:Newton-strata-and-D-LG-decomposition}.

\subsection{Basic notations}
\label{subsubsec:basic-notations}

Let $F$ denote a discretely valued (complete) local field, $\CO_F \subset F$ its ring of integers, $\fkm \subset \CO_F$ its maximal ideal and $k:=\CO_F/\fkm$ the residue field, which we assume is algebraically closed. Let $\Gamma_F$ be the Galois group of $\overline{F}$ over $F$. We also fix a uniformizer $\varpi\in \fkm$. 

Let $G$ be a connected reductive algebraic group over $F$, which is automatically quasi-split. Let $S$ be a maximal $F$-split torus of $G$. Let $T$ be the centralizer of $S$ and $N_{S}$ the normalizer of $S$. Then $T$ is a maximal torus of $G$. Let $\CS$ be the Iwahori group scheme over $\CO_F$ associated to $S$. We denote by $\CS_k$ the base change of $\CS$ to $\Spec k$. Let $\CT$ be the unique Iwahori group scheme of $T$ defined over $\CO_F$.
Let $\breve W:=N_{S}(F)/\CT(\CO_F)$ be the associated Iwahori--Weyl group. There are two natural short exact sequences
\begin{equation}\label{eq: Wa in extW}
1\to \breve W_a\to\breve W\to \pi_1(G)_{\Gamma_F}\to 1,    
\end{equation}
\begin{equation}\label{eq: extW to Wfin}
1\to X_*(T)_{\Gamma_F}\to \breve W\to \breve W_0\to 1,
\end{equation}
where $\breve W_a$ is the affine Weyl group of $G$ and $\breve W_0=N_S(F)/T(F)$ is the (relative) finite Weyl group of $G$. 

The maximal split torus $S$ determines an apartment $\sA$ in the Bruhat--Tits building $\sB(G(F))$ associated to $G(F)$.
We fix a Borel subgroup $B\subset G$ containing $T$. Let $U$ be the unipotent radical of $B$ and $e:U\to \mathbb{G}_a$ be a nondegenerate homomorphism to the additive group. The quadruple $(G,B,T,e)$ determines an absolute special vertex $v_0\in \sA$. The subgroup of $\breve W_a$ that fixes $v_0$ isomorphically maps to $\breve W_0$. Thus we can write
$\breve W=X_*(T)_{\Gamma_F}\rtimes \breve W_0$.

We can identify $\sA$ with $X_*(S_\ad) \otimes \mathbb{R}$ using $v_0$, where $S_\ad$ is the image of $S$ in the adjoint group $G_\ad$ of $G$.
Let $\fka$ be an alcove in $\sA$, contained in the anti-dominant chamber determined by $B$, and whose closure contains $v_0$.
The choice of $\fka$ determines a splitting $\breve W = \breve W_{a} \rtimes \breve \Omega_{\fka}$, where $\breve \Omega_{\fka}$ is the stabilizer of $\fka$ in $\breve W$. We denote by $\breve\BS$ the set of simple reflections of $\breve W_a$ and by $\ell$ the length function on $\breve W$ determined by $\fka$. Then $\breve \Omega_{\fka}$ is the subgroup of length-zero elements in $\breve W$. We will fix $\fka$ throughout this article and, therefore, omit it from the subscripts. Let $\breve \BS_{0}:= \breve \BS \cap \breve W_0$ be the set of simple reflections of $\breve W_0$. The hyperplanes corresponding to $\breve \BS_{0}$ divide the apartment $\sA$ into chambers.

Let $\CI_{\fka}$ denote the Iwahori group scheme corresponding to $\fka$. More generally, if $\fkf\subset\sA$ is a facet, let $\CP_{\fkf}$ be the corresponding parahoric group scheme. 
Let $\breve G:=G(F)$, $\breve I:=\CI_{\fka}(\CO_F)$, and $\breve P_{\fkf}=\CP_{\fkf}(\CO_F)$.
It is well known that we have the Cartan decomposition $\breve G=\bigsqcup_{w \in \breve W} \breve I\dot w \breve I$.

Now suppose $\th: \breve G \to \breve G$ is a group automorphism that restricts to automorphisms of $\breve I$ and $S(F)$. Then $\th$ acts on $\sB(G(F))$, preserving $\sA$ and $\fka$. In particular, $\th$ induces a bijection on the set of affine roots that preserves the positive affine roots determined by $\fka$. Thus, $\th$ induces a length-preserving automorphism of $\breve W$ (and hence of $\breve \Omega$ and a bijection of $\breve \BS$).  In this paper, we assume that the $\th$-action on $\breve W$ has finite order.

The action $\th$ restricts to an action on $X_*(T)_{\Gamma_F}\subset \breve W$, which in turn induces an action on $V=X_*(T)_{\Gamma_F}\otimes\mathbb{Q}=X_*(S)\otimes\mathbb{Q}$ by a linear automorphism, still denoted by $\th$.
Let $V_+$ be the dominant chamber in $V$ determined by $B$. The \emph{$L$-action} of $\theta$ on $V$ is defined as $\theta_0 = v \circ \theta$, where $v$ is the unique element in $\breve{W}_0$ such that $\theta_0(V_+) = V_+$\footnote{In \cite[\S 1.8.3]{He-Hecke-algebras}, $\theta_0$ was referred to as the linear part of $\th$; the definition here is the correct one ensuring that $\theta_0(V_+)=V_+$.}. Then $\theta_0$ acts on $\breve{W}_0$ and stabilizes the set of finite simple reflections $\breve \BS_{0}$. We say $\th$ is \emph{quasi-split} if $v=1$.

\begin{remark}
\begin{enumerate}
\item    Note that $\th$ being quasi-split is independent of $G$ being quasi-split. Indeed, since the residue field of $F$ is assumed to be algebraically closed, $G$ is always quasi-split. Our choice of terminology comes from the following fact:  If $G = G_0 \otimes_{F_0} F$ for a discretely valued complete local field $F_0$ with finite residue
field $k_0$, and if $\th$ is the $k_0$-Frobenius endomorphism, then $\th$ is quasi-split if and only if $G_0$ is quasi-split over $F_0$.
     
\item    It is tempting to restrict ourselves to $\th$ being quasi-split so that the action of $\th$ on $V$ preserves the dominant chamber. However, in the Hodge--Newton decomposition (see Theorem \ref{thm: NH decomposition} below), even if we start with the $\th$ quasi-split, the automorphism $\theta_{\dot x}$ of the associated Levi may not be quasi-split. 
    
\item  On the other hand, notice that if $\breve W$ is of adjoint type, then any $\th$ can be written as $\th=\t \th_0$, where $\t \in \breve \Omega$ and $\th_0$ is quasi-split. Indeed, we have that $\breve \Omega$ is isomorphic to the quotient of the coweight lattice by the coroot lattice, which is in bijection with the very special vertices of a fixed fundamental alcove (via minuscule coweights and $0$). Thus, $\t$ is the element of $\breve \Omega$ that takes $\th_0(v_0)$ back to $v_0$.
\end{enumerate}
\end{remark}

We denote the $\th$-twisted conjugation action on $\breve G$ by $g \cdot_\th g' = g g' \th(g)^{-1}$, and similarly for $\breve W$.

\subsection{Newton points and straight elements}\label{sec:minimal-length} 
We now recall the combinatorial invariants and structural results that underpin the Newton stratification that will be discussed later. 

We let $\breve W/_\th\breve W$ denote the quotient of $\breve W$ by the $\th$-twisted conjugation action. Elements in $\breve W/_\th\breve W$ are called $\th$-conjugacy classes, and are usually denoted as $\CO$. We also regard $\CO$ as a subset of $\breve W$.

Following \cite{HN2}, we consider two arithmetic invariants on the set of $\th$-twisted conjugacy classes of $\breve W$: the Kottwitz map and the Newton map.

The \emph{Kottwitz map} is the natural projection
\begin{equation}\label{eq: Kot map}
\kappa: \breve W/_\th\breve W \to (\pi_1(G)_{\Gamma_F})_{\th}
\end{equation}
induced from the exact sequence \eqref{eq: Wa in extW}.

The \emph{Newton map} is defined as follows. For $w \in \breve W$ and any sufficiently divisible positive integer $n$, we have an equation in the semidirect product $\breve W \rtimes \langle \th \rangle$:
\[
(w\th)^n = \tilde{\nu}_{w,n} \th^n
\]
for some $\tilde{\nu}_{w,n} \in X_*(T)_{\Gamma_F} \subset \breve W$ (where the inclusion comes from \eqref{eq: extW to Wfin}). Regarding $\tilde{\nu}_{w,n}$ as an element of $X_*(T)_{\Gamma_F} \otimes \mathbb{Q} = X_*(S) \otimes \mathbb{Q}$, we define
\begin{equation}\label{eq: nuw}
\tilde{\nu}_w = \frac{1}{n} \tilde{\nu}_{w,n} \in X_*(S) \otimes \mathbb{Q}.
\end{equation}
This rational coweight is independent of the choice of $n$ and satisfies $w \th(\tilde{\nu}_w) = \tilde{\nu}_w$. 

Let $\nu_w$ be the unique dominant rational coweight in the $\breve{W}_0$-orbit of $\tilde{\nu}_w$. Since  $w\th$ fixes $\tilde \nu_w$, the $\breve W_0$-orbits of $\th_0(\nu_w)$ and $\nu_w$ agree. Since $\th_0(\nu_w)$ and $\nu_w$ are both dominant, we have $\th_0(\nu_w) = \nu_w$.

The assignment
\begin{equation} \label{eq: Newton map}
\breve {W}/_{\theta}\breve {W}\longrightarrow(X_{*}(S)\otimes\mathbb{Q})^{\th_0, +}, \quad w\mapsto\nu_{w}
\end{equation}
defines the Newton map. 
In the sequel, we shall also write $\nu_{w}$ as $\nu_{\mathcal{O}}$ if $\mathcal{O}$ is the $\theta$-conjugacy class of $\breve{W}$ containing $w$. We shall call $\nu_{w}$ (or $\nu_{\mathcal{O}}$) the Newton cocharacter of $w$ (or of $\mathcal{O}$).

Although the Kottwitz and Newton maps do not distinguish all $\th$-twisted conjugacy classes, they do distinguish an important subfamily: the straight $\th$-conjugacy classes.

\begin{definition}
An element $x \in \breve W$ is called \emph{$\th$-straight} if
\[
\ell(x \th(x) \cdots \th^{n-1}(x)) = n \ell(x) \quad \text{for all } n \in \mathbb{Z}_{>0}.
\]
A $\th$-twisted conjugacy class is \emph{straight} if it contains a $\th$-straight element. For any $\th$-straight element $x$, we denote by $\CO_x$ its straight $\th$-conjugacy class.
\end{definition}

It is known that a $\th$-straight element is of minimal length in its $\th$-conjugacy class. 

Let $\breve W \sslash_\th \breve W$ denote the set of straight $\th$-conjugacy classes. This is naturally a subset of $\breve W/_\th\breve W$. For our purpose (and as the notation suggests), it is also important to regard it as a quotient of $\breve W/_\th\breve W$. Let us recall some ingredients for this construction.

For $w, w' \in \breve W$ and $s \in \breve \BS$, we write $w \xra[\th]{s} w'$ if $w' = s w \th(s)$ and $\ell(w') \le \ell(w)$. We write $w \to_\th w'$ if there exists a sequence $w = w_0, w_1, \dots, w_n = w'$ in $\breve W$ such that $w_{k-1} \xra[\th]{s} w_k$ for some $s \in \breve \BS$ at each step. We write $w \approx_\th w'$ if $w \to_\th w'$ and $w' \to_\th w$; note that $w \approx_\th w'$ whenever $w \to_\th w'$ and $\ell(w) = \ell(w')$. In this case, we say that $w$ and $w'$ are related by $\th$-cyclic shifts in $\breve W$.

For any $\th$-conjugacy class $\CO \subset \breve W$, let $\CO_{\min}$ denote the set of minimal length elements in $\CO$. We let $\breve{W}_{\min} \subset \breve{W}$ be the union of $\CO_{\min}$ over all $\th$-twisted conjugacy classes. Note that $\approx_\th$ is an equivalence relation on $\breve{W}_{\min}$ and by definition we have a surjective map
\[
\breve{W}_{\min}/ \approx_\th \ \to \ \breve W/_\th\breve W.
\]

We recall the following fundamental results from \cite[\S 2 and \S 3]{HN2}:

\begin{theorem}\label{ux}
Let $\CO$ be a $\th$-conjugacy class of $\breve W$ and $w \in \CO$. Then there exists $w' \in \CO_{\min}$ such that $w \to_\th w'$. 
\end{theorem}

\begin{theorem}\label{min-str}
Let $\CO$ be a straight $\th$-conjugacy class of $\breve W$ and $w, w' \in \CO_{\min}$. Then there exists $\tau \in \breve \Omega$ such that $w \approx_\th \tau w' \th(\tau)^{-1}$. 
\end{theorem}

To describe representatives of minimal length elements, we need the notion of admissible triples. A subset $K$ of $\breve \BS$ is called {\it spherical} if the subgroup of $\breve W_a$ generated by $K$ is finite. When $K$ is spherical, this finite Coxeter group is denoted by $W_K$. If $K,K'$ are two spherical subsets of $\breve\BS$, we let 
\[
{}^K\breve W^{K'}=\{w\in \breve W\mid w \mbox{ is of minimal length in its } W_K\backslash \breve W/W_{K'}\mbox{-coset}\}.
\]
For $w \in \breve W_a$, let $\supp(w)$ denote the set of simple reflections appearing in any reduced expression of $w$. We say $w$ is a \emph{$\th$-elliptic element of $W_K$} if $K = \bigcup_{i \in \mathbb{Z}} \th^i(\supp(w))$, or equivalently, if $W_K$ is the smallest $\th$-stable standard parahoric subgroup of $\breve W_a$ containing $w$. A $\th$-conjugacy class of $W_K$ is \emph{elliptic} if it contains a $\th$-elliptic minimal length element.

\begin{definition}\label{def:adm triple}
An \emph{admissible triple} is a triple $(x, K, C)$ where:
\begin{itemize}
    \item $x \in \breve W$ is $\th$-straight;
    \item $K \subset \breve \BS$ is a spherical subset such that $\th_x(K) = K$, where $\th_x=\Ad_x \circ \th$, and such that $x\in{}^K\breve W^{\th(K)}$;
    \item $C$ is an elliptic $\th_x$-conjugacy class of $W_K$.
\end{itemize}
An admissible triple $(x, K, C)$ is called {\it basic} if $x \in \breve \Omega$.

\end{definition}

Note that if $u$ is a minimal length element in $C$, then $u x$ is of minimal length in its $\th$-conjugacy class of $\breve W$. In addition, we have $\nu_{u x}=\nu_x$.
By \cite[Proposition 2.7 \& Theorem 2.9]{HN2}, together with \cite[Corollary 4.3]{HN1}, we have 
\begin{theorem}\label{thm:ux}
Let $w \in \breve W$ be a minimal length element in its $\th$-conjugacy class. Then there exists an admissible triple $(x, K, C)$ such that $w \approx_\th u x$ for every minimal length element $u$ of $C$. 
\end{theorem}

 Notice that Theorem \ref{thm:ux} gives the promised projection 
\begin{equation}
    \label{eq:pi-defn}
    \pi:\breve W/_\th \breve W \twoheadrightarrow \breve W \sslash_\th \breve W
\end{equation}
sending the $\th$-conjugacy class of $\breve W$ containing $C x$ (for any admissible triple $(x, K, C)$) to the straight $\th$-conjugacy class of $x$, with  the inclusion $\breve W \sslash_\th \breve W\subset \breve W/_\th \breve W$ being a section of $\pi$. 

We now define a partial order on straight $\th$-conjugacy classes. For a straight $\th$-conjugacy class $\CO$ and $w \in \breve W$, we write $\CO \preccurlyeq w$ if there exists a minimal length element $w' \in \CO$ with $w' \le w$. By \cite[Proposition 2.4]{He-KR}, if $\CO \preccurlyeq w$ and $w_1 \to_\th w$, then $\CO \preccurlyeq w_1$. Note that for fixed $w$, the set $\{\CO \preccurlyeq w\}$ is finite.

For straight $\th$-conjugacy classes $\CO_1, \CO_2$, we write $\CO_1 \preccurlyeq \CO_2$ if $\CO_1 \preccurlyeq w$ for some minimal length element $w$ of $\CO_2$. By \cite[\S 3.2]{He-KR}, this defines a partial order on $\breve W \sslash_\th \breve W$. 

Minimal elements in $\breve W\sslash_\th \breve W$ are called \emph{basic} straight $\th$-conjugacy classes. Equivalently, a straight $\th$-conjugacy class $\CO$ is basic if and only if it contains a length-zero element in $\breve W$. We let  $(\breve W\sslash_\th \breve W)_b$ denote the set of basic straight $\th$-conjugacy classes. The Kottwitz map
\eqref{eq: Kot map} restricts to a bijection $(\breve W\sslash_\th \breve W)_b\xrightarrow{\cong}(\pi_1(G)_{\Gamma_F})_\th$. 

Finally, a $\th$-conjugacy class $\CO$ is called basic if $\pi(\CO)$ is a basic straight $\th$-conjugacy class. Equivalently, $\CO$ contains $Cx$ for a basic admissible triple $(x,K,C)$. We let $(\breve W/_\th \breve W)_b$ denote the set of basic $\th$-conjugacy classes.

\begin{remark}\label{rmk:Newton points}
The set of \emph{Newton points} $B(G,\th)$\footnote{This is normally denoted simply by $B(G)$ when $\th$ is the Frobenius endomorphism.} is defined as the image of the map:
\[
      \breve {W}/_{\theta}\breve {W} \ra (\pi_1(G)_{\Gamma_F})_{\th} \times (X_{*}(S)\otimes\mathbb{Q})^{\th_0, +}, \qquad w \mapsto (\kappa(w),\nu_w).
\]
From the construction of the map \eqref{eq:pi-defn}, we see $\breve W/_\th \breve W \twoheadrightarrow B(G,\th)$ factors through a surjective map $\breve W\sslash_\th \breve W \twoheadrightarrow B(G,\th)$. Indeed, after conjugation, a straight element with Newton point $\nu$ becomes a basic element in the extended affine Weyl group of the Levi subgroup $M_\nu=Z_G(\nu)$. The pair consisting of the Kottwitz invariant and $\nu$ determines this basic class, and hence determines the original straight $\theta$-conjugacy class. Thus $\breve W\sslash_\th \breve W \twoheadrightarrow B(G,\th)$ is a bijection. See \cite[Theorem~3.3]{HN2}. Thus, in the sequel we will also use $B(G,\th)$ to denote $\breve W\sslash_\th \breve W$.

The usual partial order on $(\pi_1(G)_{\Gamma_F})_{\th} \times (X_{*}(S)\otimes\mathbb{Q})^{\th_0, +}$ induces a partial order on $B(G,\th)$. By \cite[Theorem 3.1]{He-KR}, it agrees with the partial order on $\breve W \sslash_\th \breve W$ introduced above. Furthermore, when $\th$ is induced by the Frobenius of the associated loop group, this partial order also
coincides with the closure relation on the corresponding Frobenius-twisted conjugacy classes in the loop group. We will generalize this last result in the next section.
\end{remark}

\subsection{Standard quadruples}\label{subsec:standard quadruples}

We also review the standard quadruple introduced in \cite[\S 1.8.3]{He-Hecke-algebras}. 

Let $J \subset \breve \BS_0$ and $M_J$ be the standard Levi subgroup of $G$ associated with $J$. By definition $M_J$ contains the torus $S$ and admits a natural Iwahori integral model $\CI_{\fka_J}$ such that $\CI_{\fka_J}(\CO_F)=\CI_{\fka}(\CO_F)\cap M_J(F)$.
Let $\breve W_J$ be the corresponding Iwahori--Weyl group of $M_J$ and $\breve J$ the set of simple reflections of $\breve W_J$.
Let $\ell_J$ be the associated length function on $\breve W_J$. Note that $\breve W_J$ is naturally a subgroup of $\breve W$ but $\ell_J$ is not equal to the restriction to $\breve W_J$ of the length function on $\breve W$. Let $\breve \Omega_J$ be the set of length-zero elements in $\breve W_J$ with respect to the length function $\ell_J$.

We say that $(J, \underline{x},\underline{K},\underline{C})$ is a {\it standard quadruple} for $G$ if 
\begin{enumerate}

\item $J \subset \breve \BS_0$ with $\th_0(J)=J$;

\item \label{item:condition-on-J} $\underline{x} \in \breve W$ such that $\th_{\underline{x}}=\Ad_{\underline{x}} \circ \th$ normalizes $\breve W_J$ and induces a permutation on $\breve J$, and such that $\<\a, \tilde \nu_{\underline{x}}\>>0$ for all $\a \in \breve \BS_0-J$; 

\item $\underline{K} \subset \breve J$ is spherical and $\th_{\underline{x}}(\underline{K})=\underline{K}$;

\item $\underline{C}$ is an elliptic $\th_{\underline{x}}$-conjugacy class of $W_{\underline{K}}$. 
\end{enumerate}

We say that the standard quadruples $(J, \underline{x}, \underline{K}, \underline{C})$ and $(J', \underline{x}', \underline{K}', \underline{C}')$ are \emph{equivalent} if $J=J'$ and there exists $w \in \breve W_J$ such that $\underline{x}' = w \underline{x} \th(w)^{-1}$ and $\underline{C}' = \Ad_w(\underline{C})$. Note that this condition automatically implies $\underline{K}' = \Ad_w(\underline{K})$.

We say a standard quadruple $(J,\underline{x},\underline{K},\underline{C})$ is \emph{basic} if $J=\breve \BS_0$ and \emph{straight} if $(\underline{K},\underline{C})=(\emptyset, \{1\})$. 

\begin{remark}\label{rmk: standard quadruple}
\begin{enumerate}
\item Note that condition (1) above implies that $\breve W_J$ is stable under the action of $\th_0$. Furthermore, condition (2) implies that the Newton point $\tilde \nu_{\underline{x}}$ of $\underline{x}$ is dominant in $G$. Note that $\underline{x}$ does not necessarily belong to $\breve W_J$. But if $\th$ is quasi-split, then $\underline{x}$ is a length-zero element in $\breve W_J$.

\item Suppose $(J, \underline{x}, \underline{K}, \underline{C})$ and $(J', \underline{x}', \underline{K}', \underline{C}')$ are equivalent. Since $\underline{x}, \underline{x}'$ are $\th$-conjugate by an element in $\breve{W}_J$ and both $\th_{\underline x}$ and $\th_{\underline x'}$ are length-preserving automorphisms of $\breve W_J$, they must already be $\th$-conjugate by an element in $\breve{\Omega}_J$. Thus, we can always decompose $w'$ as $w' = w \tau$ with $\tau \in \breve{\Omega}_J$ and $w \in (\breve{W}_J)_a$ (such that $\underline{x}' = \tau \underline{x} \th(\tau)^{-1}$ and $\underline{x}' \th(w)(\underline{x}')^{-1} = w$). Thus, the above definition of equivalence relation is the same as the equivalence relation on standard quadruples defined in \cite[\S 1.8.3]{He-Hecke-algebras}.

\item Note that for a basic standard quadruple $(\breve \BS_0,\underline{x},\underline{K},\underline{C})$, $(\underline{x},\underline{K},\underline{C})$ is an admissible triple for $G$. When $(J,\underline{x},\underline{K},\underline{C})$ is not basic for $G$, then $\underline{x}$ may not be a $\th$-straight element of $\breve W$ and $(\underline{x},\underline{K},\underline{C})$ is in general not an admissible triple. Nevertheless, $\underline{x}$ is always in a straight $\th$-conjugacy class of $\breve W$.
\end{enumerate}
\end{remark}

The following classification result was established in \cite[Theorem 1.19]{He-Hecke-algebras}.

\begin{theorem}\label{thm:std quad bijective to theta conjugacy class}
The assignment $(J, \underline{x}, \underline{K}, \underline{C}) \mapsto \breve{W} \cdot_\theta \underline{C}\,\underline{x}$ induces a canonical bijection from the equivalence classes of standard quadruples for $G$ to the set of $\theta$-twisted conjugacy classes $\breve{W}/_\theta \breve{W}$.

Moreover, this map restricts to:
\begin{enumerate}
    \item[(1)] a bijection between equivalence classes of basic standard quadruples and basic $\theta$-conjugacy classes of $\breve W$;
    \item[(2)] a bijection between equivalence classes of straight standard quadruples and straight $\theta$-conjugacy classes of $\breve{W}$.
\end{enumerate}
\end{theorem}

We now detail the explicit relationships among the $\theta$-conjugacy classes of $\breve{W}$, admissible triples, and standard quadruples, which underpin the proof of Theorem \ref{thm:std quad bijective to theta conjugacy class} and will be used in later sections.

Let $(x, K, C)$ be an admissible triple for $G$. 
\begin{itemize}
    \item Let $\nu_x$ be the unique dominant coweight in the $\breve{W}_0$-orbit of the Newton point $\tilde{\nu}_x$. Since $\nu_x$ is dominant and $\theta_0$-invariant, the subset $J := \{i \in \breve{\BS}_0 \mid \langle \alpha_i, \nu_x \rangle = 0\} \subset \breve{\BS}_0$ satisfies $\theta_0(J) = J$.
    \item Let $z \in {}^J \breve{W}_0$ be the unique minimal length representative in the coset space $W_J \backslash \breve{W}_0$ such that $z(\tilde{\nu}_x) = \nu_x$.
    \item Define $\underline{x} := z x \theta(z)^{-1}$. Then $\tilde{\nu}_{\underline{x}} = z(\tilde{\nu}_x) = \nu_x$ is dominant in $G$, and $\langle \alpha, \tilde{\nu}_{\underline{x}} \rangle > 0$ for all $\alpha \in \breve{\BS}_0 \setminus J$.
    \item The shifted automorphism $\theta_{\underline{x}} = \operatorname{Ad}_{\underline{x}} \circ \theta = \operatorname{Ad}_z \circ \theta_x \circ \operatorname{Ad}_z^{-1}$ preserves the standard Levi $M = M_J = Z_G(\nu_x)$ and normalizes its Iwahori--Weyl group $\breve{W}_J$.
    \item Set $\underline{K} := \operatorname{Ad}_z(K) = z K z^{-1} \subset \breve{J}$ and $\underline{C} := z C z^{-1} = \operatorname{Ad}_z(C)$. Then $W_{\underline{K}}$ is finite with $\theta_{\underline{x}}(\underline{K}) = \underline{K}$, and $\underline{C}$ is an elliptic $\theta_{\underline{x}}$-conjugacy class of $W_{\underline{K}}$.
\end{itemize}
Thus, $(J, \underline{x}, \underline{K}, \underline{C})$ forms a standard quadruple for $G$.

Conversely, given a standard quadruple $(J, \underline{x}, \underline{K}, \underline{C})$, choose any minimal length element $\underline{u} \in \underline{C}_{\min} \subset W_{\underline{K}}$. Then $\underline{u}\,\underline{x}$ is of minimal length in its $\theta$-conjugacy class in $\breve{W}$, and the assignment $(J, \underline{x}, \underline{K}, \underline{C}) \mapsto \breve{W} \cdot_\theta \underline{u}\,\underline{x} = \breve{W} \cdot_\theta \underline{C}\,\underline{x}$ is well-defined on equivalence classes and yields the inverse bijection.

For later reference, we summarize the above discussions in the following commutative diagram
\begin{equation}\label{adm-to-std}
\xymatrix{
\{\mbox{Admissible triples} \} \ar^-{Theorem\, \ref{thm:ux}}@{->>}[rr] \ar@{->>}[d]&& \breve{W}_{\mathrm{min}}/ \approx_\th \ar@{->>}[d]\\
\{\mbox{Standard quadruples} \}/{\sim}\ar^-{Theorem\, \ref{thm:std quad bijective to theta conjugacy class}}_{\simeq}[rr]\ar@{->>}[dr] & & \breve{W} /_{\th} \breve{W}\ar^\pi@{->>}[dl]\\
&B(G,\th)&.
}
\end{equation}

For any standard quadruple $(J, \underline{x}, \underline{K}, \underline{C})$ for $G$, let $M=M_J=Z_G(\tilde{\nu}_{\underline{x}})$ be the standard Levi of type $J$. The twisted automorphism $\theta_{\underline{x}} = \Ad_{\underline{x}} \circ \theta$ normalizes $\breve{W}_J$. Let $\CO_{M, \underline x, \underline C}$ be the $\theta_{\underline{x}}$-conjugacy class of $\breve{W}_J$ containing $\underline C$.

If $(J, \underline{x}, \underline{K}, \underline{C})$ and $(J,\underline{x}^{\prime},\underline{K}^{\prime},\underline{C}^{\prime})$ are equivalent standard quadruples for $G$, there exists $w\in\breve{W}_{J}$ such that $\underline{x}^{\prime}=w\underline{x}\theta(w)^{-1}$ and $\underline{C}^{\prime}=\Ad_{w}(\underline{C})$. Because $\theta_{\underline{x}^{\prime}} = \Ad_w \circ \theta_{\underline{x}} \circ \Ad_w^{-1}$, the conjugation map $\Ad_w$ provides an isomorphism from $\breve{W}_J$ equipped with $\theta_{\underline{x}}$ to $\breve{W}_J$ equipped with $\theta_{\underline{x}^{\prime}}$. This implies that $\mathcal{O}_{M, \underline{x}^{\prime}, \underline C'} = w \mathcal{O}_{M, \underline{x}, \underline C} w^{-1}$, meaning the pairs $(\underline{x}, \mathcal{O}_{M, \underline{x}, \underline C})$ and $(\underline{x}^{\prime}, \mathcal{O}_{M, \underline{x}^{\prime}, \underline C'})$ are conjugate under the $\breve{W}_J$-action.

Let $B(M_J, G, \theta)$ be the set of equivalence classes of pairs $(\underline{x}, \mathcal{O}_{M, \underline{x}, \underline C})$, where $(\underline{x}, \underline C)$ satisfies conditions of the definition of standard quadruple (with respect to the fixed $J$), and $\mathcal{O}_{M, \underline{x}, \underline C}$ is the $\theta_{\underline{x}}$-conjugacy class of $\breve{W}_J$ containing $\underline C$. The equivalence relation is given by $(\underline{x}, \mathcal{O}_{M, \underline{x}, \underline C}) \sim (w \underline{x} \theta(w)^{-1}, w \mathcal{O}_{M, \underline{x}, \underline C} w^{-1})$ for $w \in \breve{W}_J$. This observation, together with Theorem \ref{thm:std quad bijective to theta conjugacy class}, gives a canonically defined map
\begin{equation} \label{eq: conj class of G to conj class of M}
    \breve{W}/_{\theta}\breve{W} \longrightarrow \bigsqcup_{\substack{J \subseteq \breve{\BS}_0 \\ \theta_0(J)=J}} B(M_J, G, \theta), \quad \mathcal{O} \mapsto (M_J, [\underline{x}, \mathcal{O}_{M, \underline{x}, \underline C}]).
\end{equation}
Moreover, because Theorem \ref{thm:std quad bijective to theta conjugacy class} preserves straight classes, this map restricts to
\begin{equation} \label{eq: conj class of G to conj class of M-2}
    \breve{W}\sslash_{\theta}\breve{W} \longrightarrow \bigsqcup_{\substack{J \subseteq \breve{\mathbb{S}}_0 \\ \theta_0(J)=J}} B(M_J, G, \theta)_{\mathrm{str}}, \quad \mathcal{O} \mapsto (M_J, [\underline{x}, \mathcal{O}_{M, \underline{x}}]),
\end{equation}
where $B(M_J, G, \theta)_{\mathrm{str}}$ is the subset consisting of the equivalence classes of $(\underline{x}, \mathcal{O}_{M, \underline{x}})$ such that $\mathcal{O}_{M, \underline{x}} \, (= \mathcal{O}_{M, \underline{x},\{1\}})$ is the straight $\theta_{\underline{x}}$-conjugacy class of the unit element in $\breve{W}_J$. 

\subsection{Lusztig--Spaltenstein algorithm}
\label{SS:LS algorithm}
For later purposes, we need to analyze how two subsets of $\breve \BS$ are conjugate.
First we introduce the following notation. For $I,I'\subseteq\breve\BS$, we write ${}^{I'}\breve W^I$ for the set of minimal-length representatives of $W_{I'}\backslash\breve W/W_I$, and similarly for ${}^{I'}\breve W_a^I$. 

It is convenient to introduce a groupoid $\Gamma^\th(\breve W)$, or simply $\Gamma^\th$.
Its objects are $\th$-stable spherical subsets $I\subset\breve\BS$. Its morphisms from $I$ to $I'$ are
\begin{equation}\label{eq: mor from I to I'}
 {}_{I'}\Gamma_{I}^\th
 :=\{w\in{}^{I'}\breve W^I\mid \th(w)=w,\; wIw^{-1}=I'\}.
\end{equation}
Composition is multiplication in $\breve W$. For
$v\in{}_{I'}\Gamma_{I}^\th$ and $u\in{}_{I''}\Gamma_{I'}^\th$, the composite
is $uv\in{}_{I''}\Gamma_{I}^\th$. Indeed, a minimal length representative
conjugating $I$ to $I'$ carries the positive roots of $W_I$ onto
those of $W_{I'}$. This property is preserved by composition and
inversion. Write
\begin{equation}\label{eq: automorphism of I}
 \Gamma_I^\th:={}_I\Gamma_{I}^\th
 \cong \bigl(N_{\breve W}(W_I)/W_I\bigr)^\th
\end{equation}
for the automorphism group of $I$. 
Whenever ${}_{I'}\Gamma_{I}^\th$ is nonempty, it is a $\Gamma_{I'}^\th\mbox{-}\Gamma_I^\th$-bitorsor.

\begin{definition}\label{def:theta-elementary-conjugator}
    Let $I_1 \subset I$ be $\th$-stable spherical subsets of $\breve \BS$ such that $I \setminus I_1$ is a single $\th$-orbit of $\breve \BS$. Set $w = w_{0, I}w_{0,I_1}$ and $I_2 := w I_1 w^{-1} \subseteq \breve \BS$. We call $w\in {}_{I_2}\Gamma_{I_1}^\th$ an \emph{elementary conjugator} and write $I_1 \overset{w}{\sim}_\th I_2$.
\end{definition} 

We have the following $\th$-variation of the Lusztig--Spaltenstein algorithm.

\begin{proposition}\label{prop:LSalgo-th}
Let $I, I'$ be $\th$-stable spherical subsets of $\breve \BS$ and $w\in {}_{I'}\Gamma_I^{\th}$. Then there exists a decomposition of $w$ as a length-additive product
\begin{align*}
    w = w_1 \cdots w_n \t
\end{align*}
such that $\t \in \breve \Omega^\th$ and $\t(I) \overset{w_n}{\sim}_\th I_1 \overset{w_{n-1}}{\sim}_\th \cdots \overset{w_1}{\sim}_\th I'$.
\end{proposition} 

\begin{proof}
    We have the semidirect product decompositions
    \begin{gather*}
        \breve W=\breve W_a \rtimes \breve \Omega; \\
        \breve W^\th=\breve W_a^\th \rtimes \breve \Omega^\th. 
    \end{gather*}
The affine Weyl group $\breve W_a$ is a Coxeter group with the set of simple reflections $\breve \BS$.  By \cite[Theorem A.8]{Lus-hecke}, $\breve W^\th_a$ is an affine Weyl group and the set of simple reflections $\breve \BS'$ in $\breve W^\th_a$ is in natural bijection with the set of spherical $\th$-orbits of $\breve \BS$. Moreover, there is a natural bijection between the $\th$-stable spherical subsets of $\breve \BS$ and the spherical subsets of $\breve \BS'$. We denote this bijection by $J \mapsto [J]:=J/\<\th\>$. Moreover, via the natural embedding $\breve W_a^\th \to \breve W_a$, the longest element associated with the spherical subset $[J]$ is $w_{0, J}$. By
\cite[Theorem~A.9]{Lus-hecke}, the length function of $\breve W_a$ restricts to a
positive weight function on $\breve W_a^\th$, so a factorization is
length-additive in $\breve W_a$ if and only if it is
length-additive in $\breve W_a^\th$.

Now write $w=w' \t$ for some $w' \in \breve W_a^\th$ and $\t \in \breve \Omega^\th$. Then $I'=w' \t(I) (w')^{-1}$, which implies $[I']=w' [\t(I)] (w')^{-1}$.
Since $w'$ is minimal on the left for $I'$ and on the right for $\t(I)$, the weight-function property gives the same minimality for $[I']$ and $[\t(I)]$ in $\breve W_a^\th$. The assertion now follows by applying the ordinary Lusztig--Spaltenstein algorithm \cite[Lemma~2.12]{LS79} (see also \cite[Proposition~5.5]{De82}) to $w'$ in this fixed Coxeter group.
\end{proof}

We now compare the length-additive factorizations in Proposition \ref{prop:LSalgo-th}. 

Let $J\subset K$ be two $\th$-stable spherical subsets such that
$K\setminus J$ consists of two $\th$-orbits $I_1,I_2$.
Put $J'=w_{0,K}Jw_{0,K}^{-1}$. Then
$w_{0,K}w_{0,J}\in{}_{J'}\Gamma_J^\th\cap W_K^\th$ has exactly two length-additive factorizations into
elementary conjugators from $J$ to $J'$ in $W_K$.
Their rightmost factors are 
$w_{0,J\cup I_1}w_{0,J}$ and $w_{0,J\cup I_2}w_{0,J}$, respectively.
This follows from \cite[Theorem~2.4]{BH99}, in the formulation of
\cite[Theorem~3.4(1)]{Nuida11}, applied to the folded Coxeter
system $W_K^\th$ as in the proof of Proposition \ref{prop:LSalgo-th}.

Now consider a word in composable elementary conjugators, with a possible length-zero factor on the right. If one of the two expressions for $w_{0,K}w_{0,J}$ occurs as a consecutive subword, we may replace it by the other. We call this replacement a \emph{generalized braid move}.

\begin{corollary}\label{cor:relations-elementary-conjugators}
Let $w\in{}_{I'}\Gamma_I^\th$, and suppose we write
\[
    w=a_1\cdots a_r\tau=b_1\cdots b_s\tau',
\]
where $a_1\cdots a_r\tau$ is a length-additive factorization as in Proposition~\ref{prop:LSalgo-th}, and $b_1\cdots b_s\tau'$ is another (not necessarily length-additive) word with $\tau'$ length zero and each $b_i$ an elementary conjugator. Then $\tau=\tau'$, and the word
$b_1\cdots b_s$ can be transformed into $a_1\cdots a_r$ by a sequence of generalized braid moves and deletions of adjacent inverse elementary conjugators.
\end{corollary}

\begin{proof}
Note that the length-zero part is determined by the image of $w\in\breve W$ in $\breve \Omega$. Thus $\tau=\tau'$ and after replacing $w$ by $w\tau^{-1}$ we may assume that $w\in \breve W_a$.

As in Proposition~\ref{prop:LSalgo-th}, a factorization is length-additive in $\breve W_a$ if and only if it is length-additive in the Coxeter system $\breve W_a^{\th}$. We can apply \cite[Proposition~4.4(2)]{Nuida11} to this Coxeter system to conclude.
\end{proof}

\section{Newton stratification of loop groups}
\label{sec:Newton-strata-and-D-LG-decomposition}

In this section, we establish our main geometric results on the (twisted) adjoint quotient of the loop group. Specifically, we construct the Newton stratification of this quotient and relate each Newton stratum of $G$ to a basic Newton stratum of a Levi subgroup. To regard the (twisted) adjoint quotient of the loop group and the Newton strata as  algebro-geometric objects, we refer to Section \ref{subsec:geometric objects}.

\subsection{Loop groups}
\label{subsec:loop-groups}
Let $LG$ be the loop group of $G$ and $\iw \subset LG$ the Iwahori subgroup associated with $\CI$. We recall the definitions in two cases:

\begin{enumerate}[label=(\roman*)]
    \item \textbf{Equal characteristic} ($\charac k = \charac F$). Choose a uniformizer $\varpi \in \CO_F$ so that $\CO_F \simeq k[[\varpi]]$ and $F \simeq k((\varpi))$. Then $F$ is a $k$-algebra, and we define:
    \begin{equation*}
        LG, \, \iw:\Aff \ra \Spc, \quad LG(A):= G(A((\varpi))), \quad \iw(A):= \CI(A[[\varpi]]).
    \end{equation*}
    \item \textbf{Mixed characteristic} ($p = \charac k \neq \charac F = 0$). Define:
    \begin{gather*}
        LG, \, \iw:\Affperf \ra \Spc, \quad LG(A):= G(W_{\CO_F}(A)[1/p]), \\ \iw(A):=L^+\CI(A):=\CI(W_{\CO_F}(A)),
    \end{gather*}
    where $W_{\CO_F}(A) := W(A) \otimes_{W(k)} \CO_F$ and $W(A)$ is the ring of Witt vectors of a $k$-algebra $A$.
\end{enumerate}

In mixed characteristic, the positive loop functor $L^+(-)$ admits a canonical deperfection via Greenberg's realization functor $L^+_p(-)$; see \cite[\S 1.1.1]{Zhu-mixed}.

Now consider an endomorphism of group ind-schemes
\begin{equation}\label{eq: theta automorphism}
\th: LG \to LG
\end{equation}
satisfying the following conditions:

\begin{enumerate}
    \item The induced endomorphism on $LG(k) = \breve G$ (still denoted $\th$) is an automorphism preserving $\breve I$ and $S(F)$, and the induced action on $\breve W$ has finite order.
    \item For any open compact subgroup $K \subset \breve G$ such that $K$ and $\th(K)$ are schematic (i.e., arise as $\CO_F$-points of smooth affine integral models $\CG_K$ and $\CG_{\th(K)}$ of $G$), the restriction $\th: L^+\CG_K \to L^+\CG_{\th(K)}$ is a pro-algebraic group homomorphism. In mixed characteristic, we further assume this restriction is the perfection of a homomorphism $\th_K: L_p^+\CG_K \to L_p^+\CG_{\th(K)}$.
\end{enumerate}

\begin{example}\label{example of theta}
\begin{enumerate}
\item  The identity map $\th = \id$ satisfies these assumptions. More generally, for any $g \in N_{\breve G}(S) \cap N_{\breve G}(\breve I)$, the conjugation $\th = \Ad_g$ satisfies these assumptions. 
\item Suppose $F=k((\varpi))$ and let $q\in k^{\times}$. Then the automorphism of $LG$ induced by $F\to F, \varpi\mapsto q\varpi$ satisfies these assumptions. 
\item\label{example of theta-3} If $G = G_0 \otimes_{F_0} F$ for a discretely valued complete local field $F_0$ with finite residue field $k_0$, then $LG = LG_0 \otimes_{k_0} k$ admits a $k_0$-Frobenius endomorphism $\th$, which satisfies the assumptions. 
\end{enumerate}
\end{example}

Given such $\th$, we consider the $\th$-twisted conjugation action of $LG$ on itself, defined as above. In the following, we work uniformly in equal or mixed characteristics unless stated otherwise. We will also use $B(G,\th)$ to denote $\breve W \sslash_{\th} \breve W$ for the partially ordered set of ($\th$-twisted) Newton points.

\subsection{Newton strata: set-theoretic definition}
\label{subsec:recollection-set}

As a preparation to define the algebro-geometric Newton stratification of $LG$, we first study the Newton decomposition of its $k$-points.

\subsubsection{Set-theoretic Newton strata} \label{subsubsec:set-theoretic-Newton-strata}
We first recall the decomposition of $\breve G$ into a disjoint union of subsets, called the Newton strata, following \cite{HN1}. This decomposition satisfies two key properties:
\begin{itemize}
    \item Each Newton stratum is stable under the $\th$-twisted conjugation action of $\breve G$;
    \item The Newton strata are indexed by the set of straight $\th$-conjugacy classes of $\breve W$.
\end{itemize}

The construction is as follows. For $\CO \in B(G,\th)$, i.e., a straight $\th$-conjugacy class $\CO \subset \breve W$, choose a minimal length element $w \in \CO$ and a lift $\dot{w} \in \breve G$ of $w$. Define the \emph{Newton stratum} associated with $\CO$ as the $\th$-twisted conjugation orbit:
\[
\breve G_\CO = \breve G \cdot_\th (\breve I \dot{w} \breve I).
\]
By \cite[\S 3.2]{HN-Newton}, this definition is independent of the choices of $w$ and its lift $\dot{w}$. Moreover, \cite[Theorem 3.2]{HN-Newton} establishes the set-theoretic \emph{Newton decomposition}:
\[
\breve G = \bigsqcup_{\CO \in B(G,\th)} \breve G_\CO.
\]

\subsubsection{A stabilization property of \texorpdfstring{$\th$}{th}-twisted conjugation}\label{subsec:set-theoretic}
We prove a stabilization property of $\th$-twisted conjugation which will be used in Section \ref{subsec:construction-Newton}.

We begin by setting up some notation. For each $w \in \breve W$, define the closure of the Bruhat cell:
\[
\overline{\breve I \dot{w} \breve I} = \bigcup_{w' \le w} \breve I \dot{w}' \breve I.
\]
For any $n \in \mathbb{N}$ and subset $\Gamma \subseteq \breve \Omega$, let
\[
\breve G^{\le n}_{\Gamma} := \bigcup_{\substack{w \in \breve W_a \Gamma \\ \ell(w) \le n}} \breve I \dot{w} \breve I.
\]
When $\Gamma = \breve \Omega$, we simply write $\breve G^{\le n}$. In particular, note that
\[
\breve G^{\le n}_1 = \bigcup_{\substack{w \in \breve W_a \\ \ell(w) \le n}} \breve I \dot{w} \breve I = \breve G^{\le n} \cap \breve G_1.
\]

The following proposition describes the structure of $\th$-twisted conjugation orbits and their stabilization properties.

\begin{proposition}\label{prop:orbit-stabilization}
    Let $w \in \breve W$. Then:
    \begin{enumerate}
        \item \label{item:k-points-GO-closure} $\breve G \cdot_\th \overline{\breve I \dot{w} \breve I} = \bigsqcup_{\CO \preccurlyeq w} \breve G_{\CO}$.
        \item \label{item:level-n-enough-for-Iwahori-cell} For any $w' \in \breve W$, there exist $n \in \mathbb{N}$ and a finite subset $\Gamma \subseteq \breve \Omega$ such that
        \[
        \breve G^{\le n}_{\Gamma} \cdot_\th \overline{\breve I \dot{w} \breve I} \cap \breve I \dot{w}' \breve I = \breve G \cdot_\th \overline{\breve I \dot{w} \breve I} \cap \breve I \dot{w}' \breve I.
        \]
    \end{enumerate}
\end{proposition}

Before proving this proposition, we note an immediate consequence:

\begin{corollary}\label{cor:second-def-of-Newton-stratum}
    Let $w$ be a $\th$-straight element in a straight $\th$-conjugacy class $\CO$. Then
    \[
    \breve G \cdot_\th \overline{\breve I \dot{w} \breve I} = \breve G_{\CO} \sqcup \bigl( \bigcup_{w' < w} \breve G \cdot_\th \overline{\breve I \dot{w}' \breve I} \bigr).
    \]
\end{corollary}

Proposition \ref{prop:orbit-stabilization} also implies the admissibility of Newton strata. Recall from \cite[\S 2.5]{He-Hecke-algebras} that a subset $X \subseteq \breve G$ is \emph{admissible} if for every $w \in \breve W$, there exists $n \in \mathbb{N}$ such that $X \cap \breve I \dot{w} \breve I$ is stable under the right action of $\breve I_n$.

\begin{corollary}\label{cor:adm}
    For any straight $\th$-conjugacy class $\CO$ of $\breve W$, the Newton stratum $\breve G_{\CO}$ is an admissible subset of $\breve G$.
\end{corollary}

\begin{proof}
While this will also follow from Theorem \ref{thm:Newton-stratum} \eqref{item:Newton-strata-k-points} via noetherian approximation, we provide a more elementary and explicit argument here.

Let $w$ be a $\th$-straight element in $\CO$. By Proposition \ref{prop:orbit-stabilization} \eqref{item:k-points-GO-closure},
    \[
    \breve G \cdot_\th \overline{\breve I \dot{w} \breve I} = \bigsqcup_{\CO' \preccurlyeq w} \breve G_{\CO'}.
    \]
    By Proposition \ref{prop:orbit-stabilization} \eqref{item:level-n-enough-for-Iwahori-cell}, for any $w' \in \breve W$, there exists $n \in \mathbb{N}$ such that
    \[
    \breve I \dot{w}' \breve I \cap \bigl( \bigsqcup_{\CO' \preccurlyeq w} \breve G_{\CO'} \bigr) = \breve I \dot{w}' \breve I \cap \bigl( \breve G^{\le n} \cdot_\th \overline{\breve I \dot{w} \breve I} \bigr).
    \]
    For any $g \in \breve G^{\le n}$, we have $\th(g) \breve I \th(g)^{-1} \supset \breve I_n$, so $\breve G^{\le n} \cdot_\th \overline{\breve I \dot{w} \breve I}$ is stable under the right action of $\breve I_n$. Hence, $\breve I \dot{w}' \breve I \cap \bigl( \bigsqcup_{\CO' \preccurlyeq w} \breve G_{\CO'} \bigr)$ is stable under right multiplication by $\breve I_n$.

Similarly, $\breve I \dot{w}' \breve I \cap \bigl( \bigsqcup_{\CO' \preccurlyeq w, \CO' \neq \CO} \breve G_{\CO'} \bigr)$ is stable under right multiplication by $\breve I_{n'}$ for some $n' \in \mathbb{N}$. Therefore, $\breve I \dot{w}' \breve I \cap \breve G_{\CO}$ is stable under right multiplication by $\breve I_{\max\{n, n'\}}$, proving that $\breve G_{\CO}$ is admissible.
\end{proof}

\subsubsection{Minimal length element case}\label{sec:step-1} We now analyze the case where $w$ is a minimal length element in its $\th$-conjugacy class. By Theorem \ref{thm:ux}, there exists an admissible triple $(x, K, C)$ and a minimal length element $u$ of $C$ such that $w \approx_\th ux$. Let $\CO$ denote the $\th$-conjugacy class of $x$; note that $\CO$ is straight. By definition, $\CO \preccurlyeq ux$ and hence $\CO \preccurlyeq w$.

By the definition of the relation $\approx_\th$, there exists a sequence
\[
w = w_1 \xra[\th]{s_1} w_2 \xra[\th]{s_2} \cdots \xra[\th]{s_{n-1}} w_n = ux,
\]
where $s_1, \ldots, s_{n-1} \in \breve \BS$ and $w_1, \ldots, w_n \in \breve W$ satisfy
\[
\ell(w) = \ell(w_1) = \cdots = \ell(w_{n-1}) = \ell(w_n) = \ell(ux).
\]
For each $1 \le i \le n-1$, any element in $\breve I \dot{w}_i \breve I$ is $\th$-conjugated by an element of $\breve I \dot{s}_i \breve I$ to an element in $\breve I \dot{w}_{i+1} \breve I$.

Now let $\breve P$ be the parahoric subgroup of $\breve G$ generated by $\breve I$ and the elements $\dot{z}$ for $z \in W_K$. Let $U_{\breve P}$ denote the pro-unipotent radical of $\breve P$, and let $\overline{\breve P} = \breve P/U_{\breve P}$ be its reductive quotient. Since $\Ad_x \th(K) = K$, the map
\[
\bar{\th}_x: \overline{\breve P} \to \overline{\breve P}, \quad \bar{p} \mapsto \dot{x} \th(\bar{p}) \dot{x}^{-1}
\]
defines an automorphism of $\overline{\breve P}$. By our assumptions on $\th$, this arises from an endomorphism of the underlying algebraic group. Moreover, $\breve I/U_{\breve P}$ is a $\bar{\th}_x$-stable Borel subgroup of $\overline{\breve P}$.

By Steinberg's theorem, we have the decomposition
\[
\overline{\breve P} = \left\{ \bar{p} \bar{p}' \bar{\th}_x(\bar{p})^{-1} \mid \bar{p} \in \overline{\breve P}, \, \bar{p}' \in \breve I/U_{\breve P} \right\}.
\]
This implies the containment
\[
\breve I \dot{u} \dot{x} \breve I \subset \breve P \dot{x} \breve I = \left\{ p p' \dot{x} \th(p)^{-1} \mid p \in \breve P, \, p' \in \breve I \right\}.
\]
In other words, 

(a) every element of $\breve I \dot{u} \dot{x} \breve I$ is $\th$-conjugated by an element of $\breve P$ to an element of $\breve I \dot{x} \breve I$. In particular, 

(b) every element of  $\breve P$ is $\th$-conjugate to an element of $\breve I$. 

Let $w_K$ denote the longest element of $W_K$. Then we have the decomposition
\[
\breve P = \bigsqcup_{z \in W_K} \breve I \dot{z} \breve I \subset \breve G^{\le \ell(w_K)}.
\]
We now establish three key properties:

\begin{enumerate}[label={(\alph*)}, start=3]
    \item $\breve I \dot{w} \breve I \subset \breve G_{\CO}$.
    \item $\breve I \dot{w} \breve I \subset \breve G^{\le (n+\ell(w_K))}_1 \cdot_\th (\breve I \dot{x} \breve I)$.
\end{enumerate}

Now let $x'$ be another $\th$-straight element in $\CO$. By Theorem \ref{min-str}, there exists $\tau \in \breve \Omega$ such that $x \approx_\th \tau x' \th(\tau)^{-1}$, meaning that
\[
\tau x \th(\tau)^{-1} \to_\th x' \to_\th \tau x \th(\tau)^{-1}.
\]
Hence there exists $n' \in \mathbb{N}$ such that
\[
\breve I \dot{x} \breve I \subset \breve G^{\le n'}_{\{\tau\}} \cdot_\th (\breve I \dot{x}' \breve I).
\]
This yields our third key property:

\begin{enumerate}[label={(\alph*)},start=5]
    \item For any $\th$-straight element $x'$ in $\CO$, there exist $m \in \mathbb{N}$ and $\tau \in \breve \Omega$ such that
    \[
    \breve I \dot{w} \breve I \subset \breve G^{\le m}_{\{\tau\}} \cdot_\th (\breve I \dot{x}' \breve I).
    \]
\end{enumerate}

\subsubsection{Inductive procedure}\label{sec:ind}
We now proceed by induction on $\ell(w)$ to prove:
\begin{enumerate}[label={(\alph*)}]
    \item $\breve I \dot{w} \breve I \subset \bigsqcup_{\CO \preccurlyeq w} \breve G_{\CO}$.
    \item For any $\th$-straight element $x$, there exist $m \in \mathbb{N}$ and a finite subset $\Gamma \subseteq \breve \Omega$ such that
    \[
    \breve I \dot{w} \breve I \cap \breve G_{\CO_x} \subset \breve G^{\le m}_{\Gamma} \cdot_\th (\breve I \dot{x} \breve I).
    \]
\end{enumerate}

The base case, where $w$ is a minimal length element in its $\th$-conjugacy class, was established in Section \ref{sec:step-1}. Now assume $w$ is not of minimal length in its $\th$-conjugacy class. By Theorem \ref{ux}, there exists a sequence $w=w_1 \xra[\th]{s_1} w_2 \xra[\th]{s_2} \cdots \xra[\th]{s_{n-1}} w_n$, where $s_1, \ldots, s_{n-1} \in \breve \BS$, $w_1, \ldots, w_n \in \breve W$ with $\ell(w)=\ell(w_1)=\cdots=\ell(w_{n-1})>\ell(w_n)$. For any $i<n-1$, any element in $\breve I \dot w_i \breve I$ is $\th$-conjugated by an element in $\breve I \dot s_i \breve I$ to an element in $\breve I \dot w_{i+1} \breve I$.

Similarly, any element in $\breve I \dot{w}_{n-1} \breve I$ is $\th$-conjugated by an element of $\breve I \dot{s}_{n-1} \breve I$ to an element in either $\breve I \dot{w}_n \breve I$ or $\breve I \dot{w}'_n \breve I$, where $w'_n = s_{n-1} w_{n-1}$. Therefore,
\[
\breve I \dot{w} \breve I \subset \breve G^{\le n} \cdot_\th \bigl( \breve I \dot{w}_n \breve I \sqcup \breve I \dot{w}'_n \breve I \bigr).
\] 

Note that $\ell(w_n) = \ell(w) - 2$ and $\ell(w'_n) = \ell(w) - 1$, so both are strictly less than $\ell(w_{n-1}) = \ell(w)$. By the inductive hypothesis,
\[
\breve G \cdot_\th (\breve I \dot{w}_n \breve I) \cup \breve G \cdot_\th (\breve I \dot{w}'_n \breve I) \subset \bigsqcup_{\substack{\CO \preccurlyeq w_n \\ \text{or } \CO \preccurlyeq w'_n}} \breve G_{\CO}.
\]
Since $w_n < w_{n-1}$ and $w'_n < w_{n-1}$, any $\CO$ with $\CO \preccurlyeq w_n$ or $\CO \preccurlyeq w'_n$ must satisfy $\CO \preccurlyeq w_{n-1}$. By \cite[Proposition 2.4]{He-KR}, it follows that $\CO \preccurlyeq w$. Therefore,
\[
\breve I \dot{w} \breve I \subset \bigsqcup_{\CO \preccurlyeq w} \breve G_{\CO},
\]
which establishes part (a).
 
Let $x$ be a $\th$-straight element with $\CO_x \preccurlyeq w$. By the inductive hypothesis, there exist $n' \in \BN$ and finite subsets $\Gamma_1,\Gamma_2 \subseteq \breve \Omega$ such that $\breve I \dot w_n \breve I \cap \breve G_{\CO_x} \subset \breve G^{\le n'}_{\Gamma_1} \cdot_\th (\breve I \dot x \breve I)$ and $\breve I \dot w'_n \breve I \cap \breve G_{\CO_x} \subset \breve G^{\le n'}_{\Gamma_2} \cdot_\th (\breve I \dot x \breve I)$. Since $\breve I \dot w \breve I \subset \breve G^{\le n}_1 \cdot_\th (\breve I \dot w_n \breve I \sqcup \breve I \dot w'_n \breve I)$, we conclude that $\breve I \dot w \breve I \cap \breve G_{\CO_x} \subset \breve G^{\le (n+n')}_{\Gamma_1 \cup \Gamma_2} \cdot_\th (\breve I \dot x \breve I)$, which establishes part (b) and completes the induction.

\subsubsection{Proof of Proposition \ref{prop:orbit-stabilization}} 
We now complete the proof of Proposition \ref{prop:orbit-stabilization}. 

By Section \ref{sec:ind}(a), for any $y \le w$, we have
\[
\breve G \cdot_{\th} (\breve I \dot{y} \breve I) \subset \bigsqcup_{\CO \preccurlyeq y} \breve G_{\CO}.
\]
Since $\CO \preccurlyeq y$ implies $\CO \preccurlyeq w$, it follows that
\[
\overline{\breve I \dot{w} \breve I} = \bigsqcup_{y \le w} \breve I \dot{y} \breve I \subset \bigsqcup_{\CO \preccurlyeq w} \breve G_{\CO}.
\]

Conversely, if $\CO \preccurlyeq w$, then there exists a minimal length element $y \in \CO$ with $y \le w$. By definition, $\breve G_{\CO} = \breve G \cdot_\th (\breve I \dot{y} \breve I)$. Therefore,
\[
\bigsqcup_{\CO \preccurlyeq w} \breve G_{\CO} \subset \bigcup_{y \le w} \breve G \cdot_\th (\breve I \dot{y} \breve I) = \breve G \cdot_\th \overline{\breve I \dot{w} \breve I}.
\]
This establishes the equality in part (1).

Let $\CO \preccurlyeq w$ and let $x$ be a $\th$-straight element in $\CO$. By definition, there exists a minimal length element $x' \in \CO_x$ with $x' \le w$. By Section \ref{sec:step-1}, since $x$ is $\th$-straight, there exist $k \in \mathbb{N}$ and $\tau \in \breve \Omega$ such that
\[
\breve I \dot{x} \breve I \subset \breve G^{\le k}_{\{\tau\}} \cdot_\th (\breve I \dot{x}' \breve I) \subset \breve G^{\le k}_{\{\tau\}} \cdot_\th \overline{\breve I \dot{w} \breve I}.
\]

By Section \ref{sec:ind}(b), there exist $m \in \mathbb{N}$ and a finite subset $\Gamma \subseteq \breve \Omega$ such that
\[
\breve I \dot{w}' \breve I \cap \breve G_{\CO} \subset \breve G^{\le m}_{\Gamma} \cdot_\th (\breve I \dot{x} \breve I).
\]
Combining these containments, we obtain
\[
\breve I \dot{w}' \breve I \cap \breve G_{\CO} \subset \breve G^{\le (k+m)}_{\Gamma'} \cdot_\th \overline{\breve I \dot{w} \breve I},
\]
where $\Gamma' = \{z\tau \mid z \in \Gamma\}$.

Since the set $\{\CO \preccurlyeq w\}$ is finite, we can choose $n \in \mathbb{N}$ and a finite subset $\Gamma'' \subseteq \breve \Omega$ such that
\[
\breve G \cdot_\th \overline{\breve I \dot{w} \breve I} \cap \breve I \dot{w}' \breve I = \bigsqcup_{\CO \preccurlyeq w} \breve I \dot{w}' \breve I \cap \breve G_{\CO} \subset \breve G^{\le n}_{\Gamma''} \cdot_\th \overline{\breve I \dot{w} \breve I}.
\]
This completes the proof of part (2).

\subsection{Newton strata: algebro-geometric definition}
\label{subsec:construction-Newton}

Let $LG_{\mathrm{red}}\subset LG$ be the reduced sub-ind-scheme of $LG$. It is a closed subgroup of $LG$.
The main goal of this subsection is to prove the following theorem.

\begin{theorem}
    \label{thm:Newton-stratum}
    Let $\CO$ be a straight $\th$-conjugacy class of $\breve W$. Then there exists a finitely presented locally closed embedding $\imath_{\CO}: LG_{\CO} \hookrightarrow LG$ with $LG_{\CO}$ reduced such that:
    \begin{enumerate}
        \item \label{item:Newton-strata} The embedding factors as:
        \begin{equation}
            \label{eq:inclusion-Newton-strata-in-LG}
            \begin{tikzcd}
                LG_{\CO} \ar[r, hook, "\jmath_{\CO}"] & 
                LG_{\overline{\CO}} \ar[r, hook, "\imath_{\overline{\CO}}"] & 
                LG
            \end{tikzcd}
        \end{equation}
        where $\imath_{\overline{\CO}}$ is a finitely presented closed embedding and $\jmath_{\CO}$ is a quasi-compact open embedding with dense image;
        \item \label{item:Newton-strata-k-points} The $k$-points satisfy:
        \[
        LG_{\CO}(k) = \breve G_{\CO} \quad \text{and} \quad 
        LG_{\overline{\CO}}(k) = \bigcup_{\CO' \preccurlyeq \CO} \breve{G}_{\CO'};
        \]
        \item \label{item:Newton-strata-LG-stable} Each $LG_{\CO}$ is stable under the $\th$-conjugation by $LG_{\mathrm{red}}$;
        \item \label{item:finite-Newton-strata} For each finite downward-closed subset $\mathsf{S} \subset B(G,\th)$, there is a finitely presented closed embedding $\imath_{\mathsf{S}}:LG_{\mathsf{S}} \hra LG$, such that
        \begin{equation}
            \label{eq:LGred-is-colimit-of-LGS}
            \colim_{\mathsf{S}} LG_{\mathsf{S}} \simeq LG_{\mathrm{red}},
        \end{equation}
        where the colimit is over these subsets.
    \end{enumerate}
\end{theorem}

Before proceeding with the proof, we make several remarks. First, in the mixed characteristic case, we work in the context of perfect algebraic geometry, where finitely presented morphisms should be interpreted as perfectly finitely presented morphisms. 

Second, since we are working outside traditional finite-type algebraic geometry, $k$-points alone do not typically determine the underlying schemes. The crucial technical point is the finite presentation of both $\jmath_{\CO}$ and $\imath_{\overline{\CO}}$. Once this is established, one sees easily that $LG_{\CO}$ is an indscheme, and condition \eqref{item:Newton-strata-k-points} uniquely determines $LG_{\CO} \subset LG_{\overline{\CO}}$ as locally closed subspaces of $LG$.

\subsubsection{The closed scheme \texorpdfstring{$LG_{\le [w]_{\theta}}$}{LGwth}}
\label{subsubsec:LG-th-as-a-scheme}
Let $\Fl := LG/\iw$ be the affine flag variety of $G$. For each $w \in \breve W$, let 
\[
\begin{tikzcd}
    \Fl_w \ar[r, hook, "j_w"] & 
    \Fl_{\le w} \ar[r, hook, "i_{\le w}"] & 
    \Fl
\end{tikzcd}
\]
be the corresponding locally closed embedding of the Schubert cell into the Schubert variety. We write $i_w = i_{\le w} \circ j_w$.

Let $LG_{(\le) w}$ be the inverse image of $\Fl_{(\le) w}$ under the projection $LG\to \Fl$. Then $LG_{(\le) w}$ is an $\iw$-torsor over $\Fl_{(\le) w}$, and therefore is a qcqs scheme. In addition, $LG_{(\le) w}\to LG$ is an fp (locally) closed embedding, still denoted by $i_{(\le) w}$, and the inclusion $LG_w\subset LG_{\le w}$ is affine, still denoted by $j_w$. Note that $LG_w(k)=\breve I\dot w\breve I$ and $LG_{\le w}(k)=\overline{\breve I\dot w\breve I}$.

Write $LG = \colim_i S_i$ with each $S_i$ affine and $S_i \to S_j$ a closed embedding. Then $LG_{\le w} \to LG$ factors through some $LG_{\le w} \to S_i$, so $LG_{\le w}$ is affine, and hence so is $LG_w$. We also have $LG_{\mathrm{red}} = \colim_w LG_{\le w}$, since $\Fl_{\mathrm{red}} = \colim_w \Fl_{\le w}$.

Our first goal is to associate to every $w \in \breve W$ an ind-scheme $LG_{\le [w]_\theta}$ such that the inclusion
\[
i_{\le [w]_{\theta}}: LG_{\le [w]_\theta} \to LG_{\mathrm{red}}
\]
is a finitely presented closed embedding. Informally, $LG_{\le [w]_\theta}$ consists of the $LG$-orbits through $LG_{\le w}$ under the $\theta$-conjugation action. Here is the precise algebro-geometric construction.

Consider the following commutative diagram 
\begin{equation}
    \label{eq:defining-CO-diagram}
    \xymatrix{
    LG_{\le v}\times^{\iw,\Ad_\theta} LG_{\le w}\ar^{i_{\le v}}[r]\ar_{i_{\le w}}[d]&  LG\times^{\iw,\Ad_\theta} LG_{\le w}\ar[rrr]\ar_{i_{\le w}}[d]&&&\frac{LG_{\le w}}{\Ad_\theta \iw}\ar^{i_{\le w}}[d]\\
     LG_{\le v}\times^{\iw,\Ad_\theta} LG\ar^{i_{\le v}}[r]  \ar_-{\beta_{\le v}}^\cong[d]& LG\times^{\iw,\Ad_\theta}LG \ar^-{\al}_-\cong[r]\ar_{\beta}^\cong[d]& LG\times^{\iw} LG       \ar[r]\ar_{m}[d] & \frac{LG\times^{\iw} LG}{\Ad_\theta \iw} \ar^{\overleftarrow{h}}[d]\ar^{\overrightarrow{h}}[r]  &\frac{LG}{\Ad_\theta \iw} \ar^{q}[d] \\
    \Fl_{\le v}\times LG\ar^-{i_{\le v}}[r]& \Fl\times LG\ar^{\pr}[r] &LG \ar[r] & \frac{LG}{\Ad_\theta \iw} \ar^{q}[r] &\frac{LG}{\Ad_\theta LG},
    }
\end{equation}
where 
\begin{itemize}
\item $\overleftarrow{h}$ (resp.\ $\overrightarrow{h}$) is induced by $LG\times LG\to LG,\ (g_1,g_2)\mapsto g_1g_2$ (resp.\ $(g_1,g_2)\mapsto g_2\theta(g_1)$);
\item $\al$ is induced by $LG\times LG\to LG\times LG, \ (g_1,g_2)\mapsto (g_1, g_2\theta(g_1)^{-1})$;
\item $\beta$ is induced by $LG\times LG\to LG\times LG,\ (g_1,g_2)\mapsto (g_1, g_1g_2\theta(g_1)^{-1})$.
\end{itemize}
Note that all commutative squares in this diagram are Cartesian, except for the one witnessing $m \circ \alpha = \pr \circ \beta$. Moreover, by \'etale descent of affine morphisms, $LG_{\le v} \times^{\iw, \Ad_\theta} LG_{(\le) w}$ is affine over $\Fl_{\le v}$, and hence is a qcqs scheme.

It follows that the composed morphism (along the left column and the bottom arrow)
\[
\Ad_\theta^{v,w}: LG_{\le v}\times^{\iw,\Ad_\theta} LG_{\le w}\to LG, \quad (g_1,g_2)\mapsto g_1g_2\theta(g_1)^{-1}
\]
is fp proper. 

For each $m \in \BN$ and finite subset $\Gamma \subseteq \breve \Omega$, we let
\begin{equation}\label{eq: LGmGamma}
    LG^{\le m}_{\Gamma}:= \bigcup_{z \in \breve W_a\Gamma,\,\ell(z) \le m}LG_{\le z}.
\end{equation}
The morphism:
\[
\Ad_{\theta}^{m,\Gamma,w}: LG^{\le m}_{\Gamma}\times^{\iw,\Ad_\theta} LG_{\le w}\to LG
\]
is also fp proper. This means that for every closed embedding $i_{\le u}: LG_{\le u}\to LG$, the base changed morphism
\[
\Ad_{\theta}^{u,m,\Gamma,w}: LG_{\le u} \times_{LG} (LG^{\le m}_{\Gamma}\times^{\iw,\Ad_\theta} LG_{\le w}) \to LG_{\le u}
\]
is an fp proper morphism of qcqs schemes.

By noetherian approximation (\cite[\href{https://stacks.math.columbia.edu/tag/01ZM}{Lemma 01ZM}]{stacks-project} and \cite[Proposition 10.5]{Zhu-tame} in the perfect setting), this morphism arises as the base change of a proper morphism
\begin{equation}
    \label{eq:Noetherian-approximation-factorization}
    C_{u,m,\Gamma,w}^{(n)}\to \Fl_{\le u}^{(n)}:=LG_{\le u}/\iw^{(n)}
\end{equation}
between finite type schemes over $k$, where $n\gg 0$ and $\iw^{(n)}$ is the $n$th principal congruence subgroup of $\iw$. So $\Fl_{\le u}^{(n)}\to \Fl_{\le u}$ is an $\iw/\iw^{(n)}$-torsor.

This morphism factors as
\[
C_{u,m,\Gamma,w}^{(n)} \to Z_{u,m,\Gamma,w}^{(n)} \subset \Fl_{\le u}^{(n)},
\]
where $Z_{u,m,\Gamma,w}^{(n)}$ is the scheme-theoretic image (see \cite[\href{https://stacks.math.columbia.edu/tag/01R7}{Definition 01R7}]{stacks-project}) of (\ref{eq:Noetherian-approximation-factorization}). Then $C_{u,m,\Gamma,w}^{(n)} \to Z_{u,m,\Gamma,w}^{(n)}$ is proper and surjective, and $Z_{u,m,\Gamma,w}^{(n)} \subset \Fl_{\le u}^{(n)}$ is a closed embedding.

Since scheme-theoretic images of quasi-compact morphisms commute with flat base change (\cite[\href{https://stacks.math.columbia.edu/tag/081I}{Lemma 081I}]{stacks-project}), the schematic image of $\Ad_\theta^{u,m,\Gamma,w}$, denoted by $Z_{u,m,\Gamma,w}$, is the base change of $Z_{u,m,\Gamma,w}^{(n)}$ along the projection $LG_{\le u} \to \Fl_{\le u}^{(n)}$. In particular, $\Ad_{\theta}^{u,m,\Gamma,w}$ factors as
\[
LG_{\le u} \times_{LG} \bigl( LG^{\le m}_{\Gamma} \times^{\iw, \Ad_\theta} LG_{\le w} \bigr) \to Z_{u,m,\Gamma,w} \subset LG_{\le u}
\]
with the first morphism surjective, finitely presented, and proper, and the second a finitely presented closed embedding.

Now if $m\le m'$ and $\Gamma \subseteq \Gamma'$ we have the following commutative diagram
\[
\xymatrix{
LG_{\le u} \times_{LG} (LG^{\le m}_{\Gamma}\times^{\iw,\Ad_\theta} LG_{\le w}) \ar[r]\ar[d]& Z_{u,m,\Gamma,w}\ar[r]\ar[d] &LG_{\le u}\ar@{=}[d]\\
LG_{\le u} \times_{LG} (LG^{\le m'}_{\Gamma'}\times^{\iw,\Ad_\theta} LG_{\le w}) \ar[r] & Z_{u,m',\Gamma',w}\ar[r] & LG_{\le u}
}
\]
As the left vertical map is a closed embedding, so is the middle vertical map. In addition, it is fp.

We now require the following lemma. 

\begin{lemma}\label{lem:stabilization}
Fix $u, w \in \breve W$. Then there exist $m \ge 0$ and a finite subset $\Gamma \subseteq \breve \Omega$ such that for every $m' \ge m$ and every finite subset $\Gamma' \supseteq \Gamma$, the morphism
\[
Z_{u,m,\Gamma,w} \to Z_{u,m',\Gamma',w}
\]
is a nilpotent thickening.
\end{lemma}

\begin{proof}
We first note that since $k$-points lift along any finitely presented morphisms, we have
\begin{equation}\label{eq:k-points-Z}
Z_{u,m,\Gamma,w}(k) = \overline{\breve I u \breve I} \cap \bigl( \breve G^{\le m}_{\Gamma} \cdot_{\th} \overline{\breve I w \breve I} \bigr).
\end{equation}
By Proposition \ref{prop:orbit-stabilization} \eqref{item:level-n-enough-for-Iwahori-cell}, for fixed $u$ and $w$, there exist $m \in \mathbb{N}$ and a finite subset $\Gamma \subseteq \breve \Omega$ such that
\begin{equation}
    \label{eq:k-points-of-limit-agree}
    \overline{\breve I u \breve I} \cap (\breve G^{\le m}_{\Gamma}\cdot_{\th}\overline{\breve I w \breve I}) = Z_{u,m,\Gamma,w}(k) \isoarrow Z_{u,m',\Gamma',w}(k) = \overline{\breve I u \breve I} \cap (\breve G^{\le m'}_{\Gamma'}\cdot_{\th}\overline{\breve I w \breve I})
\end{equation}
for every $m' \ge m$ and every finite set $\Gamma' \supseteq \Gamma$. 

Now, both morphisms $Z_{u,m,\Gamma,w} \to Z_{u,m',\Gamma',w} \to LG_{\le u}$ are finitely presented closed embeddings. They arise as the pullbacks of morphisms
\[
Z_{u,m,\Gamma,w}^{(n)} \to Z_{u,m',\Gamma',w}^{(n)} \to LG_{\le u}/\iw^{(n)}
\]
between finite-type schemes over $k$ for some $n \gg 0$. The bijection on $k$-points in \eqref{eq:k-points-of-limit-agree} implies that $Z_{u,m,\Gamma,w}^{(n)}(k) \xrightarrow{\sim} Z_{u,m',\Gamma',w}^{(n)}(k)$, so the morphism $Z_{u,m,\Gamma,w}^{(n)} \to Z_{u,m',\Gamma',w}^{(n)}$ is a nilpotent thickening. Therefore, $Z_{u,m,\Gamma,w} \to Z_{u,m',\Gamma',w}$ is also a nilpotent thickening.
\end{proof}

The above lemma implies that
\[
LG_{\le u, \le [w]_{\theta}} := \colim_{\substack{m \geq 0 \\ \Gamma \subseteq \breve \Omega}} (Z_{u,m,\Gamma,w})_{\mathrm{red}} \subset LG_{\le u}
\]
is a finitely presented closed embedding. In particular, $LG_{\le u, \le [w]_{\theta}}$ is a quasi-compact quasi-separated (qcqs) scheme. For example, $LG_{\le w, \le [w]_{\theta}} = LG_{\le w}$.

Finally, let
\begin{equation}
    \label{eq:defn-of-closed-Newton-strata}
    LG_{\le [w]_{\theta}}:=\colim_{u \in \breve W} LG_{\le u, \le [w]_{\theta}} \subset LG.
\end{equation}
This is an ind-scheme, with the inclusion morphism $LG_{\le [w]_{\theta}}\to LG$ being an fp closed embedding, as desired. By \eqref{eq:k-points-Z}, we have
\[
LG_{\le [w]_\th}(k)= \breve G\cdot_\th \overline{\breve I \dot w\breve I}.
\]

The construction also shows that $LG_{\le [w]_{\theta}}$ is ind-placid. 

Indeed, for each $u$, $LG_{\le u, \le [w]_{\theta}} = \bigcup_{m \geq 0} (Z_{u,m,\Gamma,w})_{\mathrm{red}}$ for finitely many $m$ and $\Gamma \in \breve \Omega$, and it is an $\iw^{(n)}$-torsor over $\bigcup_{m \geq 0} (Z_{u,m,\Gamma,w})_{\mathrm{red}}^{(n)}$ for some $n$, hence placid. Furthermore, it is stable under the $\theta$-conjugation action of $LG$ on itself.

We also have $LG_{\le [w]_{\theta}}\subset LG_{\le [w']}$ if $w\le w'$, and
\begin{equation}\label{eq: presentation loop group by Newton strate}
LG_{\mathrm{red}}=\bigcup_{w \in \breve W} LG_{\le [w]_{\theta}}.
\end{equation}

\subsubsection{The locally closed scheme \texorpdfstring{$LG_{[w]_{\theta}}$}{LGwth}} \label{sec:def-LGCO}
We now construct the locally closed Newton strata. Fix a straight $\th$-conjugacy class $\CO \subset \breve W$ and let $w$ be a $\th$-straight element in $\CO$. Define
\[
LG_{[w]_{\theta}} = LG_{\le [w]_{\theta}} - \bigcup_{w' < w} LG_{\le [w']_{\theta}}.
\]
Then $LG_{[w]_{\theta}} \subset LG_{\le [w]_{\theta}}$ is a quasi-compact open embedding, making $LG_{[w]_{\theta}}$ a placid ind-scheme. By Corollary \ref{cor:second-def-of-Newton-stratum}, we have
\[
LG_{[w]_\th}(k) = \breve G_{\CO}.
\]

We now show that this construction is independent of the choice of straight elements within a conjugacy class. 

\begin{lemma}
If $w$ and $w'$ are $\th$-straight elements in the same $\th$-conjugacy class of $\breve W$, then
\[
LG_{[w]_\theta} = LG_{[w']_\theta}.
\]
\end{lemma}

\begin{proof}
It suffices to show that $LG_{[w]_\theta} \cap LG_{\le u} = LG_{[w']_\theta} \cap LG_{\le u}$ for every $u \in \breve W$. Both intersections are finitely presented locally closed embeddings into $LG_{\le u}$, and thus arise as base changes of locally closed reduced subschemes of $\Fl_{\le u}^{(n)}$ for sufficiently large $n$. 

Since both intersections have the same $k$-points:
\[
LG_{[w]_\theta}(k) \cap LG_{\le u}(k) = LG_{[w']_\theta}(k) \cap LG_{\le u}(k) = LG_{\le u}(k) \cap \breve{G}_{\CO},
\]
the result follows.
\end{proof}

This allows us to make the following well-defined definition:

\begin{definition}
For every straight $\th$-conjugacy class $\CO \subset \breve W$, define
\[
LG_{\CO} = LG_{[w]_\theta},
\]
where $w$ is any $\th$-straight element in $\CO$.
\end{definition}

\begin{remark}\label{rem: parahoric in unit Newton stratum}
     Note that by Section \ref{sec:step-1} (b),  $L^+ \CP \subset LG_{\{1\}}$ for any $\th$-stable parahoric subgroup $L^+\CP$. 
\end{remark}

We conclude with a key technical lemma about the image of the conjugation action on Schubert cells.

\begin{lemma}\label{lem: image of LGw for w straight}
   For every $u$, the composed morphism
\[
LG_{\le u}\times_{LG}(LG_{\Gamma}^{\le m}\times^{\iw,\Ad_\theta} LG_{w})\subset LG_{\le u}\times_{LG}(LG_{\Gamma}^{\le m}\times^{\iw,\Ad_\theta} LG_{\le w})\to LG_{\le u}\cap LG_{\le [w]_\theta}\] 
factors as 
\[
LG_{\le u}\times_{LG}(LG_{\Gamma}^{\le m}\times^{\iw,\Ad_\theta} LG_{w})\to LG_{\le u}\cap LG_{\CO}\subset LG_{\le u}\cap LG_{\le [w]_\theta}.
\]
\end{lemma}
\begin{proof}
We consider the map 
\[
LG_{\le u}\times_{LG}(LG_{\Gamma}^{\le m}\times^{\iw,\Ad_\theta} LG_{w})\times_{LG_{\le u}\cap LG_{\le [w]_\theta}} LG_{\le u}\cap LG_{\CO}\subset LG_{\le u}\times_{LG}(LG_{\Gamma}^{\le m}\times^{\iw,\Ad_\theta} LG_{w}),
\]
which is a quasi-compact open embedding (being the base change of $LG_{\le u} \cap LG_{\CO} \subset LG_{\le u} \cap LG_{\le [w]_\th}$). By Corollary \ref{cor:second-def-of-Newton-stratum}, this map induces a bijection on $k$-points, hence is an isomorphism. The lemma follows.
\end{proof}

\subsubsection{Proof of Theorem \ref{thm:Newton-stratum}}
Given the constructions above, the key remaining step is to establish the closure property: for a $\th$-straight element $w \in \CO$, we have
\[
\overline{LG_{\CO}} = LG_{\le [w]_\theta}.
\]
This amounts to showing that every point $x \in LG_{\le [w]_\theta}$ admits a generalization to a point $\eta \in LG_{[w]_\theta}$.

To prove this, lift $x$ to a point 
\[
x' \in LG_{\le u} \times_{LG} \bigl( LG_{\Gamma}^{\le m} \times^{\iw, \Ad_\theta} LG_{\le w} \bigr).
\]
Since $LG_w \subset LG_{\le w}$ is an open dense embedding, the induced embedding
\[
LG_{\Gamma}^{\le m} \times^{\iw, \Ad_\theta} LG_w \subset LG_{\Gamma}^{\le m} \times^{\iw, \Ad_\theta} LG_{\le w}
\]
is also open and dense. Therefore, after possibly enlarging $u$, the point $x'$ admits a generalization to a point
\[
\eta' \in LG_{\le u} \times_{LG} \bigl( LG_{\Gamma}^{\le m} \times^{\iw, \Ad_\theta} LG_w \bigr).
\]
More precisely, there exists a valuation ring $V$ and a morphism
\[
\Spec V \to LG_{\le u} \times_{LG} \bigl( LG_{\Gamma}^{\le m} \times^{\iw, \Ad_\theta} LG_{\le w} \bigr)
\]
such that the generic point of $\Spec V$ maps to $\eta'$ and the closed point maps to $x'$.

By Lemma \ref{lem: image of LGw for w straight}, the image $\eta$ of $\eta'$ in $LG_{\le u} \cap LG_{\le [w]_\theta}$ actually lies in $LG_{\le u} \cap LG_{\CO}$. Thus, we obtain a morphism $\Spec V \to LG_{\le [w]_\th}$ sending the closed point to $x$ and the generic point to $\eta \in LG_{\le u} \cap LG_{\CO}$. This proves that $\overline{LG_{\CO}} = LG_{\le [w]_\theta}$.

In particular, $LG_{\le [w]_\th}$ is independent of the choice of minimal length element in the straight $\th$-conjugacy class, and we may define
\[
LG_{\overline{\CO}} := LG_{\le [w]_\th} = \overline{LG_{\CO}}.
\]
The identification
\[
LG_{\overline{\CO}}(k) = \bigcup_{\CO' \preccurlyeq \CO} LG_{\CO'}(k)
\]
then follows from Proposition \ref{prop:orbit-stabilization} \eqref{item:k-points-GO-closure}. This completes the proof of parts \eqref{item:Newton-strata} and \eqref{item:Newton-strata-k-points} of the theorem.

Given $\mathsf{S} \subset B(G,\th)$ a finite downward-closed subset, for each $\CO \in \mathsf{S}$ one chooses a $\th$-straight representative $w_{\CO} \in \CO$. Then in the construction \eqref{eq:defn-of-closed-Newton-strata} we can pick a common bound $m$ and $\Gamma$ for all $w_{\CO}$. Thus, define
\[
    \imath_{\mathsf{S}}: LG_{\mathsf{S}} := \colim_{u \in \breve W} LG_{\le u,\mathsf{S}} \hookrightarrow LG,
\]
where $LG_{\le u,\mathsf{S}}$ is the inverse image of a finite union of finitely presented closed subschemes in $\Fl^{(n)}_{\le u}$ for a high enough level $n$  (cf.\ \eqref{eq:Noetherian-approximation-factorization}). Since $\Fl^{(n)}_{\le u}$ is Noetherian, this finite union is finitely presented hence so is $\imath_{\mathsf{S}}$. Finally, notice that the set of finite downward-closed subsets $\mathsf{S} \subset B(G,\th)$ is filtered. By \eqref{eq: presentation loop group by Newton strate}, we obtain part \eqref{item:finite-Newton-strata} of the theorem.

Finally, we prove part \eqref{item:Newton-strata-LG-stable} of the theorem. Let $w$ be a $\th$-straight element in $\CO$. We first show that $LG_{\overline{\CO}}$ is stable under the $\th$-conjugation action of $LG_{\mathrm{red}}$.

Note that both $LG^{\le m}_{\Gamma}$ (see \eqref{eq: LGmGamma}) and $LG_{\le w}$ are reduced affine schemes. The morphism
    \[
    LG^{\le m}_{\Gamma} \times LG_{\le w} \to LG, \quad (h, g) \mapsto h g \th(h)^{-1}
    \]
    factors through $LG_{\le u}$ for some $u \in \breve W$, and therefore factors through $(Z_{u,m,\Gamma,w})_{\mathrm{red}}$. Since $LG_{\mathrm{red}}$ is the union of the $LG_{\Gamma}^{\le m}$, the action map $LG_{\mathrm{red}} \times LG_{\le w} \to LG$
    factors through $LG_{\overline{\CO}}$. Moreover, the resulting map $LG_{\mathrm{red}} \times LG_{\le w} \to LG_{\overline{\CO}}$ is surjective on underlying topological spaces. In particular, for every closed affine subscheme $Z \subset LG_{\overline{\CO}}$, there exist $\Gamma$ and $m$ such that $Z$ is contained in the image of
    \[
    LG_{\Gamma}^{\le m} \times LG_{\le w} \to LG_{\overline{\CO}}.
    \]

We need to show that for every (perfect) commutative $k$-algebra $R$, the action map $LG_{\red}(R)\times LG_{\overline{\CO}}(R)\to LG(R)$ factors through $LG_{\overline{\CO}}(R)\subset LG(R)$. Since $LG_{\overline{\CO}}=\colim Z_i$ is an inductive limit of reduced affine schemes $Z_i$, it suffices to show that for each tautological embedding $g: \Spec R = Z_i \to LG_{\overline{\CO}}$, the map
\begin{equation}\label{eq: Newton strata LG-stable-1}
LG_{\mathrm{red}}(R) \to LG(R), \quad h \mapsto h g \th(h)^{-1}
\end{equation}
factors through $LG_{\overline{\CO}}(R)$. 
    
As mentioned above, there is some $(\Gamma,m)$ such that the map 
\[
\pi:\Spec A:=\Spec R\times_{LG_{\overline\CO}}(LG_{\Gamma}^{\le m}\times LG_{\le w})\to \Spec R
\]
is surjective. Let $\tilde g$ denote the composition $\Spec A\xrightarrow{\pi} \Spec R\xrightarrow{g} LG_{\overline\CO}$, which is an $A$-point of $LG_{\overline\CO}$. Then we see that the map 
    \begin{equation}\label{eq: Newton strata LG-stable-2}
    LG_{\red}(A)\to LG(A), \quad h\mapsto h\tilde{g}\th(h)^{-1}
    \end{equation}
    factors through $LG_{\overline\CO}(A)$. 
    
Note that the two maps \eqref{eq: Newton strata LG-stable-1} and \eqref{eq: Newton strata LG-stable-2} are compatible under the map $\pi:\Spec A\to \Spec R$. Now let $h\in LG_{\red}(R)$ and let $\tilde{h}=hg\th(h)^{-1}\in LG(R)$. We have $\pi(\tilde{h})=\pi(h)\tilde{g}\th(\pi(h))^{-1}\in LG_{\overline\CO}(A)$. 
    
The pair $(\pi,\pi(\tilde{h})): \Spec A\to \Spec R\times LG_{\overline\CO}$ factors through $\Spec A\to \Spec R\times_{\tilde{h},LG} LG_{\overline\CO}$, which is a closed subscheme of $\Spec R$. Since $\Spec A\to \Spec R$ is surjective and $R$ is reduced, this closed subscheme must be $\Spec R$ itself. This means that $\tilde{h}:\Spec R\to LG$ factors through $\Spec R\to LG_{\overline\CO}$, as desired.

This proves that $LG_{\overline{\CO}}$ is stable under the $\th$-conjugation action of $LG_{\mathrm{red}}$.

Since $LG_{\CO}$ is open in $LG_{\overline{\CO}}$, and its complement is a finite union of $LG_{\CO'}$ with $\CO' \preceq \CO$, it follows that $LG_{\CO}$ is also stable under the $\th$-conjugation action of $LG_{\mathrm{red}}$.

This finishes the proof of the Theorem \ref{thm:Newton-stratum}.\qedhere

\subsubsection{Newton decomposition of the (twisted) adjoint quotient of \texorpdfstring{$LG_{\mathrm{red}}$}{LGred}.}

Now consider the \'etale stack $\frac{LG_\red}{\Ad_\th LG_{\red}}$, i.e. the \'etale sheafification of the prestack quotient of $LG_{\red}$ by the $\th$-twisted conjugation action by itself. By the same argument as in \cite[Lemma 3.28]{Zhu-tame}, we see that the natural map
\begin{equation}
    \label{eq: atlas of adjoint quotient}
    q: \frac{LG_{\red}}{\Ad_\th \iw}\to \frac{LG_{\red}}{\Ad_\th LG_{\red}}
\end{equation}
is ind-fp proper. 

By Theorem \ref{thm:Newton-stratum} \eqref{item:Newton-strata-LG-stable}, the stack $\frac{LG_{\red}}{\Ad_{\theta} LG_{\red}}$ contains substacks
\[
\frac{LG_{\mathcal{O}}}{\Ad_{\theta} LG_{\red}} \xrightarrow{\jmath_{\mathcal{O}}} \frac{LG_{\overline{\mathcal{O}}}}{\Ad_{\theta} LG_{\red}} \xrightarrow{\imath_{\overline{\mathcal{O}}}} \frac{LG_{\red}}{\Ad_{\theta} LG_{\red}}.
\]

\begin{corollary}
    \label{cor:Newton-strata-stacks-fp}
    The morphism $\imath_{\overline{\mathcal{O}}}$ is a finitely-presented closed embedding. The morphism $\jmath_{\mathcal{O}}$ is a quasi-compact open embedding.
\end{corollary}
\begin{proof}
    Since the properties of being an fp closed embedding and a quasi-compact open embedding can be checked \'etale locally on the target, the corollary follows from Theorem \ref{thm:Newton-stratum}.
\end{proof}

We call $\frac{LG_{\mathcal{O}}}{\Ad_{\theta} LG_{\red}}$ the Newton stratum of $\frac{LG_{\red}}{\Ad_{\theta} LG_{\red}}$ associated with $\mathcal{O}$.

\begin{proposition}
    \label{prop:minimal-element-stratum-is-a-cover}
    Let $w$ be a minimal length element in $\mathcal{O}$. Then the natural map $LG_{w} \to LG_{\mathcal{O}}$ induces an ind-fp proper and surjective morphism
    \begin{equation}
        \label{eq:minimal-element-stratum-is-a-cover}
        \frac{LG_w}{\Ad_{\theta}\iw} \to \frac{LG_{\mathcal{O}}}{\Ad_{\theta}LG_{\red}}.
    \end{equation}
\end{proposition}

\begin{proof}
Since the morphism $q$ in \eqref{eq: atlas of adjoint quotient} is ind-proper, the composed morphism
    \[
    \frac{LG_{\le w}}{\Ad_{\theta} \iw} \to \frac{LG_{\red}}{\Ad_{\theta} \iw} \to \frac{LG_{\red}}{\Ad_{\theta} LG_{\red}}
    \]
    is ind-fp proper. This morphism factors through $\frac{LG_{\le w}}{\Ad_{\theta} \iw} \to \frac{LG_{\overline{\mathcal{O}}}}{\Ad_{\theta} LG_{\red}}$, which is ind-fp proper.

    In addition, it follows from the proof of Theorem \ref{thm:Newton-stratum} that
    \[
    \frac{LG_{w}}{\Ad_{\theta} \iw} = \frac{LG_{\le w}}{\Ad_{\theta} \iw} \times_{\frac{LG_{\overline{\mathcal{O}}}}{\Ad_{\theta} LG_{\red}}} \frac{LG_{\mathcal{O}}}{\Ad_{\theta} LG_{\red}}.
    \]
    Therefore, $\frac{LG_{w}}{\Ad_{\theta} \iw} \to \frac{LG_{\mathcal{O}}}{\Ad_{\theta} LG_{\red}}$ is ind-fp proper.

    Finally, the surjectivity follows from the definition of $LG_{\CO}$.
\end{proof}

We end this subsection with the following technical remark.

\begin{remark}\label{rem: colimit presentation of Newton strata}
Taking the \v{C}ech nerve of \eqref{eq:minimal-element-stratum-is-a-cover} induces the following morphism of prestacks
\begin{equation}
    \label{eq:geometric-realize-LGO}
    \colim \bigl( \simpobjtwo{\frac{LG_{w}}{\Ad_\th \iw} \times_{\frac{LG_{\CO}}{\Ad_\th LG_{\red}}} \frac{LG_{w}}{\Ad_\th \iw}}{\frac{LG_{w}}{\Ad_\th \iw}} \bigr) \to \frac{LG_{\CO}}{\Ad_\th LG_{\red}},
\end{equation}
where the colimit is taken in the category of (\'etale) stacks. This morphism is not an isomorphism in general, but becomes an isomorphism after further $h$-sheafification of both sides. This follows from the fact that \eqref{eq:minimal-element-stratum-is-a-cover} is surjective in $h$-topology.
\end{remark}

\subsection{Comparison between the Newton strata}\label{SS: Basic Newton strata}

The goal of this subsection is to reduce the study of a general Newton strata of $\frac{LG}{\Ad_\th LG_{\red}}$ and a cover \eqref{eq:minimal-element-stratum-is-a-cover} to the case of a basic (or the unit) Newton stratum.

\subsubsection{Basic Newton strata}
Recall that a Newton point $\CO \in B(G,\th)$ is \emph{basic} if the straight $\th$-conjugacy class $\mathcal{O} \subset \breve{W}$ contains a length-zero element of $\breve{W}$. In this case, the corresponding
Newton stratum $LG_{\mathcal{O}}$ (and $\frac{LG_{\mathcal{O}}}{\Ad_{\theta} LG_{\red}}$) is also called basic.  Note that basic Newton strata are closed, i.e., $LG_{\mathcal{O}} = LG_{\overline{\mathcal{O}}}$ (and $\frac{LG_{\mathcal{O}}}{\Ad_{\theta} LG_{\red}} = \frac{LG_{\overline{\mathcal{O}}}}{\Ad_{\theta} LG_{\red}}$).

An important special case is when $\mathcal{O} = \{1\}$ contains the unit element $e$ of $\breve{W}$.
Notice that $e$ is a $\theta$-straight element so $\{1\}$ is a straight $\th$-conjugacy class. In this case, $LG_{\{1\}}$ is called the {\it unit Newton stratum}. 
For $w=e$, \eqref{eq:minimal-element-stratum-is-a-cover} specializes to an ind-fp-proper morphism
\begin{equation}
\label{eq:affine-springer-map}
 \frac{\iw}{\Ad_{\theta}\iw} \to \frac{LG_{{\{1\}}}}{\Ad_{\theta} LG_{\red}},
\end{equation}
whose fiber over $\gamma \in LG_{{\{1\}}}$ is given by $\{g\iw \in LG/\iw \mid g^{-1}\gamma\theta(g) \in \iw\}$. When $\theta = \id$ is the identity map and $G$ is semisimple and simply connected, $LG_{{\{1\}}}$ consists of the compact elements of $LG$, and \eqref{eq:affine-springer-map} is usually called the affine Springer map, with fibers being affine Springer fibers. The geometry of the map \eqref{eq:affine-springer-map}, and its Lie algebra analogue, have been extensively studied in \cite{BKV-affine-Springer,BKV-group} (for $F$ of equal characteristic). 

Now we study general basic Newton strata.
Let $(\BS_0,\underline{x},\underline{K},\underline{C})$ be a basic standard quadruple and $\underline{u}$ a minimal length element of $\underline{C}$. 
Let $\CO=\CO_{\underline{x}}$ be the straight $\th$-conjugacy class containing $\underline{x}$. 
Note that for any lifting $\underline{\dot x}$ of $\underline{x}$ (to an element in $N_{\breve G}(\breve I)\cap N_{\breve G}(\breve S)$), the automorphism $\th_{\underline{\dot x}}:=\Ad_{\underline{\dot x}}\circ \th$ preserves $\iw$. In addition, the map $LG\to LG, \ g\mapsto g\underline{\dot x}$ induces the following commutative diagram with horizontal maps being isomorphisms
\begin{equation}\label{eq:basic Newton to unit Newton}
    \xymatrix{
\frac{LG_{\underline{u}}}{\Ad_{\th_{\underline{\dot x}}}\iw}\ar^\cong[r]\ar[d] & \frac{LG_{\underline{u}\underline{x}}}{\Ad_\th\iw}\ar[d]\\
\frac{LG_{{\{1\}}}}{\Ad_{\th_{\underline{\dot x}}} LG_{\red}} \ar^\cong[r] & \frac{LG_{\CO}}{\Ad_{\th} LG_{\red}}.
}
\end{equation}
Here the left bottom $LG_{\{1\}}$ denotes the unit Newton stratum for the $\th_{\underline{\dot x}}$-conjugation.

Thus, upon changing $\th$, any basic Newton stratum can be identified with the Newton stratum of the identity ${\{1\}}$, and the morphism \eqref{eq:minimal-element-stratum-is-a-cover} can be identified with a twisted affine Springer map.

\subsubsection{General Newton strata} \label{subsec:general-Newton-strata}
Our goal in this subsection is to show that, up to universal homeomorphism, an arbitrary Newton stratum can be identified with the basic Newton stratum associated with an appropriate Levi subgroup. 

We first consolidate some notation for the rest of this section. Let $\CO \in B(G,\th)$ be a Newton point of $G$. We define a semistandard Levi $M'$ and a standard Levi $M$ with extra data:

Pick an admissible triple $(x,K,C)$ with $x\in \CO$. Let $u \in C_{\min}$ and set $w = ux$. Let $M' = Z_G(\tilde{\nu}_x)$ be the associated semistandard Levi subgroup of $G$. Because $x \theta(\tilde{\nu}_x) = \tilde{\nu}_x$, for any lift $\dot x$ the twisted automorphism $\theta_{\dot x} := \Ad_{\dot x} \circ \theta$ preserves the semistandard Levi $M'$ and its Iwahori $\iw_{M'}$. We let $\CO_{M',x}$ denote the straight $\th_{\dot x}$-conjugacy class containing the identity of $\breve{W}_{M'}$, the image of \eqref{eq:pi-defn} for $M'$ applied to the $\th_{\dot x}$-conjugacy class containing $C$.

Let $(J, \underline x, \underline K, \underline C)$ be a standard quadruple associated with $(x, K, C)$ via \eqref{adm-to-std}. Let $M = M_J = Z_G(\nu_{\underline{x}})$ be the associated standard Levi subgroup of $G$. Let $z$ be the unique element in ${}^J \breve{W}_0$ such that $z(\tilde\nu_x)=\nu_\CO=\nu_{\underline{x}}$. Then $M = \dot{z} M' \dot{z}^{-1}$ for any lift $\dot z$ of $z$. After conjugating by a suitable element in $\breve W_J$, we may assume that $\underline x=z x \th(z)^{-1}$, and we set $\underline{u} = z u z^{-1} \in \underline{C}_{\min}$. Since $\nu_{\underline{x}}$ is $\th_0$-invariant, $\th_0$ stabilizes $M$. While $\th$ itself might not preserve $M$, the definition of a standard quadruple guarantees that for any lift $\underline{\dot x}$, the twisted automorphism $\th_{\underline{\dot x}}:=\Ad_{\underline{\dot x}} \circ \theta$ preserves both $M$ and $\iw_M$, hence normalizes $\breve{W}_J$. We let $\CO_{M, \underline x}$ be the straight $\theta_{\underline{\dot x}}$-conjugacy class of the unit element in $\breve{W}_M$.

We denote by $LM'_{\CO_{M', x}}$ the basic Newton stratum of $LM'$ with respect to the $\theta_{\dot{x}}$-twisted conjugation, and by $LM_{\CO_{M, \underline{x}}}$ the unit Newton stratum of $LM$ with respect to the $\theta_{\underline{\dot x}}$-twisted conjugation. Note that $LM_{\underline{u}} = \iw_M \underline{\dot u} \iw_M = \iw_M \underline{\dot u} \theta_{\underline{\dot x}}(\iw_M)$.

\begin{theorem}\label{thm: NH decomposition}
Let $\CO \in B(G,\th)$ be a Newton point. We keep the notation above. Then:
\begin{enumerate}
    \item[(1)] The embedding $(-)\cdot \dot x : LM' \ra LG$ induces a canonical isomorphism:
    \[
        \eta_{\dot x}: \left(\frac{LM'_{\CO_{M', x}}}{\Ad_{\th_{\dot x}} LM'_{\red}}\right)_h \to \left(\frac{LG_{\CO}}{\Ad_{\th} LG_{\red}}\right)_h.
    \]
    \item[(2)] The map
    \[
        LM \overset{\Ad^{-1}_{\dot z}}{\to} LM' \overset{\cdot \dot x}{\to} LG, \qquad m \mapsto \dot z^{-1} m \dot z \dot x,   
    \]
    induces the following commutative diagram:
    \begin{equation}
    \label{eq:isom-to-Levi-with-cover}
    \begin{tikzcd}[row sep=large, column sep=large]
        \frac{LM_{\underline{u}}}{\Ad_{\theta_{\underline{\dot x}}}\iw_{M}} \ar[d] \ar[r, "\cong"] & \frac{LG_{w}}{\Ad_\th \iw} \ar[d] \\
        \left(\frac{LM_{\CO_{M, \underline{x}}}}{\Ad_{\theta_{\underline{\dot x}}} LM_{\mathrm{red}}}\right)_h \ar[r, "\cong", "\eta_{M,\underline{\dot x}}"'] & \left(\frac{LG_\CO}{\Ad_\th LG_{\mathrm{red}}}\right)_h.
    \end{tikzcd}
    \end{equation}
    The map $\eta_{M,\underline{\dot x}}$ coincides with the morphism induced by $(-)\cdot \underline{\dot x}:LM \ra LG$ on the quotient of the respective Newton strata.
    \item[(3)] the sifted ind-placid stack $\left(\frac{LM_{\CO_{M,\underline{x}}}}{\Ad_{\theta_{\underline{\dot x}}} LM_{\mathrm{red}}}\right)_h$ and the morphism $\eta_{M,\underline{\dot x}}$ depend on the choices of $\underline{x}$ and its lifting $\underline{\dot x}$, only up to canonical isomorphism.
\end{enumerate}
\end{theorem}

\begin{remark}
    The commutative diagram \eqref{eq:isom-to-Levi-with-cover} restricts to an isomorphism 
    \[
    \begin{tikzcd}[row sep=large, column sep=large]
        \frac{LM^{\mathrm{r.ss.}}_{\underline u}}{\Ad_{\th_{\underline{\dot x}}} \iw_{M}}\ar[d]\ar[r, "\cong"]  & \frac{LG^{\mathrm{r.ss.}}_{w}}{\Ad_\th \iw}\ar[d]\\
        \left(\frac{LM^{\mathrm{r.ss.}}_{\CO_{M, \underline x}}}{\Ad_{\th_{\underline{\dot x}}} LM_{\mathrm{red}}}\right)_h\ar[r, "\cong"] & \left(\frac{LG^{\mathrm{r.ss.}}_\CO}{\Ad_\th LG_{\mathrm{red}}}\right)_h,
    \end{tikzcd}
    \]
    where $LG^{\mathrm{r.ss.}}_{\CO}$ and $LM^{\mathrm{r.ss.}}_{\CO_{M, \underline x}}$ denote the intersections of the regular semisimple loci of $LG$ and $LM$ with their respective Newton strata. Similarly, $LG^{\mathrm{r.ss.}}_{w}$ and $LM^{\mathrm{r.ss.}}_{\underline u}$ denote the intersections of the regular semisimple loci with $LG_w$ and $LM_{\underline u}$, respectively. In particular, the fibers of the vertical maps are finite-dimensional over this locus.
\end{remark}

The rest of this subsection is to prove this theorem. 

\subsubsection{Hodge--Newton decomposition}
The first result towards Theorem \ref{thm: NH decomposition} is as follows.
\begin{proposition}\label{prop:HN} 
We keep the notation as above. Assume furthermore that $\th: LG \to LG$ is an automorphism of group schemes. Then the embedding $$LM' \to LG, \quad g \mapsto g \dot x$$ induces an isomorphism of stacks
\[
   \frac{\iw_{M'} \dot w \th(\iw_{M'})}{\Ad_{\th}\iw_{M'}} \cong \frac{LG_w}{\Ad_\th\iw}.
    \]
\end{proposition}

\begin{remark}
\begin{enumerate}
    \item This isomorphism on the level of $k$-points was previously established in \cite{GHKR10, He-ALV}. It is usually referred to as the Hodge--Newton decomposition.
    \item We have $\iw_{M'} \dot w \th(\iw_{M'})=LM'_u \dot x$. Note that in general, $x \notin \breve W_{M'}$ and thus $\iw_{M'} \dot w \th(\iw_{M'})$ is not contained in $LM'$. 
\end{enumerate}
\end{remark}

\begin{proof}
Recall that $\th$ induces an automorphism of the set of affine roots, preserving the subset of positive affine roots (with respect to $\iw$). Therefore, $\th_{\dot{w}}$ also acts on the set of affine roots. Let $a$ be an affine root, with $\alpha$ its vector part. Let $U_{\alpha}\subset G$ be the root subgroup for $\alpha$. Then $a$ determines an affine smooth integral model $\underline U_a$ of $U_\alpha$ over $\CO$. We note that for $w\in \breve W$ with a lifting $\dot{w}$, conjugation by $\dot{w}$ induces an isomorphism of affine smooth group schemes $\Ad_{\dot w}: \underline U_a\cong \underline U_{w(a)}$. 

Let $P'$ (resp. $P^{', -}$) be the parabolic subgroup generated by $T$ and $U_{\tilde \nu_w}\subset G$ (resp.\ $U_{\tilde \nu_w}^-\subset G$) be the subgroup generated by the root subgroups $U_\alpha\subset G$ corresponding to those roots $\alpha\in \Phi(G,S)$ such that $\langle\tilde\nu_w,\alpha\rangle \ge 0$ (resp.\ $\langle\tilde\nu_w,\alpha\rangle \le 0$). Let $U_{P'}$ be the unipotent radical of $P$ and $U_{P^{', -}}$ be the unipotent radical of $P^{', -}$. Then $P'=M' U_{P'}$ and $P^{', -}=M' U_{P^{', -}}$. We note that $LM'$, $LU_{P'}$, and $LU_{P^{', -}}$ are stable under the action of $\th_{\dot{w}}$. We will use the same notation to denote the restriction of $\th_{\dot{w}}$ to these subgroups.

Let $\iw_{M'}=\iw\cap LM'$, $\iw_{U_{P'}}=\iw\cap LU_{P'}$ and $\iw_{U_{P^{', -}}}=\iw\cap LU_{P^{', -}}$. We have the decomposition
\begin{equation}
\iw=\iw_{U_{P^{', -}}}\cdot \iw_{M'}\cdot \iw_{U_{P'}},
\end{equation}
Note that $\iw_{U_{P'}}$ is stable under the action of $\th_{\dot w}$, while $\iw_{U_{P^{', -}}}$ is stable under the action of $\th_{\dot{w}}^{-1}$. 

Now, let $\iw' \subset \iw$ be the closed subgroup generated by the torus $\CS$ and those $L^+\underline{U}_a$, where $a$ ranges over positive affine roots such that $\theta_{\dot{w}}(a)$ remains positive. Note that we have
    \[
    \iw' = \iw \cap \theta_{\dot{w}}^{-1}(\iw) = \iw'_{U_{P^{', -}}} \cdot \iw'_{M'} \cdot \iw_{U_{P'}},
    \]
    where \begin{gather*} \iw'_{U_{P^{', -}}} =\iw_{U_{P^{', -}}} \cap \theta_{\dot{w}}^{-1}(\iw_{U_{P^{', -}}})= \iw_{U_{P^{', -}}} \cap \theta_{\dot{x}}^{-1}(\iw_{U_{P^{', -}}}), \\ \iw'_{M'}=\iw_{M'} \cap \theta_{\dot{w}}^{-1}(\iw_{M'})=\th_{\dot x}^{-1}(\iw_{M'} \cap \Ad_{\dot u}^{-1}(\iw_{M'})).\end{gather*} We observe that $\theta_{\dot{w}}$ restricts to a group homomorphism $\theta_{\dot{w}}: \iw' \to \iw$.

It is straightforward to verify that the map
    \begin{equation}\label{eq: reducing iw to iwM}
        \iw' \times \iw_{M'} \to \iw, \quad (g,h) \mapsto g h \theta_{\dot{w}}(g)^{-1}
    \end{equation}
    factors through
    \begin{equation}\label{eq: reducing iwn to iwMn}
        \iw' \times^{\iw'_{M'}} \iw_{M'} \to \iw,
    \end{equation}
    where the $\iw'_{M'}$-action on $\iw' \times \iw_{M'}$ is given by $k \cdot (g,h) = (g k^{-1}, k h \theta_{\dot{w}}(k)^{-1})$. The proposition reduces to showing that this map is an isomorphism.

    First, we prove that \eqref{eq: reducing iwn to iwMn} is a monomorphism. Let $R$ be a (perfect) $k$-algebra, $g \in \iw'(R)$, and $h, h' \in \iw_{M'}(R)$ such that $g h \dot{w} \theta(g)^{-1} \dot{w}^{-1} = h'$. As in Section \ref{sec:minimal-length}, let $n_0$ be a sufficiently large positive integer such that $(w \theta)^{n_0} = n_0 \tilde{\nu}_w \theta^{n_0} \in \breve{W} \rtimes \langle \theta \rangle$. Let $\lambda = n_0 \tilde{\nu}_w \in X_*(S)$. Then $(\dot{w} \theta)^{n_0} = s \varpi^\lambda \theta^{n_0}$ for some $s \in L^+ S(k)$ (where $\varpi$ is the chosen uniformizer). Let $h_0 = h \theta_{\dot{w}}(h) \cdots \theta_{\dot{w}}^{n_0-1}(h)$ and $h'_0 = h' \theta_{\dot{w}}(h') \cdots \theta_{\dot{w}}^{n_0-1}(h')$. Then we have
    \[
    g h_0 \theta_{\dot{w}}^{n_0}(g)^{-1} = g h_0 s \varpi^\lambda \theta^{n_0}(g)^{-1} \varpi^{-\lambda} s^{-1} = h'_0.
    \]
    Write $g = g_1 g_M g_2$ with $g_1 \in \iw_{U^-}$, $g_M \in \iw_{M'}$, and $g_2 \in \iw_U$. Choose $n_0$ also divisible by the order of the action of $\th$ on
$\breve W$.  Then $\th^{n_0}$ fixes $\lambda$ and preserves the
root subgroups occurring in this decomposition. Then $g_1 g_M g_2 h_0 = h'_0 g'_1 g'_M g'_2 \in \iw$, where $g'_1=s\varpi^\l \th^{n_0}(g_1) \varpi^{-\l}s^{-1}$, $g'_M=s\varpi^\l \th^{n_0}(g_M) \varpi^{-\l}s^{-1} \in \iw_{M'}$ and $g'_2=s\varpi^\l \th^{n_0}(g_2) \varpi^{-\l}s^{-1} \in \iw_{U}$.
    Hence $g'_1 \in \iw$. Since $n_0$ is sufficiently large, $\lambda$ is also sufficiently large, so $g_1$ must be trivial to ensure $g'_1 \in \iw$. We then have $g_M g_2 h_0 = g_M h_0 (h_0^{-1} g_2 h_0) = h'_0 g'_M g'_2$. Hence $h_0^{-1} g_2 h_0 = g'_2 \in \iw_U$. As $g'_2$ is sufficiently small for sufficiently large $\lambda$, we must have $g_2 = g'_2 = 1$. Therefore, $g = g_M \in \iw_{M'}$. This proves that \eqref{eq: reducing iw to iwM} is a monomorphism.

Next we prove that \eqref{eq: reducing iwn to iwMn} is surjective on $R$-points. When $\th$ is the Frobenius endomorphism and $R=k$, the surjectivity was established by G\"ortz, Haines, Kottwitz and Reuman \cite[Theorem 2.1.2]{GHKR10} in the split group case and \cite[Theorem 3.3.1]{GHN} in the general case. The proof uses some special property of the Frobenius endomorphism. 
When $\th$ is the identity map, the surjectivity of $k$-points was established in \cite[Theorem 4.3]{He-ALV}. This latter proof works for general $\th$ and for general $R$. We include the argument for completeness. 

Consider the filtration of $\iw$ by principal congruence subgroups:
    \[
    \iw = \iw^{(0)} \supset \iw^{(1)} \supset \iw^{(2)} \supset \cdots.
    \]
    We have the direct product decomposition (as schemes)
    \[
    \iw^{(n)} = \iw_{U_{P^{', -}}}^{(n)} \cdot \iw_{M'}^{(n)} \cdot \iw_{U_{P'}}^{(n)},
    \]
    where $\iw_{U_{P^{', -}}}^{(n)}$ (resp.\ $\iw_{M'}^{(n)}$, resp.\ $\iw_{U_{P'}}^{(n)}$) is the $n$th principal congruence subgroup of $\iw_{U_{P^{', -}}}$ (resp.\ $\iw_{M'}$, resp.\ $\iw_{U_{P'}}$). Note that conjugation by elements of $\iw_{M'}$ preserves this decomposition. In addition, $\theta_{\dot{w}}$ preserves $\iw_{U_{P'}}^{(n)}$, while $\theta_{\dot{w}}^{-1}$ preserves $\iw_{U_{P^{', -}}}^{(n)}$.

Next, we can refine the principal filtration of $\iw$ to a filtration by subgroups
\[
\iw=\iw[0]\supsetneq \iw[1]\supsetneq \iw[2]\supsetneq \cdots
\]
satisfying the following conditions.
\begin{itemize}
    \item Each $\iw[n]$ is normal in $\iw$ and admits the decomposition (as schemes)
    \[
    \iw[n]=\iw_{U_{P^{', -}}}[n]\cdot \iw_{M'}[n]\cdot \iw_{U_{P'}}[n],
    \]
    where $\iw_{M'}[n]=\iw_{M'}\cap \iw[n], \iw_{U_{P'}}[n]=\iw_{U_{P'}}\cap \iw[n]$ and $\iw_{U_{P^{', -}}}[n]=\iw_{U_{P^{', -}}}\cap \iw[n]$.
    \item Two of the three inclusions 
    \[
    \iw_{U_{P^{', -}}}[n+1]\subset \iw_{U_{P^{', -}}}[n],\quad \iw_{M'}[n+1]\subset \iw_{M'}[n], \quad \iw_{U_{P'}}[n+1]\subset \iw_{U_{P'}}[n]
    \]
    are equalities.
\end{itemize}

The filtration of $\iw$ induces a filtration on $\iw' = \iw'[0] \supset \iw'[1] \supset \cdots$ with a similar decomposition:
    \[
    \iw'[n] = \iw'_{U_{P^{', -}}}[n] \cdot \iw'_{M'}[n] \cdot \iw_{U_{P'}}[n].
    \]
    Note that $\iw_{M'} \iw[n]$ is a closed subgroup of $\iw$, and there is a direct product decomposition (as schemes)
    \[
    \iw_{M'} \iw[n] = \iw_{U_{P^{', -}}}[n] \cdot \iw_{M'} \cdot \iw_{U_{P'}}[n].
    \]
    We claim that for any element $g \in (\iw_{M'} \iw[n])(R)$, there exists a positive integer $r_n$ and an element $h_n \in \iw'[r_n](R)$ such that $h_n g \theta_{\dot{w}}(h_n)^{-1} \in (\iw_{M'} \iw[n+1])(R)$. Moreover, $r_n \to \infty$ as $n \to \infty$. Then $h := \cdots h_{n+1} h_n$ is a well-defined element of $\iw'(R)$, and we have $h g \theta_{\dot{w}}(h)^{-1} \in \bigcap_n (\iw_{M'} \iw[n])(R) = \iw_{M'}(R)$. This would imply the surjectivity of \eqref{eq: reducing iwn to iwMn} on $R$-points.

To prove the claim, write
    \[
    g = u_- m u, \quad u_- \in \iw_{U_{P^{', -}}}[n](R), \quad m \in \iw_{M'}(R), \quad u \in \iw_{U_{P'}}[n](R).
    \]
    There are two cases to consider:
    \begin{itemize}
        \item If $u_- \in \iw_{U_{P^{', -}}}[n+1]$, apply Lemma \ref{lem:tech lem} \eqref{lem:tech lem-1} to $m$ and $i = m u m^{-1}$ to find $b \in \iw_{U_{P'}}[r_n](R) \subset \iw'[r_n](R)$ such that
        \[
        b m u m^{-1} m \theta_{\dot{w}}(b)^{-1} m^{-1} \in \iw_{U_{P'}}[n+1](R).
        \]
        Since $b u_- b^{-1} \in \iw[n+1]$, we have
        \begin{align*}
        b u_- m u \theta_{\dot{w}}(b)^{-1} & = b u_- b^{-1} b m u m^{-1} m \theta_{\dot{w}}(b)^{-1} m^{-1} m \in \iw[n+1] \iw_{U_{P'}}[n+1] \iw_{M'} \\ & \subset \iw_{M'} \iw[n+1].
        \end{align*}
        \item If $u \in \iw_{U_{P'}}[n+1]$, apply Lemma \ref{lem:tech lem} \eqref{lem:tech lem-2} to find $b \in \iw'_{U_{P^{', -}}}[r_n](R) \subset \iw'[r_n](R)$ such that
        \[
        b u_- m u \theta_{\dot{w}}(b)^{-1} = m m^{-1} \theta_{\dot{w}}^{-1}(\theta_{\dot{w}}(b)) m m^{-1} u_- m \theta_{\dot{w}}(b)^{-1} \theta_{\dot{w}}(b) u \theta_{\dot{w}}(b)^{-1} \in \iw_{M'} \iw[n+1].
        \]
    \end{itemize}
This completes the proof of the proposition.
\end{proof}

The following lemma is used in the proof above and follows from the same argument as in \cite[Lemma 4.2]{He-ALV}.
\begin{lemma}\label{lem:tech lem}
Let $R$ be a (perfect) $k$-algebra and let $m\in \iw_{M'}(R)$.
\begin{enumerate}
    \item\label{lem:tech lem-1}  Given $i\in \iw_{U_{P'}}^{(n)}(R)$, there exists $b\in \iw_{U_{P'}}^{(n)}(R)$ such that $bim\th_{\dot{w}}(b)^{-1}m^{-1}\in \iw_{U_{P'}}^{(n+1)}(R)$.
    \item\label{lem:tech lem-2} Given $i\in \iw_{U_{P^{', -}}}^{(n)}(R)$, there exists $b\in \iw_{U_{P^{', -}}}^{(n)}(R)$ such that $m^{-1}\th_{\dot{w}}^{-1}(b)m ib^{-1}\in \iw_{U_{P^{', -}}}^{(n+1)}$.
\end{enumerate}
\end{lemma}

\begin{proof}
We prove the second statement; the first can be proved similarly. Choose a positive integer $r$ such that $\theta_{\dot{w}}^{-r-1}$ sends $\iw_{U_{P^{', -}}}^{(n)}$ to $\iw_{U_{P^{', -}}}^{(n+1)}$. For simplicity, write $\Theta(u) := m^{-1} \theta^{-1}_{\dot{w}}(u) m$ for $u \in \iw_{U_{P^{', -}}}^{(n)}$. Then the element
    \[
    b = \Theta^r(i) \Theta^{r-1}(i) \cdots i
    \]
    satisfies the required condition since $\Theta(b) i b^{-1} = \Theta^{r+1}(i)$.
\end{proof}

\subsubsection{Proof of Theorem \ref{thm: NH decomposition}} 

We first establish the following lemma, which follows from a similar argument to \cite[Theorem 4.4]{He-ALV}.
\begin{lemma}\label{lem:forHN}
    Let $g: \Spec R \to LG_{\red}$ be a morphism, and let $\gamma_i \in (\iw_{M'} \dot{w})(R) \subset LG_w(R)$ for $i=1,2$. Suppose $g \gamma_1 \theta(g)^{-1} = \gamma_2$. Then $g \in LM'(R)$.
\end{lemma}

\begin{proof}
We may assume that $g \in LG_{\le v}(R)$ for some $v \in \breve{W}$ that is $\theta$-invariant. 
    Let $n_0$ be a positive integer such that $(\dot{w} \theta)^{n_0} = s \varpi^\lambda \theta^{n_0}$ for some $s \in L^+ \CS_k$ and $\lambda \in X_*(S)$, as in the proof of Proposition \ref{prop:HN}. 

Note that for every $r\geq 1$, we have
$g(\gamma_1\th)^rg^{-1}=(\gamma_2\th)^r$ in $LG(R)\rtimes\langle\th\rangle$. In particular, for $r=nn_0$, we may write $(\gamma_i\th)^{nn_0}=\gamma_{i,n}\varpi^{n\lambda}\th^{nn_0}$, for some $\gamma_{i,n}\in \iw_{M'}(R), \ i=1,2$. 
Therefore, $g\gamma_{1,n}\varpi^{n\lambda}\th^{nn_0}(g)^{-1}=\gamma_{2,n}\varpi^{n\lambda}$. 
It remains to show that \[
    \bigcap_{n\in\mathbb{Z}} \varpi^{n\nu}LG_{\le v}\varpi^{-n\nu}=LG_{\le v}\cap LM'.
    \]

Note that both sides of the equality are closed subschemes of $LG_{\le v}$, and clearly the right-hand side is contained in the left-hand side.
    It is easy to check (e.g., using the Iwasawa decomposition of $G$) that if a point $h \in LG_{\le v}$ satisfies $\varpi^{n \nu} h \varpi^{-n \nu} \in LG_{\le v}$ for every $n$, then $h \in LM' \cap LG_{\le v}$. This shows that the underlying reduced subschemes satisfy
    \[
    (LG_{\le v} \cap LM')_{\red} = \bigl( \bigcap_{n \in \mathbb{Z}} \varpi^{n \nu} LG_{\le v} \varpi^{-n \nu} \bigr)_{\red}.
    \]
    
In mixed characteristic (i.e., in the perfect setting), this already implies the lemma. In equal characteristic, let $h \in \bigcap_{n \in \mathbb{Z}} \varpi^{n \nu} LG_{\le v} \varpi^{-n \nu}$. Then the tangent space at $h$ (with residue field $\kappa$) is a subspace of $L\mathfrak{g} \otimes_k \kappa$. Again, if this subspace is bounded under the adjoint action of $\varpi^{n \nu}$ for every $n$, then it must lie in the Lie algebra of $LM'$. This implies the lemma.
\end{proof}

Now we complete the proof of Theorem \ref{thm: NH decomposition}.

For part (1), notice that the equivalence $(-)\cdot \dot x: \iw_{M'} \dot u \iw_{M'} \isoarrow \iw_{M'}\dot w \th(\iw_{M'})$ intertwines the action of $\Ad_{\th_{\dot x}}$ with the action of $\Ad_{\th}$. Thus, one has $$\cdot \dot x: \frac{LM'_u}{\Ad_{\th_{\dot x}}\iw_{M'}} \isoarrow \frac{\iw_{M'}\dot w\th(\iw_{M'})}{\Ad_{\th}\iw_{M'}}.$$

Composing it with the isomorphism in Proposition \ref{prop:HN}, we obtain an isomorphism $$\tilde \eta_{\dot x}: \frac{LM'_u}{\Ad_{\theta_{\dot x}} \iw_{M'}} \isoarrow \frac{LG_w}{\Ad_\theta \iw}.$$ 

Furthermore, $\tilde \eta_{\dot x}$ is compatible with the projections to the quotient by the respective loop groups, that is, the following diagram commutes:
\[
    \begin{tikzcd}
        \frac{LM'_u}{\Ad_{\theta_{\dot x}} \iw_{M'}} \ar{d} \ar{r}{} & \frac{LG_w}{\Ad_\theta \iw} \ar{d} \\
        \frac{LM'}{\Ad_{\theta_{\dot x}}LM'_{\red}} \ar{r} & \frac{LG}{\Ad_{\theta}LG_{\red}}
    \end{tikzcd}.
\]
Thus, there is an induced map between their \v{C}ech nerves:
\[
    \begin{tikzcd}[row sep=large, column sep=huge]
        \vdots \ar[shift left =0.7ex]{d} \ar{d} \ar[shift right =0.7ex]{d} & \vdots \ar[shift left =0.7ex]{d} \ar{d} \ar[shift right =0.7ex]{d} \\
        \frac{LM'_u}{\Ad_{\th_{\dot{x}}}\iw_{M'}} \times_{\frac{LM'}{\Ad_{\th_{\dot{x}}} LM'}} \frac{LM'_u}{\Ad_{\th_{\dot{x}}}\iw_{M'}} \ar[r, "\tilde\eta_{\dot x, 1}"] \ar[d, shift right=0.7ex, "p_{1,M'}"'] \ar[d, shift left=0.7ex] & \frac{LG_w}{\Ad_{\th}\iw} \times_{\frac{LG}{\Ad_\th LG}} \frac{LG_w}{\Ad_{\th}\iw} \ar[d, shift right=0.7ex, "p_{1,G}"'] \ar[d, shift left=0.7ex] \\
        \frac{LM'_u}{\Ad_{\th_{\dot{x}}}\iw_{M'}} \ar[r, "\tilde\eta_{\dot x}", "\cong"'] & \frac{LG_w}{\Ad_{\th}\iw}.
    \end{tikzcd}
\]
Taking the geometric realization, by Remark \ref{rem: colimit presentation of Newton strata}, one obtains the map:
\[
    \eta_{\dot x}: \frac{LM'_{\CO_{M', x}}}{\Ad_{\th_{\dot x}} LM'_{\red}} \to \frac{LG_{\CO}}{\Ad_{\th} LG_{\red}}.    
\]

We now prove that $\eta_{\dot x}$ induces an isomorphism after $h$-sheafification.

We shall prove that the top arrow $\tilde \eta_{\dot x,1}$ is an fp closed embedding and a universal homeomorphism. First, we claim that it is an fp closed embedding. Indeed, the commutative diagram involving $p_{1,M'}$ and $p_{1,G}$ can be factored as:
\begin{equation}
    \label{eq:comparison-geometric-realization-diagrams}
    \begin{tikzcd}[column sep=huge]
    \frac{LM'_u}{\Ad_{\th_{\dot{x}}}\iw_{M'}} \times_{\frac{LM'}{\Ad_{\th_{\dot{x}}} LM'}} \frac{LM'_u}{\Ad_{\th_{\dot{x}}}\iw_{M'}} \ar[r, "\tilde\eta_{\dot x, 1}"] \ar[d,"i_{M'}"] & \frac{LG_w}{\Ad_{\th}\iw} \times_{\frac{LG}{\Ad_\th LG}} \frac{LG_w}{\Ad_{\th}\iw} \ar[d,"i_G"] \\
    \frac{LM'_u}{\Ad_{\th_{\dot{x}}}\iw_{M'}} \times_{\frac{LM'}{\Ad_{\th_{\dot{x}}} LM'}} \frac{LM'}{\Ad_{\th_{\dot{x}}}\iw_{M'}} \ar[r, "i"] \ar[d,"p_{M'}"] & \frac{LG_w}{\Ad_{\th}\iw} \times_{\frac{LG}{\Ad_{\th} LG}} \frac{LG}{\Ad_{\th}\iw} \ar[d,"p_G"] 
    \\
    \frac{LM'_u}{\Ad_{\th_{\dot{x}}}\iw_{M'}} \ar[r, "\tilde\eta_{\dot x}", "\cong"'] & \frac{LG_w}{\Ad_{\th}\iw}
    \end{tikzcd},
\end{equation}
where $i_{M'}$ (resp.\ $i_G$) is the fp closed embedding induced by $LM'_{u} \subset LM'_{\red}$ (resp.\ $LG_w \subset LG_{\red}$), and $p_{M'}$, $p_G$ are the first projections.

For every $\gamma: \Spec S \to \frac{LM'_u}{\Ad_{\theta_{\dot{x}}}\iw_{M'}} \cong \frac{LG_w}{\Ad_{\theta}\iw}$, we have the $\iw_{M'}$-torsor $\mathcal{P}^0_M$ over $\Spec S$ and the induced $\iw$-torsor $\mathcal{P}^0_G$. The base change of $p_{M'}$ along $\gamma$ can be identified with the set of $\iw_{M'}$-torsors $\mathcal{P}_M$ equipped with an isomorphism $\mathcal{P}_M \times^{\iw_{M'}} LM'_{\red} \cong \mathcal{P}_M^0 \times^{\iw_{M'}} LM'_{\red}$, and similarly, the base change of $p_G$ along $\gamma$ can be identified with the set of $\iw$-torsors $\mathcal{P}_G$ equipped with an isomorphism $\mathcal{P}_G \times^{\iw} LG_{\red} \cong \mathcal{P}_G^0 \times^{\iw} LG_{\red}$. The former is the reduced subscheme of the relative affine flag variety for $M'$ (twisted by $\Aut(\mathcal{P}_{M'}^0)$), which embeds into the latter, which is the reduced subscheme of the relative affine flag variety for $G$ (twisted by $\Aut(\mathcal{P}_G^0)$). Thus, we see that $i$ is an fp closed embedding, and therefore $i$ is also an fp closed embedding.

Next we prove that $\tilde \eta_{\dot x, 1}$ is a universal homeomorphism. This can be checked \'etale locally. Thus, we may assume that $\gamma: \Spec S\to \frac{LM'_u}{\Ad_{\th_{\dot x}}\iw_{M'}}$ comes from a point $\gamma \in LM'_u(S)$. Then, the fiber of $p_{1,M'}$ over $\gamma$ is isomorphic to the (twisted) affine Springer fiber 
\[
Y_u^{M'}(\gamma)=\{m\in LM'_{\red}/\iw_{M'}\mid m^{-1}\gamma\th_{\dot x}(m)\in LM'_u\},
\] 
whereas the fiber of $p_{1,G}$ over the image $\gamma \dot x$ is isomorphic to the affine Springer fiber 
\[
Y^{G}_w(\gamma\dot{x})=\{g\in LG_{\red}/\iw\mid g^{-1}\gamma\dot{x}\th(g)\in LG_w\}.
\]

We claim $Y^{G}_w(\gamma\dot{x}) \subset LM'/\iw_{M'}$, i.e., if $g \in Y^{G}_w(\gamma\dot{x})(R)$, then $g \in (LM'/\iw_{M'})(R)$. We can check this \'etale locally on $R$, so we may assume $g: \Spec R \to LG_{\red}$. By Proposition \ref{prop:HN}, after right multiplying $g$ by some element in $\iw(R)$, we may assume that $g^{-1} \gamma \dot{x} \theta(g) \in (\iw_{M'} \cdot \dot{w} \th(\iw_{M'}))(R)$.

Notice that $\iw_{M'} \dot{w} \theta(\iw_{M'})$ is precisely the orbit of $\iw_{M'} \dot{w}$ under the $\theta$-twisted conjugation action of $\iw_{M'}$. Thus, \'etale locally on $R$, there exist $m_1, m_2 \in \iw_{M'}(R)$ such that $m_1^{-1} (\gamma \dot{x}) \theta(m_1) =: \gamma_1 \in (\iw_{M'} \dot{w})(R)$ and $m_2^{-1} (g^{-1} \gamma \dot{x} \theta(g)) \theta(m_2) =: \gamma_2 \in (\iw_{M'} \dot{w})(R)$. It follows that the element $h := m_1^{-1} g m_2 \in LG(R)$ satisfies $h^{-1} \gamma_1 \theta(h) = \gamma_2$, or equivalently, $h \gamma_2 \theta(h)^{-1} = \gamma_1$. By Lemma \ref{lem:forHN}, we deduce that $h \in LM'(R)$. Since $m_1, m_2 \in \iw_{M'}(R) \subset LM'(R)$, this implies $g \in LM'(R)$, as desired.

Thus, $Y^{G}_w(\gamma\dot{x})$ is a nilpotent thickening of $Y_u^{M'}(\gamma)$. This shows that $\tilde \eta_{\dot x,1}$ is an fp closed embedding and a universal homeomorphism. Thus, Remark \ref{rem: colimit presentation of Newton strata} implies that
\[
    \frac{LM'_{\CO_{M', x}}}{\Ad_{\th_{\dot{x}}} LM'_{\red}} \to \frac{LG_{\CO}}{\Ad_\th LG_{\red}}
\]
is an isomorphism when evaluated on reduced schemes, thus an equivalence after $h$-sheafification. This finishes the proof of part (1).

For part (2), conjugation by $\dot{z}$ provides a canonical isomorphism $\Ad_{\dot z}: LM' \isoarrow LM$. We choose compatible lifts $\dot x$ and $\underline{\dot x}:= \dot{z}\dot x\th(\dot{z})^{-1}$, so that $\theta_{\underline{\dot x}} = \Ad_{\dot{z}} \circ \theta_{\dot x} \circ \Ad_{\dot{z}}^{-1}$. Note that one also has $\Ad_{\dot z}: LM'_u \isoarrow LM_{\underline{u}}$. Thus, one obtains that $\Ad_{\dot z}: LM'_{\CO_{M', x}} \isoarrow LM_{\CO_{M, \underline{x}}}$ compatibly with the twisted actions.

We obtain the following commutative diagram:
\begin{equation} \label{eq: 3-step diagram}
\begin{tikzcd}[row sep=huge, column sep=huge]
    \frac{LM_{\underline{u}}}{\Ad_{\theta_{\underline{\dot x}}} \iw_M} \ar[d] & \frac{LM'_u}{\Ad_{\theta_{\dot x}} \iw_{M'}} \ar[l, "\Ad_{\dot{z}}"', "\cong"] \ar[r, "\tilde\eta_{\dot x}", "\cong"'] \ar[d] & \frac{LG_w}{\Ad_\theta \iw} \ar[d] \\
    \frac{LM_{\CO_{M, \underline{x}}}}{\Ad_{\theta_{\underline{\dot x}}} LM_{\red}} & \frac{LM'_{\CO_{M', x}}}{\Ad_{\theta_{\dot x}} LM'_{\red}} \ar[l, "\Ad_{\dot{z}}"', "\cong"] \ar[r, "\eta_{\dot x}", "\cong"'] & \frac{LG_\CO}{\Ad_\theta LG_{\red}}
\end{tikzcd}.
\end{equation}
The composites $\tilde\eta_{\dot x}\circ (\Ad_{\dot z})^{-1}$ and $\eta_{\dot x}\circ (\Ad_{\dot z})^{-1}$ give the diagram (\ref{eq:isom-to-Levi-with-cover}). The compatibility with right multiplication by $\underline{\dot x}$ follows from $\dot z^{-1}m \underline{\dot x} \th(\dot z) = \dot z^{-1}m \dot z \dot x$.

Finally, we prove part (3) of Theorem \ref{thm: NH decomposition}.

First, we consider the independence of the lifting for a fixed $\underline{x}$. Let $m_1$ and $m_2$ be two liftings of the same element $\underline{x}$. Then their ratio $t := m_1m_2^{-1}$ lies in $\CS_k \subset \iw_M \subset LM$. Thus, we get an isomorphism $(-)\cdot t: LM_{\underline{u}} \isoarrow LM_{\underline{u}}$, which intertwines the $\th_{m_1}$ and $\th_{m_2}$-conjugation actions by $\iw_M$. Indeed, for any $g \in LM_{\red}$, we have $(g h \th_{m_1}(g)^{-1}) m_1 m_2^{-1} = g h m_1 \th(g)^{-1} m_1^{-1} m_1 m_2^{-1} = g (h t) \th_{m_2}(g)^{-1}$. Since $t \in \CS_k$, right multiplication by $t$ restricts to an automorphism of $LM_{\CO_{M, \underline{x}}}$. Thus, it induces the isomorphism on the following diagram:
\begin{equation}
    \label{eq:independence-of-lift-diagram}
    \begin{tikzcd}[row sep=large, column sep=large]
        \frac{LM_{\CO_{M, \underline{x}}}}{\Ad_{\th_{m_1}} LM_{\mathrm{red}}} \ar[rr, "\cdot t", "\cong"'] \ar[dr, "\eta_{M, m_1}"'] & & \frac{LM_{\CO_{M, \underline{x}}}}{\Ad_{\th_{m_2}} LM_{\mathrm{red}}} \ar[dl, "\eta_{M, m_2}"] \\
        & \frac{LG_\CO}{\Ad_\th LG_{\mathrm{red}}} &
    \end{tikzcd}
\end{equation}
The maps $\eta_{M,m_i}$ are induced by $h\mapsto hm_i$.
Since $(ht)m_2=hm_1$, the diagram commutes. 

Second, we show the independence of the representative $\underline{x}$. Let $\underline{x}^{\prime}$ be another element associated with $\mathcal{O}$ under the equivalence of standard quadruples. By definition of the equivalence, there exists $v\in\tilde{W}_{M}$ such that $\underline{x}^{\prime}=v\underline{x}\theta(v)^{-1}$.

We choose a lifting $\dot{v}\in LM_{\mathrm{red}}$ of $v$, and a lifting $m_{1}\in LG$ of $\underline{x}$. Then $m_{2}:=\dot{v}m_{1}\theta(\dot{v})^{-1}$ is a valid lifting of $\underline{x}^{\prime}$ in $LG$. By the previous step, the stack up to isomorphism does not depend on the specific lifting, so we may safely use $m_{2}$ for $\underline{x}^{\prime}$. In this case, the twisted actions on $LM_{\mathrm{red}}$ are conjugate via $\dot{v}$:
\[
    \th_{m_2} = \Ad_{\dot{v} m_1 \th(\dot{v})^{-1}} \circ \th = \Ad_{\dot{v}} \circ \Ad_{m_1} \circ \th \circ \Ad_{\dot{v}}^{-1} = \Ad_{\dot{v}} \circ \th_{m_1} \circ \Ad_{\dot{v}}^{-1}.
\]
Thus, the conjugation map $\Ad_{\dot{v}}: LM_{\mathrm{red}} \to LM_{\mathrm{red}}$ ($h \mapsto \dot{v} h \dot{v}^{-1}$) intertwines the $\th_{m_1}$-action with the $\th_{m_2}$-action. Since $\Ad_{\dot{v}}$ maps the Iwahori subgroup $\iw_M$ to the shifted Iwahori $\Ad_{\dot{v}}\iw_M$, we obtain the following commutative diagram of quotient stacks:
\[
    \begin{tikzcd}
        \frac{LM_u}{\Ad_{\th_{m_1}}\iw_{M}} \ar[r, "\Ad_{\dot{v}}", "\cong"'] \ar[d] & \frac{\Ad_{\dot{v}}LM_u}{\Ad_{\th_{m_2}}(\Ad_{\dot{v}}\iw_{M})} \ar[d] \\
        \frac{LM_{\red}}{\Ad_{\th_{m_1}} LM_{\red}} \ar[r, "\Ad_{\dot{v}}", "\cong"'] & \frac{LM_{\red}}{\Ad_{\th_{m_2}} LM_{\red}}
    \end{tikzcd}.
\]
The geometric realization of the \v{C}ech nerve of the left vertical map yields the quotient stack $\frac{LM_{\CO_{M, \underline{x}}}}{\Ad_{\th_{m_1}} LM_{\mathrm{red}}}$. For the right vertical map, the \v{C}ech nerve is built using the Iwahori $\Ad_{\dot{v}}\iw_M$. By construction, the Newton stratum is independent of the choice of Iwahori subgroup, so the geometric realization of the \v{C}ech nerve of the right vertical map is canonically identified with $\frac{LM_{\CO_{M, \underline{x}'}}}{\Ad_{\th_{m_2}} LM_{\mathrm{red}}}$. 

By passing to these geometric realizations, the diagram above induces a canonical isomorphism:
\[
    \Ad_{\dot{v}}: \frac{LM_{\CO_{M, \underline{x}}}}{\Ad_{\th_{m_1}} LM_{\mathrm{red}}} \xrightarrow{\;\cong\;} \frac{LM_{\CO_{M, \underline{x}'}}}{\Ad_{\th_{m_2}} LM_{\mathrm{red}}}.
\]
We now check that the diagram
\begin{equation}
    \label{eq:independence-of-representative-diagram}
    \begin{tikzcd}
        \frac{LM_{\CO_{M, \underline{x}}}}{\Ad_{\th_{m_1}} LM_{\mathrm{red}}} \ar[rr, "\Ad_{\dot{v}}", "\cong"'] \ar[dr, "\eta_{M,m_1}"'] & & \frac{LM_{\CO_{M, \underline{x}'}}}{\Ad_{\th_{m_2}} LM_{\mathrm{red}}} \ar[dl, "\eta_{M,m_2}"] \\
        & \frac{LG_\CO}{\Ad_\th LG_{\mathrm{red}}} &
    \end{tikzcd}
\end{equation}
commutes. By picking a local section $h \in LM_{\CO_{M, \underline{x}}}$, its image in $LG_\CO$ under $\Ad_{\dot{v}}$ followed by right-multiplication by $m_2$ is:
\[
    \Ad_{\dot{v}}(h) m_2 = (\dot{v} h \dot{v}^{-1}) (\dot{v} m_1 \th(\dot{v})^{-1}) = \dot{v} (h m_1) \th(\dot{v})^{-1}.
\]
In the quotient stack $\frac{LG_\CO}{\Ad_\th LG_{\mathrm{red}}}$, this agrees with the image of $hm_1$ which induces the map $\eta_{M,m_1}$. 

This finishes the proof of Theorem \ref{thm: NH decomposition}.

\subsection{Categorical properties of \texorpdfstring{$D\bigl(\frac{LG}{\Ad_\th LG}\bigr)$}{D(LG)}}

We now apply Theorem \ref{thm:Newton-stratum} to study the category of $\ell$-adic sheaves on $\frac{LG}{\Ad_\theta LG}$. We refer to Section \ref{subsubsec:summary-sheaves-sind-placid} for a summary of the sheaf theory $D(-)$.

Since the category of $\ell$-adic sheaves does not change under universal homeomorphism,
the sheaf theories $D$ and $\Dfg$ on sind-placid stacks factor through the localization of sind-placid stacks with respect to universal homeomorphisms. In particular, the canonical map $\frac{LG_{\red}}{\Ad_\theta LG_{\red}} \ra \frac{LG}{\Ad_\theta LG}$ gives an equivalence for either of the sheaf theories. So to simplify notation, we shall omit the subscript $\red$ in the rest of the paper.

\subsubsection{Compact generation}

Recall that we have the surjective ind-fp proper morphism \eqref{eq: atlas of adjoint quotient}.
Note that $\frac{LG}{\Ad_{\th}\iw}=\colim_{w \in \breve W} \frac{LG_{\le w}}{\Ad_\th\iw}$ is an ind-placid stack. It follows that $\frac{LG}{\Ad_{\th}LG}$ is a sifted ind-placid stack with $q$ an ind-atlas.

We start with the following proposition, generalizing \cite[Proposition 3.65, 3.82]{Zhu-tame} in the case when $\theta=\sigma$ is the Frobenius endomorphism.

\begin{proposition}
    \label{prop:self-duality-LG-mod-LG}
    The category $D\bigl(\frac{LG}{\Ad_\th LG}\bigr)$ is compactly generated. It admits a canonical Frobenius structure
    $$
    R\Gamma^{\can}(\frac{LG}{\Ad_\th LG},-): D\bigl(\frac{LG}{\Ad_\th LG}\bigr)\to \Mod_E,
    $$
    which induces a canonical self-duality
\[
\verd^{\can}: D\bigl(\frac{LG}{\Ad_\th LG}\bigr)^\vee\cong D\bigl(\frac{LG}{\Ad_\th LG}\bigr)
\]
Similar statements hold with $\frac{LG}{\Ad_\th LG}$ replaced by $\frac{LG_{\overline{\CO}}}{\Ad_\th LG}$ and $\frac{LG_{\CO}}{\Ad_\th LG}$.
\end{proposition}

\begin{proof}
    The proof is almost identical to the case when $\th$ is the Frobenius endomorphism. We sketch the proof for the statements about $LG$ for completeness.
    
    Let $\mathrm{Hk}_\bullet(\frac{LG}{\Ad_\theta \iw})$ be the \v{C}ech nerve of the morphism \eqref{eq: atlas of adjoint quotient}. All face maps are ind-fp. Each $\mathrm{Hk}_n(\frac{LG}{\Ad_\theta \iw}) = \frac{LG \times^{\iw} \cdots \times^{\iw} LG}{\Ad_\theta \iw}$ is ind-placid, so $D(\mathrm{Hk}_\bullet(\frac{LG}{\Ad_\theta \iw}))$ is compactly generated. Moreover, by ind-proper descent we have
    \[
    D\bigl(\frac{LG}{\Ad_\theta LG}\bigr) = \colim_{\Delta^{\mathrm{op}}} D\bigl(\mathrm{Hk}_\bullet\bigl(\frac{LG}{\Ad_\theta \iw}\bigr)\bigr),
    \]
    which is compactly generated.

    As in \cite[\S 3.4.2]{Zhu-tame}, the usual constant sheaf on $LG/\iw$ induces a generalized constant sheaf on $\mathrm{Hk}_\bullet(\frac{LG}{\Ad_\th \iw})$, defining a Frobenius structure 
    $$
    R\Gamma^{\can}(\mathrm{Hk}_\bullet(\frac{LG}{\Ad_\th \iw}),-): D\bigl(\mathrm{Hk}_\bullet(\frac{LG}{\Ad_\th \iw})\bigr)\to \Mod_E,
    $$
    which in turn induces a Frobenius structure on $D(\frac{LG}{\Ad_\th LG})$.
\end{proof}

\begin{remark}
    \label{rem:explicit-compact-objects-in-D-LG-mod-LG}
    Since $LG=\colim_{\mathsf{S} \subset B(G,\th)} LG_{\mathsf{S}}$, where the colimit is over finite down\-ward-closed subsets $\mathsf{S}$, we obtain
    \begin{equation}
        \label{eq:colimit-presentation-of-sheaves-on-LG-mod-LG}
        \colim_{\mathsf{S} \subset B(G,\th)}D\bigl(\frac{LG_{\mathsf{S}}}{\Ad_{\th}LG}\bigr) \isoarrow D\bigl(\frac{LG}{\Ad_{\th}LG}\bigr) \;\; \mbox{and} \;\; \colim_{\mathsf{S} \subset B(G,\th)} (\imath_{\mathsf{S}})_* \imath^!_{\mathsf{S}} \CF \isoarrow \CF,
    \end{equation}
    for any $\CF \in D\bigl(\frac{LG}{\Ad_{\th}LG}\bigr)$. In particular, this gives the equivalence
    \[
        \colim_{\mathsf{S} \subset B(G,\th)}D\bigl(\frac{LG_{\mathsf{S}}}{\Ad_{\th}LG}\bigr)^{\omega} \isoarrow D\bigl(\frac{LG}{\Ad_{\th}LG}\bigr)^{\omega}.
    \]
    where the colimit is taken in the $\infty$-category of (small) idempotent-complete $E$-linear stable $\infty$-categories. Thus, any compact object $\CF \in D\bigl(\frac{LG}{\Ad_{\th}LG}\bigr)^{\omega}$ is given by $(\imath_{\mathsf{S}})_*\CF_{\mathsf{S}}$ for some $\mathsf{S} \subset B(G,\th)$ and $\CF_{\mathsf{S}}\in D\bigl(\frac{LG_{\mathsf{S}}}{\Ad_{\th}LG}\bigr)^{\omega}$.
\end{remark}

\subsubsection{Recollements and stratifications of categories}\label{subsec:decomposition-D(LG/LG)}

A \emph{recollement} of a presentable (resp. idempotent-complete) stable $\infty$-category $\CX$ consists of two presentable (resp. idempotent-complete) stable $\infty$-categories $\CZ$ (the ``closed'' part) and $\CU$ (the ``open'' part), connected by six functors arranged in the following diagram of adjunctions:
    \begin{equation}
        \label{eq:recollement}
        \begin{tikzcd}[column sep = large]
            \CU
            \arrow[bend left=40,hook]{r}[description,name=JL]{\jmath}
            \arrow[bend right=40,hook]{r}[description,name=JR]{\jmath^{\rm RR}}
            &
            \arrow{l}[description,name=Y]{\jmath^{\rm R}} 
            \CX
            \arrow[bend left=40]{r}[description,name=J]{\imath^{\rm L}}
            \arrow[bend right=40]{r}[description,name=JRR]{\imath^{\rm R}}
            &
            \arrow[hook']{l}[description,name=N]{\imath} 
            \CZ
        \end{tikzcd},
    \end{equation}
    where $-^{\rm L}$ stands for the left adjoint functor and $-^{\rm R}$ stands for the right adjoint functor, such that 
    \begin{itemize}
    \item $\imath$ and $\jmath$ are fully faithful;
    \item 
    $\Im \jmath = \Ker \imath^{\rm L}$ (equivalently  $\Im \imath = \Ker \jmath^{\rm R}$ or $\Im \jmath^{\rm RR} = \Ker \imath^{\rm R}$). 
    \end{itemize}
    These induce the following gluing sequences:
    \[
        \jmath\circ \jmath^{\rm R}X \ra X \ra \imath\circ\imath^L X, \qquad \imath\circ \imath^{\rm R}X \ra X \ra \jmath^{RR}\circ\jmath^{R} X,
    \]
    for any object $X \in \CX$.
    In the above, we say $\CU$ is an open subcategory and $\CZ$ a closed subcategory of $\CX$.   

We now apply this categorical formalism to the geometric Newton strata. Recall that for every straight $\th$-conjugacy class $\CO$, we have a chain of inclusions
\[
    \begin{tikzcd}
        \imath_{\CO}:\dfrac{LG_{\CO}}{\Ad_{\th}LG} \ar[hook]{r}{\jmath_{\CO}} & \dfrac{LG_{\ov{\CO}}}{\Ad_{\th}LG} \ar[hook]{r}{\imath_{\overline{\CO}}} & \dfrac{LG}{\Ad_{\th}LG},
    \end{tikzcd}
\]
where, by Corollary \ref{cor:Newton-strata-stacks-fp}, $\jmath_{\CO}$ is a quasi-compact open embedding and $\imath_{\overline{\CO}}$ is a finitely-presented closed embedding. Let $\mathsf{S}_{\prec \CO}:=\{\CO' \in B(G,\th) \; | \; \CO' \prec \CO\}$. As in Theorem \ref{thm:Newton-stratum} \eqref{item:finite-Newton-strata} we define $LG_{\partial \CO}:=LG_{\mathsf{S}_{\prec \CO}}$ and denote its quotient by $LG$ by $\frac{LG_{\partial \CO}}{\Ad_{\theta}LG}$.

Write:
\[
    \begin{tikzcd}
        \imath_{\partial \CO}: \dfrac{LG_{\partial \CO}}{\Ad_{\th}LG} \ar[hook]{r}{k_{\partial \CO}} & \dfrac{LG_{\ov{\CO}}}{\Ad_{\th}LG} \ar[hook]{r}{\imath_{\overline{\CO}}} & \dfrac{LG}{\Ad_{\th}LG}.
    \end{tikzcd}
\]
Notice that by Theorem \ref{thm:Newton-stratum} \eqref{item:finite-Newton-strata} $\imath_{\partial \CO}$ is an fp closed embedding.

Applying Lemma \ref{lem:ind-constructible-sheaf-glueing-on-prestacks} to the current situation gives the following.

\begin{proposition}\label{prop:semi-orthogonal-LG}
    The following diagram is a recollement
    \[
    \begin{tikzcd}[column sep = large]
        D\bigl(\frac{LG_{\CO}}{\Ad_{\th}LG}\bigr)
        \arrow[bend left=40,hook]{r}[description,name=JL]{(\jmath_{\CO})_!}
        \arrow[bend right=40,hook]{r}[description,name=JR]{(\jmath_{\CO})_*}
        &
        \arrow{l}[description,name=Y]{(\jmath_{\CO})^!}
        D\bigl(\frac{LG_{\ov{\CO}}}{\Ad_{\th}LG}\bigr)
        \arrow[bend left=40]{r}[description,name=J]{(k_{\partial \CO})^*}
        \arrow[bend right=40]{r}[description,name=JRR]{(k_{\partial \CO})^!}
        &
        \arrow[hook']{l}[description,name=N]{(k_{\partial \CO})_*} 
        D\bigl(\frac{LG_{\partial \CO}}{\Ad_{\th}LG}\bigr)
    \end{tikzcd}.
\]
\end{proposition}

\begin{remark}
\label{rem:semi-orthogonal-decomposition-of-D-LG-mod-LG}
We will not use this Remark in the rest of this article. There is a more general notion of \emph{semi-orthogonal decomposition} (or stratification) of $\CX$ indexed by a partially ordered set $\SP$. This is defined as a functor:
    \[
        \CZ_{\bu}:\SP \ra \Cl_{\CX}, \;\; p \mapsto 
            \begin{tikzcd}[column sep = huge]
            \CZ_p
            \arrow[hook]{r}[description,name=I]{\imath_{p}} 
            & 
            \arrow[bend right=40]{l}[description,name=IL]{\imath^{\rm L}_{p}}
            \arrow[bend left=40]{l}[description,name=IR]{\imath^{\rm R}_p}
            \CX
            \end{tikzcd},
    \] 
    where $\Cl_{\CX}$ denotes the category of closed subcategories of $\CX$. Satisfying conditions similar to \cite[Definition 1.3.2]{AMR-noncommutative}. For each $p \in \SP$, the corresponding $p$-stratum is defined as in \cite[Definition 1.3.5]{AMR-noncommutative}.

In our setting, the assignment
\[
    \CO \in B(G,\th) \;\; \mapsto \;\;  \begin{tikzcd}[column sep = large]
        D\bigl(\frac{LG_{\ov{\CO}}}{\Ad_{\th}LG}\bigr)
        \arrow[hook]{r}[description,name=Y]{(\imath_{\overline{\CO}})_*}
        &
        \arrow[bend left=40]{l}[description,name=JL]{(\imath_{\overline{\CO}})^!}
        \arrow[bend right=40]{l}[description,name=JR]{(\imath_{\overline{\CO}})^*}
        D\bigl(\frac{LG}{\Ad_{\th}LG}\bigr)
    \end{tikzcd}
\]
determines a $B(G,\th)$-indexed closed stratification of $D\bigl(\frac{LG}{\Ad_\th LG}\bigr)$ in the sense of \cite[Definition 1.3.2]{AMR-noncommutative}. (Note that our convention for closed subcategories is opposite to that of \emph{loc.~cit.}) We call this stratification the {\it Newton decomposition} of $D\bigl(\frac{LG}{\Ad_{\th}LG}\bigr)$.
\end{remark}

By \cite[Proposition 10.74]{Zhu-tame}, $h$-sheafification does not change the category of $\ell$-adic sheaves. Thus by Theorem \ref{thm: NH decomposition}, we have

\begin{proposition}\label{prop:reduction-for-sheaves}
Let $\CO \in B(G,\th)$ and pick a standard quadruple $(J,\underline{x},\underline{K},\underline{C})$ mapping to $\CO$ and a lift $\dot{x} \in LG$. This determines a standard Levi $M_J$ and the Newton stratum $\CO_{M,\underline{x}}$ associated to $\th_{\dot{x}}$-conjugation on $LM_J$ that
contains the identity. Then the right-translation map $m \mapsto m \underline{\dot x}$ induces an equivalence of categories:
\[
\begin{tikzcd}[column sep=large]
    D\left(\frac{LM_{\mathcal{O}_{M,\underline{x}}}}{\Ad_{\theta_{\underline{\dot x}}}LM}\right) \ar[r, "(\eta_{M,\underline{\dot x}})_{*}", shift left=1ex] & D\left(\frac{LG_{\mathcal{O}}}{\Ad_{\theta}LG}\right). \ar[l, "(\eta_{M,\underline{\dot x}})^{!}", shift left=1ex]
\end{tikzcd}
\]
\end{proposition}

\begin{remark}
By Theorem \ref{thm: NH decomposition} (3), this equivalence of categories is independent of the choice of standard quadruple and lift $\underline{\dot x}$.
\end{remark}

\subsubsection{The category $\Dfg\left(\frac{LG}{\Ad_\th LG}\right)$}\label{subsubsec: Dfg of LG} 
The stack $\frac{LG}{\Ad_\th LG}$ is a sind-placid stack. Thus, besides $D(\frac{LG}{\Ad_\th LG})$ one can also attach the category $\Dfg\left(\frac{LG}{\Ad_\th LG}\right)$ of ind-finitely generated sheaves on $\frac{LG}{\Ad_\th LG}$, together with a continuous functor
$\Psi: \Dfg\bigl(\frac{LG}{\Ad_\th LG}\bigr)\to D\left(\frac{LG}{\Ad_\th LG}\right)$.
We refer to Section \ref{subsubsec:ind-fg-sheaves-on-sind-placid-stacks} for a summary of this sheaf theory, and in particular  \eqref{eq:Psi-on-ind-placid} for the functor $\Psi$.

By definition, $\Dfg\left(\frac{LG}{\Ad_\th LG}\right)$ is compactly generated, with the full subcategory of compact objects being $D_{\fg}\left(\frac{LG}{\Ad_\th LG}\right)$. Objects in this subcategory are called finitely generated sheaves on $\frac{LG}{\Ad_\th LG}$. 

We do not know whether $\Psi$ restricts to a fully faithful embedding 
\begin{equation}\label{eq: fg sheaves to all sheaves}
\Psi: D_{\fg}(\frac{LG}{\Ad_\th LG})\to D(\frac{LG}{\Ad_\th LG}).
\end{equation}
This is certainly not the case if $\frac{LG}{\Ad_\th LG}$ is replaced by a general sind-placid stack, see Example \ref{ex: difference fgshv and shv} below. 

In \cite{Zhu-tame}, it was proved that when $\th$ is as in Example \ref{example of theta} \eqref{example of theta-3}, \eqref{eq: fg sheaves to all sheaves} is fully faithful. However, we do not know whether this is true when $\th=\id$. Thus, compared with the case studied in \cite{Zhu-tame}, we will face extra complications when studying affine character sheaves. In any way, we will still be able to define the full subcategory $\RC\RS_{\fg}^{\rm tame}(LG,\th)\subset D_{\fg}(\frac{LG}{\Ad_\th LG})$ of finitely generated tame character sheaves and show that it maps fully faithfully into $D(\frac{LG}{\Ad_\th LG})$ under the functor \eqref{eq: fg sheaves to all sheaves}.

\begin{example}\label{ex: difference fgshv and shv}
Let $X=\BB LG$. It is sifted ind-placid as it admits an ind-atlas $\pi: \BB \iw\to \BB LG$. Using \cite[Lemma 10.180]{Zhu-tame} and the discussion after that lemma, one checks that $\End(\pi^{\ifg}_*\omega_{\BB \iw})\to \End(\pi_*\omega_{\BB \iw})$ is not an isomorphism. Indeed, the former is the $\CS_k$-equivariant homology of the affine flag while the latter is certain completion of the former.

This example also indicates that when computing the endomorphism algebra of a certain sheaf on a sind-placid stack, usually $\Dfg$ is the correct version to consider.
\end{example}

Similarly, we have the categories $\Dfg(\frac{LG_{\overline\CO}}{\Ad_\th LG})$, $\Dfg(\frac{LG_{\CO}}{\Ad_\th LG})$ and  $\Dfg(\frac{LG_{\partial \CO}}{\Ad_\th LG})$ associated to Newton strata. Then Theorem \ref{thm:ind-finitely-sheaves-sifted-placid-stacks} \eqref{thm:ind-finitely-sheaves-sifted-placid-stacks-5} specializes to 
    \[
    \begin{tikzcd}[column sep = large]
        D_{\mathrm{Ind}\text{-}\mathrm{fg}}\bigl(\frac{LG_{\CO}}{\Ad_{\th}LG}\bigr)
        \arrow[bend right=40,hook]{r}[description,name=JR]{(\jmath_{\CO})_*}
        &
        \arrow{l}[description,name=Y]{(\jmath_{\CO})^!}
        \Dfg\bigl(\frac{LG_{\ov{\CO}}}{\Ad_{\th}LG}\bigr)
        \arrow[bend right=40]{r}[description,name=JRR]{(k_{\partial \CO})^!}
        &
        \arrow[hook']{l}[description,name=N]{(k_{\partial \CO})_*}
        \Dfg\bigl(\frac{LG_{\partial \CO}}{\Ad_{\th}LG}\bigr)
    \end{tikzcd}.
\]
We do not know whether this diagram can be completed into a recollement. Nevertheless, this diagram is compatible with the recollement in Proposition \ref{prop:semi-orthogonal-LG} under the functor $\Psi$. In addition, all the functors above preserve compact objects.

\begin{remark}\label{rem: Comparison Dfg for Newton}
    We do not know whether the analogue of Proposition \ref{prop:reduction-for-sheaves} holds for $D_{\ifg}$.
\end{remark}

\section{Tame character sheaves on loop groups: global construction}
\label{sec:tame-character-sheaves-on-loop-groups}

In this section, we define tame character sheaves on loop groups using the affine horocycle transform \eqref{eq: affine horocycle correspondence-1}. Special care has to be taken since the notion of finitely generated sheaves on $\frac{LG}{\Ad_{\th}LG}$ is subtle and character sheaves should be filtered colimits of finitely generated objects. In Subsection \ref{subsec:equivariant-affine-Hecke-category}, we prove this definition is equivalent to the trace of either monodromic or equivariant affine Hecke categories. This equivalence is particularly relevant to establish a stratification of the category of tame character sheaves in Section \ref{sec:depth-0-CS}. In the last subsection, by using endoscopic results from \cite{dhillonEndoscopyMetaplecticAffine2025} and formal properties, we restrict the results to the important case of unipotent character sheaves and show that in many cases tame character sheaves can be recovered from unipotent character sheaves.

\subsection{Monodromic and equivariant sheaves}\label{subsec:mon and equiv sheaves}
In this subsection, we briefly recall the theory of monodromic and equivariant sheaves associated to a torus action on a space, following \cite[\S 4.1]{Zhu-tame}. In this section,
we will assume $E=\overline{\mathbb Q}_\ell$ or $\overline{\mathbb F}_\ell$. (See \emph{loc. cit.} for treatment of more general coefficients.)

Let $H$ be a torus over $k$ with $m:H \times H \ra H$ its multiplication map. Denote by $\Loc(H)$ the groupoid of \emph{Kummer} local systems on $H$, i.e., rank $1$ $E$-linear local systems $\Ch_{\chi}$ of \emph{finite} monodromy equipped with an isomorphism $m^*\Ch_{\chi} \simeq \Ch_{\chi}\boxtimes \Ch_{\chi}$. It is well-known that this groupoid is discrete so $\Loc(H)$ forms an abelian group. 

Recall that the characteristic exponent of a field is its characteristic if the field is of positive characteristic and is $1$ if the field is of characteristic zero.
Let $p'$ be the product of the characteristic exponent of $k$ and the characteristic exponent of $E$. Note that the order of a Kummer local system is always coprime to $p'$, and for every $n$ coprime to $p'$, there exist Kummer local systems of order exactly $n$. Now for every positive integer $n$, let $\Loc(H)[n]$ be the subgroup of Kummer local systems annihilated by $n$. Then we have
\[
\Loc(H)=\bigcup_{(n,p')=1}\Loc(H)[n].
\]

For every $\Ch_{\chi}$, let $D_{\chi\mbox{-}\mon}(H)$ denote the full presentable stable subcategory of $D(H)$ generated by $\Ch_{\chi}$. Let $D_{\mon}(H)$ denote the full presentable stable subcategory of $D(H)$ generated by all Kummer local systems on $H$. In the sequel, we shall write $(\chi\mbox{-})\mon$ for either $\chi$-monodromic or monodromic version.

\begin{remark}
   If $E=\overline{\mathbb{F}}_\ell$, then every character local system on $H$ is Kummer, so $D_{\mon}(H)$ defined here coincides with $\mathrm{Shv}_{\mon}(H)$ considered in \cite[Section 4.1]{Zhu-tame}. If $E=\overline{\mathbb{Q}}_\ell$, not all character local systems on $H$ are Kummer, and $D_{\mon}(H)$ is strictly contained in $\mathrm{Shv}_{\mon}(H)$ considered in \emph{loc.~cit.} The current version is enough for all applications we have in mind.
\end{remark}

Every $\Ch_{\chi}$ determines an $E$-linear functor $\imath_\chi: \Mod_E\to D(H)$, which factors into a sequence of $E$-linear functors
\[
\Mod_E\xrightarrow{E\mapsto \Ch_{\chi}} D_{\chi\mbox{-}\mon}(H)\subset D_{\mon}(H)\subset D(H),
\]
We write the inclusion $D_{(\chi\mbox{-})\mon}(H)\subset D(H)$ as $\imath_{(\chi\mbox{-})\mon}$.

All the above functors admit $E$-linear right adjoints. We write the adjoint pairs as
\begin{equation}\label{eq: adj pair for equiv and mon sheaves}
\adjCDFG{\Mod_E}{D(H)}{\imath_{\chi}}{\Av^{\chi}}, \quad \adjCDFG{D_{(\chi\mbox{-})\mon}(H)}{D(H)}{\imath_{(\chi\mbox{-})\mon}}{\Av^{(\chi\mbox{-})\mon}}.
\end{equation}

Notice that $\Av^{\chi}$ is monoidal with respect to the convolution monoidal structure on $D(H)$ and the usual tensor structure on $\Mod_E$. Via this monoidal functor $\Av^\chi$, we regard $\Mod_E$ as both left and right $D(H)$-modules, denoted by $(\Mod_E)_\chi$. In addition, as explained in \cite[Proposition 4.17]{Zhu-tame}, $D_{(\chi\mbox{-})\mon}(H)$ has a natural monoidal structure such that $\imath_{(\chi\mbox{-})\mon}$ is non-unital monoidal and $\Av^{(\chi\mbox{-})\mon}$ is monoidal. We regard $D_{(\chi\mbox{-})\mon}(H)$ as both left and right $D(H)$-modules via the functor $\Av^{(\chi\mbox{-})\mon}$. All the functors in \eqref{eq: adj pair for equiv and mon sheaves} are $D(H)$-linear.

Let $\sX$ be a prestack equipped with a left action of $H$. We define the category of ($\chi$-)monodromic sheaves on $\sX$ as
\[
D\left((H,(\chi\mbox{-})\mon)\backslash \sX\right):= \Fun^{\rm L}_{D(H)}(D_{(\chi\mbox{-})\mon}(H),D(\sX))\cong D_{(\chi\mbox{-})\mon}(H)\otimes_{D(H)}D(\sX).
\]
We refer to \cite[Section 4.1.3]{Zhu-tame} for an explanation of the second equivalence. 
When $H$ is clear, we simply write $D\left((H,(\chi\mbox{-})\mon)\backslash \sX\right)$ as
$D_{(\chi\mbox{-})\mon}(\sX)$. 
Via the $D(H)$-linear adjunction \eqref{eq: adj pair for equiv and mon sheaves}, we obtain the adjunction
\begin{equation}
    \begin{tikzcd}
        D_{(\chi\mbox{-})\mon}(\sX) \ar[yshift=3pt]{r}{\imath_{(\chi\mbox{-})\mon}} & \ar[yshift=-3pt]{l}{\Av^{(\chi\mbox{-})\mon }} D(\sX)
    \end{tikzcd}.
\end{equation}
In addition, the functor $\imath_{(\chi\mbox{-})\mon}$ realizes $D_{(\chi\mbox{-})\mon}(\sX)$ as a full subcategory of $D(\sX)$.

\begin{remark}
    If $\sX$ is equipped with a right action of $H$, we write
   \[
D\left(\sX/(H,(\chi\mbox{-})\mon)\right):=D(\sX)\otimes_{D(H)}D_{(\chi\mbox{-})\mon}(H).
\]
    Note that if we convert the right $H$-action to a left $H$-action, i.e., $h\cdot x=xh^{-1}$, then $D\left(\sX/(H,(\chi\mbox{-})\mon)\right)=D\left((H,(\chi^{-1}\mbox{-})\mon)\backslash \sX\right)$.   This same remark applies to the following discussion on equivariant categories.
\end{remark}

Similarly, for a left action of $H$ on $\sX$, we define the category of \emph{$(H,\chi)$-equivariant sheaves on $\sX$} as 
\[
D((H,\chi) \backslash \sX) := \Fun^{\rm L}_{D(H)}((\Mod_E)_{\chi},D(\sX))\cong (\Mod_E)_\chi\otimes_{D(H)}D(\sX).
\]
We have the adjunction
\begin{equation}
    \label{eq:equivariant-averaging}
    \begin{tikzcd}
        D((H,\chi) \backslash \sX) \ar[yshift=3pt]{r}{\imath_{\chi}} & \ar[yshift=-3pt]{l}{\Av^{\chi }} D(\sX)
    \end{tikzcd}.
\end{equation}
When $\chi=u$ is trivial, we refer to $D_{u\mbox{-}\mon}(\sX)$ as the category of unipotent monodromic sheaves. Moreover, in the equivariant version by \cite[Lemma 4.23]{Zhu-tame} (\ref{eq:equivariant-averaging}) recovers the adjunction:
\begin{equation}
    \label{eq:unipotent-equivariant-averaging}
    \begin{tikzcd}
        D((H,u) \backslash \sX) \ar[yshift=3pt]{r}{\pi^*} & \ar[yshift=-3pt]{l}{\pi_{*}} D(\sX),
    \end{tikzcd}
\end{equation}
induced by the projection $\pi:\sX \ra H \backslash \sX$. It is also convenient to consider:
\[
    D_{\rm eq}(\sX) := \bigoplus_{\chi \in \Loc(H)} D((H,\chi) \backslash \sX).
\]
Note that unlike the monodromic case, the category of equivariant sheaves is not a subcategory of $D(\sX)$.

\subsection{Tame character sheaves on loop groups via horocycle transform}\label{subsec: CS via affine horocycle}
In this subsection, we give our global definition of tame character sheaves on loop groups.

We first review the theory of $\th$-twisted character sheaves on reductive groups. Let $H$ be a
connected reductive group over $k$, equipped with an algebraic automorphism $\th$. 

Let $H\cdot\th$ be the component of $H\rtimes\langle\th\rangle$, where $H$ acts by $g(x\th)g^{-1}=gx\th(g)^{-1}\th$, thus we have an equivalence $\frac{H\cdot\th}{H}\cong\frac{H}{\Ad_\th H}$ (as used before). When $\th$ has finite order, $H\cdot\th$ agrees with the disconnected reductive groups, and $\th$-twisted character sheaves coincide with character sheaves on disconnected reductive groups considered by Lusztig in the series \cite{Lus-disconnected-CS}. 

Fix a $\th$-stable Borel subgroup $B_H$, let $U_H$ be its unipotent radical, and put $T_H=B_H/U_H$.

Let us recall Lusztig's constructions via the (twisted) horocycle transforms. We consider the horocycle correspondence
\[
\frac{U_H\backslash H/U_H}{\Ad_\th T_H}\xleftarrow{\delta^u}\frac{H}{\Ad_\th B_H}\xrightarrow{p}\frac{H}{\Ad_\th H},
\]
where $\delta^u$ is induced from the natural quotient map $\frac{H}{\Ad_\th U_H}\to U_H\backslash H/U_H$ by further taking the quotient with respect to the $\Ad_\th T_H$-action.
The torus $T_H$ still acts on $\frac{U_H\backslash H/U_H}{\Ad_\th T_H}$ by left and right multiplications and we have the category $D_{\mon}(\frac{U_H\backslash H/U_H}{\Ad_\th T_H})\subset D(\frac{U_H\backslash H/U_H}{\Ad_\th T_H})$ of monodromic sheaves.

We consider the full idempotent-complete stable subcategory of $D_c\left(\frac{H}{\Ad_\th H}\right)$  generated by $p_*(\delta^u)^!\CF$ for $\CF\in D_{\mon}(\frac{U_H\backslash H/U_H}{\Ad_\th T_H})\cap D_c(\frac{U_H\backslash H/U_H}{\Ad_\th T_H})$, where
\begin{equation}\label{eq: fin character functor}
CH^{\mon}_{\rm fin}=p_*(\delta^u)^!: D_{\mon}\left(\frac{U_H\backslash H/U_H}{\Ad_\th T_H}\right)\to D(\frac{H}{\Ad_\th H})
\end{equation}
is the character functor.

Denote this category by $\RC\RS_{\fg}(H,\th)$\footnote{We use the notation $\RC\RS_{\fg}$ rather than $\RC\RS_c$ to be consistent with our notation in the affine case.}. The usual perverse $t$-structure on $D_c(\frac{H}{\Ad_\th H})$ induces a $t$-structure on $\RC\RS_{\fg}(H,\th)$, and Lusztig defined $\th$-twisted character sheaves on $H$ as (semisimple) objects in the heart $\RC\RS_{\fg}(H,\th)^{\heartsuit}$. 

For categorical considerations, it is also useful to introduce the full presentable stable subcategory $\RC\RS(H,\th)$ of $D\left(\frac{H}{\Ad_\th H}\right)$  generated by $p_*(\delta^u)^!\CF$ for $\CF\in D_{\mon}(\frac{U_H\backslash H/U_H}{\Ad_\th T_H})$. By 
definition, $\RC\RS_{\fg}(H,\th)$ is a full subcategory of $\RC\RS(H,\th)$. There is a natural colimit-preserving functor \[
\RC\RS_{\ifg}(H,\th):=\Ind(\RC\RS_{\fg}(H,\th))\to \RC\RS(H,\th).
\]
This functor admits a fully faithful left adjoint, since $\RC\RS(H,\th)$ is compactly generated, with compact objects belonging to $\RC\RS_{\fg}(H,\th)$.

The goal of this subsection is to generalize the above construction to the affine case. Let $G$ be a connected reductive group over $F$ as in Section \ref{subsubsec:basic-notations}.
Recall the torus $\CS$ over $\CO_F$. Let $L^+\CS$ be the associated arc group over $k$, i.e., $L^+\CS(A)=\CS(A[[\varpi]])$ in the equal characteristic setting, or $L^+\CS(A)=\CS(W_{\CO_F}(A))$ in the mixed characteristic setting. The splitting of the canonical projection $L^+\CS \ra \CS_k$ given by the maximal torus of $L^+\CS$ gives the semi-direct product decomposition $\iw = \CS_k \cdot \iw^u$, where $\iw^u$ is the pro-unipotent radical of $\iw$. Consider the action of $(\CS_{k}\times \CS_{k})$ on the Hecke stack
\[
\HekStk^u:=\iw^u \backslash LG / \iw^u
\]
given by left and right multiplication. 

The endomorphism $\th:LG\to LG$ from \eqref{eq: theta automorphism} preserves $\iw$ and $\iw^u$, and hence induces an endomorphism of $\CS_k=\iw/\iw^u$, again denoted by $\th$. Thus we consider $\frac{\HekStk^u}{\Ad_\th\CS_k}$, which still admits the residual left and right actions of $\CS_k$.

We let
\[
D_{\mon}\left(\frac{\HekStk^u}{\Ad_\th \CS_k}\right)\subset D\left(\frac{\HekStk^u}{\Ad_\th \CS_k}\right)
\]
be the corresponding category of monodromic sheaves. In addition, instead of allowing all possible monodromies, we can consider the subcategory $D_{u\mbox{-}\mon}\left(\frac{\HekStk^u}{\Ad_\th \CS_k}\right)$ of unipotent monodromic sheaves, or more generally for a fixed $\breve W$-stable collection $\Xi$ of monodromies, the category $D_{\Xi\mbox{-}\mon}\left(\frac{\HekStk^u}{\Ad_\th \CS_k}\right)$.

We consider the following affine horocycle correspondence
\begin{equation}\label{eq: affine horocycle correspondence-1}
\frac{\iw^u\backslash LG/\iw^u}{\Ad_\th \CS_k}\xleftarrow{\delta^u} \frac{LG}{\Ad_\th \iw} \xrightarrow{p} \frac{LG}{\Ad_\th LG},
\end{equation}
where $\delta^u$ is induced from the natural quotient map 
\[
\delta^u:\frac{LG}{\Ad_\th \iw^u}\to \iw^u\backslash LG/\iw^u
\]
by further taking quotient with respect to the $\Ad_\th \CS_k$-action.
Since $p$ is an ind-fp morphism, the functor $p_*: D\left(\frac{LG}{\Ad_\th\iw}\right)\to D\left(\frac{LG}{\Ad_\th LG}\right)$ is defined.

\begin{definition}
   We define the category $\RC\RS^{\mathrm{tame}}(LG,\th)$ as the full presentable stable subcategory of $D\left(\frac{LG}{\Ad_\th LG}\right)$ generated by 
    \[
    p_*(\delta^u)^!(\CF), \quad \CF\in D_{\mon}\left(\frac{\iw^u \backslash LG / \iw^u}{\Ad_\th \CS_k}\right).
    \]
\end{definition}

Here are some basic properties of $\RC\RS^{\mathrm{tame}}(LG,\th)$.
\begin{proposition}\label{prop: compact generation of character sheaf}
    The category $\RC\RS^{\mathrm{tame}}(LG,\th)$ is compactly generated, and the inclusion $\RC\RS^{\mathrm{tame}}(LG,\th)\subset D\left(\frac{LG}{\Ad_\th LG}\right)$ preserves compact objects. In addition, the canonical self-duality of $D\left(\frac{LG}{\Ad_\th LG}\right)$ (as constructed in Proposition \ref{prop:self-duality-LG-mod-LG}) restricts to a self-duality of $\RC\RS^{\mathrm{tame}}(LG,\th)$.
\end{proposition}
\begin{proof}
Note that both $D_{\mon}\left(\frac{\iw^u \backslash LG / \iw^u}{\Ad_\th \CS_k}\right)$ and $D\left(\frac{LG}{\Ad_\th LG}\right)$ are compactly generated. For $D\left(\frac{LG}{\Ad_\th LG}\right)$, this is Proposition \ref{prop:self-duality-LG-mod-LG}. For $D_{\mon}\left(\frac{\iw^u \backslash LG / \iw^u}{\Ad_\th \CS_k}\right)$, it is enough to show that for every $w\in\breve W$, $D_{\mon}\left(\frac{\iw^u \backslash LG_w / \iw^u}{\Ad_\th \CS_k}\right)$ is compactly generated.  Note that after fixing a lifting $\dot{w}$ of $w$ to $N_G(S)(F)$, we have
\begin{equation}\label{eq: Bruhat stratum}
\iw^u\backslash LG_w/\iw^u\cong \BB (\iw^u\cap \Ad_{\dot{w}} \iw^u) \times \CS_k\dot{w}.
\end{equation}
Thus 
\[
D_{\mon}\left(\frac{\iw^u \backslash LG_w / \iw^u}{\Ad_\th \CS_k}\right)\cong D_{\mon}\left(\frac{\CS_k}{\Ad_{\th_{ w}}\CS_k}\right),
\]
where $\th_w=\Ad_{\dot{w}}\circ \th$, which is independent of the choice of the lifting $\dot{w}$. By Lemma \ref{lem: monodromic sheaves on A/A} below, $D_{\mon}\left(\frac{\CS_k}{\Ad_{\th_{ w}}\CS_k}\right)$ is compactly generated.

All functors in the following sequence
    \[
D_{\mon}\left(\frac{\iw^u \backslash LG / \iw^u}{\Ad_\th \CS_k}\right)\hookrightarrow D\left(\frac{\iw^u \backslash LG / \iw^u}{\Ad_\th \CS_k}\right)\xrightarrow{(\delta^u)^!} D\left(\frac{LG}{\Ad_\th\iw}\right)\xrightarrow{p_*} D\left(\frac{LG}{\Ad_\th LG}\right) \]
    admit continuous right adjoint.  
    Thus, the composed functor sends compact objects to compact objects. 

    For the statement about duality, notice that there is a canonical self-duality of $D_{\mon}\left(\frac{\iw^u \backslash LG / \iw^u}{\Ad_\th \CS_k}\right)$, induced by the generalized constant sheaf whose $!$-pullback to $\frac{LG}{\Ad_\th \iw}$ is the generalized constant sheaf used in Proposition \ref{prop:self-duality-LG-mod-LG}. Then $p_*(\delta^u)^!$ commutes with duality. Thus, the canonical self-duality of $D\left(\frac{LG}{\Ad_\th LG}\right)$ restricts to a duality of $\RC\RS^{\rm tame}(LG,\th)$.
\end{proof}

The following lemma will be used several times in the sequel.
\begin{lemma}\label{lem: monodromic sheaves on A/A}
    Let $\varphi: A\to A$ be an endomorphism of a torus $A$ over $k$.
    Let $\overline{A}=A/^\varphi A$ be the quotient stack of $A$ by the $\varphi$-action. Then $D_{A\mbox{-}\mon}(\overline{A})$ is compactly generated. In addition, let $[n]: A\to A$ be the multiplication by $n$ map, inducing a map $\overline{A}\to \overline{A}$ still denoted by $[n]$. Then $D_{A\mbox{-}\mon}(\overline{A})$ is  generated under colimits by (not necessarily compact objects) $[n]_*\omega_{\overline{A}}$, for all $n$ coprime to $p'$. 
    \end{lemma}
    \begin{proof}
    We consider the $*$-pushforward $D(A)\to D(\overline{A})$, which sends monodromic sheaves to monodromic sheaves (see \cite[Lemma 4.26]{Zhu-tame}), and when restricted to the subcategory of monodromic sheaves, the $*$-pushforward and the $!$-pushforward differ by a shift \cite[Lemma 4.27]{Zhu-tame}, and therefore admits a continuous right adjoint given by $!$-pullback up to a shift, which automatically sends monodromic sheaves to monodromic sheaves (see \cite[Lemma 4.26]{Zhu-tame}) and is conservative. This shows that the image of the $*$-pushforward $D_\mon(A)\to D_\mon(\overline{A})$ generates the latter (as a presentable stable category). In addition, it also sends compact objects in $D(A)$ to compact objects in $D(\overline{A})$ (e.g. see \cite[Corollary 10.152]{Zhu-tame}). Since $D_{\mon}(A)$ is compactly generated by Kummer local systems (and their shifts), we see that $D_{\mon}(\overline A)$ is compactly generated.

    By \cite[Remark 4.24, Example 4.37]{Zhu-tame}, we see that $D_{A\mbox{-}\mon}(\overline{A})$ is generated by $!$-pullbacks of $D(A^{[n]}\backslash A/^\varphi A)$ along the map $A/^\varphi A\to A^{[n]}\backslash A/^\varphi A$, for all $n$ coprime to $p'$. Here the left action of $A$ on itself is by multiplication by $[n]$.
    We have the following Cartesian diagram
    \[
    \xymatrix{
    A/^\varphi A\ar[r]\ar^{[n]}[d]& A \backslash A/^\varphi A\ar^{[n]}[d]\\
    A/^\varphi A\ar[r] & A^{[n]}\backslash A/^\varphi A.
    }
    \]
    Thus via base change, it is enough to show that $D(A^{[n]}\backslash A/^\varphi A)$ is generated by $[n]_*\omega_{A\backslash A/^\varphi A}$.

    We can identify the right vertical map with $\BB f: \BB K_1\to \BB K_2$, where $K_1=\{(a',a)\in A\times A\mid a'=\varphi(a)\}\simeq A$,  $K_2=\{(a',a)\in A\times A\mid {a'}^n=\varphi(a)\}$, and $f: K_1\to K_2, \ (a',a)\mapsto (a',a^n)$. Note that the image of $f$ is the reduced subgroup $(K_2^\circ)_{\red}$ of the neutral connected component of $K_2$. We can factor $\BB f$ as $\BB K_1\to \BB (K_2^\circ)_{\red}\to \BB K_2$. The first is a gerbe under $\ker\varphi\cap A[n]$, and the second map is a torsor under $K_2/(K_2^\circ)_{\red}$.
    
    Note that since $K_1$ is connected, $D(\BB K_1)$ is generated by $\omega_{\BB K_1}$. Since $n$ is invertible in $E$, the $*$-pushforward along $\BB K_1\to \BB (K_2^\circ)_{\red}$ induces an equivalence of categories of $\ell$-adic sheaves. Finally, since $\BB (K_2^\circ)_{\red}\to \BB K_2$ is an $h$-cover, the essential image of the $*$-pushforward along $D(\BB (K_2^\circ)_{\red})\to D(\BB K_2)$ generates the target category. The lemma follows by combining the above facts.
    \end{proof}

\begin{example}\label{ex: monodromic sheaves on overlineA}
    If $\varphi:A\to A$ is the Lang isogeny associated to some rational structure of $A$ over some finite field $k_0\subset k$, then $\overline{A}$ is isomorphic to the classifying stack of the finite group $A^{\varphi}:=\ker\varphi$, and $D_{\mon}(\overline{A})=D(\overline{A})$ is identified with the stable category of representations of the finite group $A^{\varphi}$.
    In this case,
    it was shown in \cite[Lemma 4.39]{Zhu-tame} that the pushforward of the monoidal unit of $D_{\mon}(A)$ gives the regular representation of $A^{\varphi}$.

    On the other hand, suppose $\varphi$ is trivial. Then $\overline{A}\cong A\times \BB A$. In this case, the $*$-pushforward of $\CF\in D_{\mon}(A)$ to $\overline{A}$ is identified with $\CF\boxtimes (\Spec k\to \BB A)_*E$.

    In general, let $\varphi(A)\subset A$ be the image of $\varphi$. If $\Ch_\chi$ is a Kummer local system on $A$, then its $*$-pushforward to $\overline{A}$ is non-zero if and only if $\Ch_{\chi}|_{\varphi(A)}$ is trivial.
\end{example}

As in the finite dimensional case, for applications to various concrete problems in representation theory, we need to understand ``constructible perverse sheaf'' in $\RC\RS(LG,\th)$. However, as discussed in \cite[Section 10.6.4]{Zhu-tame} and reviewed in Appendix \ref{subsubsec:ind-fg-sheaves-on-sind-placid-stacks}, the correct notion of ``constructible" sheaves on general sind-placid stacks such as $\frac{LG}{\Ad_{\th} LG}$ is subtle. In fact, the notion of ``constructible sheaves'' needs to be replaced by the notion of ``finitely generated sheaves''. More seriously, finitely generated sheaves may not form a full subcategory of all sheaves. In addition, there is in general no natural ``perverse'' $t$-structure.
See Section \ref{subsubsec: Dfg of LG} for a preliminary discussion.  Nevertheless, we can still define the category $\RC\RS_{\fg}^{\rm tame}(LG,\th)$ as follows.

Note that $\frac{\HekStk^u}{\Ad_\th\CS_k}$  is ind-placid and $\frac{LG}{\Ad_\th LG}$ is sind-placid. We have the categories of finitely generated sheaves $D_{\fg}(\frac{\HekStk^u}{\Ad_\th\CS_k})$ 
and $D_{\fg}\left(\frac{LG}{\Ad_\th LG}\right)$ on these spaces. Recall that
$D_{\fg}(\frac{\HekStk^u}{\Ad_\th\CS_k})
\subset D(\frac{\HekStk^u}{\Ad_\th\CS_k})$, but $D_{\fg}\left(\frac{LG}{\Ad_\th LG}\right)$ may not be a subcategory of $D\left(\frac{LG}{\Ad_\th LG}\right)$. We refer to Theorem \ref{thm:ind-finitely-sheaves-sifted-placid-stacks} for a summary of the sheaf theory $\Dfg$.

\begin{definition}
We define $\RC\RS^{\mathrm{tame}}_{\fg}(LG,\th)\subset D_{\fg}(\frac{LG}{\Ad_\th LG})$ to be the idempotent complete stable subcategory generated by
\[
p^{\ifg}_*(\delta^u)^{\ifg,!}(\CF),\quad \CF\in D_{\mon}(\frac{\HekStk^u}{\Ad_\th\CS_k})\cap D_{\fg}(\frac{\HekStk^u}{\Ad_\th\CS_k}),
\]
and define
\[
\RC\RS_{\ifg}^{\mathrm{tame}}(LG,\th)=\Ind(\RC\RS^{\mathrm{tame}}_{\fg}(LG,\th)).
\]
We call $\RC\RS_{\ifg}^{\mathrm{tame}}(LG,\th)$ the category of \emph{tame character sheaves} on $LG$.
\end{definition}

It follows from the definition that
\[
\RC\RS^{\mathrm{tame}}_{\ifg}(LG,\th)\subset \Dfg\left(\frac{LG}{\Ad_\th LG}\right).
\]
We do not know whether the natural functor $D_{\fg}\left(\frac{LG}{\Ad_\th LG}\right)\to D\left(\frac{LG}{\Ad_\th LG}\right)$ is fully faithful.
However, later we will show that 
\begin{proposition}\label{prop: fg char sheaves vs char sheaves}
\begin{enumerate}
\item    The composed functor $$\RC\RS^{\mathrm{tame}}_{\fg}(LG,\th)\hookrightarrow D_{\fg}\left(\frac{LG}{\Ad_\th LG}\right)\xrightarrow{\eqref{eq: fg sheaves to all sheaves}} D\left(\frac{LG}{\Ad_\th LG}\right)$$
    is fully faithful.
\item The inclusion $\RC\RS^{\mathrm{tame}}_{\fg}(LG,\th)\subset \RC\RS^{\mathrm{tame}}(LG,\th)$ induces a continuous functor, still denoted as $$
\Psi: \RC\RS^{\mathrm{tame}}_{\ifg}(LG,\th)\to \RC\RS^{\mathrm{tame}}(LG,\th),$$ which admits a fully faithful left adjoint $\Psi^L$.
\end{enumerate}
\end{proposition}
The proof will be given at the end of Section \ref{subsec:equivariant-affine-Hecke-category} after we introduce needed notations.

\subsection{Tame character sheaves as categorical traces}
\label{subsec:equivariant-affine-Hecke-category}

In this subsection, we identify the category of tame character sheaves as the categorical trace of affine Hecke categories.

First, note that $\CS_k$ acts on $\HekStk^u=\iw^u\backslash LG/\iw^u$ by left and right multiplication and we can define
\[
_{\mon}\CH_{\mon}:=D_{\mon}(\HekStk^u)\subset D(\HekStk^u)
\]
to be the corresponding subcategory of monodromic sheaves. As explained in \cite[Section 4.2.3]{Zhu-tame}, the convolution pattern equips $_{\mon}\CH_{\mon}$ with a natural monoidal structure. The resulting monoidal category is called the monodromic affine Hecke category of $G$. Informally, the monoidal structure is given by pull-push along the following correspondence
\[
\iw^u \backslash LG / \iw^u\times \iw^u \backslash LG / \iw^u\xleftarrow{\eta^u} \iw^u \backslash LG\times^{\iw^u} LG/\iw^u\xrightarrow{m^u} \iw^u \backslash LG / \iw^u.
\]

 Let $\th:LG \ra LG$ be an automorphism as in (\ref{eq: theta automorphism}), which preserves $\iw^u\subset \iw$. Thus it induces a monoidal automorphism of ${}_{\mon}\CH_{\mon}$ by
\[
\Theta=\th_*: {}_{\mon}\CH_{\mon}\to {}_{\mon}\CH_{\mon}.
\]

Then we can define the $\Theta$-twisted categorical trace of $_{\mon}\CH_{\mon}$, denoted by $\Tr(_{\mon}\CH_{\mon},\Theta)$, see Section \ref{subsec:categorical-geometric-traces} for details. On the other hand, consider 
\begin{equation}\label{eq: affine horocycle transform-2}
\iw^u\backslash LG/\iw^u \xleftarrow{\delta^u} \frac{LG}{\Ad_\th \iw^u}\xrightarrow{p^u} \frac{LG}{\Ad_\th LG}.
\end{equation}
Let
\begin{equation}\label{eq: affine mon character functor}
CH^{\mon} := (p^u)_*(\delta^u)^!: {}_{\mon}\CH_{\mon}\to D\bigl(\frac{LG}{\Ad_\th LG}\bigr),
\end{equation}
called the monodromic affine character functor.
\begin{theorem}
    \label{thm:mon-trace-computation}
    We have the following commutative diagram:
    \begin{equation}   \label{eq:trace-Hek-mon}
        \begin{tikzcd}
            _{\mon}\CH_{\mon} \ar{d} \ar{rr}{(\delta^{u})^{!}} & & D\bigl(\frac{LG}{\Ad_{\th}\iw^u}\bigr) \ar{d}{(p^{u})_{*}} \\
            \Tr( {}_{\mon}\CH_{\mon},\Theta) \ar[hook]{rr}[swap]{F} & 
            & D\bigl(\frac{LG}{\Ad_{\th}LG}\bigr),
        \end{tikzcd}
    \end{equation}
    where $F$ is fully faithful and induces an equivalence
    \[
    \Tr({}_{\mon}\CH_{\mon},\Theta)\cong \RC\RS^{\mathrm{tame}}(LG,\th).
    \]
\end{theorem}
\begin{proof}
    The commutativity of the diagram and the full faithfulness of $F$ follow from the same argument as in the case when $\th$ is the Frobenius endomorphism, as discussed in \cite[Theorem 4.125]{Zhu-tame}.

To show the last statement, let $p_s:\HekStk^u\to \frac{\HekStk^u}{\Ad_\th \CS_k}$  be the quotient map. We have the Cartesian diagram
\[
\xymatrix{
\HekStk^u\ar[d]_{p_s} &\ar[l] \frac{LG}{\Ad_\th \iw^u}\ar[d]\\
\frac{\HekStk^u}{\Ad_\th \CS_k} &\ar[l]\frac{LG}{\Ad_\th \iw}.
}
\]

By base change, it is enough to show that the image of $(p_s)_*: D_{\mon}(\HekStk^u)\to D_{\mon}(\frac{\HekStk^u}{\Ad_\th \CS_k})$ generates the latter. Then it reduces to proving a similar statement with $\HekStk^u$ replaced by $\iw^u\backslash LG_w/\iw^u$
for each $w\in \breve W$.
Under the identification \eqref{eq: Bruhat stratum}, this functor can be identified with the $*$-pushforward $D_{\mon}(\CS_k)\to D_{\mon}(\frac{\CS_k}{\Ad_{\th_w}\CS_k})$.
Then the desired statement follows from Lemma \ref{lem: monodromic sheaves on A/A}.
\end{proof}

We can also realize the category of tame character sheaves as the categorical trace of the equivariant Hecke category.

Given $\Ch_\chi,\Ch_{\chi'}\in \Loc(\CS_k)$ two Kummer local systems, we can define
\[
    D\bigl((\iw,\chi) \backslash LG / (\iw,\chi')\bigr) := D\bigl((\CS_k,\chi) \backslash (\iw^u \backslash LG / \iw^u) / (\CS_k,\chi')\bigr).
\]

Now the {\it equivariant affine Hecke category} is defined to be 
\begin{equation}\label{eq:Heq}
    {}_{\rm eq}\CH_{\rm eq}:= \bigoplus_{\chi,\chi' \in \Loc(\CS_k)} D\bigl((\iw,\chi) \backslash LG / (\iw,\chi')\bigr). 
\end{equation}
There are two ways to endow ${}_{\rm eq}\CH_{\rm eq}$ with a monoidal structure, as discussed in \cite[Sect. 4.2.4]{Zhu-tame}. The first is to consider the left ${}_{\mon}\CH_{\mon}$-module
\[
_{\mon}\CH_{\rm eq}:={}_{\mon}\CH_{\mon}\otimes_{D_{\mon}(\CS_k)}\left(\bigoplus_{\chi}(\Mod_E)_\chi\right)=\bigoplus_{\chi} D_{\mon}\bigl(\iw^u\backslash LG/(\iw,\chi)\bigr).
\]
Then by \cite[Lemma 4.53]{Zhu-tame} there is a canonical equivalence of $E$-linear categories
\[
{}_{\rm eq}\CH_{\rm eq}\cong \End_{{}_{\mon}\CH_{\mon}}(_{\mon}\CH_{\rm eq}).
\]
Under this identification, the opposite monoidal structure on $\End_{{}_{\mon}\CH_{\mon}}({}_{\mon}\CH_{\rm eq})$ transports to a monoidal structure of ${}_{\rm eq}\CH_{\rm eq}$. We call it the endomorphism monoidal structure on ${}_{\rm eq}\CH_{\rm eq}$. 

Now $_{\mon}\CH_{\rm eq}$ is a right ${}_{\rm eq}\CH_{\rm eq}$-module, and thus is a ${}_{\mon}\CH_\mon\mbox{-}{}_{\rm eq}\CH_{\rm eq}$-bimodule. By \cite[Proposition 8.7]{dhillonEndoscopyMetaplecticAffine2025}, we have the following statement.
\begin{lemma}
    The natural monoidal functor ${}_{\mon}\CH_{\mon}\to \End_{{}_{\rm eq}\CH_{\rm eq}}({}_{\mon}\CH_{\rm eq})$ is an equivalence. Thus, ${}_{\mon}\CH_{\mon}$ and ${}_{\rm eq}\CH_{\rm eq}$ are Morita equivalent.
\end{lemma}

Note that the automorphism $\th$ also induces a monoidal autoequivalence $\Theta=\th_*$ of $_{\mon}\CH_{\rm eq}$ and therefore ${}_{\rm eq}\CH_{\rm eq}$. We thus obtain the following.
\begin{corollary}
    There is a canonical equivalence
    \begin{equation*}
    \Tr({}_{\rm eq}\CH_{\rm eq},\Theta)\cong\Tr({}_{\mon}\CH_\mon, \Theta)\cong \RC\RS^{\rm tame}(LG,\th).    
    \end{equation*}
\end{corollary}

Let us also discuss the second approach, which is more geometric and allows us to consider the ind-finitely generated sheaf version.
Let $n$ be a positive integer, such that $(n,p')=1$. Consider the Cartesian diagram
\[
    \begin{tikzcd}
        \iw^{[n]} \ar{r}{\varphi^n} \ar{d} & \iw \ar{d} \\
        \CS_k^{[n]} \ar{r}{\varphi^n} & \CS_k
    \end{tikzcd},
\]
where $\CS_k^{[n]}$ is a copy of $\CS_k$ and $\varphi^n:\CS_k^{[n]} \ra \CS_k$ is the $n$th power map.

By pre-composing with $\varphi^n$, we obtain left and right actions of $\iw^{[n]}$ on $LG$ and we let
\[
\HekStk^{[n]}=\iw^{[n]}\backslash LG/\iw^{[n]}.
\]
Alternatively, the left and right actions of $\CS_k$ on $\iw^u \backslash LG / \iw^u$ induce left and right actions of $\CS_k^{[n]}$ by pre-composing with $\varphi^n$, and $\HekStk^{[n]}=\CS_k^{[n]}\backslash(\iw^u \backslash LG / \iw^u)/\CS_k^{[n]}$.
As explained in \cite[Sect. 4.2.4]{Zhu-tame}, the convolution pattern equips 
\[
{}_{[n]}\CH_{[n]}:=D(\iw^{[n]} \backslash LG / \iw^{[n]})
\]
with a natural monoidal structure, which in turn endows the right hand side of \eqref{eq: equiv Hecke via convolution pattern} with a monoidal structure. 
Explicitly, the monoidal structure is given by pull-push along the following correspondence
\[
\iw^{[n]} \backslash LG / \iw^{[n]}\times \iw^{[n]} \backslash LG / \iw^{[n]}\xleftarrow{\eta^{[n]}} \iw^{[n]} \backslash LG\times^{\iw^{[n]}} LG/\iw^{[n]}\xrightarrow{m^{[n]}} \iw^{[n]} \backslash LG / \iw^{[n]}.
\]
Note that $m^{[n]}$ belongs to the class $R^1$ as discussed in Example \ref{ex:H-gerbe}.
In addition, $(m^{[n]})_*$ is the left adjoint of $(m^{[n]})^!$. 
In addition, as in the monodromic version, the automorphism $\th$ induces a monoidal auto-equivalence
\[
\Theta:=\th_*: {}_{[n]}\CH_{[n]}\to {}_{[n]}\CH_{[n]}.
\]

By \cite[(4.33)]{Zhu-tame}, there is a natural equivalence
\begin{equation}\label{eq: equiv Hecke via convolution pattern}
    {}_{[n]}\CH_{[n]}:= D(\HekStk^{[n]}) \simeq \bigoplus_{n'\mid n}\bigoplus_{\chi,\chi'\in \Loc(\CS_k)[n']} D\bigl((\iw,\chi) \backslash LG / (\iw,\chi')\bigr).
\end{equation}
By transport of structure, we endow the right hand side with a monoidal structure.

To relate the two constructions of the monoidal structures, we consider $_{\mon}\CH_{[n]}=D_{\mon}(\iw^u\backslash LG/\iw^{[n]})$. Then
\[
_{\mon}\CH_{\rm eq}=\colim_n\ _{\mon}\CH_{[n]},
\]
where the positive integers $n$ are ordered by divisibility. Note that each $_{\mon}\CH_{[n]}$ is a ${}_{\mon}\CH_{\mon}\mbox{-}{}_{[n]}\CH_{[n]}$-bimodule, and the induced functor ${}_{[n]}\CH_{[n]}\to \End_{{}_{\mon}\CH_{\mon}}(_{\mon}\CH_{[n]})^{\mathrm{op}}$ is an equivalence. In addition, every ${}_{\mon}\CH_{\mon}$-endomorphism of $_{\mon}\CH_{\rm eq}$ must preserve each $_{\mon}\CH_{[n]}$. It follows that for $n\mid m$ we have the monoidal functor ${}_{[m]}\CH_{[m]}\to {}_{[n]}\CH_{[n]}$, and  an equivalence of monoidal categories
\[
{}_{\rm eq}\CH_{\rm eq}=\underset{n \ge 1,\, (n,p') = 1}{\lim} {}_{[n]}\CH_{[n]},
\]
where the monoidal structure on ${}_{\rm eq}\CH_{\rm eq}$ is the endomorphism monoidal structure and on each ${}_{[n]}\CH_{[n]}$ is the convolution monoidal structure.

\begin{remark}
Note that ${}_{\rm eq}\CH_{\rm eq}$ is a semi-rigid monoidal category. We may also write 
\[
{}_{\rm eq}\CH_{\rm eq}=\underset{n \ge 1,\, (n,p') = 1}{\colim} {}_{[n]}\CH_{[n]},
\]
as ${}_{\rm eq}\CH_{\rm eq}$-bimodules.
\end{remark}

Note that $D_{\fg}(\iw^{[n]}\backslash LG/\iw^{[n]})$ is a monoidal subcategory of ${}_{[n]}\CH_{[n]}$, denoted by ${}_{[n]}\CH_{\fg,[n]}$. This follows from the fact that since $n$ is invertible in $E$, $(m^{[n]})_*$ preserves finitely generated objects. We also write ${}_{[n]}\CH_{\ifg,[n]}=D_{\ifg}(\iw^{[n]}\backslash LG/\iw^{[n]})$. Finally, we write
\begin{equation}
    \label{eq:defn-ind-fg-equivariant-Hecke-category}
    {}_{\rm eq}\CH_{\ifg,\rm eq}=\underset{n \ge 1,\, (n,p') = 1}{\lim} {}_{[n]}\CH_{\ifg, [n]},
\end{equation}
where the limit is with respect to Ind-f.g.\ $*$-pushforwards.

On the other hand, consider the following version of the horocycle correspondence
\begin{equation}
    \label{eq:n-th-level-horocycle-correspondence}
    \iw^{[n]}\backslash LG/\iw^{[n]} \xleftarrow{\delta^{[n]}} \frac{LG}{\Ad_\th \iw^{[n]}}\xrightarrow{p^{[n]}} \frac{LG}{\Ad_\th LG}.
\end{equation}
Let
\begin{equation}\label{eq:affine eq character functor}
CH^{\ifg,[n]}= (p^{[n]})^{\ifg}_*
(\delta^{[n]})^{\ifg,!}: {}_{[n]}\CH_{\ifg,[n]}\to D_{\ifg}\left(\frac{LG}{\Ad_\th LG}\right),
\end{equation}
called the equivariant affine character functor. Applying the functor $\Psi$ from \eqref{eq:Psi-on-ind-placid} gives a functor for usual sheaf theory. We denote this functor by $CH^{[n]}$.

\begin{theorem}
    \label{thm:eq-trace-computation}
    We have the following commutative diagram:
    \begin{equation}
        \begin{tikzcd}
            {}_{[n]}\CH_{\ifg,[n]} \ar{d} \ar{rr}{(\delta^{[n]})^{\ifg,!}} & & D_{\ifg}\bigl(\frac{LG}{\Ad_{\th}\iw^{[n]}}\bigr) \ar{d}{(p^{[n]})^{\ifg}_{*}} \\
            \Tr({}_{[n]}\CH_{\ifg,[n]},\Theta) \ar[hook]{rr}[swap]{F} &
            & D_{\ifg}\bigl(\frac{LG}{\Ad_{\th}LG}\bigr)
        \end{tikzcd},
    \end{equation}
    where $F$ is fully faithful with essential image generated by $CH^{\ifg,[n]}$ under colimits.
    
    In addition, we have
    \[
    \colim_{n, (n,p')=1}\Tr({}_{[n]}\CH_{\ifg,[n]},\Theta)\cong \RC\RS^{\rm tame}_{\ifg}(LG,\th).
    \]
There is a similar version with $D_{\ifg}$ replaced by $D$.
\end{theorem}

\begin{proof}
    Notice that the same argument as \cite[Proposition 4.41]{Zhu-tame} gives that
    \[
        \Dfg(\HekStk^{[n]})^{\otimes k} \isoarrow \Dfg((\HekStk^{[n]})^{\times k})
    \]
    for every $k \ge 1$. Thus, the canonical morphism:
    \[
        \Tr(\Dfg(\HekStk^{[n]}),\Dfg({^{\th}\HekStk^{[n]}})) \ra \Tr_{\rm geo}(\Dfg(\HekStk^{[n]}),\Dfg({^{\th}\HekStk^{[n]}}))  
    \]
    is an equivalence.

    Since $n$ is coprime to $p'$, the morphism $f:\BB\iw^{[n]} \ra \BB LG$ is pushforward nicely right-adjointable, i.e., one has the adjunction $(f^{\ifg}_{*},f^{\ifg,!})$ (see Example \ref{ex:H-gerbe-prime-to-p}).
    The morphism $\Delta_{\BB \iw^{[n]}}: \BB \iw^{[n]} \ra \BB \iw^{[n]}\times\BB \iw^{[n]}$ is representable coh.\ pro-smooth and therefore is pullback nicely right-adjointable.
   Thus, we can apply Proposition \ref{prop:geometric-trace-computation} to obtain
    \[
        \begin{tikzcd}
            \Dfg(\HekStk^{[n]}) \ar{r}{CH^{\ifg,[n]}} \ar{dd}[swap]{(\delta^{[n]})^{\ifg,!}} & \Tr(\Dfg(\HekStk^{[n]}),D({^{\th}\HekStk^{[n]}})) \ar{d}{\simeq}  \\
            & \Tr_{\rm geo}(\Dfg(\HekStk^{[n]}),\Dfg({^{\th}\HekStk^{[n]}})) \ar[hook]{d}{F} \\
            \Dfg\bigl(\frac{LG}{\Ad_{\th}\iw^{[n]}}\bigr) \ar{r}[swap]{(p^{[n]})^{\ifg}_{*}} & \Dfg\bigl(\frac{LG}{\Ad_{\th}LG}\bigr)
        \end{tikzcd}.
    \]
    The last statement follows from Lemma \ref{lem:double-orbits-generated-diagonal-quotient} below.
\end{proof}

Consider the following commutative diagram with the middle square Cartesian
\[\xymatrix{
\iw^{[n]}\backslash LG/\iw^{[n]}&\ar[l]_-{\delta^{s}}  
\frac{\iw^u\backslash LG/\iw^u}{\Ad_\th \CS_k^{[n]}} \ar^-{\varphi^n}[d]&\ar_-{\tilde\delta'}[l] \frac{LG}{\Ad_\th \iw^{[n]}}\ar^{\varphi^n}[d]\ar^-{p^{[n]}}[dr] & \\
&\frac{\iw^u\backslash LG/\iw^u}{\Ad_\th \CS_k} &\ar[l]_-{\tilde\delta} \frac{LG}{\Ad_\th\iw}\ar^-{p}[r]&\frac{LG}{\Ad_\th LG}. 
}\]
We also write $\delta^{[n]}=\delta^s\circ \tilde\delta'$.

\begin{lemma}
\label{lem:double-orbits-generated-diagonal-quotient}
The images of the functors 
\[
(\varphi^n)_*\circ (\delta^s)^!: D_{\fg}(\iw^{[n]}\backslash LG/\iw^{[n]})\to D\left(\frac{\iw^u\backslash LG/\iw^u}{\Ad_\th \CS_k}\right),
\]
for all $n$ that are coprime to $p'$, generate $D_{\mon}(\frac{\iw^u\backslash LG/\iw^u}{\Ad_\th \CS_k})$ (resp.\ $D_{\mon}(\frac{\iw^u\backslash LG/\iw^u}{\Ad_\th \CS_k})\cap D_{\fg}(\frac{\iw^u\backslash LG/\iw^u}{\Ad_\th \CS_k})$) as a presentable (resp.\ idempotent-complete) stable category.
\end{lemma}
\begin{proof}
Again, it is enough to show that for a fixed $w\in \breve W$, the images of the functors $(\varphi^n)_*\circ (\delta^s)^!: D(\iw^{[n]}\backslash LG_w/\iw^{[n]})\to D_{\mon}(\frac{\iw^u\backslash LG_w/\iw^u}{\Ad_\th \CS_k})$ generate the latter. This reduces to show that as $n$ vary (satisfying $(n,p')=1$), the images of the functors
\[
D(\CS_k^{[n]}\backslash \CS_k \dot{w} /\CS_k^{[n]})\to D_{\mon}\left(\frac{\CS_k}{\Ad_{\th_w}\CS_k^{[n]}}\right)\to D_{\mon}\left(\frac{\CS_k}{\Ad_{\th_w}\CS_k}\right)
\]
generate the latter under colimits.

We have the commutative diagram
\[
\xymatrix{
\CS_k^{[n]}\backslash \CS_k^{[n]} \dot{w} /\CS_k^{[n]}\ar[d]&\ar[l] \frac{\CS_k^{[n]}}{\Ad_{\th_w}\CS_k^{[n]}}\ar[d] \ar^{q^n}[dr]& \\
\CS_k^{[n]}\backslash \CS_k \dot{w} /\CS_k^{[n]} & \ar[l]\frac{\CS_k}{\Ad_{\th_w}\CS_k^{[n]}}\ar[r] & \frac{\CS_k}{\Ad_{\th_w}\CS_k}
}
\]
with the left square Cartesian. It follows that it is enough to show that the collection $\{(q^n)_*\omega^{[n]}\}$ for all $n$ that are coprime to $p'$ generates $D_{\mon}\left(\frac{\CS_k}{\Ad_{\th_w}\CS_k}\right)$ under colimits. Here $\omega^{[n]}$ denotes the dualizing sheaf of $\frac{\CS_k^{[n]}}{\Ad_{\th_w}\CS_k^{[n]}}$.
Now the desired statement follows from Lemma \ref{lem: monodromic sheaves on A/A}.
\end{proof}

\begin{corollary}
\label{cor:ind-fg-CS-as-trace}
    There are canonical equivalences
    \begin{equation}
    \label{eq:eq-mon-traces-agree}
    \Tr({}_{\rm eq}\CH_{\ifg,\rm eq},\Theta)
 \simeq \colim_n \Tr({}_{[n]}\CH_{\ifg,[n]},\Theta)
 \simeq \RC\RS_{\ifg}^{\rm tame}(LG,\th).
    \end{equation}
    In particular, there are canonical equivalences
    \begin{equation}
        \label{eq:eq-mon-traces-agree-on-compacts}
        \Tr({}_{\rm eq}\CH_{\ifg,\rm eq},\Theta)^{\omega} \simeq \colim_n \Tr({}_{[n]}\CH_{\fg,[n]},\Theta) \simeq \RC\RS_{\fg}^{\rm tame}(LG,\th).
    \end{equation}
    Thus, every object $\CF \in \RC\RS_{\fg}^{\rm tame}(LG,\th)$ is in the essential image of $\Tr({}_{[n]}\CH_{\fg,[n]},\Theta)$ for some $n$. 
\end{corollary}

\begin{proof}
    Notice that the maps $f_{m,n}: \iw^{[m]} \backslash LG / \iw^{[m]} \ra \iw^{[n]} \backslash LG / \iw^{[n]}$ are gerbes for a finite group of order prime to $p'$. Thus $(f_{m,n})^{\ifg}_* \simeq (f_{m,n})_{\blacktriangle}$ is both a left and a right adjoint to $(f_{m,n})^{\ifg, !}$ (see \cite[Example 10.103]{Zhu-tame}). Thus, passing to left adjoints in \eqref{eq:defn-ind-fg-equivariant-Hecke-category}, we obtain:
    \begin{equation*}
        {}_{\rm eq}\CH_{\ifg,\rm eq} \simeq \underset{n \ge 1,\, (n,p') = 1}{\colim} {}_{[n]}\CH_{\ifg, [n]},
    \end{equation*}
    where the functors are Ind-fg $!$-pullbacks.

    The functors $(f_{m,n})^{\ifg, !}$ are compatible with $\Theta$ and convolution, and they preserve compact objects. However, they don't preserve monoidal units \footnote{In fact, ${}_{\rm eq}\CH_{\ifg,\rm eq}$ does not have a monoidal unit.}. Therefore, we consider the restriction of the twisted cyclic bar construction \eqref{eq:cyclic-bar} to $\Delta^{\rm op}_{\rm inj}$ where $\Delta_{\rm inj} \subset \Delta$ is the sub-category of injective order-preserving maps. Since $({}_{\rm eq}\CH_{\ifg,\rm eq})^{\otimes k} \simeq \colim_n ({}_{[n]}\CH_{\ifg,[n]})^{\otimes k}$ and the inclusion $\Delta_{\rm inj} \subset \Delta$ is cofinal \cite[Lemma 6.5.3.7]{HTT}, by interchanging colimits we obtain the first isomorphism in \eqref{eq:eq-mon-traces-agree}. The second one was proved in Theorem \ref{thm:eq-trace-computation}.

    We notice that at each level $k$, the compact objects of $({}_{\rm eq}\CH_{\ifg,\rm eq})^{\otimes k}$ are $({}_{\rm eq}\CH_{\fg,\rm eq})^{\otimes k}$ and the functors $(f_{m,n})^{\ifg, !}$ preserve these categories, hence taking the colimit in idempotent-complete stable categories gives \eqref{eq:eq-mon-traces-agree-on-compacts} and the last assertion.
\end{proof}

To finish this subsection, we introduce a few objects that will be used later.

For $\dot w \in N_G(S)(F)$ a lift of $w$, \eqref{eq: Bruhat stratum} induces a map
\[
    \pr^{[n]}_{\dot w}: \iw^{[n]} \backslash LG_w / \iw^{[n]} \ra \CS_k^{[n]} \backslash \CS_k / \CS_k^{[n]} \ra \CS_k^{[n]} \backslash \CS_k \simeq \BB(\ker \varphi^n).
\]

Given a Kummer local system $\Ch_\chi \in \Loc(\CS_k)$ annihilated by $n$, considered as a local system on $\BB(\ker\varphi^n)$, we can define the standard and costandard objects as:
\begin{equation}\label{eq: chi-equiv (co)standard}
    \Delta_{w,\chi}:=(i_w)_!(\pr^{[n]}_{\dot w})^!(\Ch_\chi[-\ell(w)]) \;\; \mbox{and} \;\; \nabla_{w,\chi}:=(i_w)_*(\pr^{[n]}_{\dot w})^!(\Ch_\chi[-\ell(w)]).
\end{equation}
They belong to $D_{\fg}(\iw^{[n]}\backslash LG / \iw^{[n]})$, as well as to
$D((\iw,\chi) \backslash LG / (\iw, w^{-1}\chi))\subset D(\iw^{[n]}\backslash LG / \iw^{[n]})$. 

\begin{remark}
Strictly speaking, we should write $\Delta_{w,\chi}$ as $\Delta_{\dot{w},\chi}$ and $\nabla_{w,\chi}$ as $\nabla_{\dot{w},\chi}$ since these objects depend on the choice of the lifting $\dot{w}$ up to isomorphism. However, in this article, we only need to make use of these objects up to isomorphism, and therefore choose to use lighter notations.
\end{remark}

Next, for any pair $(w, \chi)$, we set 
\begin{equation}\label{eq: sheaf Fwchi}
    \CF^!_{w,\chi}:=CH^{\ifg,[n]}(\Delta_{w,\chi}) \;\;\;  \mbox{and} \;\;\; \CF^*_{w,\chi}:=CH^{\ifg,[n]}(\nabla_{w,\chi}).    
\end{equation}

By abuse of notations, we use the same notations to denote their images in $D\left(\frac{LG}{\Ad_\th LG}\right)$. 

\begin{remark}
    \label{rem:character-condition-non-zero}
    Note that by the proof of Lemma \ref{lem:double-orbits-generated-diagonal-quotient} and the last paragraph of Example \ref{ex: monodromic sheaves on overlineA}, these objects are zero unless $w\th(\chi)=\chi$.
\end{remark}

Since the collection $\{\Delta_{w,\chi}\}_{w,\chi}$ as well as the collection $\{\nabla_{w,\chi}\}_{w,\chi}$ generate ${}_{\rm eq}\CH_{\fg,\rm eq}$ (resp.~${}_{\rm eq}\CH_{\rm eq}$) by finite colimits and retracts (resp.~all colimits),
we can rephrase Lemma \ref{lem:double-orbits-generated-diagonal-quotient} as the following statement.
\begin{lemma}\label{lem: CS generated by (co)standard}
   The category $\RC\RS_{\fg}^{\rm tame}(LG,\th)$ (resp.~$\RC\RS^{\rm tame}(LG,\th)$) is generated under finite colimits and retracts (resp.~all colimits)  by objects $\{\CF^!_{w,\chi}\}_{w,\chi}$, as well as by objects $\{\CF^*_{w,\chi}\}_{w,\chi}$.
\end{lemma}

We also have the following simple observation.

\begin{lemma}\label{lem: support of Fwchi}
    Suppose $LG_w\subset LG_{\CO}$. Then $\CF^*_{w,\chi}\in (\imath_{\CO})^{\ifg}_*D_{\fg}\left(\frac{LG_{\CO}}{\Ad_\th LG}\right)$. Regarded as objects in $D\left(\frac{LG}{\Ad_\th LG}\right)$, $\CF^!_{w,\chi}\in (\imath_{\CO})_!D\left(\frac{LG_{\CO}}{\Ad_\th LG}\right)$ while $\CF^*_{w,\chi}\in (\imath_{\CO})_*D\left(\frac{LG_{\CO}}{\Ad_\th LG}\right)$.
\end{lemma}

Note that we have a slight asymmetry in the above statement because for the sheaf theory $D_{\ifg}$, we do not have $!$-pushforward even for finitely presented locally closed embeddings.

We finish this section by proving Proposition \ref{prop: fg char sheaves vs char sheaves}. For that we first need a Mackey type formula for horocycle construction to compute Hom's between affine character sheaves.

Let 
\[
    (CH^{\ifg,[n]})^R := (\delta^{[n]})^{\ifg}_{\blacktriangle} \circ (p^{[n]})^{\ifg,!}: \Dfg\bigl(\frac{LG}{\Ad_{\th}LG}\bigr) \ra \Dfg\bigl(\iw^{[n]}\backslash LG / \iw^{[n]}\bigr)
\]
denote the continuous right adjoint to \eqref{eq:affine eq character functor}.

\begin{proposition}
    \label{prop:filtration-hom-CS}
    The functor
    \[
        (CH^{\ifg,[n]})^R \circ CH^{\ifg,[n]}: \Dfg\bigl(\iw^{[n]}\backslash LG / \iw^{[n]}\bigr) \ra \Dfg\bigl(\iw^{[n]}\backslash LG / \iw^{[n]}\bigr),
    \]
    when restricted to $D_{\fg}\bigl(\iw^{[n]}\backslash LG / \iw^{[n]}\bigr)$ admits a filtration whose associated graded is 
    \begin{align*}
        \nabla_{w^{-1},w^{-1}(\chi)}\star^{[n]}(-)\star^{[n]}\nabla_{\th(w),\th(\chi)}\otimes_{C^{\bu}(\BB\CS_k^{[n]})\otimes C^{\bu}(\BB\CS_k^{[n]})}C^{\bu}(\BB\CS_k^{[n]}) \\
        : \Dfg\bigl(\iw^{[n]}\backslash LG / \iw^{[n]}\bigr) \ra \Dfg\bigl(\iw^{[n]}\backslash LG / \iw^{[n]}\bigr),
    \end{align*}
    where $w\in \breve W$ and $\chi \in \Loc(\CS_k)[n]$.
    In particular, for $\CF_1,\CF_2 \in \Dfg\bigl(\iw^{[n]}\backslash LG / \iw^{[n]}\bigr)$ there is a filtration on the $E$-module:
    \[
\Hom_{\Dfg\bigl(\frac{LG}{\Ad_{\th}LG}\bigr)}(CH^{\ifg,[n]}(\CF_1),CH^{\ifg,[n]}(\CF_2))
    \]
    with associated graded being
    \[
\Hom_{\Dfg\bigl(\iw^{[n]}\backslash LG / \iw^{[n]}\bigr)}(\CF_1,\nabla_{w^{-1},w^{-1}(\chi)}\star^{[n]}\CF_2\star^{[n]}\nabla_{\th(w),\th(\chi)}\otimes_{C^{\bu}(\BB\CS_k^{[n]})\otimes C^{\bu}(\BB\CS_k^{[n]})}C^{\bu}(\BB\CS_k^{[n]})).
    \]
\end{proposition}

\begin{proof}
    The proof is similar to \cite[Proposition 4.75]{Zhu-tame}. We give it here for completeness.
    Consider the diagram
    \[
    \begin{tikzcd}[row sep=4em, column sep=4em]
    \HekStk^{[n]}\times\HekStk^{[n]}
    & \iw^{[n]}\backslash LG\times^{\iw^{[n]}}LG/\iw^{[n]}
    \ar[l,"\eta^{[n]}"']\ar[r,"m^{[n]}"]
    & \HekStk^{[n]} \\
    \HekStk^{[n]}\times\HekStk^{[n]}
    \ar[u,"\mathrm{sw}\circ \th^{-1}_2","\simeq"']
    & \dfrac{LG\times^{\iw^{[n]}}LG}{\Ad_\th\iw^{[n]}}
    \ar[u,"\overline \delta^{[n]}"]
    \ar[r,"\overline m^{[n]}"]
    & \dfrac{LG}{\Ad_\th\iw^{[n]}}
    \ar[u,"\delta^{[n]}"]\ar[dd,"p^{[n]}"] \\
    \iw^{[n]}\backslash LG\times^{\iw^{[n]}}LG/\iw^{[n]}
    \ar[u,"\eta^{[n]}"]\ar[d,"m^{[n]}"']
    & \dfrac{LG\times^{\iw^{[n]}}LG}{\Ad_\th\iw^{[n]}}
    \ar[u,"\mathrm{sw}\circ\th^{-1}_2","\simeq"']
    \ar[l,"\overline \delta^{[n]}"']
    \ar[ru]\ar[d,"\overline m^{[n]}"']
    & {}
    \\
    \HekStk^{[n]}
    & \dfrac{LG}{\Ad_\th\iw^{[n]}}
    \ar[l,"\delta^{[n]}"']\ar[r,"p^{[n]}"]
    & \dfrac{LG}{\Ad_\th LG}
    \end{tikzcd}
    \]
    Here all the squares and rectangles are Cartesian.

    We start by computing the Hom in $\Dfg\bigl(\frac{LG}{\Ad_{\th}LG}\bigr)$. For simplicity we omit the superscripts $\ifg$ in the functors below. By base change, we have:
    \begin{align*}
    & \Hom_{\Dfg\bigl(\frac{LG}{\Ad_{\th}LG}\bigr)}((p^{[n]})_* (\delta^{[n]})^!(\CF_1),(p^{[n]})_* (\delta^{[n]})^!(\CF_2)) \\
    & \simeq \Hom_{\Dfg\bigl(\frac{LG}{\Ad_{\th} \iw^{[n]}}\bigr)}((\delta^{[n]})^!(\CF_1),(p^{[n]})^!(p^{[n]})_* (\delta^{[n]})^!(\CF_2)) \\
    & \simeq \Hom_{\Dfg\bigl(\iw^{[n]}\backslash LG / \iw^{[n]}\bigr)}(\CF_1,(\delta^{[n]})_{\blacktriangle}(p^{[n]})^!(p^{[n]})_* (\delta^{[n]})^!(\CF_2)) \\
    & \simeq \Hom_{\Dfg\bigl(\iw^{[n]}\backslash LG / \iw^{[n]}\bigr)}(\CF_1,(m^{[n]})_*(\eta^{[n]})^!(\mathrm{sw}\circ \th^{-1}_2)^{!}(\eta^{[n]})_{\blacktriangle}(m^{[n]})^!\CF_2).
    \end{align*}

    Consider the factorization:
    \[
        \eta^{[n]}: \iw^{[n]}\backslash LG\times^{\iw^{[n]}}LG/\iw^{[n]} \overset{\eta_1}{\ra} \iw^{[n]} \backslash LG / \iw^u \times^{\BB\CS_k^{[n]}} \iw^u \backslash LG / \iw^{[n]} \overset{\eta_2}{\ra} \HekStk^{[n]} \times \HekStk^{[n]}.
    \]
    By \cite[Remark 4.78]{Zhu-tame}, $(\eta_1)_{\blacktriangle}(m^{[n]})^!\CF_2 \in \Dfg\bigl(\HekStk^{[n]} \times \HekStk^{[n]}\bigr)$ admits a filtration whose associated graded is\footnote{Notice that we index our (co)standard objects by the left characters as opposed to the right characters in \cite{Zhu-tame} notation.}
    \[
        \bigoplus \nabla_{w,\chi} \boxtimes_{\BB\CS_k^{[n]}} \nabla_{w^{-1},w^{-1}(\chi)}\star^{[n]}\CF_2.
    \]
    Here given two sheaves $\CG_1,\CG_2 \in \Dfg(\HekStk^{[n]})$ we have:
    \[
        \CG_1 \boxtimes_{\BB\CS_k^{[n]}} \CG_2 = \eta^!_2(\CG_1\boxtimes \CG_2).
    \]
    We have $(\eta_2)_{\blacktriangle}\eta^!_2(\CG_1\boxtimes \CG_2) \simeq \CG_1\boxtimes \CG_2 \otimes_{A\otimes A} A$, for $A=C^{\bu}(\BB\CS_k^{[n]},E)$. Indeed, this can be seen by base change in the diagram
    \[
        \begin{tikzcd}
            \HekStk^{[n]} \times \HekStk^{[n]} \ar{d}{b} & \ar{l}[swap]{\eta_2} \iw^{[n]} \backslash LG / \iw^u \times^{\CS_k^{[n]}} \iw^u \backslash LG / \iw^{[n]} \ar{d} \ar{r}{\eta_2} & \HekStk^{[n]} \times \HekStk^{[n]} \ar{d}{b} \\
            \BB\CS_k^{[n]} \times \BB\CS_k^{[n]} & \ar{l}[swap]{\Delta} \BB\CS_k^{[n]} \ar{r}{\Delta} & \BB\CS_k^{[n]} \times \BB\CS_k^{[n]}
        \end{tikzcd},
    \]
    and noticing that since $\eta_{2}$ is smooth we have
    \[
        (\eta_2)_{\blacktriangle}\eta^!_2(\CG_1\boxtimes \CG_2)\simeq (\eta_2)_{*}\eta^*_2(\CG_1\boxtimes \CG_2) \simeq (\CG_1\boxtimes \CG_2) \otimes (\eta_2)_*\underline{E} \simeq (\CG_1\boxtimes \CG_2)\otimes b^*\Delta_*\underline{E}.
    \]
    Thus, we obtain that $(\eta^{[n]})_{\blacktriangle}(m^{[n]})^!\CF_2$ has a filtration by 
    \begin{align*}
        & (m^{[n]})_*(\eta^{[n]})^!(\id \times\th^{-1})^!\mathrm{sw}^!(\eta_2)_{\blacktriangle}\left(\bigoplus \nabla_{w,\chi} \boxtimes_{\BB\CS_k^{[n]}} \nabla_{w^{-1},w^{-1}(\chi)}\star^{[n]}\CF_2\right) \\
        & \simeq \bigoplus (m^{[n]})_*(\eta^{[n]})^!(\id \times\th^{-1})^!\mathrm{sw}^! \bigl(\nabla_{w,\chi} \boxtimes \nabla_{w^{-1},w^{-1}(\chi)}\star^{[n]}\CF_2\bigr) \underset{A\otimes A}{\otimes} A \\
        & \simeq \bigoplus (m^{[n]})_*(\eta^{[n]})^! \bigl(\nabla_{w^{-1},w^{-1}(\chi)}\star^{[n]}\CF_2 \boxtimes \nabla_{\th(w),\th(\chi)}\bigr) \underset{A\otimes A}{\otimes} A \\
        & \simeq \bigoplus \nabla_{w^{-1},w^{-1}(\chi)}\star^{[n]}\CF_2 \star^{[n]} \nabla_{\th(w),\th(\chi)} \underset{A\otimes A}{\otimes} A.
    \end{align*}
    This finishes the proof.
\end{proof}

\begin{proof}[Proof of Proposition \ref{prop: fg char sheaves vs char sheaves}]
    By Lemma \ref{lem: CS generated by (co)standard}, it suffices to show that
\begin{equation}\label{eq:ff-comparison}
    \Hom_{D_{\ifg}(\frac{LG}{\Ad_\th LG})}
       (\CF^!_{w,\chi},\CF^*_{w',\chi'}) \longrightarrow \Hom_{D(\frac{LG}{\Ad_\th LG})}
       (\Psi\CF^!_{w,\chi},\Psi\CF^*_{w',\chi'})
\end{equation}
is an equivalence for $w,w' \in \breve W$ and $\chi,\chi' \in \Loc(\CS_k)[n]$ such that $w\th(\chi)=\chi$ and $w'\th(\chi')=\chi'$.

    By Proposition \ref{prop:filtration-hom-CS}, we have a filtration of 
    \begin{equation}
        \label{eq:ff-comparison-on-Hecke-stack}
        \Hom_{\Dfg\bigl(\iw^{[n]}\backslash LG / \iw^{[n]}\bigr)}
       (\Delta_{w,\chi},(CH^{\ifg,[n]})^{R}CH^{\ifg,[n]}(\nabla_{w',\chi'}))
    \end{equation}
    whose associated graded is given by
    \[
    \Hom_{\Dfg\bigl(\iw^{[n]}\backslash LG / \iw^{[n]}\bigr)}(\Delta_{w,\chi},\nabla_{u^{-1},u^{-1}(\lambda)}\star^{[n]}\nabla_{w',\chi'}\star^{[n]}\nabla_{\th(u),\th(\lambda)})\underset{A\otimes A}{\otimes}A
    \]
    as $u$ varies in $\breve W$ and $\lambda \in \Loc(\CS_k)[n]$. Notice that because left and right characters need to match for non-zero convolution we have the condition $\lambda = \chi'$, which implies $\th(\lambda) = \th(\chi')$. The resulting convolution on the right-hand side belongs to the block $(u^{-1}(\chi'),\th(u^{-1}\chi'))$ whereas the left-hand side belongs to the block $(\chi,w^{-1}(\chi)) = (\chi,\th(\chi))$. Thus, we get the condition $u^{-1}(\chi') = \chi$ and we can assume that $u\chi = \chi'$.
    By Lemma \ref{lem:convolution-equivariant}(2), we simplify the equation above to
    \begin{equation}
        \label{eq:bounding-negative-coh-degree}
        \Hom_{\Dfg\bigl(\iw^{[n]}\backslash LG / \iw^{[n]}\bigr)}(\Delta_{u,\chi'}\star^{[n]}\Delta_{w,\chi},\nabla_{w',\chi'}\star^{[n]}\nabla_{\th(u),\th(\chi')}).
    \end{equation}
    Now choose reduced word representations for the fixed elements $w$ and $w'$. By Lemma \ref{lem:convolution-equivariant}(1--3), the left-hand side of \eqref{eq:bounding-negative-coh-degree} is an iterated extension of objects $\Delta_{x,\alpha}[-a]$ with $a \le \ell (w)$.
    Similarly, the right-hand side is an iterated extension of objects $\nabla_{y,\beta}[b]$ with $b \le \ell (w')$. Since $\Hom_{\Dfg(\HekStk^{[n]})}(\Delta_{x,\alpha},\nabla_{y,\beta}) \in \Mod^{\ge 0}_E$, we have that
    \eqref{eq:bounding-negative-coh-degree} belongs to $\Mod_E^{\ge -\ell(w) -\ell(w')}$; in particular, it is independent of $u$. Tensoring over $A\otimes A$ with $A_{\th^*}$ preserves the uniform lower bound, since this module has a finite Koszul resolution. Thus, \eqref{eq:ff-comparison-on-Hecke-stack} has a lower bound depending only on the fixed $w$ and $w'$.

    We now return to showing that \eqref{eq:ff-comparison} is an equivalence. Let
    \[
        \CK:=(CH^{\ifg,[n]})^R CH^{\ifg,[n]}(\nabla_{w',\chi'}),
    \]
    and let $\CK_S$ denote the stage of its Bruhat filtration indexed by a finite $S \subset \breve W$ such that if $x \in S$ and $y \le x$, then $y \in S$. Each $\CK_S$ is finitely generated and we have $\CK \simeq \colim_{S \subset \breve W} \CK_S$, where the colimit is taken over such subsets.

    By adjunction, the left-hand side of \eqref{eq:ff-comparison} is $\Hom_{\Dfg(\HekStk^{[n]})}(\Delta_{w,\chi},\CK)$. The same adjunction holds on the right-hand side, since $\Psi$ commutes with the horocycle functor and its right adjoint, thus we obtain $\Hom_{D(\HekStk^{[n]})}(\Psi(\Delta_{w,\chi}),\Psi(\CK))$. Since $\Delta_{w,\chi}$ is compact and $\Psi$ is fully faithful on $D_{\fg}(\HekStk^{[n]})$, the source becomes:
    \[
        \colim_S \Hom_{D(\HekStk^{[n]})}
       (\Psi\Delta_{w,\chi},\Psi\CK_S).
    \]
    Under these identifications \eqref{eq:ff-comparison} is the canonical map:
    \begin{equation}
        \label{eq:commuting-colimit-past-Psi-Delta}
        \colim_S \Hom_{D(\HekStk^{[n]})}
       (\Psi\Delta_{w,\chi},\Psi\CK_S) \ra \Hom_{D(\HekStk^{[n]})}
       (\Psi\Delta_{w,\chi},\colim_S \Psi\CK_S).
    \end{equation}
    Write $\Psi(\Delta_{w,\chi}) = (i_w)_!L_{w,\chi}$ (cf.\ \eqref{eq: chi-equiv (co)standard}). By adjunction and the preceding bound we have
    \[
        \Hom_{D(\iw^{[n]} \backslash LG_w / \iw^{[n]})}(L_{w,\chi},(i_w)^!\Psi\CK_S) \in \Mod_E^{\ge N}
    \]
    uniformly on $S$.

    Consider the atlas $q_w: LG_{w} \ra \iw^{[n]} \backslash LG_w / \iw^{[n]}$. Then the complexes
    \[
        \Hom_{D(LG_w)}(q^!_w L_{w,\chi},q^!_w(i_w)^!\Psi\CK_S)
    \]
    also have a uniform lower bound, since $q_w$ factors as a pro-unipotent torsor and a $(\CS_k^{[n]})^2$-torsor, which only contributes finite shifts and extensions. Moreover, the pullback to any level $m$ of the \v{C}ech cover is bounded, since it has the form $R\Gamma((\CS_k^{[n]})^{2m})\otimes \Hom_{D(LG_w)}(q^!_w L_{w,\chi},q^!_w(i_w)^!\Psi\CK_S)$, where $R\Gamma((\CS_k^{[n]})^{2m}) \in \Mod^{\ge 0}_{E}$. Since $q^!_w L_{w,\chi} = q^!_w (\pr^{[n]}_{\dot w})^!(\Ch_{\chi}[-\ell(w)])$ is compact, at each level of the \v{C}ech nerve the Hom-complex commutes with filtered colimits, and the uniform bound gives commutation with the totalization, since only finitely many \v{C}ech degrees contribute to each cohomological degree. Thus, we obtain:
    \[
        \colim_{S}\Hom_{D(\iw^{[n]} \backslash LG_w / \iw^{[n]})}(L_{w,\chi},(i_w)^!\Psi\CK_S) \simeq \Hom_{D(\iw^{[n]} \backslash LG_w / \iw^{[n]})}(L_{w,\chi},\colim_{S}(i_w)^!\Psi\CK_S).
    \]
    By adjunction \eqref{eq:commuting-colimit-past-Psi-Delta} is an isomorphism, so we obtain that \eqref{eq:ff-comparison} is an isomorphism. By taking finite colimits and retracts this proves (1).

    For (2), by the proof of Proposition~\ref{prop: compact generation of character sheaf} we have compact generators $\CK \in \Dmon\bigl(\frac{\iw^u \backslash LG /\iw^u}{\Ad_{\th} \CS_k}\bigr)$. It also shows that as objects in $D\bigl(\frac{\iw^u \backslash LG /\iw^u}{\Ad_{\th} \CS_k}\bigr)$ they are compact; so $\CK \in D_{\fg}\bigl(\frac{\iw^u \backslash LG /\iw^u}{\Ad_{\th} \CS_k}\bigr)$. Thus, $CH^{\ifg}(\CK)$ are compact and by (1), we obtain: 
    \[
        \Phi:\langle CH^{\ifg}\CK\rangle^{\rm ic} \hra \RC\RS^{\rm tame}_{\fg}(LG,\th).
    \]
    By Ind-extension of $\Phi$ we obtain a fully faithful left adjoint of $\Psi$.
\end{proof}

\subsection{Jordan decomposition and unipotent character sheaves}
\label{subsec:Jordan-decomposition}

In this subsection, we specialize the discussions of Sections \ref{subsec: CS via affine horocycle} and \ref{subsec:equivariant-affine-Hecke-category} to the unipotent case.

Below we work with the category $\RC\RS^{\rm tame}_{\ifg}(LG,\th)$, but similar arguments also prove the analogous statements for $\RC\RS^{\rm tame}(LG,\th)$.

In this subsection, we first introduce unipotent character sheaves and describe them in terms of the categorical trace of the affine Hecke category. We then specialize to the case $\th = \id$ and establish a Jordan decomposition of tame character sheaves.

Recall that $\breve W$ acts on $\CS_k$ via the quotient $\breve W \ra \breve W_0$. Given $\chi \in \Loc(\CS_k)$, we let $w \chi:= (\Ad_{w})_*(\chi)$.
Recall the category ${}_{\eq}\CH_{\ifg,\eq}$ defined in \eqref{eq:defn-ind-fg-equivariant-Hecke-category}. Fix $\chi_1,\chi_2 \in \Loc(\CS_k)$ we define the subcategory
\[
    {}_{\chi_1}\CH_{\ifg, \chi_2}:=\langle\nabla_{w,\chi_1}\rangle_{\loc} \subset {}_{\eq}\CH_{\ifg,\eq},
\]
for all $w \in \breve W$ such that $\chi_1 = w\chi_2$. Since ${}_{\chi_1}\CH_{\ifg, \chi_2}$ vanishes unless $\chi_1$ and $\chi_2$ are in the same orbit, we obtain:

\begin{lemma}
    For each $\breve W$-orbit $\Xi \subset \Loc(\CS_k)$, let
    \[
        {}_{\Xi}\CH_{\ifg,\Xi}:= \bigoplus_{\chi_1,\chi_2\in\Xi}{}_{\chi_1}\CH_{\ifg,\chi_2}.
    \]
    Then there is a canonical decomposition:
    \[
        {}_{\eq}\CH_{\ifg,\eq} \simeq \bigoplus_{\Xi \in \Loc(\CS_k)/\breve W} {}_{\Xi}\CH_{\ifg,\Xi}.
    \]
\end{lemma}

The restriction of the monoidal structure to ${}_{\Xi}\CH_{\ifg,\Xi}$ agrees with the convolution monoidal structure on ${}_{\rm eq}\CH_{\ifg,\rm eq}$, and by Example \ref{ex: monodromic sheaves on overlineA}, we see that the restriction:
\[
    (-)\star(-): {}_{\chi_1}\CH_{\ifg,\chi_2}\otimes {}_{\chi_3}\CH_{\ifg,\chi_4} \ra {}_{\chi_1}\CH_{\ifg,\chi_4}
\]
vanishes, unless $\chi_2 = \chi_3$. So each subcategory ${}_{\Xi}\CH_{\ifg,\Xi}$ inherits a monoidal structure.

Notice that $\Theta$ sends ${}_{\Xi}\CH_{\ifg,\Xi}$ to ${}_{\th(\Xi)}\CH_{\ifg,\th(\Xi)}$. In particular, if $u$ is the trivial character of $\CS_k$, the monoidal subcategory
\[
  {}_u\CH_{\ifg,u} = {}_{[1]}\CH_{\ifg,[1]} = \Dfg(\iw\backslash LG/\iw)  
\]
is preserved by $\Theta$.

Recall that using the action of $\CS_k$ on $\frac{\HekStk^u}{\Ad_\th \CS_k}$ we can define the category of unipotent monodromic sheaves $D_{u\mbox{-}\mon}\bigl(\frac{\HekStk^u}{\Ad_\th \CS_k}\bigr)$.

\begin{definition}
We define $\RC\RS^{\mathrm{unip}}_{\fg}(LG,\th)\subset D_{\fg}(\frac{LG}{\Ad_\th LG})$ to be the idempotent-complete stable subcategory generated by
\[
p^{\ifg}_*(\delta^u)^{\ifg,!}\CF, \quad \CF\in D_{u\mbox{-}\mon}(\frac{\HekStk^u}{\Ad_\th\CS_k})\cap D_{\fg}(\frac{\HekStk^u}{\Ad_\th\CS_k}),
\]
and define
\[
\RC\RS_{\ifg}^{\mathrm{unip}}(LG,\th)=\Ind(\RC\RS^{\mathrm{unip}}_{\fg}(LG,\th)).
\]
We refer to objects of $\RC\RS_{\ifg}^{\mathrm{unip}}(LG,\th)$ as \emph{unipotent character sheaves} on $LG$.
\end{definition}

It follows from the definition that
\[
\RC\RS^{\mathrm{unip}}_{\ifg}(LG,\th) \subset \Dfg\left(\frac{LG}{\Ad_\th LG}\right).
\]

By Proposition \ref{prop: fg char sheaves vs char sheaves}, the inclusion
\[
    \RC\RS^{\mathrm{unip}}_{\fg}(LG,\th)\subset \RC\RS^{\mathrm{tame}}_{\fg}(LG,\th)\ra D\left(\frac{LG}{\Ad_\th LG}\right)
\]
is fully faithful.

\begin{corollary}
    The affine character functor \eqref{eq:affine eq character functor} (for $n=1$) induces a canonical equivalence
    \[
        \Tr({}_u\CH_{\ifg,u},\Theta) \simeq \RC\RS^{\rm unip}_{\ifg}(LG,\th).
    \]
\end{corollary}

\begin{proof}
    By Theorem~\ref{thm:eq-trace-computation} applied to $n=1$, it suffices to show that the essential image of $CH^{\ifg,[1]}$ generates $\RC\RS^{\rm unip}_{\ifg}(LG,\th)$ under colimits. This follows from the proof of Lemma \ref{lem:double-orbits-generated-diagonal-quotient}, observing that for unipotent monodromy the trivial character already occurs at level one, and its extensions generate the unipotent monodromic category on each Bruhat stratum.
\end{proof}

\subsubsection{Jordan decomposition}

For the rest of this subsection we assume that $\th = \id$.

Given an orbit $\Xi \in \Loc(\CS_k) / \breve W$ and a choice of representative $\chi \in \Xi$, consider the category:
\[
    {}_{\Xi}\CH_{\ifg,\chi} := \bigoplus_{\chi' \in \Xi}{}_{\chi'}\CH_{\ifg,\chi}.
\]
Notice that ${}_{\Xi}\CH_{\ifg,\chi}$ is a ${}_{\Xi}\CH_{\ifg,\Xi}\text{-}{}_{\chi}\CH_{\ifg,\chi}$-bimodule. As discussed before, \cite[Proposition 8.7]{dhillonEndoscopyMetaplecticAffine2025} gives:

\begin{lemma}
    The natural monoidal functor
    \[
        {}_{\Xi}\CH_{\ifg,\Xi} \ra \End_{{}_{\chi}\CH_{\ifg,\chi}}({}_{\Xi}\CH_{\ifg,\chi})
    \]
    is an equivalence. Thus, ${}_{\Xi}\CH_{\ifg,\Xi}$ and ${}_{\chi}\CH_{\ifg,\chi}$ are Morita equivalent. So, we have an equivalence of categories:
    \[
        \Tr({}_{\Xi}\CH_{\ifg,\Xi}) \cong \Tr({}_{\chi}\CH_{\ifg,\chi}).
    \]
\end{lemma}

For $\chi \in \Xi$, let
\[
    \RC\RS^{\chi}_{\ifg}(LG):= \Tr(_{\chi}\CH_{\ifg,\chi}) \cong \Tr(_{\Xi}\CH_{\ifg,\Xi}),
\]
we summarize the discussion above.

\begin{theorem}
    \label{thm:decomposition-into-affine-weyl-group-orbits}
    There is an orthogonal decomposition:
    \[
        \RC\RS^{\rm tame}_{\ifg}(LG)=\bigoplus_{\Xi \in \Loc(\CS_k) /\breve W}\RC\RS^{\chi}_{\ifg}(LG),
    \]
    where $\chi \in \Xi$. Moreover, there is a self-duality of $\RC\RS^{\rm tame}_{\ifg}(LG)$ interchanging $\RC\RS^{\chi}_{\ifg}(LG)$ and $\RC\RS^{\chi^{-1}}_{\ifg}(LG)$.
\end{theorem}

\begin{proof}
    The first statement is clear. For the second we notice that Verdier duality restricted to finitely generated objects exchanges the trace computation in \eqref{eq:eq-mon-traces-agree-on-compacts} with that of the opposite categories, thus inducing a duality
    \[
        (\RC\RS^{\rm tame}_{\fg}(LG))^{\rm op} \simeq \RC\RS^{\rm tame}_{\fg}(LG).
    \]
    Passing to Ind-completions gives the self-duality of $\RC\RS^{\rm tame}_{\ifg}(LG)$. The last claim reduces to the fact that Verdier duality on each Bruhat stratum sends $\nabla_{w,\chi} $ to $\Delta_{w,\chi^{-1}}$.\qedhere
\end{proof}

\begin{remark}
    The theorem above is the affine analog of \cite[Proposition 11.2 and Corollary 11.4]{Lus-CS}.
\end{remark}

In particular, for the trivial character $u$, we have
\[
    \RC\RS^{u}_{\ifg}(LG) \simeq \RC\RS^{\rm unip}_{\ifg}(LG).
\]
Since $u^{-1}=u$, the above self-duality preserves this summand.

Assume further that $G$ is split over $F$ and that $\th$ is the identity. Let $\chi \in \Loc(\CS_k)$ be a character which corresponds to a point $s_{\chi}:\Spec(E) \ra \check{\CS}_k$, where $\check{\CS}_k$ is the dual torus of $\CS_k$ over $E$. Let $Z_{\check{G}}(s_{\chi}) \subset \check{G}$ denote the centralizer of $s_{\chi}$ in the dual group $\check{G}$. Let $\check{H}_{\chi} := Z_{\check{G}}(s_{\chi})^{\circ}$ be the neutral component of $Z_{\check{G}}(s_{\chi})$. We define $H_{\chi}$ as the Langlands dual group to $\check{H}_{\chi}$.

The group $H_{\chi}$ is a connected reductive group and is equipped with a canonical pinning, in particular a Borel subgroup $B_{H_{\chi}}$ and a maximal torus $T_{H_{\chi}} \subset B_{H_{\chi}}$. We let $LH_{\chi}$ denote its loop group and let $\iw_{H_{\chi}}$ denote the Iwahori subgroup associated to $B_{H_{\chi}}$.

Now we further assume that the center of $G$ is connected, then $Z_{\check{G}}(s_{\chi})$ is already connected.
In this particular case, one of the main results of \cite[Corollary 9.34]{dhillonEndoscopyMetaplecticAffine2025} gives a canonical monoidal equivalence:
\begin{equation}
    D_{\chi\text{-}\mon}(\iw^u \backslash LG / \iw^u) \cong D_{u\text{-}\mon}(\iw^u_{H_{\chi}} \backslash LH_{\chi} / \iw^u_{H_{\chi}}),
\end{equation}
where $D_{\chi\text{-}\mon}(\iw^u \backslash LG / \iw^u)$ is the category of $\chi$-monodromic sheaves for the left and right action of $\CS_k$. There is also the equivariant version
\[
D\left((\iw,\chi) \backslash LG / (\iw,\chi)\right) \cong D(\iw_{H_{\chi}} \backslash LH_{\chi} / \iw_{H_{\chi}}).
\]

Notice that $\CF \in D_{\fg}\left((\iw,\chi) \backslash LG / (\iw,\chi)\right)$ if and only if its image in $D_{\chi\text{-}\mon}(\iw^u \backslash LG / \iw^u)$ is compact. Indeed, finite generation can be checked after forgetting equivariance by \eqref{eq:fg-sheaves-on-ind-placid-is-colimit-of-constructible}. Moreover, each finite closed union of Bruhat strata in $\iw^u \backslash LG / \iw^u$ admits a coh.~pro-unipotent atlas. The assertion follows from Lemma~\ref{lem:compact-objects-on-placid-stacks}~(3) and \cite[Proposition 4.44 and Remark 10.162]{Zhu-tame}.

By the construction of the equivariant equivalence in
\cite[Propositions 8.12 and 8.20]{dhillonEndoscopyMetaplecticAffine2025},
the above equivalences are compatible with the functors
forgetting equivariance. Passing to Ind-completions we obtain a monoidal equivalence
\[
    {}_{\chi}\CH_{\ifg,\chi} \simeq \Dfg\bigl(\iw_{H_{\chi}} \backslash LH_{\chi} / \iw_{H_{\chi}}\bigr).
\]
Taking traces we obtain the endoscopic equivalence of character sheaves.

\begin{corollary}
    \label{cor:endoscopic-equivalence}
    We have an equivalence
    \[
    \RC\RS^{\chi}_{\ifg}(LG)\cong \RC\RS^{\rm unip}_{\ifg}(LH_\chi).
    \]
\end{corollary}

Thus, in principle, we can use Theorem \ref{thm:decomposition-into-affine-weyl-group-orbits} and Corollary \ref{cor:endoscopic-equivalence} to reduce the theory of tame character sheaves to the unipotent case, at the cost of passing to different endoscopic groups:

\begin{theorem}
    For a choice of representative $\chi$ in each orbit $\Xi$, we have an equivalence:
    \[
        \RC\RS^{\rm tame}_{\ifg}(LG) \cong \bigoplus_{\Xi \in \Loc(\CS_k)/\breve W} \RC\RS^{\rm unip}_{\ifg}(LH_{\chi}).
    \]
\end{theorem}

This is an analogue of the Jordan decomposition in the finite case, cf.~\cite[Theorem 1.8]{Lusztig-Yun-asymptotic}.

\section{Tame character sheaves on Newton strata: local construction}
\label{sec:depth-0-CS}

In this section, we define and study tame character sheaves on the Newton strata of $LG$. 

We start by summarizing results from Lusztig's theory of character sheaves on disconnected groups to obtain a cuspidal decomposition of $\th$-twisted character sheaves on reductive groups. Then we define parahoric induction and prove a Mackey formula in this context. The next two subsections explore the consequences of this formula, which are the existence of a $t$-structure on the category of tame character sheaves and its block decomposition over cuspidal equivalence classes. The last subsection uses our results on Hodge--Newton reduction from Section \ref{SS: Basic Newton strata} to transport the study to arbitrary strata. For the rest of the article we assume that $E=\overline\BQ_\ell$.

\subsection{Cuspidal decomposition of character sheaves on reductive groups}
\label{subsec:adm-complexes}

In this subsection, we review the notion of cuspidal character sheaves in the twisted case and the decomposition of character sheaves in terms of cuspidal data. In our context, this is equivalent to the notion of (strong) cuspidality for disconnected groups as defined by Lusztig. We reformulate Lusztig's equivalence relation on cuspidal data in terms of associated parabolic subgroups and their reductive quotients (Proposition \ref{prop:eq}). This formulation is well-suited for extension to the affine setting and is analogous to the association relation for depth-zero types in the work of Moy--Prasad \cite{MP96}.

As in Section~\ref{subsec: CS via affine horocycle}, let $H$ be a connected reductive group with an algebraic automorphism $\th:H \ra H$. We assume that $[\th] \in \mathrm{Out}(H)$ has finite order. Choose a pinning of $H$, and let $\widetilde H$ be the semidirect product of $H$ with the finite subgroup $\langle[\th]\rangle \subset \mathrm{Out}(H)$, acting through its pinning-preserving lifts. Choose $a \in \widetilde{H}$ such that $\Ad_a|_{H} = \th$, and set $D=Ha \subset \widetilde H$. Right multiplication by $a$ induces an isomorphism:
\begin{equation}
    \label{eq:twisted-to-disconnected}
    \frac{H}{\Ad_{\th}H} \isoarrow \frac{D}{\Ad\, H}, \qquad x \mapsto xa.
\end{equation}
Thus, Lusztig's theory of character sheaves on disconnected groups applies to $(H,\th)$.

\subsubsection{Cuspidal data}
We first introduce a notion of cuspidal character sheaves, defined analogously to \cite[\S 7.1.5]{Lus-CS}. Let $\mathrm{Par}^{\th}$ be the set of $\th$-stable parabolic subgroups of $H$. Let $P\in \mathrm{Par}^{\th}$ and set $L_P=P/U_P$. We also write $\th$ for the automorphism induced on $L_P$.
Consider the correspondence:
\[
    \begin{tikzcd}
        \frac{L_P}{\Ad_{\th} L_P} & \ar{l}[swap]{q_{P}} \frac{P}{\Ad_{\th} P} \ar{r}{r_{P}} & \frac{H}{\Ad_{\th} H}
    \end{tikzcd}.
\]

The parabolic induction functor is defined as:
\[
    \Ind^H_{P}:=(r_{P})_{*}\circ q^{!}_P : D_c\bigl(\frac{L_P}{\Ad_{\th} L_P}\bigr) \ra D_c\bigl(\frac{H}{\Ad_\th H}\bigr).
\]
It admits a right adjoint restriction functor given by:
\[
    (\Ind^H_{P})^R = (q_{P})_{\flat}\circ (r_P)^{!}: D_c\bigl(\frac{H}{\Ad_\th H}\bigr) \ra D_c\bigl(\frac{L_P}{\Ad_{\th} L_P}\bigr).
\]
For comparison with Lusztig's restriction functor, we also consider the left adjoint restriction functor given by :
\[
    (\Ind^H_{P})^L = (q_{P})_{!}\circ (r_P)^{*}: D_c\bigl(\frac{H}{\Ad_\th H}\bigr) \ra D_c\bigl(\frac{L_P}{\Ad_{\th} L_P}\bigr).
\]

An object $\CK \in \RC\RS_{\fg}(H, \th)$ is called \emph{cuspidal} if $(\Ind^H_{P})^R(\CK)$ vanishes for any proper $\th$-stable parabolic $P \subset H$. A \emph{cuspidal pair} is the data of $(P,\CK)$, where $P$ is a $\th$-stable parabolic of $H$ and $\CK \in \RC\RS_{\fg}(L_{P},\th)^{\heartsuit}$ is simple and cuspidal.

We fix some notations for twisted conjugation. For $h\in H$, let 
\begin{equation}\label{eq: the map ch}
c_h:H \ra H, \quad x\mapsto hx\th(h)^{-1}.
\end{equation}
It is equivariant for twisted conjugation
with respect to $\Ad_h$ on the acting group. We denote the induced
automorphism of $\frac{H}{\Ad_\th H}$ again by $c_h$. The arrows
$h: x\to c_h(x)$ give a canonical $2$-isomorphism
\begin{equation}\label{eq: trivialization ch}
\id\stackrel{\sim}{\Rightarrow} c_h,
\end{equation}
since $\Ad_h(g)h=hg$ for every $g\in H$.

Let $P\subset H$ be a $\th$-stable parabolic and suppose that $h^{-1}\th(h)\in P$. Then $Q:=hPh^{-1}$ is a $\th$-stable parabolic and the map \eqref{eq: the map ch} induces an isomorphism $P \isoarrow Q$. On passing to the reductive quotients, it induces a map denoted by $\overline c_h$. These fit into a commutative diagram:
\begin{equation}
    \label{eq:induced-iso-on-reductive-quotients}
    \begin{tikzcd}[row sep = large, column sep = large]
        \frac{L_{P}}{\Ad_{\th}L_P} \ar{d}[swap]{\simeq}{\overline c_h} & \ar{l}[swap]{q_P} \frac{P}{\Ad_\th P} \ar{d}[swap]{\simeq}{c_h} \ar{r}{r_P} & \frac{H}{\Ad_{\th}H} \ar{d}[swap]{\simeq}{c_h} \\
        \frac{L_{Q}}{\Ad_{\th}L_Q} & \ar{l}[swap]{q_Q} \frac{Q}{\Ad_\th Q} \ar{r}{r_Q} & \frac{H}{\Ad_{\th}H}.
    \end{tikzcd}
\end{equation}

For the rest of this subsection we assume in addition that $\th$ is quasi-semisimple, i.e., that it preserves a Borel subgroup $B_H$ and a maximal torus $T_H \subset B_H$.

\begin{definition}
\label{defn:cuspidal-pairs-parabolics}
We say that two $\th$-stable parabolic subgroups $P_1$ and $P_2$ are {\it associated} denoted by $P_1 \approx_\th P_2$ if there exists $h \in H$ such that 
\begin{enumerate}
    \item \label{item:h-conj-is-th-stable} $h P_1 h^{-1}$ is $\th$-stable; 
    \item \label{item:Levi-quotients-surjection} $P_2 \cap h P_1 h^{-1}$ maps surjectively to $L_{P_2}$ and $L_{h P_1 h^{-1}}$.
\end{enumerate}
In this case, we say $P_1$ and $P_2$ are associated by $h$. Let $Q:=h P_1 h^{-1}$. Since $N_{H}(Q) = Q$, Condition \eqref{item:h-conj-is-th-stable} implies that $h^{-1}\th(h) \in P_1$. Condition \eqref{item:Levi-quotients-surjection}  identifies $L_Q$ and $L_{P_2}$ in a $\th$-equivariant way via the reductive quotient of $Q\cap P_2$. We thus may regard the left vertical map in \eqref{eq:induced-iso-on-reductive-quotients} as an isomorphism $\overline c_h:  \frac{L_{P_1}}{\Ad_{\th}L_{P_1}}\to \frac{L_{P_2}}{\Ad_{\th}L_{P_2}}$.

We say that two cuspidal pairs $(P_1, \CK_1)$ and $(P_2, \CK_2)$ are {\it associated}, denoted by $(P_1, \CK_1) \approx_\th(P_2, \CK_2)$,
if there exists $h \in H$ such that $P_1$ and $P_2$ are associated by $h$ and 
\begin{enumerate}[resume]
    \item \label{item:cuspidal-coefficients-iso} there is an isomorphism $\iota: (\overline c_h)_*\CK_1\simeq \CK_2$.
\end{enumerate}
In this case we also say $(P_1, \CK_1)$ and $(P_2, \CK_2)$ are associated by $(h,\iota)$.
\end{definition}

We still denote by $\approx_{\th}$ the equivalence relation generated by the associated relation, and denote by $\mathbf{A}$ the resulting set of associated classes of cuspidal pairs.

We want to compare the notion of classes of cuspidal pairs introduced above, with the notion considered by Lusztig in the disconnected setup.

Let $P\subset H$ be any parabolic with $N_D(P)\ne\emptyset$, and choose a Levi subgroup $L\subset P$. Write
\[
    D_L=N_D(P)\cap N_D(L),\qquad N_D(P)=D_LU_P.
\]
For any element $h \in N_D(P)$, $hL h\i$ is a Levi of $P$ and can be carried back to $L$ by an element of $U_P$. This gives the factorization above (see \cite[I, \S 1.26]{Lus-disconnected-CS}). Write $\pi_P:N_D(P)\to D_L$ for projection along $U_P$, and $\iota_P:N_D(P)\hookrightarrow D$ for inclusion. Lusztig's restriction is
\[
    \res_{D}^{D_L}(A):=(\pi_P)_!\iota_P^*A.
\]
A perverse sheaf $\CA$ on $D$ is \emph{strongly cuspidal} in Lusztig's sense if $\res_{D}^{D_L}(\CA) = 0$ for every such proper $P$ and its Levi $L$ (cf.~\cite[V, \S 23.3]{Lus-disconnected-CS}). By \cite[VI, Corollary 31.15]{Lus-disconnected-CS} this is equivalent to the notion of \emph{cuspidal} defined in \cite[V, \S 23.3]{Lus-disconnected-CS}.

We apply these definitions to $D_L$, which is a connected component of the reductive group $N_{\widetilde H}(P)\cap N_{\widetilde H}(L)$ with the identity component $L$. For each proper parabolic subgroup $Q\subsetneq L$ with $N_{D_L}(Q)\ne\emptyset$ and each Levi subgroup $M$ of $Q$, set
\[
    D_M=N_{D_L}(Q)\cap N_{D_L}(M).
\]
The restriction functor $\res_{D_L}^{D_M}$ takes complexes on $D_L$ to complexes on $D_M$.

Recall the notion of an isolated stratum $\Sigma \subset D_L$ (see \cite[I, \S 3]{Lus-disconnected-CS}) and consider an irreducible local system $\CE$ on $\Sigma$ satisfying Lusztig's conjugation and central equivariance condition (see \cite[I, \S3,6]{Lus-disconnected-CS}). Put
\[
    \CA_{\Sigma,\CE}:= \mathrm{IC}(\overline{\Sigma},\CE)[\dim \Sigma],
\]
extended by zero to $D_L$.
A \emph{Lusztig cuspidal triple} is the data of $(L,\Sigma,\CE)$ as above such that $\CA_{\Sigma,\CE}$ is a cuspidal character sheaf on $D_L$ (cf.~\cite[VI, 28.14]{Lus-disconnected-CS}).

In fact, $\CA_{\Sigma,\CE}$ is cuspidal exactly when $\CE$ is cuspidal in the sense of \cite[I, \S 6]{Lus-disconnected-CS}. Moreover, every cuspidal character sheaf on $D_L$ has such a presentation by \cite[VI, Lemma 30.2 and VI, \S 28.15(a)]{Lus-disconnected-CS}. Thus $\Sigma$ is unique and $\CE$ is unique up to isomorphism.

\begin{definition}
    We say that two Lusztig cuspidal triples $(L_1,\Sigma_1,\CE_1)$ and $(L_2,\Sigma_2,\CE_2)$ are \emph{associated}, denoted by $(L_1,\Sigma_1,\CE_1) \sim_{\th} (L_2,\Sigma_2,\CE_2)$, if there exists $h \in H$ such that
    \begin{enumerate}
        \item $L_2 = hL_1 h^{-1}$, and
        \item \label{item:conjugation-of-local-system-on-isolated-stratum} $\Sigma_2 = h \Sigma_1 h^{-1}$ and $\CE_2 \simeq (\Ad_h)_*(\CE_1)$.
    \end{enumerate}
\end{definition}

We let $\mathbf{A}_{\rm Lus}$ denote the set of associated classes of Lusztig's cuspidal triples.

The first main result of this subsection is a comparison between cuspidal data in our sense and cuspidal data in the sense of Lusztig.

\begin{proposition}
    \label{prop:isomorphic-cuspidal-data}
    There is a natural bijection
    \[
        \mathbf{A} \isoarrow \mathbf{A}_{\rm Lus}.
    \]
\end{proposition}

Before proving the proposition we need to compare the two notions of cuspidality.

\begin{lemma}
    \label{lem:comparison-of-cuspidal-condition}
    Under \eqref{eq:twisted-to-disconnected}, a simple perverse character sheaf $\CF$ on $\frac{H}{\Ad_\th H}$ is cuspidal in our sense if and only if $a_D^*\CF[\dim H]$ is strongly cuspidal on $D$, where $a_D:D\to \frac{D}{\Ad\, H}$ is the quotient atlas.
\end{lemma}

\begin{proof}
    First we notice that for a simple perverse character sheaf $\CF$, $\CF$ is cuspidal if and only if $(\Ind^H_P)^L\CF$ vanishes for all proper $\th$-stable parabolics $P$. Indeed, by \cite[VI, Theorem 30.6 and 31.14]{Lus-disconnected-CS} restriction and induction of character sheaves are perverse $t$-exact and send simples to semisimples. Thus, $(\Ind^H_P)^L\CF$ or $(\Ind^H_P)^R\CF$ are nonzero exactly when $\CF$ is a direct summand of $(\Ind^H_P)\CG$ for some simple perverse character sheaf $\CG$.

    By \eqref{eq:induced-iso-on-reductive-quotients} and the
reduction to standard representatives in the proof of
Proposition~\ref{prop:eq}, it suffices to consider proper
$\th$-stable standard parabolics. Let $P$ be such a parabolic
and $L$ its standard Levi. Then $N_D(P)=Pa$ and $D_L=La$.
Consider the commutative diagram
    \begin{equation}\label{eq:cuspidal-comparison}
        \begin{tikzcd}[column sep=large,row sep=large]
            & N_D(P)\ar[dl,"\pi_P"']\ar[r,"\iota_P"]\ar[d,"t_P"]
            & D\ar[dd,"a_D"]\\
            D_L\ar[d,"a_{D_L}"']
            & \dfrac{N_D(P)}{\Ad\,U_P}\ar[l,"\overline\pi_P"']\ar[d,"b"]
            & \\
            \dfrac{D_L}{\Ad\,L}
            & \dfrac{N_D(P)}{\Ad\,P}\ar[l,"q_{P,D}"']\ar[r,"r_{P,D}"]
            & \dfrac{D}{\Ad\,H}\\
            \dfrac{L_P}{\Ad_\th L_P}\ar[u,"\sim"]
            & \dfrac{P}{\Ad_\th P}\ar[l,"q_P"']\ar[r,"r_P"]\ar[u,"\sim"]
            & \dfrac{H}{\Ad_\th H}\ar[u,"\sim"].
        \end{tikzcd}.
    \end{equation}
    Here the bottom vertical isomorphisms are induced by right multiplication by $a$. The disconnected correspondence is induced by $q_{P,D}$ is induced by $\pi_P$ and $P\to L_P\simeq L$, while $r_{P,D}$ is induced by $\iota_P$. The square involving $a_{D_{L}}$ is Cartesian since $U_P$ is the kernel of $P\to L$.

    Let $\CF \in D\bigl(\frac{D}{\Ad\,H}\bigr)^{\heartsuit}$ and put $\CA:=a^*_{D}\CF[\dim H]$. By base change along $a_{D_L}$ we have $$(a_{D_L})^*(q_{P,D})_! (r_{P,D})^{*}\CF [\dim H] \simeq (\overline\pi_P)_! b^* (r_{P,D})^{*}\CF [\dim H].$$ Since $t_P$ is a $U_P$-torsor, we have that $(t_P)_!t_P^*$ contributes a shift $[-2\dim U_P](-\dim U_P)$. Thus, we obtain:
    \begin{equation}\label{eq:cuspidal-restriction}
        a^*_{D_L}((q_{P,D})_! (r_{P,D})^{*}\CF) [\dim L] \simeq \operatorname{res}_{D}^{D_L}(\CA)(\dim U_P)
    \end{equation}
    The bottom rows of \eqref{eq:cuspidal-comparison} identify $(q_P)_!(r_P)^*\CF$ with $(q_{P,D})_!(r_{P,D})^*\CF$. Since $a_{D_L}^*$ is conservative, \eqref{eq:cuspidal-restriction} shows that $(\Ind^H_P)^L\CF$ vanishes exactly when Lusztig's restriction does. 
    Let $Q\subsetneq H$ be a parabolic subgroup with $N_D(Q)\ne\emptyset$, and let $M$ be a Levi subgroup of $Q$. As in the proof of Proposition~\ref{prop:eq} below, $(Q,M)$ is $H$-conjugate to a $\th$-stable standard pair. By $H$-equivariance of $\CA$, its restriction vanishes for $(Q,M)$ if and only if it vanishes for the conjugate standard pair. This finishes the proof.
\end{proof}

\begin{proof}[Proof of Proposition \ref{prop:isomorphic-cuspidal-data}]
    Let $(P,\CK) \in \mathbf{A}$. Choose a Levi subgroup $L \subset P$ such that $D_L$ is nonempty. Via the lower left isomorphism in \eqref{eq:cuspidal-comparison}, regard $\CK$ as a sheaf on $\frac{D_L}{\Ad\,L}$. Applying the comparison to $(L_P,D_L)$ makes $a_{D_L}^*\CK[\dim L]$ a cuspidal character sheaf on $D_L$. Its isolated-stratum presentation gives the triple $(L,\Sigma,\CE)$ by
    \[
        a_{D_L}^*\CK[\dim L]\simeq\CA_{\Sigma,\CE}.
    \]
    The above isomorphism is compatible with conjugation of the chosen Levi by $U_P$, thus the class of the triple is independent of the choice of $L$.

    Let $h$ witness the association of $(P_1,\CK_1)$ and $(P_2,\CK_2)$ in Definition \ref{defn:cuspidal-pairs-parabolics}. Set $Q=hP_1h^{-1}$, take a common Levi $L_2$ of $Q$ and $P_2$, and put $L_1=h^{-1}L_2h$. Let $\pi_Q:N_D(Q)\to N_D(Q)\cap N_D(L_2)$ and $\pi_{P_2}:N_D(P_2)\to N_D(P_2)\cap N_D(L_2)$ be the projections to the Levi. Then $L_2$ is a Levi subgroup of $Q\cap P_2$, and $U_Q\cap U_{P_2}$ is the unipotent radical of $Q\cap P_2$. Since $\th(L_2)$ is another Levi of $Q\cap P_2$, we can choose $u\in U_Q\cap U_{P_2}$ such that $u\th(L_2)u^{-1}=L_2$. Then $ua$ normalizes $Q$, $P_2$, and $L_2$. Restricted to $(Q\cap P_2)a=(L_2ua)(U_Q\cap U_{P_2})$ the projections $\pi_Q$ and $\pi_{P_2}$ agree. 
    Since $c_h(p)a=h(pa)h^{-1}$, the quotient identifications give the commutative diagram
    \begin{equation}
        \label{eq:different-Levis-comparison}
        \begin{tikzcd}
           \frac{L_{P_1}}{\Ad_{\th} L_{P_1}} \ar{d}[swap]{\simeq} \ar{r}{\overline{c}_h}[swap]{\simeq} & \frac{L_{P_2}}{\Ad_{\th} L_{P_2}} \ar{d}{\simeq} \\
            \frac{D_{L_1}}{\Ad\, L_1} \ar{r}[swap]{\Ad_{h}}{\simeq} & \frac{D_{L_2}}{\Ad\, L_2}
        \end{tikzcd}
    \end{equation}
    Conjugation by $h$ therefore transports the normalized pullbacks and their isolated-stratum presentations, giving condition \eqref{item:conjugation-of-local-system-on-isolated-stratum}.

    Conversely, by Proposition \ref{prop:eq} we can conjugate a Lusztig triple so that $(L,D_L)=(L_J,L_Ja)$ for some object $J$ of $\Gamma^\th(W_H)$. The sheaf $\CA_{\Sigma,\CE}$ descends to $\frac{D_L}{\Ad\,L}$.
    Transport it to a simple character sheaf $\CK$ on $\frac{L_{P_J}}{\Ad_{\th} L_{P_J}}$. Since $\CA_{\Sigma,\CE}$ is cuspidal on $D_L$, by Lemma \ref{lem:comparison-of-cuspidal-condition}, we deduce that the pair $(P_J,\CK)$ is cuspidal.

    If $h$ conjugates one standard triple to another, it carries $L_J$ to $L_{J'}$ and $L_Ja$ to $L_{J'}a$. Hence $h^{-1}\th(h)\in L_J$. Thus $hP_Jh^{-1}$ is $\th$-stable and shares the Levi $L_{J'}$ with $P_{J'}$. Thus the diagram \eqref{eq:different-Levis-comparison} shows the construction descends to $\mathbf A_{\rm Lus}$. The two constructions are inverse by the uniqueness of the IC presentation and the quotient identifications.\qedhere

\end{proof}

Let $\mathrm{Lev}_{\th}$ be the set of pairs $(L,D_L)$, where $L \subset H$ is a Levi and $D_L$ is nonempty for some parabolic $P \supset L$. Two pairs in $\mathrm{Lev}_{\th}$ are \emph{associated},
denoted by $\sim_\th$ if they are conjugate by an element of $H$.

Let $W_H=N_H(T_H)/T_H$
, and let $\BS_H$ be the set of simple reflections determined by $B_H$. Since $\th$ preserves $T_H\subset B_H$, it acts on $(W_H,\BS_H)$. We write $\Gamma^\th(W_H)$ for the groupoid
defined as in Section~\ref{SS:LS algorithm}, with $\breve W$ replaced by $W_H$. Its objects are the $\th$-stable subsets of $\BS_H$. For such a subset $I$, let $P_I$ be the corresponding standard parabolic subgroup and $L_I\subset P_I$ its standard Levi subgroup.

\begin{proposition}\label{prop:eq}
The assignments $I\mapsto P_I$ and $I\mapsto (L_I,L_Ia)$ induce natural bijections
\[
  \mathrm{Par}^\th/\approx_\th\xleftarrow{\sim}  \pi_0\Gamma^\th(W_H)  \xrightarrow{\sim}  \mathrm{Lev}_\th/\sim_\th .
\]
\end{proposition}
\begin{proof}
Note that for each object $I$ of $\Gamma^\th(W_H)$, both $P_I$ and $L_I$ are $\th$-stable. So $N_D(P_I)\cap N_D(L_I)=L_Ia$. If $w\colon I\to I'$ is a morphism in $\Gamma^{\th}(W_H)$, any lift $\dot w\in N_H(T_H)$ satisfies $\dot w^{-1}\th(\dot w)\in T_H$. Hence conjugation by $\dot w$ carries $(L_I,L_Ia)$ to $(L_{I'},L_{I'}a)$. Moreover, $\dot wP_I\dot w^{-1}$ and $P_{I'}$ have the common Levi subgroup $L_{I'}$, so $P_I$ and $P_{I'}$ are associated by $\dot w$. Thus both maps are well defined.

Every parabolic $P$ is conjugate to a unique standard parabolic $P_I$. If $P$ is $\th$-stable, then $\th(P_I)=P_I$ by uniqueness. If $hPh^{-1}=P_I$, then $h^{-1}\th(h)\in N_H(P)=P$. This proves that the left arrow is surjective.

Next, suppose that $P_I$ and $P_{I'}$ are associated by $h$. Let $w\in{}^{I'}W_H^I$ be determined by $h\in P_{I'}\dot w P_I$. Since $h^{-1}\th(h)\in P_I$, this double coset is $\th$-stable, and its unique minimal length representative $w$ is fixed by $\th$. By minimality of $w$, the images of $P_{I'}\cap hP_Ih^{-1}$ in the two reductive quotients have types $I'\cap wIw^{-1}$ and $I\cap w^{-1}I'w$ respectively, and the second reductive quotient is identified with $L_I$ by $h$. Both images are surjective, so $wIw^{-1}=I'$. Thus $w$ is a morphism from $I$ to $I'$ in $\Gamma^\th(W_H)$. This proves that the left arrow is injective.

Finally, given $(L,D_L)\in\mathrm{Lev}_\th$, we can choose a parabolic $P$ with Levi $L$ realizing $D_L$, and conjugate $(L,P)$ to $(L_I,P_I)$. Since $N_D(P_I)$ is nonempty, $P_I$ and $\th(P_I)$ are conjugate. Since both are standard, we have $\th(I)=I$, and the conjugated component is $L_Ia$. This proves surjectivity of the right arrow. If $h$ conjugates $(L_I,L_Ia)$ to $(L_{I'},L_{I'}a)$, then $h^{-1}\th(h)\in L_I$, and $hP_Ih^{-1}$ and $P_{I'}$ have the common Levi subgroup $L_{I'}$. Thus $P_I$ and $P_{I'}$ are associated, and injectivity of the left arrow
shows that $I$ and $I'$ are isomorphic in $\Gamma^\th(W_H)$.
\end{proof}

\subsubsection{Block decomposition}
We can now use Lusztig's theory of character sheaves on disconnected groups to derive two facts that we will need as input in the affine section below.

\begin{lemma}\label{lem:indep-P}
Let $(P_1,\CK_1)$ and $(P_2,\CK_2)$ be two cuspidal pairs associated by $(h,\iota)$ as in Definition~\ref{defn:cuspidal-pairs-parabolics}. Then there is a canonical isomorphism
\[
  T(h,\iota)\colon \Ind^H_{P_1}\CK_1 \xrightarrow{\sim} \Ind^H_{P_2}\CK_2.
\]
In particular, cuspidal pairs in the same association class have isomorphic parabolic inductions.
\end{lemma}

\begin{proof}
Put $Q=hP_1h^{-1}$ and let $\CK_Q=(\overline c_h)_*\CK_1$. The diagram \eqref{eq:induced-iso-on-reductive-quotients} gives
\[
    \Ind_{P_1}^H(\CK_1)\xrightarrow{\sim}(c_h)_*\Ind_{P_1}^H(\CK_1)\xrightarrow{\sim} \Ind_Q^H(\CK_Q),
\]
where the first arrow uses the canonical $2$-isomorphism \eqref{eq: trivialization ch}.

We identify $L_Q$ with $L_{P_2}$ (and the corresponding quotient stacks by twisted conjugation) via the reductive quotient of $Q\cap P_2$ as in Definition~\ref{defn:cuspidal-pairs-parabolics}. We construct a canonical
comparison
\begin{equation}\label{eq: comparison P2 and Q induction}
    \Ind_Q^H(\CK_Q) \xrightarrow{\sim} \Ind_{P_2}^H(\CK_Q).
\end{equation}
Choose a common Levi subgroup $L$ of $Q$ and $P_2$. Then the two pairs $(P_2, \CK_Q)$ and $(Q, \CK_Q)$
give the same cuspidal datum $(L,\Sigma,\CE)$, as in \eqref{eq:different-Levis-comparison}. Let $\pi\colon \widetilde Y_{L,\Sigma}\to Y_{L,\Sigma}$
be the finite cover constructed in \cite[I, \S3.13(a)]{Lus-disconnected-CS}.
By base change in \eqref{eq:cuspidal-comparison} and
\cite[I, Lemma~5.5, \S5.6(a) and Proposition~5.7]{Lus-disconnected-CS},
the normalized pullbacks of both inductions to the atlas
$a_D\colon D\to D/\Ad\,H$ are identified with
\[
    \mathrm{IC}\bigl(\overline{Y}_{L,\Sigma},     \pi_*\widetilde\CE\bigr)[\dim Y_{L,\Sigma}].
\]
The identity on $\pi_*\widetilde\CE$ therefore extends uniquely to
the desired comparison on $D$, which is $H$-equivariant and hence
descends to the quotient stack, giving \eqref{eq: comparison P2 and Q induction}.
Note that this isomorphism is independent of the choice of $L$ since any two common Levi subgroups are conjugate by
an element of $U_Q\cap U_{P_2}$, and this conjugation identifies the two covers
and the local systems on them.

Composing the two comparisons gives
\begin{equation}\label{eq: Hecke operator Th}
    T_h\colon \Ind_{P_1}^H(\CK_1)  \xrightarrow{\sim}\Ind_{P_2}^H\bigl((\overline c_h)_*\CK_1\bigr)
\end{equation}
Then $T(h,\iota)= \Ind_{P_2}^H(\iota)\circ T_h$ is the desired isomorphism.
\end{proof}

The second main result is an orthogonal decomposition of character sheaves in terms of cuspidal data.

\begin{theorem}
    \label{thm:finite-CS-cuspidal-data-decomposition}
    Let $(H,\th)$ be as above. We have an orthogonal decomposition:
    \[
        \RC\RS_{\fg}(H,\th) \cong \bigoplus_{(P,\CK) \in \mathbf{A}} \RC\RS_{\fg}(H,\th)_{(P,\CK)},
    \]
    where $\RC\RS_{\fg}(H,\th)_{(P,\CK)}:= \langle \Ind^{H}_{P}\CK \rangle^{\rm ic}$ is the full stable subcategory generated by finite colimits and retracts of $\Ind^{H}_{P}\CK$.
\end{theorem}

\begin{proof}
    By \cite[VI, Theorem 30.6 (d)]{Lus-disconnected-CS} for each simple perverse $\CF \in \RC\RS_{\fg}(H,\th)^{\heartsuit}$ there exists $(P,\CK) \in \mathbf{A}$ such that $\CF$ is a direct summand of $\Ind^H_P \CK$. Thus, the categories $\RC\RS_{\fg}(H,\th)_{(P,\CK)}$ as $(P,\CK)$ vary in $\mathbf{A}$ generate $\RC\RS_{\fg}(H,\th)$.

    Given two different classes $(P,\CK)$ and $(P',\CK')$ in $\mathbf{A}$, by Proposition \ref{prop:isomorphic-cuspidal-data}, there are two triples $(L,\Sigma,\CE)$ and $(L',\Sigma',\CE')$ representing the corresponding classes in $\mathbf{A}_{\rm Lus}$.
    Let
    \[
        \phi_P:X_P=\{(g,hP)\in D\times H/P\mid h^{-1}gh\in\overline\Sigma U_P\}\longrightarrow D,
        \qquad (g,hP)\longmapsto g.
    \]
    and similarly we have $\phi_{P'}$. Let
    \[
        \CF_{L,\Sigma,\CE}:=(\phi_{P})_*\mathrm{IC}(X_{P},\overline \CE), \qquad \CF_{L',\Sigma',\CE'}:=(\phi_{P'})_*\mathrm{IC}(X_{P'},\overline \CE'),
    \]
    Notice that by descent to check that 
    \[        \Hom_{D_{\fg}\bigl(\frac{H}{\Ad_\th H}\bigr)}(\Ind^H_{P}\CK,\Ind^H_{P'}\CK')
    \]
    vanishes, it is enough to check that their pullback to $D_{\fg}\bigl(H\bigr)$ vanishes, and that is equivalent to the vanishing of
    \begin{equation}
        \label{eq:vanishing-of-cuspidal-induction-from-isolated-strata}
        \Hom_{D_{\fg}(D)}(\CF_{L,\Sigma,\CE},\CF_{L',\Sigma',\CE'}).
    \end{equation}
    By \cite[I, \S 5.6]{Lus-disconnected-CS}, we have:
    \[
        \BD_{D}(\CF_{L,\Sigma,\CE}) \simeq \CF_{L,\Sigma,\CE^{\vee}}[2 \dim X_P](\dim X_P)
    \]
    and $(L,\Sigma,\CE^{\vee})$ is a Lusztig cuspidal triple, by \cite[VI, 28.18 (a), Theorem 30.6 (a), Corollary 31.15]{Lus-disconnected-CS}.
    Thus, we obtain:
    \begin{equation}
        \label{eq:Verdier-dual-computation-cuspidal-data}
        \Hom_{D(D)}(\CF_{L',\Sigma',\CE'},\CF_{L,\Sigma,\CE}) \simeq \RGamma_{c}(D,\CF_{L',\Sigma',\CE'}\otimes \CF_{L,\Sigma,\CE^{\vee}}[2 \dim X_P](\dim X_P))^{\vee}.
    \end{equation}

    By \cite[V, Proposition 23.7]{Lus-disconnected-CS}, it suffices to prove, for every $h \in H$ such that $hLh^{-1} = L'$, that
    \begin{equation}
        \label{eq:cuspidal-hom-computation-on-NLD}
        \RGamma_c(N_D(L'),\mathrm{IC}(\overline{\Sigma'},\CE')\otimes (\Ad_{h^{-1}})^*\mathrm{IC}(\overline{\Sigma},\CE^{\vee}))=0.
    \end{equation}
    Here $\Ad_{h^{-1}}: N_D(L') \ra N_D(L)$, and the IC-complexes are extended by zero to the respective normalizers.

    If $\Sigma'\ne h\Sigma h^{-1}$, the corresponding IC-complexes can only have non-trivial tensor product on their boundaries. However, by Lemma \ref{lem:cleanness} below their restrictions to the boundary vanish.
    
    If $\Sigma' = h\Sigma h^{-1}$, then $\CE' \not\simeq (\Ad_{h^{-1}})^*\CE$. So again by Lemma \ref{lem:cleanness} below, we only need to check that
    \[
        \RGamma_c(\Sigma',\CE'\otimes (\Ad_{h^{-1}})^*\CE^{\vee})
    \]
    vanishes. By hypothesis $\CE'\otimes (\Ad_{h^{-1}})^*\CE^{\vee}$ has no direct summand isomorphic to $\underline{E}_{\Sigma'}$, thus we can apply \cite[V, 23.5 (a)]{Lus-disconnected-CS}. Thus \eqref{eq:vanishing-of-cuspidal-induction-from-isolated-strata} vanishes. This finishes the proof.\qedhere 
\end{proof}

Given an isolated stratum $\Sigma \subset N_D(L)$ and an irreducible local system $\CE$ on $\Sigma$, we say that $\CE$ is \emph{clean} if
\[
    \left.IC(\overline{\Sigma},\CE)\right|_{\Xi} = 0,
\]
for every $\Xi \subset \overline{\Sigma} \backslash \Sigma$.

\begin{lemma}
    \label{lem:cleanness}
    Let $(L,\Sigma,\CE)$ be a Lusztig cuspidal datum, then $\CE$ is clean.
\end{lemma}

\begin{proof}
    By \cite[V, \S 23.4]{Lus-disconnected-CS}, cleanness reduces to IC-complexes with unipotent support. By the reduction of \cite[II, \S 12]{Lus-disconnected-CS}, we only need to consider the cases $(L,D_{L})$
    \begin{enumerate}[label=(\roman*)]
        \item connected, i.e., $D_L = L$;
        \item ${}^2A_n$ and ${}^2D_n$ in characteristic $2$
        \item ${}^2E_6$ in characteristic $2$ and ${}^3D_4$ in characteristic $3$.
    \end{enumerate}
    
    For (i), by \cite[Theorem 2.12 (a)]{Ostrik-cuspidal} $IC(\overline{\Sigma},\CE)[\dim \Sigma]$ is a character sheaf; hence by \cite[Theorem 1.2]{Lus-clean} it is clean.

    For (ii), the ${}^2A_n$ case follows from \cite[X, \S 46.4 (a) (c)]{Lus-disconnected-CS} and the ${}^2D_n$ case follows from \cite[X, \S 46.14 (a) (d)]{Lus-disconnected-CS}.

    For (iii), we follow the argument in \cite[X, \S 46.2(a)]{Lus-disconnected-CS}. The reductions preserve the notion of cuspidality by \cite[V, \S 23.4(b)]{Lus-disconnected-CS}. By the proper-Levi lists in the proof of \cite[II, Theorem 12.9]{Lus-disconnected-CS}, the proper Levi quotients carrying cuspidal data whose support meets the unipotent locus are tori in type ${}^3D_4$, and tori or of semisimple type ${}^2A_5$ in type ${}^2E_6$.
    Thus the proper-Levi hypothesis required by \cite[X, \S 46.2(a)]{Lus-disconnected-CS} follows from the torus case and (ii) above. Moreover, the uniqueness in \cite[II, Theorem 12.9(c)]{Lus-disconnected-CS} implies that no boundary orbit supports a cuspidal local system. Hence the proof of \cite[X, \S 46.2(a)]{Lus-disconnected-CS} applies, and we obtain cleanness in this case.\qedhere
\end{proof}

\subsection{Parahoric induction}\label{sec:parahoric-ind}

We now turn to loop groups. Let $\theta: LG \ra LG$ be an algebraic automorphism satisfying the conditions of Section \ref{subsec:loop-groups}.
We assume in addition that the automorphism induced by $\th$ on $\iw/\iw^u \simeq \CS_k$ has finite order.

Let $L^+\CP$ be a $\th$-stable parahoric subgroup of $LG$, and let $L_\CP$ be its reductive quotient. We still denote by $\th:L_{\CP} \ra L_{\CP}$ the induced automorphism. Choose a $\th$-stable Borel $B_{L_{\CP}} \subset L_{\CP}$ and let $\iw_{\CP}$ be its inverse image in $L^+\CP$. Then $\iw_{\CP}$ is a $\th$-stable Iwahori. We claim that the automorphism induced by $\th$ on $\iw_{\CP}/\iw^u_{\CP} \simeq B_{L_{\CP}}/U_{L_{\CP}}$ has finite order. Indeed, since all Iwahori subgroups are conjugate, this action is identified with $\Ad_{w}\circ \overline{\th}$, for some $w \in \breve W_0$ where $\overline{\th}$ denotes the action induced by $\th$ on $\iw/\iw^u$. Since $\overline{\th}$ has finite order and normalizes $\breve W_0$, so does $\Ad_{w}\circ \overline{\th}$. Consequently, $[\th] \in \mathrm{Out}(L_{\CP})$ has finite order, and the results of Section \ref{subsec:adm-complexes} apply to $(L_{\CP},\th)$.

\subsubsection{Cuspidal pairs}
A \emph{parahoric cuspidal pair} is a pair $(\CP,\CK)$,
where $L^+\CP$ is a $\th$-stable parahoric subgroup of $LG$
and $\CK \in \RC\RS_{\fg}(L_{\CP},\th)^{\heartsuit}$ is simple and cuspidal.

We have the following affine analogue of Definition \ref{defn:cuspidal-pairs-parabolics}.
\begin{definition}\label{def:parahoric-cuspidal}
    We say two $\th$-stable parahoric subgroups $L^+\CP_1$ and $L^+\CP_2$ are {\it associated}, denoted by $\CP_1 \approx_\th \CP_2$ if there exists $g \in LG$ such that
    \begin{enumerate}
        \item \label{item:parahorics-associated-1} $g^{-1}\th(g)\in L^+\CP_1$;
        \item \label{item:parahorics-associated-2} $L^+\CP_2 \cap L^+\CQ$ surjects to $L_{\CP_2}$ and $L_{\CQ}$, where $\CQ$ is the parahoric of $G$ such that $L^+\CQ=gL^+\CP_1g^{-1}$.
    \end{enumerate}
    In this case we say $L^+\CP_1$ and $L^+\CP_2$ are associated by $g$. We have the following commutative diagram analogous to \eqref{eq:induced-iso-on-reductive-quotients}
    \begin{equation}\label{eq:induced-iso-on-reductive-quotients-aff-version}
    \begin{tikzcd}[column sep=large, row sep=large]
        \frac{L_{\CP_1}}{\Ad_\th L_{\CP_1}} \ar[d, "\overline{c}_g"', "\simeq"] & \frac{L^+\CP_1}{\Ad_\th L^+\CP_1} \ar[l, "q_{\CP_1}"'] \ar[r, "r_{\CP_1}"] \ar[d, "c_g"', "\simeq"] & \frac{LG}{\Ad_\th LG} \ar[d, "c_g", "\simeq"'] \\
        \frac{L_{\CQ}}{\Ad_\th L_{\CQ}} & \frac{L^+\CQ}{\Ad_\th L^+\CQ} \ar[l, "q_{\CQ}"'] \ar[r, "r_{\CQ}"] & \frac{LG}{\Ad_\th LG}
    \end{tikzcd}.
    \end{equation}
   and Condition (2) identifies $\frac{L_{\CQ}}{\Ad_\th L_{\CQ}}$ canonically with $\frac{L_{\CP_2}}{\Ad_{\th}L_{\CP_2}}$. Thus we have an isomorphism
   \[
   \overline{c}_g:\frac{L_{\CP_1}}{\Ad_{\th}L_{\CP_1}}\isoarrow \frac{L_{\CP_2}}{\Ad_{\th}L_{\CP_2}}.
   \]
    
    We say that the parahoric cuspidal pairs $(\CP_1, \CK_1)$ and $({\CP_2}, \CK_2)$ are {\it associated}, denoted by $(\CP_1, \CK_1) \approx_\th (\CP_2, \CK_2)$,
    if there exists $g \in LG$ such that $L^+\CP_1$ and $L^+\CP_2$ are associated by $g$ and in addition
    \begin{enumerate}[resume]
        \item \label{item:parahorics-associated-3} there is an isomorphism $\iota: (\overline c_g)_*\CK_1\simeq\CK_2$.
    \end{enumerate}
    In this case, we say $(\CP_1, \CK_1)$ and $(\CP_2, \CK_2)$ are associated by $(g,\iota)$.
\end{definition}

For a spherical subset $I\subset\breve\BS$, let $\CP_I$ be the standard parahoric group scheme of $G$ of type $I$. Thus
\[
  \breve P_I:=\CP_I(\CO_F)=\bigsqcup_{w\in W_I}\breve I\dot w\breve I .
\]
We write $L_I:=L_{\CP_I}$ for its reductive quotient. When $\th(I)=I$, $L^+\CP_I$ is $\th$-stable and we denote the induced automorphism of $L_I$ by $\th$.
Recall the groupoid $\Gamma^\th=\Gamma^\th(\breve W)$ from Section \ref{SS:LS algorithm}.

\begin{proposition}\label{prop:eqLG}
\begin{enumerate}
\item\label{prop:eqLG-1} For every $\th$-stable parahoric $L^+\CP$, there exist a $\th$-stable spherical subset $I$ and an element $g\in\breve G$ such that
\[
  gL^+\CP g^{-1}=L^+\CP_I, \quad  g^{-1}\th(g)\in L^+\CP .
\]

\item\label{prop:eqLG-2} The assignment $I\mapsto L^+\CP_I$ induces a bijection from $\pi_0\Gamma^\th(\breve W)$ to the set of association classes of $\th$-stable parahoric subgroups of $LG$.
\end{enumerate}
\end{proposition}

\begin{proof}
    let $\breve G_1 \subset \breve G$ denote the subgroup generated by all parahoric subgroups. By the affine Tits system of $\breve G_1$, see
\cite[Lemma~17]{HR-parahoric} and the discussion following it, we may choose $g\in\breve G_1$ to conjugate $L^+\CP$ to a standard
parahoric $L^+\CP_I$. Since $\th(L^+\CP)=L^+\CP$, conjugation by
$\th(g)g^{-1}\in\breve G_1$ sends $\breve P_I$
to $\breve P_{\th(I)}$. Therefore $\th(I)=I$. It follows that
$g^{-1}\th(g)$ normalizes $\CP(\CO_F)$, and therefore $g^{-1}\th(g)\in\CP(\CO_F)$. This proves Part \eqref{prop:eqLG-1}.

It remains to determine when two standard parahorics are associated. Let $I,I'$ be objects of $\Gamma^\th$. If $L^+\CP_I$ and $L^+\CP_{I'}$ are associated by $g$, let $w\in{}^{I'}\breve W^I$ such that $g\in\breve P_{I'}\dot w\breve P_I$. Since $g^{-1}\th(g)\in\breve P_I$, the double coset is $\th$-stable and $\th(w)=w$. As in the proof of Proposition~\ref{prop:eq}, the images of $L^+\CP_{I'}\cap gL^+\CP_Ig^{-1}$ in the two reductive quotients have types $I'\cap wIw^{-1}$ and $I\cap w^{-1}I'w$. Surjectivity onto both reductive quotients therefore gives $wIw^{-1}=I'$. Thus $w\in{}_{I'}\Gamma_I^\th$.

Conversely, let $w\in{}_{I'}\Gamma_I^\th$ and choose any lift $\dot w\in N_G(S)(F)$. Then $\dot w^{-1}\th(\dot w)\in\CT(\CO_F)\subset\breve P_I$. Since $wIw^{-1}=I'$, the same calculation shows that $\dot{w} L^+\CP_I \dot{w}^{-1}\cap L^+\CP_{I'}$ maps onto both reductive quotients. Hence $L^+\CP_I$ and $L^+\CP_{I'}$ are associated by $\dot w$.
\end{proof}

By the proof of Proposition \ref{prop:eqLG}, if $I,I'$ are two $\th$-stable spherical subsets of $\breve\BS$ and $w\in {}_{I'}\Gamma_I^\th$, then $L^+\CP_I$ and $L^+\CP_{I'}$ are associated by a lifting $\dot{w}\in N_G(S)(F)$. Thus we have an isomorphism
\[
\overline{c}_{\dot{w}}: \frac{L_I}{\Ad_{\th} L_I}\xrightarrow{\sim} \frac{L_{I'}}{\Ad_{\th} L_{I'}}.
\]
Note that if $s\dot{w}$ is another lifting of $w$ with $s\in \CT(\CO_F)$, then the image $\overline{s}$ of $s$ in $\CS_k$ belongs to $L_{I'}$ and therefore by \eqref{eq: trivialization ch} we have a canonical $2$-isomorphism 
\[
\overline{c}_{\dot{w}} \stackrel{\sim}{\Rightarrow}  c_{\overline{s}}\circ\overline{c}_{\dot{w}}=\overline{c}_{s\dot{w}}.
\]
For $w\in {}_{I''}\Gamma_{I'}^\th,v\in{}_{I'}\Gamma_I^\th$, put $t(w,v)=\dot w\dot v(\dot{wv})^{-1}\in \CT(\CO_F)$ and denote its image in $L_{I''}$ by $\bar t(w,v)$. For composable $u,v,w\in\Gamma^\th$, we have
\[
 t(u,v)t(uv,w)=\Ad_{\dot u}(t(v,w))\,t(u,vw).
\]
Thus we see that $\bar t(w,v)$ induces a canonical $2$-isomorphism $\overline c_{\dot{wv}}\stackrel{\sim}{\Rightarrow} \overline c_{\dot w}\circ\overline c_{\dot v}$ satisfying the further natural compatibilities. 

We can summarize the above discussions into the following statement.
\begin{lemma}\label{lemma: groupoid action on adjoint quotient}
    There is a natural functor $\Gamma^\th\to \PStk$ sending $I$ to $\frac{L_I}{\Ad_{\th} L_I}$ and $w\in {}_{I'}\Gamma_I^\th$ to $\overline{c}_{\dot{w}}$.
\end{lemma}

\subsubsection{Parahoric inductions}
Consider the following ``parahoric induction" diagram:
\begin{equation}
\label{eq: affine parabolic induction}
\frac{L_{\CP}}{\Ad_{\th} L_{\CP}}\xleftarrow{q_{\CP}} \frac{L^+\CP}{\Ad_\th L^+\CP}\xrightarrow{r_{\CP}} \frac{LG}{\Ad_\th LG}
\end{equation}
By Remark \ref{rem: parahoric in unit Newton stratum}, the map $\frac{L^+\CP}{\Ad_\th L^+\CP}\rightarrow \frac{LG}{\Ad_\th LG}$ factors through
the closed embedding $\frac{LG_{\{1\}}}{\Ad_\th LG}\to \frac{LG}{\Ad_\th LG}$. Notice that both $\frac{L_{\CP}}{\Ad_{\th} L_{\CP}}$ and $\frac{L^+\CP}{\Ad_\th L^+\CP}$ are placid stacks, and $r_\CP$ is ind-fp proper. Thus, 
\[
(q_\CP)^{\ifg,!}: \Dfg\bigl(\frac{L_{\CP}}{\Ad_{\th} L_{\CP}}\bigr)\to \Dfg\bigl(\frac{L^+\CP}{\Ad_\th L^+\CP}\bigr)
\]
\[
(r_\CP)^{\ifg}_*: \Dfg\bigl(\frac{L^+\CP}{\Ad_\th L^+\CP}\bigr)\to \Dfg\bigl(\frac{LG_{\{1\}}}{\Ad_\th LG}\bigr)
\]
are defined and preserve the subcategories $D_{\fg}$ of finitely generated (a.k.a.~constructible) objects. Borrowing notations from the representation theory of $p$-adic groups, we denote
\begin{equation}\label{eq: parahoric induction of character sheaves}
   \cind_{\CP}^{LG}:=(r_\CP)^{\ifg}_*\circ (q_\CP)^{\ifg,!}: \Dfg\bigl(\frac{L_{\CP}}{\Ad_{\th} L_{\CP}}\bigr)\to \Dfg(\frac{LG_{\{1\}}}{\Ad_\th LG}).
\end{equation}
Since $(q_{\CP})^{\ifg,!}$ and $(r_{\CP})_*^{\ifg}$ preserve finitely
generated objects, parahoric induction restricts to a functor
\[
\cind_{\CP}^{LG}:
D_{\fg}\bigl(\frac{L_{\CP}}{\Ad_{\th}L_{\CP}}\bigr)
\longrightarrow
D_{\fg}\bigl(\frac{LG_{\{1\}}}{\Ad_{\th}LG}\bigr).
\]
It admits a continuous right adjoint
\begin{equation}\label{eq: right adjoint parahoric induction of character sheaves}
    (\cind_{\CP}^{LG})^R:= (q_\CP)^{\ifg}_{\blacktriangle} \circ (r_\CP)^{\ifg,!}:  \Dfg\bigl(\frac{LG_{\{1\}}}{\Ad_\th LG}\bigr) \to \Dfg\bigl(\frac{L_{\CP}}{\Ad_{\th} L_{\CP}}\bigr),
\end{equation}
which however does not preserve the subcategory of finitely generated objects.

We note that $q_{\CP}$ factors as
\[
\frac{L^+\CP}{\Ad_\th L^+\CP}\to \frac{L_{\CP}}{\Ad_\th L^+\CP}\to \frac{L_{\CP}}{\Ad_{\th} L_{\CP}},
\]
where the first morphism is an $L^+\CP^u$-torsor, and the second morphism is an $L^+\CP^u$-gerbe. Here $L^+\CP^u$ denotes the pro-unipotent radical of $L^+\CP$. Therefore, the functor $(q_{\CP})^{\ifg,!}$ is fully faithful, and $(q_{\CP})_{\blacktriangle}$ preserves compact objects. However, $(r_\CP)^{\ifg,!}$ does not preserve compact objects.

\begin{lemma}\label{lem:trans-of-cind}
    Let $L^+\CP_1\subset L^+\CP_2$ be $\th$-stable parahoric subgroups of $LG$. Let $(\CP_1)_{L_{\CP_2}}$ be the image of the composed map $L^+\CP_1\subset L^+\CP_2\to L_{\CP_2}$, which is a parabolic subgroup of $L_{\CP_2}$. Then we have 
    \[
        \cind^{LG}_{\CP_1} = \cind^{LG}_{\CP_2} \circ \Ind^{L_{\CP_2}}_{(\CP_1)_{L_{\CP_2}}}.
    \]
\end{lemma}

\begin{proof} 
    We have the parabolic induction correspondence
    \[
    L_{\CP_1}\leftarrow (\CP_1)_{L_{\CP_2}}\to L_{\CP_2}
    \]
    which induces the following commutative diagram:
    \[
    \begin{tikzcd}[column sep=huge, row sep=large]
        \frac{L_{\CP_1}}{\Ad_\th L_{\CP_1}} & \frac{L^+\CP_1}{\Ad_\th L^+\CP_1} \ar[l, "q_{\CP_1}"'] \ar[r, "r_{\CP_1}"] \ar[d, equal] & \frac{LG}{\Ad_\th LG} \ar[dd, equal] \\
        \frac{(\CP_1)_{L_{\CP_2}}}{\Ad_\th (\CP_1)_{L_{\CP_2}}} \ar[u, "q_{(\CP_1)_{L_{\CP_2}}}"] \ar[d, "r_{(\CP_1)_{L_{\CP_2}}}"'] & \frac{L^+\CP_1}{\Ad_\th L^+\CP_1} \ar[l] \ar[d] & \\
        \frac{L_{\CP_2}}{\Ad_\th L_{\CP_2}} & \frac{L^+\CP_2}{\Ad_\th L^+\CP_2} \ar[l, "q_{\CP_2}"'] \ar[r, "r_{\CP_2}"] & \frac{LG}{\Ad_\th LG}
    \end{tikzcd}
    \]
    Because $L^+\CP_1$ is precisely the preimage of the parabolic subgroup $(\CP_1)_{L_{\CP_2}}$ under the natural projection $L^+\CP_2 \to L_{\CP_2}$, the lower-left square in the diagram is Cartesian. Thus, by smooth base change, we have 
    \begin{equation*}
        (r_{\CP_1})^{\ifg}_* \circ (q_{\CP_1})^{\ifg,!} \simeq (r_{\CP_2})^{\ifg}_* \circ (q_{\CP_2})^{\ifg,!} \circ (r_{(\CP_1)_{L_{\CP_2}}})^{\ifg}_* \circ (q_{(\CP_1)_{L_{\CP_2}}})^{\ifg,!}.
    \end{equation*}
    This finishes the proof.
\end{proof}

\begin{lemma}\label{lem:invariance_of_character_sheaf_change_parahoric}
    Let $L^+\CP$ and $L^+\CP'$ be two $\th$-stable parahorics of $LG$. If there exists $g \in LG(k)$ such that 
    \[
        L^+\CP'=g L^+\CP g^{-1}\;\;\;\text{and}\;\;\;g \i \th(g) \in L^+ \CP.
    \]
    Then for every $\CF \in \Dfg\bigl(\frac{L_{\CP}}{\Ad_{\th}L_{\CP}}\bigr)$, there is a canonical isomorphism:
    \[
        \cind^{LG}_{\CP}(\CF) \simeq \cind^{LG}_{\CP'}((\overline{c}_g)^{\ifg}_*\CF),
    \]
    where the map $\overline{c}_g$ is defined as in Definition \ref{def:parahoric-cuspidal}.    
\end{lemma}

Together with Proposition \ref{prop:eqLG}, we see that for parahoric induction, it suffices to consider the standard $\th$-stable parahoric subgroups.

\begin{proof}
    Let $\CF':=(\overline{c}_g)^{\ifg}_*(\CF)$. By base change along the isomorphisms in the commutative diagram \eqref{eq:induced-iso-on-reductive-quotients-aff-version}, we have that:
    \begin{align*}
        \cind^{LG}_{\CP'}(\CF') &= (r_{\CP'})^{\ifg}_*(q_{\CP'})^{\ifg,!}(\overline{c}_g)^{\ifg}_*\CF \\
        &= (r_{\CP'})^{\ifg}_*(c_g)^{\ifg}_*(q_{\CP})^{\ifg,!}\CF \\
        &= (c_g)^{\ifg}_*(r_{\CP})^{\ifg}_*(q_{\CP})^{\ifg,!}\CF \\
        &= (r_{\CP})^{\ifg}_*(q_{\CP})^{\ifg,!}\CF \\
        &= \cind^{LG}_{\CP}(\CF). \qedhere
    \end{align*}
\end{proof}

For Section \ref{sec: local-global compatibility} we also need the following compatibility between parahoric induction and the affine character functor.

\begin{lemma}
    \label{lem:cind-horocycle-comparison}
    Assume that $L^+\CP$ is a standard $\th$-stable parahoric, and let $B_{L_{\CP}}$
    be the image of $\iw$ in its reductive quotient $L_{\CP}$, and write $U_{L_{\CP}}$ for its unipotent radical. The quotient map gives an identification $B_{L_{\CP}}/U_{L_{\CP}} \simeq \iw/\iw^u$, and we identify both with $\CS_k$. Fix $n$ coprime to $p'$.
    For $v \in W_{\CP} \simeq W_{L_{\CP}}$ and $\Ch_{\psi} \in \Loc(\CS_k)[n]$, let $\nabla^{\rm fin}_{v,\psi}$ denote the costandard object for $L_{\CP}$ defined as in \eqref{eq: chi-equiv (co)standard}. Then we have:
    \begin{equation}
        \label{eq:cind-recovers-horocycle-on-finite-weyl-group}
        (\imath_{\{1\}})^{\ifg}_*\cind_\CP^{LG}CH^{\ifg}_{L_\CP,\th}(\nabla^{\rm fin}_{v,\psi}) \simeq CH^{\ifg}_{G,\th}(\nabla_{v,\psi}).
    \end{equation}
    The same formula holds for the standard objects $\Delta^{\rm fin}_{v,\psi}$ and $\Delta_{v,\psi}$. Applying $\Psi$ gives the same formulas in $D\bigl(\frac{LG}{\Ad_{\th}LG}\bigr)$.
\end{lemma}

\begin{proof}
    The quotient map $L^+\CP \ra L_{\CP}$ induces an equivalence
    \begin{equation}\label{eq:finite-part}
     \rho^{\ifg,!}_{\CP}:\Dfg(B_{L_{\CP}}^{[n]}\backslash L_\CP/B_{L_{\CP}}^{[n]})
     \xrightarrow{\ \cong\ }
     \Dfg(\iw^{[n]}\backslash L^+\CP/\iw^{[n]}).
    \end{equation}
    After closed pushforward to the affine Hecke category, this equivalence sends $\nabla^{\rm fin}_{v,\psi}$ to $\nabla_{v,\psi}$. 
    Consider the commutative diagram

    \begin{equation}
    \label{eq:parahoric-n-cover-comparison}
        \begin{tikzcd}[column sep=large, row sep=large]
        B_{L_{\CP}}^{[n]}\backslash L_\CP/B_{L_{\CP}}^{[n]}
        &
        \iw^{[n]}\backslash L^+\CP/\iw^{[n]}
        \ar[l,"\rho_\CP"']
        \ar[r,hook,"j_\CP"]
        &
        \iw^{[n]}\backslash LG/\iw^{[n]}
        \\
        \dfrac{L_\CP}{\Ad_{\th}B_{L_{\CP}}^{[n]}}
        \ar[u,"\delta_{L_\CP}"]
        \ar[d,"p_{L_\CP}"']
        &
        \dfrac{L^+\CP}{\Ad_\th\iw^{[n]}}
        \ar[l,"\pi"']
        \ar[u,"\delta_\CP"]
        \ar[d,"p"]
        \ar[r,hook,"k_\CP"]
        &
        \dfrac{LG}{\Ad_\th\iw^{[n]}}
        \ar[u,"\delta"]
        \ar[dd,"p_G"]
        \\
        \dfrac{L_\CP}{\Ad_{\th}L_\CP}
        &
        \dfrac{L^+\CP}{\Ad_\th L^+\CP}
        \ar[l,"q_\CP"']
        \ar[d,"r_\CP"]
        &
        \\
        &
        \dfrac{LG_{\{1\}}}{\Ad_\th LG}
        \ar[r,hook,"\imath_{\{1\}}"']
        &
        \dfrac{LG}{\Ad_\th LG}.
        \end{tikzcd}
    \end{equation}
    The upper-right and lower-left squares are Cartesian. Applying base change to \eqref{eq:parahoric-n-cover-comparison}, we obtain:
    \begin{align*}
    CH^{\ifg}_{G,\th}(j_\CP)^{\ifg}_*(\rho_\CP)^{\ifg,!}
    &\simeq
    (\imath_{\{1\}})^{\ifg}_*(r_\CP)^{\ifg}_*(p)^{\ifg}_*
    (\delta_\CP)^{\ifg,!}(\rho_\CP)^{\ifg,!} \\
    &\simeq
    (\imath_{\{1\}})^{\ifg}_*(r_\CP)^{\ifg}_*(q_\CP)^{\ifg,!}
    (p_{L_\CP})^{\ifg}_*(\delta_{L_\CP})^{\ifg,!} \\
    &=
    (\imath_{\{1\}})^{\ifg}_*\cind_\CP^{LG}
    CH^{\ifg}_{L_\CP,\th}.
    \end{align*}
    Evaluating on $\nabla^{\rm fin}_{v,\psi}$ and $\Delta^{\rm fin}_{v,\psi}$ proves \eqref{eq:cind-recovers-horocycle-on-finite-weyl-group}. The last claim follows by applying $\Psi$ and Theorem~\ref{thm:ind-finitely-sheaves-sifted-placid-stacks}(1).
\end{proof}

\subsubsection{Mackey formula}
We have the following Mackey formula for the loop groups. The proof follows the same strategy as the proof for reductive groups over algebraically closed fields, except that we need to be careful with infinite dimensional geometry and sheaf theory in the affine setting.

First we introduce some notations. For spherical subsets $J\subseteq I\subseteq\breve\BS$, write $P_J^I$ for the image of $L^+\CP_J$ in $L_I$. This is the standard parabolic of type $J$ in $L_I$, with reductive quotient $L_J$. We write $q_I,r_I$ for the maps $q_{\CP_I},r_{\CP_I}$ in \eqref{eq: affine parabolic induction}.

\begin{proposition}\label{lem: geometric lemma}
Let $I,I'\subset\breve\BS$ be $\th$-stable spherical subsets. Then the functor
\[  (\cind_{\CP_I}^{LG})^R\circ\cind_{\CP_{I'}}^{LG}\colon \Dfg\Bigl(\frac{L_{I'}}{\Ad_\th L_{I'}}\Bigr) \to  \Dfg\Bigl(\frac{L_I}{\Ad_\th L_I}\Bigr),
\]
when restricted to $\RC\RS_{\fg}(L_{I'},\th)$, admits a filtration indexed by $({}^{I}\breve W^{I'})^\th$, equipped with the Bruhat order. For $w\in({}^{I}\breve W^{I'})^\th$, let $J=I\cap wI'w^{-1}$ and $J'=I'\cap w^{-1}Iw$. 
Then $w\in{}_{J}\Gamma_{J'}^\th$, and the associated graded piece $\mathrm{gr}_w$ indexed by $w$ is
\begin{equation}\label{eq: grw of the functor}
\Ind_{P_J^I}^{L_I}\circ(\overline c_{\dot w})_*^{\ifg} \circ\bigl(\Ind_{P_{J'}^{I'}}^{L_{I'}}\bigr)^R.
\end{equation}
Here the three functors are
\[
  \RC\RS_{\fg}(L_{I'},\th)\to  \RC\RS_{\fg}(L_{J'},\th)\to \RC\RS_{\fg}(L_J,\th)\to  \RC\RS_{\fg}(L_I,\th),
\]
and $\overline c_{\dot w}$ is the isomorphism of Lemma~\ref{lemma: groupoid action on adjoint quotient} for the morphism $w\colon J'\to J$.
\end{proposition}

\begin{proof}
To lighten notations in the proof, we write $P=L^+\CP_I$ and $P'=L^+\CP_{I'}$. Consider the following diagram with the central square being Cartesian:
\[
\xymatrix{
  &&&\ar_-{h}[dl]
    \frac{P}{\Ad_\th P}\times_{\frac{LG}{\Ad_\th LG}}\frac{P'}{\Ad_\th P'}\ar^-{h'}[dr]&&&\\
  &&\ar_-{q_I}[dll]\frac{P}{\Ad_\th P}\ar^-{r_I}[dr]
  &&\ar_-{r_{I'}}[dl]\frac{P'}{\Ad_\th P'}\ar^-{q_{I'}}[drr]&&\\
  \frac{L_I}{\Ad_\th L_I}&&&\frac{LG}{\Ad_\th LG}
  &&&\frac{L_{I'}}{\Ad_\th L_{I'}}
}
\]
Let us denote the ind-placid stack
\[
  \mathrm{St}_{I,I'}:=
  \frac{P}{\Ad_\th P}\times_{\frac{LG}{\Ad_\th LG}}\frac{P'}{\Ad_\th P'}.
\]
The notation is chosen since this fiber product is an affine analogue of the Steinberg stack. Note that there is a natural morphism
\[
  \mathrm{St}_{I,I'}\to \mathbb B P\times_{\mathbb B LG}\mathbb B P'=P\backslash LG/P'.
\]
Informally, $\mathrm{St}_{I,I'}$ classifies triples $(\gamma,gP,g'P')$ up to $LG$-conjugacy, where $\gamma\in LG$, $g^{-1}\gamma\th(g)\in P$ and $(g')^{-1}\gamma\th(g')\in P'$. The above morphism sends such a triple to the double coset of $x=g^{-1}g'$. Since $xP'\th(x)^{-1}\cap P\ne\emptyset$, we have $\th(x)\in PxP'$. Hence $x\in P\dot wP'$ for some $w\in({}^{I}\breve W^{I'})^\th$.

The standard Schubert stratification of $P\backslash LG/P'$ induces the corresponding filtration of $\mathrm{St}_{I,I'}$ by fp closed subspaces. For every $w\in({}^{I}\breve W^{I'})^\th$, let
\[
  \mathrm{St}_{I,I',w}\xrightarrow{j_w}\mathrm{St}_{I,I',\leq w}\xrightarrow{i_{\leq w}}\mathrm{St}_{I,I'}
\]
denote the corresponding (locally) closed subspace.
Let
\[
  h_{\leq w}=h\circ i_{\leq w},\qquad h'_{\leq w}=h'\circ i_{\leq w},
\]
both of which are fp proper, and let
\[
  h_w=h_{\leq w}\circ j_w,\qquad h'_w=h'_{\leq w}\circ j_w,
\]
both of which are fp.

The base change isomorphism implies that for $\CF'\in\Dfg(\frac{L_{I'}}{\Ad_\th L_{I'}})$, we have
\begin{align}
  (\cind_{\CP_I}^{LG})^R\circ\cind_{\CP_{I'}}^{LG}\CF'  &\cong (q_I)_{\blacktriangle}h^{\ifg}_*(h')^{\ifg,!}
          (q_{I'})^{\ifg,!}\CF' \nonumber\\
  &\cong \colim_w (q_I)_{\blacktriangle}(h_{\leq w})^{\ifg}_*(h'_{\leq w})^{\ifg,!}(q_{I'})^{\ifg,!}\CF'.
       \label{eq: fil of parahoric ind res}
\end{align}
This gives a filtration of $(\cind_{\CP_I}^{LG})^R\circ\cind_{\CP_{I'}}^{LG}$. By excision and adjunction we see that the associated graded is
\begin{equation}\label{eq: graded piece of hom of char sheaf}
  (q_I)_{\blacktriangle}(h_w)_*^{\ifg}(h'_w)^{\ifg,!}(q_{I'})^{\ifg,!}.
\end{equation}
It remains to identify this with the functor in the proposition. It is slightly easier to understand this functor by computing
\begin{equation}\label{eq: hom graded piece of hom of char sheaf}
  \Hom\bigl((h_w)^{\ifg,*}(q_I)^{\ifg,!}\CF,(h'_w)^{\ifg,!}(q_{I'})^{\ifg,!}\CF'\bigr),
\end{equation}
for $\CF\in\Dfg(\frac{L_I}{\Ad_\th L_I})$ and $\CF'\in\Dfg(\frac{L_{I'}}{\Ad_\th L_{I'}})$. Here $(h_w)^{\ifg,*}$ is the left adjoint to $(h_w)^{\ifg}_*$, which exists because $h_w$ is a finitely presented morphism between placid stacks (see \cite[Theorem~10.164(3)]{Zhu-tame}).

Fix $w$ and write $Q=\dot wP'\dot w^{-1}$. Let $P^u,(P')^u,Q^u$ denote the pro-unipotent radicals of $P,P',Q$, respectively. Also write $\overline Q=Q/Q^u$, so that $\Ad_{\dot w}$ identifies $L_{I'}=P'/(P')^u$ with $\overline Q$. We use $c_{\dot w}$ and its map on reductive quotients to identify the corresponding twisted conjugation quotient stacks. Write $\CF'_Q$ for the transport of $\CF'$ to
$\frac{\overline Q}{\Ad_\th\overline Q}$.

Let $K=(P\cap Q)/(P^u\cap Q^u)$, which is a finite dimensional algebraic group over $k$. Let
\[
  M=(P\cap Q)/(P^u\cap Q)\subset L_I,\qquad N=(P\cap Q)/(P\cap Q^u)\subset\overline Q,
\]
which are parabolic subgroups. Finally, let $H=(P\cap Q)/\bigl((P^u\cap Q)(P\cap Q^u)\bigr)$, which is the Levi quotient of both $M$ and $N$. As in the proof of Proposition~\ref{prop:eqLG}, we have $M=P_J^I$ and $N=\Ad_{\dot w}(P_{J'}^{I'})$. In addition, the quotient map $M\to H$ identifies $H$ with $L_J$.

Since $\dot w\th(\dot w)^{-1}\in\CT(\CO_F)\subset P\cap Q$, we have
$P\cap\dot wP'\th(\dot w)^{-1}=P\cap Q$. We notice
\[
  (\mathrm{St}_{I,I',w})_{\red}\cong
  \frac{P\cap Q}{\Ad_\th(P\cap Q)},
\]
and $h_w$ (resp.~$h'_w$) is identified with the natural map induced by
$P\cap Q\subset P$ (resp.~$P\cap Q\subset Q$), using $c_{\dot w}$
for the second identification. Thus we have the following commutative diagram
with the middle Cartesian square, where $q_Q$ is the map to the
reductive quotient of $Q$:
\[
\xymatrix{
  &&\ar_-{h_w}[dl]\frac{P\cap Q}{\Ad_\th(P\cap Q)}
    \ar^\pi[d]\ar^-{h'_w}[dr]&&\\
  &\ar_-{q_I}[dl]\frac{P}{\Ad_\th P}
  &\ar_-{h_M}[dl]\frac{K}{\Ad_\th K}\ar^-{h_N}[dr]
  &\frac{Q}{\Ad_\th Q}\ar^-{q_Q}[dr]&\\
  \frac{L_I}{\Ad_\th L_I}
  &\ar_-{r_M}[l]\frac{M}{\Ad_\th M}\ar^-{q_M}[dr]
  &&\ar_-{q_N}[dl]\frac{N}{\Ad_\th N}\ar^-{r_N}[r]
  &\frac{\overline Q}{\Ad_\th\overline Q}\\
  &&\frac{H}{\Ad_\th H}&&
}
\]

Now we compute \eqref{eq: hom graded piece of hom of char sheaf}. Notice
that since all the stacks in the above diagram are placid and since both
$\CF$ and $\CF'$ are constructible, we may remove $\ifg$ in all computations.

We claim that for every $\CF\in\Dc(\frac{L_I}{\Ad_\th L_I})$, we have
\begin{equation}\label{eq: geom lemma commuting * and ! pullbacks}
  (h_w)^*q_I^!\CF\cong\pi^!(h_M)^!(r_M)^*\CF.
\end{equation}
To see this we choose a $\th$-stable connected pro-unipotent normal
subgroup $P_1$ of $P$ such that $P_1\subset P^u\cap Q^u$ and $P/P_1$
is finite dimensional. Such a group exists: we may take
$\bigl(\bigcap_{p\in P}p(P^u\cap Q^u)p^{-1}\bigr)^0_{\red}$. We have
\[
\xymatrix{
  \frac{P\cap Q}{\Ad_\th(P\cap Q)}
    \ar^-{\pi_1}[r]\ar_-{h_w}[d]
  &\frac{(P\cap Q)/P_1}{\Ad_\th((P\cap Q)/P_1)}
    \ar^-{h_{w,1}}[d]\ar^-{\pi_2}[r]
  &\frac{K}{\Ad_\th K}\ar^{h_M}[r]
  &\frac{M}{\Ad_\th M}\ar^{r_M}[d]\\
  \frac{P}{\Ad_\th P}\ar^-{q_{I,1}}[r]
  &\frac{P/P_1}{\Ad_\th(P/P_1)}\ar^-{q_{I,2}}[rr]
  &&\frac{L_I}{\Ad_\th L_I}
}
\]
with the left square Cartesian. Since $q_{I,1}$ is weakly cohomologically
pro-smooth and $h_{w,1}$ is fp, by
Theorem~\ref{thm:sheaf-theory-on-sifted-placid-stacks}
\eqref{item:6-functors-pushforwards}, we have
\[
  (h_w)^*(q_{I,1})^!\cong(\pi_1)^!(h_{w,1})^*.
\]
On the other hand, $q_{I,2},\pi_2,h_M$ are still weakly cohomologically
pro-smooth, but now between algebraic stacks of finite presentation.
In addition, all of these morphisms are of relative dimension zero.
Therefore, using the equivalence $D\simeq D^*$ (induced by the usual
dualizing sheaf) and the usual $D^*$-theory of \'etale sheaves on
algebraic stacks, we have
\[
  (q_{I,2})^*\cong(q_{I,2})^!,\qquad
  (\pi_2)^*\cong(\pi_2)^!,\qquad
  (h_M)^*\cong(h_M)^!.
\]
In addition, we have
\[
  (h_{w,1})^*(q_{I,2})^*\cong(\pi_2)^*(h_M)^*(r_M)^*.
\]
Putting these isomorphisms between functors together, we obtain
\eqref{eq: geom lemma commuting * and ! pullbacks}.

We also notice that $\pi$ factors as
\[
  \frac{P\cap Q}{\Ad_\th(P\cap Q)}
  \xrightarrow{\pi'_1}\frac{K}{\Ad_\th(P\cap Q)}
  \xrightarrow{\pi'_2}\frac{K}{\Ad_\th K}.
\]
Now $\pi'_2$ is a gerbe under a pro-unipotent group and therefore
\[
  (\pi'_2)^!\colon D\Bigl(\frac{K}{\Ad_\th K}\Bigr)
  \longrightarrow D\Bigl(\frac{K}{\Ad_\th(P\cap Q)}\Bigr)
\]
is an equivalence. On the other hand, $\pi'_1$ is a torsor under a
pro-unipotent group and therefore is pro-unipotent. Thus
\[
  (\pi'_1)^!\colon D\Bigl(\frac{K}{\Ad_\th(P\cap Q)}\Bigr)
  \longrightarrow D\Bigl(\frac{P\cap Q}{\Ad_\th(P\cap Q)}\Bigr)
\]
is fully faithful. We thus conclude that $\pi^!$ is fully faithful.

Now using \eqref{eq: geom lemma commuting * and ! pullbacks}, we may rewrite
\eqref{eq: hom graded piece of hom of char sheaf} as
\[
  \Hom\bigl((h_M)^!(r_M)^*\CF,\,(h_N)^!(r_N)^!\CF'_Q\bigr)
  \cong
  \Hom\bigl(\CF,\,(r_M)_*(q_M)^!(q_N)_\flat(r_N)^!\CF'_Q\bigr).
\]
Under the identifications $M=P_J^I$ and $N=\Ad_{\dot w}(P_{J'}^{I'})$,
$(q_N)_\flat(r_N)^!\CF'_Q$ is identified with $(\overline c_{\dot w})_*\bigl(\Ind_{P_{J'}^{I'}}^{L_{I'}}\bigr)^R\CF'$. This identifies \eqref{eq: graded piece of hom of char sheaf} with the functor given in the proposition.
\end{proof}

We need the following fact that can be extracted from the proof.

\begin{lemma}\label{lem:mackey-composition}
Let $I_1,I_2,I_3$ be $\th$-stable spherical subsets of $\breve\BS$.
For $i=1,2,3$, let $\CK_i$ be a character sheaf on
$\frac{L_{I_i}}{\Ad_{\th}L_{I_i}}$. Let
$u\in{}_{I_1}\Gamma_{I_2}^{\th}, v\in{}_{I_2}\Gamma_{I_3}^{\th}$ satisfying
  $\ell(uv)=\ell(u)+\ell(v)$.
Suppose that $f\colon \cind_{\CP_{I_1}}^{LG}\CK_1\to \cind_{\CP_{I_2}}^{LG}\CK_2$ and $g\colon \cind_{\CP_{I_2}}^{LG}\CK_2\to \cind_{\CP_{I_3}}^{LG}\CK_3$
are in the $u$-step filtered piece and $v$-step filtered piece in the filtration constructed in Proposition~\ref{lem: geometric lemma}, respectively.
Write $\sigma_u(f)$ and $\sigma_v(g)$ for their image in the associated graded piece. By
Proposition~\ref{lem: geometric lemma}, these are morphisms
\[
  \sigma_u(f)\colon \CK_1\to u_*\CK_2,
  \qquad
  \sigma_v(g)\colon \CK_2\to  v_*\CK_3.
\]
Then $g\circ f$ is in the $uv$-step filtered piece, and
\[
  \sigma_{uv}(g\circ f)
  = u_*\bigl(\sigma_v(g)\bigr)\circ\sigma_u(f)
\]
under the canonical identification $u_*v_*\CK_3\simeq(uv)_*\CK_3$.
\end{lemma}
\begin{proof}
Write $P_i=L^+\CP_{I_i}$ for $i=1,2,3$. Since $uI_2u^{-1}=I_1$, we have
$P_1\dot uP_2/P_2=\iw\dot uP_2/P_2$, and similarly
$P_2\dot vP_3/P_3=\iw\dot vP_3/P_3$.
Since lengths add, forgetting the middle flag gives a proper morphism
\[
  \mathrm{St}_{I_1,I_2,\leq u}\times_{\frac{P_2}{\Ad_\th P_2}} \mathrm{St}_{I_2,I_3,\leq v} \to \mathrm{St}_{I_1,I_3,\leq uv},
\]
which restricts to an isomorphism over $\mathrm{St}_{I_1,I_3,uv}$. Under the identifications of
Proposition~\ref{lem: geometric lemma}, restriction of the composite to this stratum is therefore the composite
\[
  \CK_1 \xrightarrow{\sigma_u(f)} u_*\CK_2 \xrightarrow{u_*(\sigma_v(g))} u_*v_*\CK_3.
\]
This proves the formula.
\end{proof}

\subsection{Tame character sheaves on the unit Newton stratum}
\label{subsec:defn-CS-unit-stratum}
In this subsection we define tame character sheaves on the unit Newton stratum by parahoric induction from character sheaves on (finite type) reductive groups. 

\subsubsection{The category of tame character sheaves on the unit Newton stratum}
\begin{definition}\label{def: depth zero char sheaf unit stratum}

First, define the finitely generated category
\[
\RC\RS_{\fg}^{\mathrm{tame}}(LG_{\{1\}},\th)
\subset
D_{\fg}\left(\frac{LG_{\{1\}}}{\Ad_{\th}LG}\right)
\]
to be the idempotent-complete stable subcategory generated by $\cind_{\CP}^{LG}\CF$,
where $L^+\CP$ ranges over the $\th$-stable parahoric subgroups and $\CF\in\RC\RS_{\fg}(L_{\CP},\th)$. By Proposition \ref{prop:eqLG} and Lemma \ref{lem:trans-of-cind}, we obtain the same category by considering only the standard $\th$-stable parahoric subgroups.

Let
\[
\RC\RS_{\ifg}^{\mathrm{tame}}(LG_{\{1\}},\th)
:=
\operatorname{Ind}\left(
\RC\RS_{\fg}^{\mathrm{tame}}(LG_{\{1\}},\th)
\right).
\] 
Objects in $\RC\RS_{\ifg}^{\mathrm{tame}}(LG_{\{1\}},\th)$ are called \emph{tame (or depth zero) character sheaves on the unit Newton stratum} $\frac{LG_{\{1\}}}{\Ad_\th LG}$. We let 
 \[
 \RC\RS^{\rm tame}(LG_{\{1\}},\th)\subset D\bigl(\frac{LG_{\{1\}}}{\Ad_\th LG}\bigr)
 \]
 be the presentable stable subcategory generated by $\Psi(\RC\RS_{\fg}^{\mathrm{tame}}(LG_{\{1\}},\th))$, where $\Psi$ is from \eqref{eq: fg sheaves to all sheaves}.

Similarly, we have the unipotent variant $\RC\RS_{\fg}^{\mathrm{unip}}(LG_{\{1\}},\th)$, where we consider the idempotent-complete stable subcategory generated by $\cind^{LG}_{\CP}\CF$ where $\CF\in \RC\RS^{\rm unip}_{\fg}(L_{\CP},\th)$, and its Ind-completion $\RC\RS_{\ifg}^{\mathrm{unip}}(LG_{\{1\}},\th)$. Here $\RC\RS^{\rm unip}_{\fg}(L_{\CP},\th)$ is the subcategory of $\Dc\bigl(\frac{L_{\CP}}{\Ad_{\th} L_{\CP}}\bigr)$ generated by \eqref{eq: fin character functor} restricted to unipotent monodromic sheaves. Finally, we have $\RC\RS^{\mathrm{unip}}(LG_{\{1\}},\th)$
as the presentable stable subcategory of $D\bigl(\frac{LG_{\{1\}}}{\Ad_\th LG}\bigr)$ generated by $\Psi(\RC\RS_{\fg}^{\mathrm{unip}}(LG_{\{1\}},\th))$.
\end{definition}

We have the following remark concerning the above definition.
\begin{remark}\label{rmk: CS should be in Dfg}
 Note that by definition  $\RC\RS_{\fg}^{\mathrm{tame}}(LG_{\{1\}},\th)\subset D_{\fg}(\frac{LG_{\{1\}}}{\Ad_\th LG})$. It follows that $\RC\RS_{\ifg}^{\mathrm{tame}}(LG_{\{1\}},\th)$ is the full presentable stable subcategory of $D_{\ifg}(\frac{LG_{\{1\}}}{\Ad_\th LG})$ generated by $\cind_{\CP}^{LG}\CF$ for various $\CP$ and character sheaves $\CF$ on $\frac{L_{\CP}}{\Ad_\th L_{\CP}}$. In addition,
 $\RC\RS^{\rm tame}(LG_{\{1\}},\th)=\Psi(\RC\RS_{\ifg}^{\mathrm{tame}}(LG_{\{1\}},\th))$, where $\Psi$ is the functor \eqref{eq:Psi-on-ind-placid}.

 As mentioned before, we do not know whether the functor \eqref{eq: fg sheaves to all sheaves} is fully faithful. However, as we shall see shortly, the composed functor
 \begin{equation}\label{eq: CSfg to shv on adjoint quotient}
\RC\RS_{\fg}^{\mathrm{tame}}(LG_{\{1\}},\th)\subset D_{\fg}\bigl(\frac{LG_{\{1\}}}{\Ad_\th LG}\bigr)\to D\bigl(\frac{LG_{\{1\}}}{\Ad_\th LG}\bigr)
 \end{equation}
 turns out to be fully faithful, for non-trivial reasons. Therefore, we may also regard $\RC\RS_{\fg}^{\mathrm{tame}}(LG_{\{1\}},\th)$ as a full subcategory of $D\bigl(\frac{LG_{\{1\}}}{\Ad_\th LG}\bigr)$.
\end{remark}

By Lemma \ref{lem:cind-horocycle-comparison} and the analogue of Lemma \ref{lem: CS generated by (co)standard} for (finite) reductive groups, we obtain:

\begin{corollary}
    \label{cor:unit-CS-horocycle-generators}
    The category $\RC\RS_{\fg}^{\rm tame}(LG_{\{1\}},\th)$
    is generated under finite colimits and retracts by $(\imath_{\{1\}})^{\ifg,!}CH^{\ifg}_{G,\th}(\nabla_{v,\psi})$, where $L^+\CP$ ranges over the standard $\th$-stable parahoric subgroups of $LG$, $v\in W_\CP$, and $\psi\in\Loc(\CS_k)[n]$, with $n$ ranging over the allowed levels.
    
    Similarly, $\RC\RS^{\rm tame}(LG_{\{1\}},\th)$ is generated by arbitrary colimits of the image of these objects in $D\bigl(\frac{LG_{\{1\}}}{\Ad_\th LG}\bigr)$.
\end{corollary}

We deduce a few consequences of Proposition \ref{lem: geometric lemma}.

\begin{corollary}
    The functor $(\cind_{\CP}^{LG})^R$ sends $\RC\RS_{\ifg}^{\mathrm{tame}}(LG_{\{1\}},\th)$ to $\RC\RS_{\ifg}(L_{\CP}, \th)$.
\end{corollary}

\begin{proof}
    By definition, the category $\RC\RS_{\ifg}^{\mathrm{tame}}(LG_{\{1\}},\th)$ is generated under colimits by objects of the form $\cind_{\CP'}^{LG}(\CF')$ where $\CF' \in \RC\RS_{\ifg}(L_{\CP'},\th)$. Thus, it suffices to show that the composed functor $(\cind_{\CP}^{LG})^R \circ \cind_{\CP'}^{LG}$ sends $\RC\RS_{\ifg}(L_{\CP'},\th)$ to $\RC\RS_{\ifg}(L_{\CP},\th)$.

    By Proposition \ref{lem: geometric lemma}, this composition admits a filtration whose associated graded pieces are isomorphic to functors given by \eqref{eq: grw of the functor}.
    In that expression, the induction and restriction functors on the finite-dimensional Levi quotients correspond exactly to the standard parabolic induction and restriction functors for (possibly disconnected) reductive groups.
    These finite-dimensional functors send character sheaves to character sheaves. 
    Indeed for induction this is \cite[VIII, \S 38.3 (a)]{Lus-disconnected-CS}, for the left adjoint restriction this is \cite[VI, Theorem 31.14]{Lus-disconnected-CS} and Verdier duality of character sheaves \cite[VI, \S 28.18 (a)]{Lus-disconnected-CS} implies that the right adjoint restriction also sends character sheaves to character sheaves. Furthermore, the pushforward $(\overline c_{\dot w})_*$ also preserves character sheaves. 
    
    Because $\RC\RS_{\ifg}(L_{\CP},\th)$ is a stable subcategory (and thus closed under extensions), the fact that every associated graded piece of the filtration preserves character sheaves guarantees that the entire filtered functor $(\cind_{\CP}^{LG})^R \circ \cind_{\CP'}^{LG}$ does as well. 
\end{proof}

\begin{corollary}\label{cor: coconnective hom of character sheaves}
Let $\CP,\CP'$ be $\th$-stable parahorics, and let $\CK\in\RC\RS_{\fg}(L_{\CP},\th)$ and $\CK'\in\RC\RS_{\fg}(L_{\CP'},\th)$ be perverse. Then
 \[ \Hom(\cind_{\CP}^{LG}\CK,\cind_{\CP'}^{LG}\CK')\in \Mod_{E}^{\geq 0}.
 \]
\end{corollary}

\begin{proof}
We may assume that $\CP=\CP_I$ and $\CP'=\CP_{I'}$ are standard
Note that $\Hom(\CK,-)$ commutes with colimits since $\CK$ is compact in $D_{\ifg}(\frac{L_{\CP}}{\Ad_\th L_{\CP}})$. Thus, by adjunction and \eqref{eq: fil of parahoric ind res}, we have
\begin{align*}
 \Hom(\cind_{\CP}^{LG}\CK,\cind_{\CP'}^{LG}\CK') & \cong \Hom(\CK, (\cind_{\CP}^{LG})^R\cind_{\CP'}^{LG}\CK')\\
  & \cong \colim_{w} \Hom(\CK, (q_{I})_{\blacktriangle}(h_{\leq w})^{\ifg}_*(h'_{\leq w})^{\ifg,!}(q_{I'})^{\ifg,!}\CK').
 \end{align*}
    Since $\Mod_E^{\geq 0}$ is closed under filtered colimits, it is enough to show that each complex $\Hom(\CK, (q_{I})_{\blacktriangle}(h_{\leq w})^{\ifg}_*(h'_{\leq w})^{\ifg,!}(q_{I'})^{\ifg,!}\CK')\in \Mod_{E}^{\geq 0}$. Taking the associated graded, it is enough to show that 
    \[
    \Hom(\CK, \Ind_{P_J^I}^{L_I}\circ(\overline c_{\dot w})_*^{\ifg} \circ\bigl(\Ind_{P_{J'}^{I'}}^{L_{I'}}\bigr)^R\CK')\in \Mod_{E}^{\geq 0}.
    \]
    By \cite[VI, Theorem 30.6 (a)]{Lus-disconnected-CS}, the parabolic induction functor $\Ind_{P_J^I}^{L_I}$ is perverse $t$-exact on character sheaves. Therefore, its right adjoint is left $t$-exact. Thus, the above complex is indeed in $\Mod_{E}^{\geq 0}$.
\end{proof}

In fact the above argument also gives the following statement, as claimed in Remark \ref{rmk: CS should be in Dfg}.

\begin{lemma}\label{lem: fully faithfulness from CSfg to all sheaves}
The composed functor 
 \[
\RC\RS_{\fg}^{\mathrm{tame}}(LG_{\{1\}},\th )\subset D_{\fg}\bigl(\frac{LG}{\Ad_\th LG}\bigr)\to D\bigl(\frac{LG}{\Ad_\th LG}\bigr)
 \]
is fully faithful.    
\end{lemma}
\begin{proof}
    By the definition of $\RC\RS_{\fg}^{\mathrm{tame}}(LG_{\{1\}},\th )$ it suffices to compare mapping spaces between its generators.

    Thus, let $\CP=\CP_I$ and $\CP'=\CP_{I'}$ be two $\th$-stable standard parahorics and $\CF \in \RC\RS_{\fg}(L_{I},\th)$ and $\CF' \in \RC\RS_{\fg}(L_{I'},\th)$ be two character sheaves.
    We need to show that
    \begin{multline*}
    \Hom((r_I)^{\ifg}_*\circ (q_I)^{\ifg,!}\CF, (r_{I'})^{\ifg}_*\circ (q_{I'})^{\ifg,!}\CF')\\
    \to \Hom((r_I)_*\circ (q_I)^{!}\CF, (r_{I'})_*\circ (q_{I'})^{!}\CF')
    \end{multline*}
    is an isomorphism. The argument of Proposition \ref{lem: geometric lemma} also implies that
    \[
    \Hom((r_I)_*\circ (q_I)^{!}\CF, (r_{I'})_*\circ (q_{I'})^{!}\CF')\cong\Hom(\CF, \colim_w(q_{I})_{\flat}(h_{\leq w})_*(h'_{\leq w})^{!}(q_{I'})^{!}\CF').
    \]
    Once we can pull the colimit out, then the associated graded pieces can be identified, since $\ifg$ can be removed in \eqref{eq: hom graded piece of hom of char sheaf}. 

    Since $\CF$ and $\CF'$ are constructible, we may assume both have perverse cohomology of degree $\geq N$ for some $N$. Now the associated graded of $(q_{I})_{\flat}(h_{\leq w})_*(h'_{\leq w})^{!}(q_{I'})^{!}\CF'$ are of the form \[
\Ind_{P_J^I}^{L_I}\circ(\overline c_{\dot w}')_*^{\ifg} \circ\bigl(\Ind_{P_{J'}^{I'}}^{L_{I'}}\bigr)^R\CF'
\]
for $J=I\cap w'I'{w'}^{-1}$ and $J'=I'\cap {w'}^{-1}Iw'$ with $w'\leq w$ and each term is in perverse degree $\geq N$ due to left exactness of the functor $\Ind_{P_J^I}^{L_I}\circ(\overline c_{\dot w})_*^{\ifg} \circ\bigl(\Ind_{P_{J'}^{I'}}^{L_{I'}}\bigr)^R$ as mentioned in the proof of Corollary \ref{cor: coconnective hom of character sheaves}. Thus \[(q_{I})_{\flat}(h_{\leq w})_*(h'_{\leq w})^{!}(q_{I'})^{!}\CF'\in D(\frac{L_{I}}{\Ad_\th L_{I}})^{\geq N}.\] Now since $\Hom_{D(\frac{L_{I}}{\Ad_\th L_{I}})^{\geq N}}(\CF,-)$ commutes with filtered colimits, we can pull the colimit out as desired. 
\end{proof}

\subsubsection{$t$-structure} The discussion so far allows us to put a $t$-structure on the category of tame character sheaves on the unit Newton stratum.

\begin{definition}\label{def: t-str on tame character sheaves}
We define an accessible $t$-structure on $\RC\RS^{\mathrm{tame}}_{\ifg}(LG_{\{1\}},\th)$, such that the connective part $\RC\RS^{\mathrm{tame}}_{\ifg}(LG_{\{1\}},\th)^{\leq 0}$ is the subcategory generated under colimits by $\cind_{\CP}^{LG}\CF$ for $\th$-stable $\CP$ and for $\CF\in \RC\RS_{\ifg}(L_{\CP}, \th)^{\leq 0}$.

Similarly, we define an accessible $t$-structure on $\RC\RS^{\mathrm{tame}}(LG_{\{1\}},\th)$, such that the connective part $\RC\RS^{\mathrm{tame}}(LG_{\{1\}},\th)^{\leq 0}$ is generated by $\Psi(\RC\RS^{\mathrm{tame}}_{\ifg}(LG_{\{1\}},\th)^{\leq 0})$.
\end{definition}

\begin{corollary}\label{cor: compact induction is t-exact}
    With respect to the above defined $t$-structure, the functor $\cind_{\CP}^{LG}: \RC\RS_{\ifg}(L_{\CP}, \th)\to \RC\RS^{\mathrm{tame}}_{\ifg}(LG_{\{1\}}, \th)$ is $t$-exact.
\end{corollary}
\begin{proof}
This is a general fact: Let $\CC$ be a presentable stable category with a collection of objects $\{c_i\}_i$ such that $\Hom(c_i, c_j)\in \Mod_{E}^{\geq 0}$. Let $\CC^{\leq 0}$ be the subcategory generated by $\{c_i[n]\}_{i, n\geq 0}$ under colimits, which defines a connective part of an accessible $t$-structure. Then $\{c_i\}$ are in the heart of this $t$-structure. Namely, by definition $c_i\in \CC^{\leq 0}$. On the other hand, for every $c_j$ and every $n\geq 1$, $\mathrm{Map}_{\CC}(c_j[n],c_i)\simeq \tau^{\leq -n}\Hom(c_j,c_i)=0$. Thus, $c_i\in \CC^{\geq 0}$, as desired.
\end{proof}

\begin{proposition}\label{lem:Psi-coconnective-unit}
For every $N\in\mathbb Z$, the functor $\Psi$ restricts to an
equivalence
\[
  \RC\RS_{\ifg}^{\mathrm{tame}}(LG_{\{1\}},\th)^{\geq N}
  \xrightarrow{\sim}
  \RC\RS^{\mathrm{tame}}(LG_{\{1\}},\th)^{\geq N}.
\]
In particular, $\Psi$ is $t$-exact and induces an equivalence on the hearts.
\end{proposition}

\begin{proof}
It suffices to consider the case $N=0$. To lighten notations, write $\CC_{\ifg}$ and $\CC$
for the two categories. Let $\Psi^R$ be the not necessarily continuous right adjoint of $\Psi$.
Let $\CP$ be a $\th$-stable parahoric and $\CK$ a constructible perverse
character sheaf on its Levi quotient. We first show that, for $\CF\in\CC_{\ifg}^{\geq 0}$,
the natural map
\begin{equation}\label{eq: comparison of hom under psi}
  \Hom_{\CC_{\ifg}}(\cind_{\CP}^{LG}\CK,\CF)
  \to \Hom_{\CC}(\Psi \cind_{\CP}^{LG}\CK,\Psi \CF)\cong\Hom_{\CC}((r_{\CP})_*(q_{\CP})^!\Psi\CK, \Psi\CF)
\end{equation}
is an isomorphism. 

Passing to the right adjoint, this is equivalent to showing that
\begin{multline*}
\Hom_{\Dfg(\frac{L_{\CP}}{\Ad_\th L_{\CP}})}(\CK, (\cind_{\CP}^{LG})^R \CF)\to  \\
\Hom_{D(\frac{L_{\CP}}{\Ad_\th L_{\CP}})}(\Psi\CK, (q_{\CP})_{\flat}(r_{\CP})^!\Psi\CF)\cong \Hom_{D(\frac{L_{\CP}}{\Ad_\th L_{\CP}})}(\Psi\CK, \Psi((\cind_{\CP}^{LG})^R \CF))
\end{multline*}
is an isomorphism. Here for the second isomorphism, we use the fact that $(r_{\CP})^!$ commutes with $\Psi$ by
Theorem~\ref{thm:ind-finitely-sheaves-sifted-placid-stacks} (1).
For the right adjoint of $(q_{\CP})^!$, this compatibility can be checked by smooth base change to the atlas $L_{\CP}$ of the Levi quotient. After this base change the source has a pro-unipotent atlas, so the two sheaf theories agree by Lemma~\ref{lem:compact-objects-on-placid-stacks}(3).

By Corollary~\ref{cor: compact induction is t-exact},
$(\cind_{\CP}^{LG})^R \CF$ is in perverse degrees $\geq 0$. Now the desired isomorphism follows from the classical fact that $\Psi$ restricts to an equivalence $\Dfg(\frac{L_{\CP}}{\Ad_\th L_{\CP}})^{\geq 0}\to D(\frac{L_{\CP}}{\Ad_\th L_{\CP}})^{\geq 0}$.

The objects $\cind_{\CP}^{LG}\CK$ generate $\CC_{\ifg}$, so \eqref{eq: comparison of hom under psi} implies that
$\CF\to \Psi^R\Psi \CF$ is an isomorphism for $\CF\in\CC_{\ifg}^{\geq 0}$.
It also shows that $\Psi \CF\in\CC^{\geq 0}$, since the objects
$\Psi(\cind_{\CP}^{LG}\CK)$ generate the connective part under colimits and extensions.
Conversely, if $\CF\in\CC^{\geq 0}$, then $\Psi^R \CF\in\CC_{\ifg}^{\geq 0}$
by adjunction and Definition~\ref{def: t-str on tame character sheaves}.
Applying \eqref{eq: comparison of hom under psi} to $\Psi^R(\CF)$ shows that the counit $\Psi \Psi^R(\CF)\to \CF$ induces
an isomorphism on maps from every $\Psi(\cind_{\CP}^{LG}\CK)$. Therefore, the counit of the adjunction is an isomorphism as well.

Finally by the definition of the $t$-structure, $\Psi$ is right $t$-exact. We have also shown that it is left $t$-exact, and therefore is $t$-exact.
\end{proof}

\begin{remark}
 We note that however $\Psi$ does not restrict to an equivalence on the connective parts.   
\end{remark}

\subsection{Block decomposition and classification of simple objects}
\subsubsection{Block decomposition}
Another application of Proposition \ref{lem: geometric lemma} is a block decomposition of $\RC\RS_{\ifg}^{\mathrm{tame}}(LG_{\{1\}},\th)$, similar to the block decomposition of the category of character sheaves on a reductive group.

We show that the idempotent-complete stable subcategory coming from parahoric induction only depends on the Levi quotient of the parahoric subgroup, and does not depend on the parahoric subgroup itself.

\begin{proposition}\label{prop:cind-P}
    Let $L^+\CP, L^+\CP'$ be $\th$-stable parahoric subgroups of $LG$ and let $(\CP, \CK) \approx_\th(\CP', \CK')$ be equivalent parahoric cuspidal pairs. Then $\cind^{LG}_{\CP} \CK$ and $\cind^{LG}_{\CP'} \CK'$ are isomorphic.
\end{proposition}

\begin{proof}
    By Proposition \ref{prop:eqLG} and Lemma \ref{lem:invariance_of_character_sheaf_change_parahoric}, it suffices to consider the case where $\CP=\CP_I$ and $\CP'=\CP_{I'}$ are standard parahorics, associated by $\dot{w}$ for some $w\in {}_{I'}\Gamma_I^\th$.

    By Proposition \ref{prop:LSalgo-th}, it suffices to consider the following two cases: 

    \begin{enumerate}
        \item $I'=\t(I)$ for some $\t \in \breve \Omega^\th$, and $\CK'=(\overline{c}_{\dot \tau})_* \CK$ for a lift $\dot \tau$ of $\tau$. In this case, $\CP'=\t \CP \t^{-1}$ and the statement follows from Lemma \ref{lem:invariance_of_character_sheaf_change_parahoric}. 

        \item $I \overset{w}{\sim}_{\th} I'$ and $\CK'=(\overline{c}_{\dot w})_* \CK$. Let $J$ be the $\th$-stable spherical set in the definition of this
elementary conjugator, so that $w=w_{0,J}w_{0,I}$ and $I,I'\subset J$. Then $L_{J}$ is a connected reductive group with the automorphism $\th$. Let $P^J_I$ (resp.~$P^{J}_{I'}$) be the image of $L^+\CP$ (resp.~$L^+\CP'$) in $L_{\CP_J}$. Then $P^J_I$ and $P^J_{I'}$ are $\th$-stable parabolic subgroups of $L_{J}$. By Lemma \ref{lem:indep-P}, $\Ind^{L_{J}}_{P^J_I} \CK$ and $\Ind^{L_{J}}_{P^J_{I'}} \CK'$ are canonically isomorphic. The statement then follows from Lemma \ref{lem:trans-of-cind}. \qedhere
    \end{enumerate}
\end{proof}

\begin{definition}\label{defn:parahoric-part-of-depth-zero-on-unit-stratum}
    Let $(\CP, \CK)$ be a parahoric cuspidal pair. We denote by $$\RC\RS_{\fg}^{\mathrm{tame}}(LG_{\{1\}},\th)_{(\CP, \CK)} := \langle\cind_{\CP}^{LG}\CK\rangle^{\rm ic}$$ the subcategory of $\Dfg(\frac{LG_{\{1\}}}{\Ad_{\th}LG})$.
    We let $\RC\RS^{\mathrm{tame}}_{\ifg}(LG_{\{1\}},\th)_{(\CP, \CK)}$ be its ind-completion.
\end{definition}

By Proposition \ref{prop:cind-P}, $\RC\RS^{\mathrm{tame}}_{\ifg}(LG_{\{1\}},\th)_{(\CP, \CK)}$ depends only on the equivalence class of $(\CP, \CK)$.

\begin{theorem}\label{thm:block}
We have the block decomposition
\[
\RC\RS_{\ifg}^{\mathrm{tame}}(LG_{\{1\}},\th)= \bigoplus_{(\CP, \CK)/\approx_\th} \RC\RS_{\ifg}^{\mathrm{tame}}(LG_{\{1\}},\th)_{(\CP, \CK)}.
\]
\end{theorem}

\begin{proof}
By Theorem \ref{thm:finite-CS-cuspidal-data-decomposition} and Lemma \ref{lem:trans-of-cind}, the category $\RC\RS_{\ifg}^{\mathrm{tame}}(LG_{\{1\}},\th)$  is generated by $\RC\RS_{\ifg}^{\mathrm{tame}}(LG_{\{1\}},\th)_{(\CP, \CK)}$, where $(\CP, \CK)$ runs over all equivalence classes of parahoric cuspidal pairs.

It remains to show orthogonality. Suppose $(\CP,\CK)$ and $(\CP',\CK')$ are not associated. We must show that $\Hom(\cind_{\CP}^{LG}\CK, \cind_{\CP'}^{LG}\CK')$ vanishes. By Proposition \ref{lem: geometric lemma}, this Hom-space is computed via a filtration whose associated graded pieces are of the form $\Ind_{P_J^I}^{L_I}\circ(\overline c_{\dot w})_*^{\ifg} \circ\bigl(\Ind_{P_{J'}^{I'}}^{L_{I'}}\bigr)^R$.

Since $\CK$ and $\CK'$ are cuspidal character sheaves, their parabolic restrictions to any proper Levi subgroup vanish. Therefore, an associated graded piece can be non-zero only if $w\in {}_{I'}\Gamma_I^\th$. 

In this case, we need to check that the term $\Hom\bigl(\CK,(\overline c_{\dot w})_*\CK'\bigr)$ vanishes. These simple cuspidal sheaves are nonisomorphic, since an isomorphism would associate the two pairs by Definition~\ref{def:parahoric-cuspidal}. They belong to different cuspidal blocks of $L_{I}$, so this derived Hom vanishes by Theorem~\ref{thm:finite-CS-cuspidal-data-decomposition}.
\end{proof}

For each $(\CP,\CK)$, we let
\[
H_{(\CP,\CK)}=\End(\cind_{\CP}^{LG}\CK)^{\mathrm{op}},
\]
which is a coconnective $E_1$-algebra. By Proposition \ref{prop:cind-P}, $H_{(\CP,\CK)}$ is independent of the choice of $\CP$. We thus obtain the following equivalence
\[
\RC\RS^{\mathrm{tame}}_{\ifg}(LG_{\{1\}},\th)\cong \bigoplus_{(\CP,\CK)/\approx_\th} H_{(\CP,\CK)}\mbox{-}\Mod.
\]

\begin{remark}
Let us point out one difference between block decompositions in the finite case and in the affine case. Namely, in the finite case, each parabolically induced character sheaf from a cuspidal character sheaf is a finite direct sum of simple perverse sheaves on $\frac{H}{\Ad H}$. In other words, the abelian category of character sheaves is semisimple.
In the affine case, although $\cind_{\CP}^{LG}\CK$ is still in the heart of a suitable $t$-structure by Corollary \ref{cor: compact induction is t-exact}, it is no longer the finite direct sum of simple objects when regarded as an object in the corresponding abelian category. We will analyze this abelian category more closely in a subsequent work.
\end{remark}

\subsubsection{Classification of simple objects}\label{subsec:parahoric-block-simples}
We classify simple objects in the abelian category 
\[
\RC\RS^{\mathrm{tame}}_{\ifg}(LG_{\{1\}},\th)^{\heartsuit}=\RC\RS^{\mathrm{tame}}(LG_{\{1\}},\th)^{\heartsuit}
\]
of the $t$-structure given in Definition \ref{def: t-str on tame character sheaves}. Under the block decomposition Theorem \ref{thm:block}, this $t$-structure restricts to a $t$-structure of each block and therefore it suffices to classify simple objects in each block $\RC\RS_{\ifg}^{\mathrm{tame}}(LG_{\{1\}},\th)_{(\CP, \CK)}^{\heartsuit}$.  Thus we fix $(\CP,\CK)$ in this subsection. We may assume that $\CP=\CP_I$ is standard for a $\th$-stable spherical subset $I\subset \breve \BS$. For simplicity, we denote $\RC\RS_{\ifg}^{\mathrm{tame}}(LG_{\{1\}},\th)_{(\CP, \CK)}$ by $\CB$.

We also write $H=H_{(\CP,\CK)}=(\End\cind_{\CP}^{LG}\CK)^{\mathrm{op}}$, and let $H_{cl}=H^0H$ for simplicity.
Since $H$ is coconnective, we have a natural $E_1$-algebra map $H_{cl}\to H$, through which $H_{cl}$ acts on $\cind_{\CP}^{LG}\CK$. On the other hand, let $A=(\End \CK)^{\mathrm{op}}$. The induction induces a natural $E_1$-algebra homomorphism $A\to H$. Then the multiplication induces left and right $H_{cl}$-module maps
\begin{equation}\label{eq: H as Hcl module}
H_{cl}\otimes_EA\to H,\quad A\otimes_EH_{cl}\to H.
\end{equation}

For simplicity, we write $W_I=W_\CP$ and $L_I=L_{\CP_I}$ as before. Recall the group $\Gamma_I^\th$ from \eqref{eq: automorphism of I}. By Lemma \ref{lemma: groupoid action on adjoint quotient} there is an action of $\Gamma_I^\th$ on $\frac{L_I}{\Ad_{\th}L_I}$ given by $w\mapsto \overline{c}_{\dot{w}}$. For simplicity, we write $w_*=(\overline c_{\dot w})_*$ for the $*$-pushforward of (constructible) $\ell$-adic sheaves. Let
\[
 \Gamma_{\CK}=\{w\in\Gamma_I^\th\mid w_*\CK\simeq\CK\},\quad \mathscr L_w=H^0\Hom(w_*\CK,\CK)\quad(w\in\Gamma_{\CK}).
\]
Since $\CK$ is irreducible perverse, $ \mathscr L_w$ is an $E$-line. Then the usual linearization of a projective representation gives a central extension $\widetilde{\Gamma}_{\CK}$ of $\Gamma_{\CK}$ by $E^\times$, where
\[
\widetilde{\Gamma}_{\CK}=\{(w, \lambda)\mid w\in  \Gamma_{\CK}, \lambda\in \mathscr L_w^\times\},
\]
and $\CK$ acquires a canonical $\widetilde{\Gamma}_{\CK}$-equivariant structure.  Let $\alpha_{\CK}\in H^2(\Gamma_{\CK},E^\times)$ denote the cohomology class defined by this central extension and let $E^{\alpha_{\CK}}[\Gamma_{\CK}]$ denote the corresponding twisted group algebra. Explicitly, $E^{\alpha_{\CK}}[\Gamma_{\CK}]$ is the quotient of $E[\widetilde\Gamma_{\CK}]$ by identifying $a\in E^\times\subset \widetilde\Gamma_{\CK}$ with $a$. In particular, simple $E^{\alpha_{\CK}}[\Gamma_{\CK}]$-modules are identified with irreducible representations of $\widetilde\Gamma_{\CK}$ on which $a\in E^\times\subset \widetilde\Gamma_{\CK}$ acts by multiplication by $a$.

\begin{theorem}\label{thm:parahoric-block-cohomology-simples}
\begin{enumerate}
\item\label{thm:parahoric-block-cohomology-simples-1} There is a natural isomorphism of algebras
\[
H_{cl}\cong E^{\alpha_{\CK}}[\Gamma_{\CK}].
\]
For every $i$, $H^iH$ is free as a right and as a left $H_{cl}$-module. More precisely both maps in \eqref{eq: H as Hcl module} are isomorphisms.

\item\label{thm:parahoric-block-cohomology-simples-2} There is a well-defined $t$-exact functor
\[
F: H_{cl}\mbox{-}\Mod\to \CB,\quad V\mapsto \cind_{\CP}^{LG}\CK\otimes_{H_{cl}}V,
\]
where $H_{cl}\mbox{-}\Mod$ is equipped with the standard $t$-structure, and $\CB$ is equipped with the $t$-structure defined in Definition \ref{def: t-str on tame character sheaves}.
It induces a bijection between isomorphism classes of (ordinary) simple $H_{cl}$-modules and isomorphism classes of simple objects in $\CB^{\heartsuit}$.
\end{enumerate}
\end{theorem}

\begin{corollary}
The simple objects in $\CB^{\heartsuit}$ up to isomorphism are in bijection with the isomorphism classes of irreducible representations of $\widetilde\Gamma_{\CK}$ on which $E^\times$ acts by homotheties.
\end{corollary}

\begin{remark}
We will show that the induced functor $F:H_{cl}\mbox{-}\Mod^{\heartsuit}\to \CB^{\heartsuit}$ between abelian categories is fully faithful. However, it is in general not an equivalence. 
\end{remark}

\begin{remark}
By the standard theory of projective representations, the class $\alpha_{\CK}$ vanishes if and only if $E^{\alpha_\CK}[\Gamma_{\CK}]$ admits a one-dimensional module. 
Then $E^{\alpha_\CK}[\Gamma_{\CK}]=E[\Gamma_{\CK}]$ so simple objects in the block are parametrized by ordinary irreducible representations of $\Gamma_{\CK}$. This is the case in some important examples, although not the case in general. 
\end{remark}

\begin{example}\label{rem:parahoric-unipotent-cocycle}
In the finite unipotent generalized Springer setting, Lusztig constructed a distinguished one-dimensional module of (the finite dimensional analogue of) $H_{cl}$. Thus in this case, the cohomology class $\alpha_\CK$ vanishes, see \cite[II, Lemma~11.8 and Proposition~11.9]{Lus-disconnected-CS}.

In the affine setting, let $G$ be a split, simple adjoint group over $F=k((\varpi))$,  $\th=\Ad_{\dot{\omega}}$ for a length-zero element $\omega\in \breve W$, and let $\CK$ be a unipotent cuspidal character sheaf on $\frac{L_I}{\Ad_{\th} L_I}$. Then Lusztig's construction also implies that $\alpha_\CK=0$. In addition, in this case
\[
\Gamma_{\CK}=\Gamma_I^\theta=W_{\mathrm{aff}}^{\mathrm{rel}}\rtimes\Omega_I, \quad \Omega_I=\{\tau\in\breve\Omega\mid \tau(I)=I\}.
\]
Here $W_{\mathrm{aff}}^{\mathrm{rel}}$ is an irreducible affine Weyl group when the complement of $I$ has at least two $\omega$-orbits. Its simple reflections are indexed by those orbits. If there is only one orbit, the reflection subgroup is trivial. See \cite[\S1.4(a), \S\S3.1--3.5]{lusztigUnipotentAlmostCharacters2015}.
\end{example}

\begin{example}\label{rem:parahoric-toral-cocycle}
Suppose $L_I$ is a torus and $\th=\id$. Then $\alpha_{\CK}=0$ for every cuspidal $\CK$. Indeed, in this case $\CK$ is, up to the perverse shift, a rank-one Kummer character local
system. Each $w\in\Gamma_{\CK}$ acts on the torus by a group automorphism. On the fiber at $1$ there is a canonical
identification $(w_*\CK)_1=\CK_1$. Thus
\[
  \mathscr L_w \xrightarrow{\sim} \Hom((w_*\CK)_1,\CK_1) = \End(\CK_1) \cong E
\]
is canonically trivialized, compatible with multiplication. We refer to \cite[\S3.8, Lemma~3.43]{dhillonEndoscopyMetaplecticAffine2025} for more discussions of $\Gamma_{\CK}$ in this case.
\end{example}

Although $\alpha_\CK$ may not be trivial in general, we have the following general result on simple $E^{\alpha_\CK}[\Gamma_{\CK}]$-modules.

\begin{proposition}\label{lem:finite-dimensional-simple-twisted-modules}
Every simple $E^{\alpha_{\CK}}[\Gamma_{\CK}]$-module is
finite-dimensional over $E$.
\end{proposition}

\begin{proof}
Let $\CE$ be the irreducible local system on the isolated stratum
$\Sigma$ defining $\CK$, and let $r=\operatorname{rk}(\CE)$.
By \cite[I, \S5.2]{Lus-disconnected-CS}, $\CE$ is equivariant
for a transitive action of a connected algebraic group on $\Sigma$.
It therefore corresponds to a representation of the finite component
group of the stabilizer of a point in $\Sigma$. In particular, we may fix a trivialization
of $(\det\CE)^{\otimes m}$ for some $m\geq 1$.

Now for each $w\in\Gamma_{\CK}$, choose an isomorphism
$\CK\xrightarrow{\sim}w_*\CK$. Since $E$ is algebraically closed,
we may rescale it so that the induced isomorphism on
$(\det\CE)^{\otimes m}$ preserves the chosen trivialization. Thus $\alpha_{\CK}$ is represented
by a cocycle with values in $\mu_N(E)$ where $N=rm$. Let $\Gamma'$ be the
corresponding central extension of $\Gamma_{\CK}$ by $\mu_N(E)$.

By \eqref{eq: extW to Wfin}, $\Gamma_{\CK}\subset\breve W$ contains a finitely generated abelian subgroup $\Lambda$ of finite index. By replacing $\Lambda$ by $N\Lambda$ we may assume that $\Lambda$ lifts to a finitely
generate abelian subgroup of $\Gamma'$ of finite index.

Now it is a standard fact that every irreducible representation of a group with a finite index finitely generated abelian subgroup is finite dimensional.
\end{proof}

The rest of this subsection is devoted to the proof of Theorem \ref{thm:parahoric-block-cohomology-simples}. We first prove Part \eqref{thm:parahoric-block-cohomology-simples-2} assuming Part \eqref{thm:parahoric-block-cohomology-simples-1}.

\subsubsection{Proof of Part \eqref{thm:parahoric-block-cohomology-simples-2}}
We notice that for an ordinary $H_{cl}$-module $V$, by taking a resolution by free modules, we see that $\cind_{\CP}^{LG}\CK\otimes_{H_{cl}}V\in \CB^{\leq 0}$. On the other hand
\[
\tau^{\leq 0}\Hom(\cind_{\CP}^{LG}\CK[1], \cind_{\CP}^{LG}\CK\otimes_{H_{cl}}V) \cong \tau^{\leq -1} (H\otimes_{H_{cl}}V)=0,
\]
where the last equality follows since $H\in \Mod_E^{\geq 0}$ and each degree is a flat $H_{cl}$-module. It follows that $\cind_{\CP}^{LG}\CK\otimes_{H_{cl}}V\in \CB^{\heartsuit}$. Thus the functor $F$ is $t$-exact, and therefore restricts to an exact additive functor between abelian categories, still denoted by
\[
F: H_{cl}\mbox{-}\Mod^{\heartsuit}\to \CB^{\heartsuit}, \quad V\mapsto \cind_{\CP}^{LG}\CK\otimes_{H_{cl}}V.
\]
As a functor between abelian categories, it admits a right adjoint
\[
G: \CB^{\heartsuit}\to H_{cl}\mbox{-}\Mod^{\heartsuit},\quad \CF\mapsto H^0\Hom(\cind_{\CP}^{LG}\CK,\CF),
\]
and the above argument already shows that
\[
G(F(V))\cong \tau^{\leq 0}\Hom(\cind_{\CP}^{LG}\CK, \cind_{\CP}^{LG}\CK\otimes_{H_{cl}}V)\cong \tau^{\leq 0}(H\otimes_{H_{cl}}V)\cong V.
\]
On the other hand, note that if $\CF\in \CB^{\heartsuit}$ and $G(\CF)=0$, then $\Hom(\cind_{\CP}^{LG}\CK, \CF)\in \Mod_E^{\geq 1}$. Since $\cind_{\CP}^{LG}\CK$ generates $\CB^{\leq 0}$ under colimits, we see that $\CF\in \CB^{\geq 1}$ and thus $\CF=0$. I.e. $\ker G=0$.  Now Part \eqref{thm:parahoric-block-cohomology-simples-2} of the theorem follows from the following standard lemma.

\begin{lemma}
Let $F: \CA^{\heartsuit}\to \CB^{\heartsuit}$ be an exact additive functor between abelian categories and suppose $F$ admits a right adjoint $G$ such that $GF\cong \id$ and $\ker G=0$. Then $F$ induces a bijection between isomorphism classes of simple objects in $\CA^{\heartsuit}$ and isomorphism classes of simple objects in $\CB^{\heartsuit}$.
\end{lemma}
\begin{proof}
We include a proof for completeness. First $GF\cong \id$ implies that $F$ is fully faithful.

Let $Y\in \CB^{\heartsuit}$, and let $\varepsilon_Y: FG(Y)\to Y$ be the counit of the adjunction. Then $G(\varepsilon_Y)$ is an isomorphism since $GF\cong id$.
Being a right adjoint, $G$ is left exact. Therefore, $G(\ker\varepsilon_Y)=\ker G(\varepsilon_Y)=0$. As $\ker G=0$, we see that $\varepsilon_Y$ is a monomorphism.

Now suppose $0\neq Y\in\CB^\heartsuit$ is simple. Then $FG(Y)\ne0$, and $\varepsilon_Y:FG(Y)\to Y$ is non-zero subobject, and therefore is an isomorphism. Moreover, $G(Y)$ is simple, since exactness and faithfulness of $F$ would carry any nonzero proper subobject of $G(Y)$ to a nonzero proper subobject of $FG(Y)\cong Y$.

Conversely, let $X\in\CA^\heartsuit$ be simple and let $i:Y\hookrightarrow F(X)$ be a nonzero subobject. Then $G(i):G(Y)\hookrightarrow GF(X)\cong X$ is a nonzero monomorphism, hence an isomorphism. Applying $F$ again gives an isomorphism $FG(Y)\to F(X)$ which on the other hand factors as $FG(Y)\hookrightarrow Y\hookrightarrow F(X)$. Thus $Y=F(X)$, showing that $F(X)$ is simple. The lemma follows immediately.
\end{proof}

\subsubsection{Proof of Part \eqref{thm:parahoric-block-cohomology-simples-1}}

To prove Part \eqref{thm:parahoric-block-cohomology-simples-1}, we need a key lemma. Recall the action of the groupoid $\Gamma^{\th}$ on $\sqcup_I \frac{L_I}{\Ad_{\th} L_I}$ from Lemma \ref{lemma: groupoid action on adjoint quotient}.

\begin{lemma}\label{lem:parahoric-elementary-comparison}
    Let $I_1,I_2$ be $\th$-stable spherical subsets of $\breve\BS$ and let $\CF$ be a cuspidal character sheaf on $\frac{L_{I_1}}{\Ad_{\th} L_{I_1}}$. For $w\in {}_{I_2}\Gamma_{I_1}^\th$, there is a canonical isomorphism
    \[
    T_w: \cind_{\CP_{I_1}}^{LG}\CF\xrightarrow{\sim}\cind_{\CP_{I_2}}^{LG}(w_*\CF).
    \]
    If $w=1$, then $T_1=\id$. If $v\in{}_{I_3}\Gamma_{I_2}^{\th}$ then under the canonical isomorphism $(vw)_*\cong v_*w_*$ we have
\[
 T_{vw}= T_v \circ T_w.
\]
\end{lemma}
\begin{proof}
First, if $w=\tau$ is of length zero, such $T_\tau$ is given by the inverse of the isomorphism in Lemma \ref{lem:invariance_of_character_sheaf_change_parahoric}.

Next, suppose $I_1, I_2$ are contained in a $\th$-stable spherical subset $K$ of $\breve\BS$ and $w\in W_K$. Let $P_1=P^K_{I_1}\subset L_K$ and $P_2=P^K_{I_2}\subset L_K$ be the parabolics given by $I_1,I_2$. We apply the
comparison isomorphism \eqref{eq: Hecke operator Th} in Lemma~\ref{lem:indep-P} to the pairs $(P_1,\CF)$ and $(P_2, w_*\CF)$, and $h=\dot{w}$, giving
\[
T_w: \Ind_{P_1}^{L_K}\CF\xrightarrow{\sim} \Ind_{P_2}^{L_K}(w_*\CF). 
\]
Using transitivities of parahoric/parabolic inductions, we obtain the desired isomorphism
\[
T_w: \cind_{\CP_{I_1}}^{LG}\CF\xrightarrow{\sim}\cind_{\CP_{I_2}}^{LG}(w_*\CF).
\]

If all $I_1,I_2,I_3$ are subsets of $K$ and both $w,v$ are in $W_K$, then since all the comparisons in Lemma~\ref{lem:indep-P} are induced from the identity map of the local system $\CE$ on the cover $\widetilde{Y}_{L,\Sigma}$, we have $T_vT_w= T_{vw}$ on $L_K$, where we use the canonical identification $w_*v_*\CF\cong(wv)_*\CF$. See also  \cite[I, Proposition~5.7; II, \S7.10(a)]{Lus-disconnected-CS}. Therefore, after further parahoric induction we obtain $T_{vw}= T_w \circ T_v$ in this case.

Now for general $I_1$, $I_2$ and $w\in{}_{I_2}\Gamma_{I_1}^{\th}$, we may write it as $w=w_1\cdots w_n\tau$, a product of elementary conjugators and a length-zero element as in Proposition~\ref{prop:LSalgo-th} (without length additivity requirement). Then each $T_{w_i}$ and $T_\tau$ is defined and then we define $T_w=T_{w_1}\cdots T_{w_n}T_\tau $. By Corollary \ref{cor:relations-elementary-conjugators}, any two such factorizations are related by a sequence of generalized braid moves and deletions of adjacent inverse elementary conjugators, and since each such move happens in a $\th$-stable spherical subset $K$, we see that $T_w$ as defined is independent of the choice of the product expression. The property $T_{vw}=T_vT_w$ then follows by definition.
\end{proof}

\begin{lemma}\label{lem:parahoric-block-leading-term}
The morphism $T_w$ belongs to $w^{-1}$-step filtration of 
\[
\Hom(\cind_{\CP_{I_1}}^{LG}\CF,\cind_{\CP_{I_2}}^{LG}(w_*\CF))
\]
as constructed in Proposition \ref{lem: geometric lemma}.
In addition, it has nonzero image in the degree-zero cohomology of the $w$-th graded piece.
\end{lemma}
\begin{proof}
First, suppose that $w$ is an elementary conjugator. Let $K$ be the $\th$-stable spherical subset defining $w$, so that $w=w_{0,K}w_{0,I_1}$ and $I_2=wI_1w^{-1}$. Put $P_i=P_{I_i}^K$, and $Q=\dot wP_1\dot w^{-1}$. The comparison $T_w$
is induced from $L_K$. Since $W_{I_1}w^{-1}W_{I_2}$ contains $w_{0,K}$, the open stratum in $L_K/P_1\times L_K/P_2$ has relative position $w^{-1}$. Thus $T_w$ belongs to the filtration step indexed by $w^{-1}$.

It remains to show that its image in the corresponding graded piece is nonzero. The parabolics $Q$ and $P_2$ have the common Levi subgroup $L=L_{I_2}$. Let $(L,\Sigma,\CE)$ be the cuspidal datum of $w_*\CF$, and let $X_Q$ and $X_{P_2}$ be as in the proof of Theorem~\ref{thm:finite-CS-cuspidal-data-decomposition}.
On the atlas $D$, the map from $X_{P_2}\times_D X_Q$ to the finite Steinberg correspondence for $(P_1,P_2)$ is
\[
  (g,xP_2,yQ)\mapsto(g,y\dot wP_1,xP_2).
\]
Write $Y=Y_{L,\Sigma}$ and $\widetilde Y=\widetilde Y_{L,\Sigma}$. By \cite[I, Lemma~5.5]{Lus-disconnected-CS}, the restriction of $X_{P_2}\times_D X_Q$ to $Y$ is canonically isomorphic to $\widetilde Y\times_Y\widetilde Y$.
By the construction in Lemma~\ref{lem:indep-P}, the comparison isomorphism over $Y$ is given by $\id_{\widetilde\CE}$ on the diagonal. A diagonal point $(g,xL)$ maps to $(g,x\dot wP_1,xP_2)$, which
has relative position $w^{-1}$. Thus the restriction of the finite comparison to the $w^{-1}$-stratum is nonzero in degree zero. By the transitivity of induction, this proves the lemma for such $w$.

Now for general $w$, choose a length-additive factorization of $w$ as in Proposition~\ref{prop:LSalgo-th}. The lemma follows from the construction of $T_w$ and Lemma \ref{lem:mackey-composition}
\end{proof}

Now, come back to $(\CP_I,\CK)$. For $(w,\lambda)\in \widetilde\Gamma_\CK$, we can define $T_w(\lambda)\in H_{cl}$ as the composition
\[
\cind_{\CP_I}^{LG}(\CK)\xrightarrow{T_w}\cind_{\CP_I}^{LG}(w_*\CK) \xrightarrow{\cind_{\CP_I}^{LG}(\lambda)} \cind_{\CP_I}^{LG}(\CK).
\]
By naturality and Lemma~\ref{lem:parahoric-elementary-comparison},
multiplication in the opposite endomorphism algebra gives
\[
 T_v(\mu)T_w(\lambda)=T_{vw}\bigl(\mu\circ v_*(\lambda)\bigr).
\]
This defines an (ordinary) algebra homomorphism $T: E[\widetilde\Gamma_{\CK}]\to H_{cl}$, 
which factors through
\begin{equation}\label{eq: from grp alg to Hecke}
T: E^{\alpha_{\CK}}[\Gamma_{\CK}]\to H_{cl}.
\end{equation}

\begin{proof}[Proof of Part \eqref{thm:parahoric-block-cohomology-simples-1}]
By the cuspidality of $\CK$, the $w$-indexed associated graded term of the filtration of $H=\Hom(\cind_{\CP}^{LG}\CK,\cind_{\CP}^{LG}\CK)$ in Proposition \ref{lem: geometric lemma} is non-zero only if $w\in (N_{\breve W}(W_I)/W_I)^\th\cong \Gamma_I^\th$. For such $w$, the graded piece is $\Hom(\CK,w_*\CK)$, which by Theorem~\ref{thm:finite-CS-cuspidal-data-decomposition} is non-zero if and only if $w_*\CK\simeq \CK$.
Thus the surviving pieces are indexed by $\Gamma_{\CK}$ and
\[
 H^i\mathrm{gr}_w H =H^i\Hom(\CK,w_*\CK),\quad w\in\Gamma_{\CK}
\]
as vector spaces. For $i=0$ this is $\mathscr L_w$. Together with Lemma \ref{lem:parahoric-block-leading-term}, we see that \eqref{eq: from grp alg to Hecke} is an isomorphism.

Fix $0\ne\phi_w\in\mathscr L_w$. The two actions of $A$ on $\Hom(\cind_{\CP}^{LG}\CK,\cind_{\CP}^{LG}\CK)$, by pre- and post-compositions, preserve the filtration in Proposition \ref{lem: geometric lemma}, and
on $\mathrm{gr}_w$ these actions are pre-composition on $\CK$ and post-composition on $w_*\CK$. Lemma \ref{lem:parahoric-block-leading-term} identifies the symbol of $T_w(\phi_w)$ with a nonzero multiple of
$\phi_w$. Since $\phi_w$ is an isomorphism, multiplication by the
classes $a\in H^iA$ gives an isomorphism
$H^iA\cong \Hom^i(\CK,w_*\CK)$, on either side. This proves Part \eqref{thm:parahoric-block-cohomology-simples-1}.
\end{proof}

\subsection{Tame character sheaves on an arbitrary Newton stratum}
\label{subsec:CS-on-arbitrary-Newton-stratum}
Next we give the local construction of tame character sheaves on an arbitrary Newton stratum.

Given $\CO \in B(G,\th)$. Recall that the map \eqref{eq: conj class of G to conj class of M-2} determines $(M_J, [\underline{x}, \mathcal{O}_{M,\underline{x}}])$, where $M_J$ is a standard Levi subgroup and $[\underline{x},\CO_{M,\underline{x}}]$ is an equivalence class
of pairs with $\underline{x}\in\breve W$ such that
$(J,\underline{x},\emptyset,\{1\})$ is a standard quadruple. Choose a representative $(\underline{x},\CO_{M,\underline{x}})$, where $\CO_{M,\underline{x}}$ is the $\th_{\underline{x}}$-Newton stratum of the identity in $M_J$. Let $M= M_J$ and fix a lifting $\underline{\dot x}\in LG$.
By the definition of a standard quadruple,
$\th_{\underline{\dot x}}=\Ad_{\underline{\dot x}}\circ\th$
preserves $LM$ and $\iw_M$. Then \eqref{eq:isom-to-Levi-with-cover} from Theorem \ref{thm: NH decomposition} gives an equivalence of categories:
\begin{equation} \label{eq:M-to-G}
    (\eta_{M,\underline{\dot x}})_*: D\left(\frac{LM_{\mathcal{O}_{M,\underline{x}}}}{\Ad_{\theta_{\underline{\dot x}}}LM}\right)\xrightarrow{\;\cong\;} D\left(\frac{LG_{\mathcal{O}}}{\Ad_{\theta}LG}\right).
\end{equation}

Let $\tau:=\left.\th_{\underline{\dot x}}\right|_{LM}:LM \ra LM$. We write $\ov{\tau}:\iw_M/\iw^u_M \simeq \CS_k$ for the action induced by $\tau$ and $\ov{\th}:\iw/\iw^u \simeq \CS_k$ for the action induced by $\th$. Then
\[
    \ov{\tau} = w_{\underline{x}}\circ \ov{\th},
\]
where $w_{\underline{x}}$ is the finite component of $\underline{x}$ in $\breve W_0$. Then if $\ov{\th}$ has finite order, so does $\ov{\tau}$. Thus, we can apply the constructions of Sections \ref{sec:parahoric-ind} and \ref{subsec:defn-CS-unit-stratum} to $LM_{\CO_{M,\underline{x}}},\theta_{\underline{\dot x}}$.

We define $\RC\RS_{\fg}^{\mathrm{tame}}\left(LG_{\CO},\th\right)$ as the image of $\RC\RS^{\mathrm{tame}}_{\fg}\left(LM_{\CO_{M,\underline{x}}},\theta_{\underline{\dot x}}\right)$ under the functor \eqref{eq:M-to-G}. Note that this makes sense thanks to Lemma \ref{lem: fully faithfulness from CSfg to all sheaves}. (Due to Remark \ref{rem: Comparison Dfg for Newton}, we cannot work with $D_{\ifg}$ directly.)

We check that this is well-defined.
First, for two different lifts $m_1, m_2$ of $\underline{x}$, let $t = m_1 m_2^{-1}$, then the diagram \eqref{eq:independence-of-lift-diagram} induces an equivalence:
\[
    (\cdot t)_*: D\left(\frac{LM_{\CO_{M,\underline{x}}}}{\Ad_{\th_{m_1}}LM}\right) \isoarrow D\left(\frac{LM_{\CO_{M,\underline{x}}}}{\Ad_{\th_{m_2}}LM}\right),
\]
which sends $\RC\RS_{\fg}^{\mathrm{tame}}\left(LM_{\CO_{M,\underline{x}}},\theta_{m_1}\right)$ to $\RC\RS_{\fg}^{\mathrm{tame}}\left(LM_{\CO_{M,\underline{x}}},\theta_{m_2}\right)$. Indeed, any $\th_{m_1}$-stable standard parahoric $\CP$ is also $\th_{m_2}$-stable and the following diagram commutes:
\[
    \begin{tikzcd}
        \frac{L_{\CP}}{\Ad_{\theta_{m_1}}L_{\CP}} \arrow[d, "\cdot t","\cong"'] 
        & \frac{L^+\CP}{\Ad_{\theta_{m_1}}L^+\CP} \arrow[l, "q_{\CP}"'] \arrow[r, "r_{\CP}"] \arrow[d, "\cdot t","\cong"'] 
        & \frac{LM_{\CO_{M,\underline{x}}}}{\Ad_{\theta_{m_1}}LM} \arrow[d, "\cdot t","\cong"'] \\
        \frac{L_{\CP}}{\Ad_{\theta_{m_2}}L_{\CP}} 
        & \frac{L^+\CP}{\Ad_{\theta_{m_2}}L^+\CP} \arrow[l, "q_{\CP}"] \arrow[r, "r_{\CP}"'] 
        & \frac{LM_{\CO_{M,\underline{x}}}}{\Ad_{\theta_{m_2}}LM}
    \end{tikzcd}.
\]

Next, for two different representatives $\underline{x},\underline{x}'$, there is $v\in\breve W_J$ such that
$\underline{x}'=v\underline{x}\th(v)^{-1}$.
Choose a lift $\dot v\in LM$.
By independence of the lift, we may take $m_2=\dot v m_1\th(\dot v)^{-1}$
as the lift of $\underline{x}'$. Then $\th_{m_2}=\Ad_{\dot v}\circ\th_{m_1}\circ\Ad_{\dot v}^{-1}$. The diagram \eqref{eq:independence-of-representative-diagram} induces an equivalence of categories:
\[
    (\Ad_{\dot v})_*: D\left(\frac{LM_{\CO_{M,\underline{x}}}}{\Ad_{\th_{m_1}}LM}\right) \isoarrow D\left(\frac{LM_{\CO_{M,\underline{x}'}}}{\Ad_{\th_{m_2}}LM}\right),
\]
which sends $\RC\RS_{\fg}^{\mathrm{tame}}\left(LM_{\CO_{M,\underline{x}}},\theta_{m_1}\right)$ to $\RC\RS_{\fg}^{\mathrm{tame}}\left(LM_{\CO_{M,\underline{x}'}},\theta_{m_2}\right)$. Indeed, the $\th_{m_1}$-stable parahoric $\CP$ is sent to $\CP':= \dot v \CP \dot v^{-1}$ which is $\th_{m_2}$-stable. Hence, we obtain the following commutative diagram:
\[
    \begin{tikzcd}
    \frac{L_{\CP}}{\Ad_{\theta_{m_1}}L_{\CP}} \arrow[d, "\Ad_{\dot{v}}", "\cong"'] 
    & \frac{L^+\CP}{\Ad_{\theta_{m_1}}L^+\CP} \arrow[l, "q_{\CP}"'] \arrow[r, "r_{\CP}"] \arrow[d, "\Ad_{\dot{v}}", "\cong"'] 
    & \frac{LM_{\CO_{M,\underline{x}}}}{\Ad_{\theta_{m_1}}LM} \arrow[d, "\Ad_{\dot{v}}", "\cong"'] \\
    \frac{L_{\CP'}}{\Ad_{\theta_{m_2}}L_{\CP'}} 
    & \frac{L^+\CP'}{\Ad_{\theta_{m_2}}L^+\CP'} \arrow[l, "q_{\CP'}"] \arrow[r, "r_{\CP'}"'] 
    & \frac{LM_{\CO_{M,\underline{x}'}}}{\Ad_{\theta_{m_2}}LM}
    \end{tikzcd}.
\]
Finally, \eqref{eq:independence-of-lift-diagram} and \eqref{eq:independence-of-representative-diagram} imply that the equivalences 
\[
    (\cdot t)_*: \RC\RS_{\fg}^{\mathrm{tame}}\left(LM_{\CO_{M,\underline{x}}},\theta_{m_1}\right) \isoarrow \RC\RS_{\fg}^{\mathrm{tame}}\left(LM_{\CO_{M,\underline{x}}},\theta_{m_2}\right)
\]
and
\[
    (\Ad_{\dot v})_*: \RC\RS_{\fg}^{\mathrm{tame}}\left(LM_{\CO_{M,\underline{x}}},\theta_{m_1}\right) \isoarrow \RC\RS_{\fg}^{\mathrm{tame}}\left(LM_{\CO_{M,\underline{x}'}},\theta_{m_2}\right)
\]
are compatible with \eqref{eq:M-to-G}. Thus, $\RC\RS_{\fg}^{\mathrm{tame}}\left(LG_{\CO},\th\right)$ is independent of the choice of $\underline{x}$ and its lift $\underline{\dot x}$. 

We can in addition define $\RC\RS_{\ifg}^{\mathrm{tame}}\left(LG_{\CO},\th\right)$ as the ind-completion of $\RC\RS_{\fg}^{\mathrm{tame}}\left(LG_{\CO},\th\right)$ and $\RC\RS^{\mathrm{tame}}\left(LG_{\CO},\th\right)\subset D\left(\frac{LG_{\mathcal{O}}}{\Ad_{\theta}LG}\right)$ as the presentable stable category generated by $\RC\RS_{\fg}^{\mathrm{tame}}\left(LG_{\CO},\th\right)$.

\begin{corollary}
    \label{cor:local-CS-horocycle-generators}
    With $(M,\underline{x},\underline{\dot x})$ as above, let
    \[
        \imath^M_{\CO_{M,\underline{x}}}: \frac{LM_{\CO_{M,\underline{x}}}}{\Ad_{\th_{\underline{\dot x}}} LM} \hra \frac{LM}{\Ad_{\th_{\underline{\dot x}}} LM}
    \]
    be the closed embedding of the unit stratum. The category $\RC\RS^{\rm tame}_{\fg}(LG_{\CO},\th)$ is generated under finite colimits and retracts by
    \[
        (\eta_{M,\underline{\dot x}})_*(\imath^M_{\CO_{M,\underline{x}}})^!CH_{M,\th_{\underline{\dot x}}}(\nabla_{v,\psi}),
    \]
    where $L^+\CP$ ranges over standard $\th_{\underline{\dot x}}$-stable parahoric subgroups of $LM$, $v \in W_{\CP}$, and $\psi \in \Loc(\CS_k)[n]$, with $n$ ranging over the allowed levels. The same objects generate $\RC\RS^{\rm tame}(LG_{\CO},\th)$ under arbitrary colimits.

    Moreover, we obtain the same generation statement if we restrict to $v$ of minimal length in its $\th_{\underline{x}}$-conjugacy class in $W_{\CP}$ and $\psi$ satisfying $v\th_{\underline{\dot x}}(\psi) = \psi$.
\end{corollary}

\begin{proof}
    Apply Corollary \ref{cor:unit-CS-horocycle-generators} to $(M,\th_{\underline{\dot x}})$ and transport the generators via \eqref{eq:M-to-G}.
    
    For the refinement, Lemma~\ref{lem:cind-horocycle-comparison} identifies the generators before transfer by $(\eta_{M,\underline{\dot x}})_*$ with parahoric inductions of finite character-sheaves on $\RC\RS_{\fg}(L_{\CP},\th_{\underline{\dot x}})$. Under $W_{\CP} \simeq W_{L_{\CP}}$, the automorphism induced by $\th_{\underline{\dot x}}$ is $\left.\th_{\underline{x}}\right|_{W_{\CP}}$. By a finite version of Remark~\ref{rem:character-condition-non-zero}, these vanish unless $v\th_{\underline{\dot x}}(\psi) = \psi$. Twisted minimal length reduction in $W_{\CP}$ and the finite analogue of Lemma \ref{lem:equivariant-sheaf-computation} give the asserted family. Taking the localizing closure gives the result for $\RC\RS^{\rm tame}(LG_{\CO},\th)$.
\end{proof}

\section{Local-global compatibility of tame character sheaves}\label{sec: local-global compatibility}

In the previous two sections, we introduced a construction of tame
character sheaves on loop groups: the global construction via affine
horocycle transforms and categorical traces, and a construction of character sheaves on Newton strata, the local construction via parahoric induction and the Hodge--Newton
decomposition. In this section, we relate these two constructions. This is an affine analogue of Lusztig's identification of character sheaves with admissible complexes for reductive groups over algebraically closed fields.

\subsection{Main result}
We have defined and studied the category $\RC\RS^{\mathrm{tame}}(LG,\th)\subset D\left(\frac{LG}{\Ad_{\th}LG}\right)$ and for each $\CO\in B(G,\th)$, the category $\RC\RS^{\mathrm{tame}}(LG_{\CO},\th)\subset D\left(\frac{LG_{\CO}}{\Ad_{\th}LG}\right)$. We also have
$\RC\RS_{\fg}^{\mathrm{tame}}(LG,\th)$ and for each $\CO$, the category $\RC\RS_{\fg}^{\mathrm{tame}}(LG_\CO,\th)$.

Recall that for each $\CO\in B(G,\th)$, we have a finitely presented locally closed embedding $\imath_{\CO}: \frac{LG_{\CO}}{\Ad_{\th}LG}\to \frac{LG}{\Ad_{\th}LG}$. See Section \ref{subsec:conventions} \ref{item:generated-subcategories} for the notation used below.

We retain the assumptions on \eqref{eq: theta automorphism} from Section \ref{sec:parahoric-ind}: its induced action on $\iw/\iw^u$ has finite order.

Now we state the last main result of this paper. 

\begin{theorem}\label{thm:defn-of-CO-characters}
\begin{enumerate}
\item The full presentable stable subcategories of $D\bigl(\frac{LG}{\Ad_{\th}LG}\bigr)$ are equivalent
\[
\begin{aligned}
\RC\RS^{\mathrm{tame}}(LG,\th) & \cong \Tr({}_{\mon}\CH_{\mon},\Theta) \\
& = \left\langle(\imath_{\CO})_!\RC\RS^{\mathrm{tame}}(LG_{\CO}, \th)\ \middle|\ \CO\in B(G,\th) \right\rangle_{\mathrm{loc}},\\
& = \left\langle(\imath_{\CO})_*\RC\RS^{\mathrm{tame}}(LG_{\CO}, \th) \ \middle|\ \CO\in B(G,\th) \right\rangle_{\mathrm{loc}},\\
& = \{\CF\in D\bigl(\frac{LG}{\Ad_{\th}LG}\bigr)\mid (\imath_{\CO})^!\CF\in  \RC\RS^{\mathrm{tame}}(LG_{\CO},\th) \text{ for every }\CO\}.
\end{aligned}
\]

\item \label{item:main-thm-small-cats-version} The full stable idempotent-complete subcategories of $D\bigl(\frac{LG}{\Ad_{\th}LG}\bigr)$ are equivalent
\[
\begin{aligned}
\RC\RS_{\fg}^{\mathrm{tame}}(LG,\th) 
&\cong \Tr({}_{\rm eq}\CH_{\ifg,\mathrm{eq}},\Theta)^{\omega} \\
& = \left\langle(\imath_{\CO})_!\RC\RS_{\fg}^{\mathrm{tame}}(LG_{\CO},\th)\ \middle|\ \CO\in B(G,\th)\right\rangle^{\mathrm{ic}}\\
& = \left\langle(\imath_{\CO})_*\RC\RS_{\fg}^{\mathrm{tame}}(LG_{\CO},\th) \ \middle|\ \CO\in B(G,\th)\right\rangle^{\mathrm{ic}},\\
& = \left\{\CF\in D\bigl(\frac{LG}{\Ad_{\th}LG}\bigr)\ \middle|\
\begin{array}{l}
(\imath_{\CO})^!\CF
\in\RC\RS_{\fg}^{\mathrm{tame}}(LG_{\CO},\th)
\text{ for every }\CO,\\
(\imath_{\CO})^!\CF=0
\text{ for all but finitely many }\CO
\end{array}
\right\}.
\end{aligned}
\]
\end{enumerate}
\end{theorem}

\subsection{Stratification of \texorpdfstring{$\RC\RS_{\fg}^{\rm tame}(LG,\th)$}{CS-fg(LG,th)} and \texorpdfstring{$\RC\RS^{\rm tame}(LG,\th)$}{CS(LG,th)}}
\label{subsec:stratification-of-categorical-trace}

For each $\CO \in B(G,\th)$, let 
\[
\RC\RS^{\rm tame}(LG,\th)_{\ov\CO} 
\subset D\bigl(\frac{LG_{\ov\CO}}{\Ad_{\th}LG}\bigr)
\]
be the full presentable stable subcategory generated under colimits by the objects $(\imath_{\ov{\CO}})^!(\CF)$ for $\CF \in \RC\RS^{\rm tame}(LG,\th)$.
Similarly, let
\[
\RC\RS_{\fg}^{\rm tame}(LG,\th)_{\ov\CO} \subset \Dfg\bigl(\frac{LG_{\ov\CO}}{\Ad_{\th}LG}\bigr)    
\]
be the full stable idempotent-complete subcategory generated under finite colimits and retracts by the objects $(\imath_{\ov{\CO}})^{\ifg,!}(\CF)$ for $\CF \in \RC\RS^{\rm tame}_{\fg}(LG,\th)$.

Since $\imath_{\ov\CO}$ 
is a finitely presented closed embedding, $(\imath_{\ov{\CO}})^{\ifg,!}$ preserves finitely generated objects by Theorem \ref{thm:ind-finitely-sheaves-sifted-placid-stacks}(3).

Our goal in this subsection is to give more explicit descriptions of these categories.

Recall the $\chi$-equivariant standard and costandard objects introduced in \eqref{eq: chi-equiv (co)standard}. The following result is standard, and can be proved in a similar way as the monodromic version established in \cite[Proposition 4.47 and the proof of Corollary 4.49]{Zhu-tame}.

\begin{lemma}
    \label{lem:convolution-equivariant}
    Let $w,v \in \breve W$ and $\chi,\phi \in \Loc(\CS_k)$ be two Kummer local systems annihilated by $n$. Then we have:
    \begin{enumerate}
        \item Assume that $\ell(w) + \ell(v) = \ell(wv)$, then
        \begin{equation}
            \label{eq:eq-Hecke-ww'-relation}
            \nabla_{w,\chi}\star^{[n]} \nabla_{v,\phi} = \nabla_{wv,\chi}
        \end{equation}
        if $\phi = w^{-1} \chi$
        and it vanishes otherwise.
        \item Similarly, for any $w \in \breve W$, we have
        \begin{equation}
            \label{eq:Hecke-costd-std-relation}
            \nabla_{w,\chi} \star^{[n]} \Delta_{w^{-1},\phi} \simeq \Delta_{w,\chi} \star^{[n]} \nabla_{w^{-1},\phi} \simeq \nabla_{e,\chi},
        \end{equation}
        if $\phi = w^{-1} \chi$ and it vanishes otherwise.
        \item Let $s$ be a simple reflection and $\alpha^{\vee}_s:\Gm \ra \CS_k$ be the vector part of its affine simple coroot.
            \begin{itemize}\item If $(\alpha^{\vee}_s)^*(\Ch_{\chi})$ is nontrivial, then
                \begin{equation}
                    \label{eq:not-fixed-s-convolution}
\nabla_{s,\chi}\star^{[n]}\nabla_{s,s\chi} \simeq \nabla_{e,\chi}
                \end{equation}
                \item If $(\alpha^{\vee}_s)^*(\Ch_{\chi})$ is trivial, then there is a fiber sequence
                \begin{equation}
                    \label{eq:fixed-s-convolution}
                    \nabla_{e,\chi} \ra \nabla_{s,\chi}\star^{[n]}\nabla_{s,\chi} \ra \CK^*_{s,\chi},\end{equation}
                where $\CK^*_{s,\chi}$ is an extension of $\nabla_{s,\chi}$ by $\nabla_{s,\chi}[1]$.
            \end{itemize}
    \end{enumerate}
    There is a similar statement for $\Delta_{w,\chi}$, with the same \eqref{eq:eq-Hecke-ww'-relation} and \eqref{eq:not-fixed-s-convolution}; however \eqref{eq:fixed-s-convolution} becomes:
    \begin{equation}
        \CK^!_{s,\chi} \ra \Delta_{s,\chi}\star^{[n]}\Delta_{s,\chi} \ra \Delta_{e,\chi},
    \end{equation}
    where $\CK^!_{s,\chi}$ is an extension of $\Delta_{s,\chi}[-1]$ by $\Delta_{s,\chi}$.
\end{lemma}

Recall the objects introduced in \eqref{eq: sheaf Fwchi}. We write $\Ch_{\th(\chi)}:=\th_*(\Ch_{\chi})$, for the action induced by $\th$ on the local systems on $\CS_k$.

The following lemma can be regarded as a sheaf theoretic version of the Deligne--Lusztig reduction method.

\begin{lemma}
    \label{lem:equivariant-sheaf-computation}
    Let $\chi\in \Loc(\CS_k)$ be a Kummer local system annihilated by $n$. Let $w \in \breve W$, $s \in \breve \BS$, and set $w'=s w \th(s)$. Assume that $w'\th(\chi)=\chi$.
    \begin{enumerate}
            \item Assume that $\ell(w') = \ell(w) + 2$. 
            \begin{itemize}
                \item If $(\alpha^{\vee}_s)^{*}(\Ch_{\chi})$ is non-trivial, then 
                \begin{equation}
                    \label{eq:non-fixed-s-character-sheaf}
                    \CF^*_{w',\chi} \simeq \CF^*_{w,s\chi}.
                \end{equation}
                \item If $(\alpha^{\vee}_s)^{*}(\Ch_{\chi})$ is trivial, then
                \begin{equation}
                    \label{eq:fixed-s-character-sheaf}
                    \CF^*_{w',\chi} \in \langle\CF^*_{w,\chi},\CF^*_{sw,\chi}\rangle^{\rm ic}
                \end{equation}
            \end{itemize}
            \item If $\ell(w') = \ell(w)$, then 
            \begin{equation}
                \label{eq:th-conjugation-character-sheaf}
                \CF^*_{w,s\chi} \simeq \CF^*_{w',\chi}.
            \end{equation}
    \end{enumerate}
    For $\CF^!_{w,\chi}$, we have the same equations as above.\end{lemma}

\begin{proof}
    We prove the ind-finitely generated version, the other version is obtained by applying the functor \eqref{eq:Psi-on-ind-placid}.

    For brevity we write $CH$ for $CH^{\ifg,[n]}$ and $\star$ for $\star^{[n]}$. 
    
    For (1), notice that
    \begin{align*}
        \CF^*_{w',\chi} & \cong CH(\nabla_{s,\chi} \star \nabla_{w,s\chi} \star \nabla_{\th(s),\th(s\chi)}) \\
        & \cong CH(\nabla_{w,s\chi} \star \nabla_{\th(s),\th(s\chi)} \star \nabla_{\th(s),\th(\chi)}),
    \end{align*}
    where the first isomorphism follows from \eqref{eq:eq-Hecke-ww'-relation} and the second isomorphism follows from the cyclic property of the trace and $\Theta(\nabla_{w,\chi}) = \nabla_{\th(w),\th(\chi)}$.

    We have $(\alpha^{\vee}_s)^*(\Ch_{s\chi}) \cong \mathrm{inv}^{*}\circ (\alpha^{\vee}_{s})^*(\Ch_{\chi})$, where $\mathrm{inv}:\Gm \ra \Gm$ is the inverse map. Hence $(\alpha^{\vee}_s)^*(\Ch_{s\chi})$ is non-trivial (resp.~trivial) if and only if $(\alpha^{\vee}_{s})^*(\Ch_{\chi})$ is non-trivial (resp.~trivial).

    In the non-trivial case, applying \eqref{eq:not-fixed-s-convolution} and the monoidal functor $\Theta$, we obtain:
    \[
        \nabla_{\th(s),\th(s\chi)} \star \nabla_{\th(s),\th(\chi)} \cong \nabla_{e,\th(s\chi)}.
    \]
    Thus, $\CF^*_{w',\chi} \cong CH(\nabla_{w,s\chi} \star \nabla_{e,\th(s\chi)}) \cong CH(\nabla_{w,s\chi})$ by \eqref{eq:eq-Hecke-ww'-relation}, since $\th(s\chi) = w^{-1}(s\chi)$.

    In the trivial case, apply $CH(\nabla_{w,s\chi} \star \Theta(-))$ to \eqref{eq:fixed-s-convolution} to obtain the fiber sequence:
    \[
        \CF^*_{w,\chi} \ra \CF^*_{w',\chi} \ra CH(\nabla_{w,s\chi} \star \Theta(\CK^*_{s,\chi})).
    \]
    In this case $s\chi = \chi$. Since $\CK^*_{s,\chi}$ is an extension of $\nabla_{s,\chi}$ and $\nabla_{s,\chi}[1]$, the last term belongs to $\langle\CF^*_{sw,\chi}\rangle^{\rm ic}$, by \eqref{eq:eq-Hecke-ww'-relation} and cyclicity of trace. The fiber sequence then gives \eqref{eq:fixed-s-character-sheaf}. This proves (1).

    In case (2), if $\ell(sw) = \ell(w)-1$, the assertion follows directly from \eqref{eq:eq-Hecke-ww'-relation} and trace cyclic property. So we can assume that $\ell(sw) = \ell(w) + 1$. Then \eqref{eq:eq-Hecke-ww'-relation} gives $$\nabla_{sw,\chi} \cong \nabla_{w',\chi}\star\nabla_{\th(s),{w'}^{-1}\chi}.$$ Apply convolution with $\Delta_{s,s\chi}$ and $CH$ to obtain: 
    \begin{align*}
        \CF^*_{w,s\chi}
        & \cong CH(\Delta_{s,s\chi} \star \nabla_{sw,\chi})
        \cong CH(\Delta_{s,s\chi} \star \nabla_{w',\chi}\star\nabla_{\th(s),(w')^{-1}\chi}) \\
        & \cong CH(\nabla_{s,\chi} \star \Delta_{s,s\chi} \star \nabla_{w',\chi}) \\ & 
        \cong CH(\nabla_{e,\chi} \star \nabla_{w',\chi}) \\
        & \cong \CF^*_{w',\chi}.
    \end{align*}
    The statements for $\CF^!_{w,\chi}$ follow by applying the same reasoning to $\Delta_{w,\chi}$ with the corresponding equations.
    \qedhere
    
\end{proof}

By Theorem \ref{ux} and Lemma \ref{lem: CS generated by (co)standard}, the previous Lemma gives:

\begin{corollary}
    \label{cor:CS-minimal-length-generators}
    Either of the families $\{\CF^!_{w,\chi}\}$ and $\{\CF^*_{w,\chi}\}$, where $w\in\breve W$ is of minimal length in its $\th$-conjugacy class and $\chi\in\Loc(\CS_k)$ satisfies $w\th(\chi)=\chi$, generates $\RC\RS^{\rm tame}_{\fg}(LG,\th)$ under finite colimits and retracts (resp.\ $\RC\RS^{\rm tame}(LG,\th)$ under arbitrary colimits).
\end{corollary}

\begin{proposition}
    \label{prop:concrete-description-of-closed-stratum-in-trace-equivariant-Hecke}
    Let $X_{\overline{\CO}} = \{w \in \breve W \mid LG_w \subset LG_{\overline{\CO}}\}$, and let $X_{\overline{\CO}, \min}$ be its subset of elements of minimal length in their $\th$-conjugacy classes. In the following we consider families, with $w\in X_{\overline{\CO}, \min}$ and $\chi \in \Loc(\CS_k)$ satisfying $w\th(\chi) = \chi$.
    Then we have the generation results:
\begin{enumerate}
    \item For each $\epsilon \in \{!,*\}$,
    $\RC\RS_{\fg}^{\rm tame}(LG,\th)_{\ov\CO} = \langle(\imath_{\ov{\CO}})^{\ifg,!}(\CF^{\epsilon}_{w,\chi})\rangle^{\rm ic} \subset D_{\fg}\bigl(\frac{LG_{\ov{\CO}}}{\Ad_{\th}LG}\bigr)$.
    \item For each $\epsilon_1,\epsilon_2 \in \{!,*\}$,
    $\RC\RS^{\rm tame}(LG,\th)_{\ov\CO} = \langle(\imath_{\ov{\CO}})^{\epsilon_1}(\CF^{\epsilon_2}_{w,\chi})\rangle_{\rm loc} \subset D\bigl(\frac{LG_{\ov{\CO}}}{\Ad_{\th}LG}\bigr)$.
    \item[(3)] The comparison functor
    $\Psi:\RC\RS_{\fg}^{\rm tame}(LG,\th)_{\ov\CO}
     \longrightarrow D\bigl(\frac{LG_{\ov\CO}}{\Ad_\th LG}\bigr)$
    is fully faithful, with essential image
    $\langle(\imath_{\ov{\CO}})^{\epsilon_1}(\CF^{\epsilon_2}_{w,\chi})\rangle^{\rm ic} \subset D\bigl(\frac{LG_{\ov{\CO}}}{\Ad_{\th}LG}\bigr)$
    for each $\epsilon_1,\epsilon_2 \in \{!,*\}$.
\end{enumerate}
\end{proposition}

\begin{proof}
    For (1), by definition and Corollary \ref{cor:CS-minimal-length-generators}, the objects $(\imath_{\ov{\CO}})^{\ifg,!}(\CF^{*}_{w,\chi})$ with $w$ of minimal length generate $\RC\RS_{\fg}^{\rm tame}(LG,\th)_{\ov\CO}$ under finite colimits and retracts. For such $w$, let $\CO'$ be the class of $w$ with $LG_{w} \subset LG_{\CO'}$. Lemma \ref{lem: support of Fwchi} and base change give vanishing if $\CO' \not\preccurlyeq \CO$. Otherwise $\CF^{*}_{w,\chi}$ is in the image of $(\imath_{\ov{\CO}})^{\ifg}_*$. Thus, we have $\RC\RS^{\rm tame}_{\fg}(LG,\th)_{\ov{\CO}} = \langle(\imath_{\ov{\CO}})^{\ifg,!}(\CF^{*}_{w,\chi})\mid w \in X_{\ov{\CO},\min}\rangle^{\rm ic}$.

    It remains to replace the costandard objects by standards. For each $w \in X_{\ov\CO}$, we have $LG_{\le w} \subseteq LG_{\ov{\CO}}$. At level $n$, recollement on $D_{\fg}(\iw^{[n]}\backslash LG_{\le w}/\iw^{[n]})$ shows that it is generated by standards $\Delta_{v,\chi}$ with $v \le w$ and also by costandards $\nabla_{v,\chi}$ with $v \le w$. Applying $CH^{\ifg,[n]}$, and letting $w$ and $n$ vary, gives the same thick subcategory generated by both families indexed by $X_{\ov{\CO}}$. The reduction to minimal length stays inside of $X_{\ov\CO}$. Indeed, equal-length cyclic shifts preserve the containments in Sections \ref{sec:step-1} and \ref{sec:ind} and the two shorter indices in a length-reduction step are below the original one in the Bruhat order. Thus Theorem \ref{thm:ux} and Lemma \ref{lem:equivariant-sheaf-computation} reduce either family to $X_{\ov\CO,\min}$. We can omit the objects with $w\th(\chi) \neq \chi$, by Remark \ref{rem:character-condition-non-zero}. Thus for $\epsilon \in \{!,*\}$ we obtain
    \begin{equation}
    \label{eq:standard-or-costandard-restriction-and-inclusion}
    (\imath_{\ov{\CO}})^{\ifg}_*(\imath_{\ov{\CO}})^{\ifg,!}(\CF^{\epsilon}_{w,\chi}) \simeq \CF^{\epsilon}_{w,\chi}.
    \end{equation}
    Applying $(\imath_{\ov{\CO}})^{\ifg,!}$ to their common thick closure gives (1).

    For (2), compatibility with $\Psi$ gives the equality \eqref{eq:standard-or-costandard-restriction-and-inclusion} in $D\bigl(\frac{LG}{\Ad_{\th}LG}\bigr)$. On the image of $(\imath_{\ov{\CO}})_*$, both pullbacks $(\imath_{\ov{\CO}})^!$ and $(\imath_{\ov{\CO}})^*$ are inverses. Hence it suffices to take $\epsilon_1=!$. By Corollary \ref{cor:CS-minimal-length-generators} and continuity, the objects $(\imath_{\ov{\CO}})^!(\CF^{\epsilon_2}_{w,\chi}) \simeq \Psi(\imath_{\ov{\CO}})^{\ifg,!}(\CF^{\epsilon_2}_{w,\chi})$ generate $\RC\RS^{\rm tame}(LG,\th)_{\ov\CO}$ under colimits. By (1) and exactness of $\Psi$, their localizing closure is generated by the ind-constructible $!$-restriction for either choice of $\epsilon_2$.

    For (3), the closed push-forwards in both sheaf theories are fully faithful and commute with $\Psi$. By (1) and \eqref{eq:standard-or-costandard-restriction-and-inclusion}, the Ind-fg pushforward lands in $\RC\RS^{\rm tame}_{\fg}(LG,\th)$. Thus, Proposition \ref{prop: fg char sheaves vs char sheaves}(1) gives full faithfulness of the comparison functor. By exactness and (1), its image is the thick closure of the $!$-restriction for either choice of $\epsilon_2$. The pullback argument in (2) gives the same image for $\epsilon_1 = *$.
\end{proof}

\subsection{Tame character sheaves on Newton strata}

\begin{definition}
    Let $\CO\in B(G,\th)$. We define
    \[
    \RC\RS^{\rm tame}_{\fg}(LG,\th)_{\CO}\subset D_{\fg}\left(\frac{LG_{\CO}}{\Ad_{\th}LG}\right),\qquad \text{resp.}\ \ \ \  \RC\RS^{\rm tame}(LG,\th)_{\CO}\subset D\left(\frac{LG_{\CO}}{\Ad_{\th}LG}\right)
    \]
    to be the full idempotently complete stable subcategory (resp.~presentable stable subcategory) generated by $(\jmath_{\CO})^{\ifg,!}(\RC\RS_{\fg}^{\rm tame}(LG,\th)_{\ov\CO})$ (resp.~$(\jmath_{\CO})^!(\RC\RS^{\rm tame}(LG,\th)_{\ov\CO})$), where we recall $\jmath_\CO: \frac{LG_{\CO}}{\Ad_{\th}LG} \to \frac{LG_{\ov{\CO}}}{\Ad_{\th}LG}$ is the open embedding.
\end{definition}

\begin{proposition}\label{prop:trace-co}
The same assertions as in Proposition \ref{prop:concrete-description-of-closed-stratum-in-trace-equivariant-Hecke} hold for the Newton stratum $LG_{\CO}$ itself, with $\imath_{\CO}$, $w\in \CO$ of minimal length and $LG_w \subset LG_{\CO}$.
\end{proposition}

\begin{proof}
    For (1) and (2), $(\jmath_{\CO})^{\ifg,!}$ and $(\jmath_{\CO})^{!}$ preserve the colimits in question, so we apply them to the generating families of Proposition \ref{prop:concrete-description-of-closed-stratum-in-trace-equivariant-Hecke}. If $LG_w \subset LG_{\CO'}$ with $\CO' \prec \CO$, by \eqref{eq:standard-or-costandard-restriction-and-inclusion} both objects are in the closed pushforward from $LG_{\ov{\CO'}}$ in the two sheaf theories. Since $LG_{\ov{\CO'}} \subset LG_{\partial \CO}$, their restrictions to $LG_{\CO}$ vanish. For the remaining indices, the factorization $\imath_{\CO} = \imath_{\ov{\CO}} \circ \jmath_{\CO}$ gives the stated $!$-restrictions from the corresponding closed generators. The two usual restrictions agree on these generators by \eqref{eq:standard-or-costandard-restriction-and-inclusion}.

    For (3), Lemma \ref{lem: support of Fwchi} realizes each global costandard with $LG_{w} \subset LG_{\CO}$ as an Ind-pushforward from the stratum. Factoring this pushforward through the closure of the stratum shows that its restriction to the stratum pushes forward to the restriction to the closure. Hence the comparison square restrict to 
    \[
    \begin{tikzcd}
        \RC\RS^{\rm tame}_{\fg}(LG,\th)_\CO \ar{r}{\Psi}
        \ar[hook]{d}[swap]{(\jmath_{\CO})^{\ifg}_*} & D\bigl(\frac{LG_\CO}{\Ad_\th LG}\bigr) \ar[hook]{d}{(\jmath_{\CO})_*} \\
        \RC\RS^{\rm tame}_{\fg}(LG,\th)_{\ov{\CO}} \ar{r}[swap]{\Psi} & D\bigl(\frac{LG_{\ov{\CO}}}{\Ad_\th LG}\bigr)
    \end{tikzcd}.
    \]
    Both vertical maps are fully faithful and so is the bottom one by Proposition \ref{prop:concrete-description-of-closed-stratum-in-trace-equivariant-Hecke}(3). Thus the top functor is fully faithful. By exactness and (1), its image is the thick closure of the $!$-restrictions for each $\epsilon_2$. The pullback agreement in (2) gives the same image for $\epsilon_1 = *$.
\end{proof}

We henceforth identify $\RC\RS_{\fg}^{\rm tame}(LG,\th)_\CO$ with its essential image under $\Psi$.

The main result of this subsection is the following.
\begin{proposition}
\label{prop:newton-tr}
    Let $\CO\in B(G,\th)$. We have equalities
    \begin{align*}
        \RC\RS^{\rm tame}_{\fg}(LG,\th)_{\CO} = \RC\RS^{\rm tame}_{\fg}(LG_{\CO},\th) \;\; \mbox{and} \;\;
        \RC\RS^{\rm tame}(LG,\th)_{\CO} = \RC\RS^{\rm tame}(LG_{\CO},\th)
    \end{align*}
    as full subcategories of $D\left(\frac{LG_{\CO}}{\Ad_\th LG}\right)$.
\end{proposition}

\begin{proof}
By Proposition \ref{prop:trace-co}, the category $\RC\RS^{\rm tame}_{\fg}(LG,\th)_{\CO}$ is generated under finite colimits and retracts by $(\imath_\CO)^{\ifg,!}(\CF^*_{w,\chi})$ for $w\in \breve W$ of minimal length in its $\th$-conjugacy class such that $LG_w\subset LG_\CO$, and $\chi\in\Loc(\CS_k)$ with $w\th(\chi)=\chi$. By Theorem \ref{thm:ux} and \eqref{eq:th-conjugation-character-sheaf}, we may further assume that the elements $w$ involved above are of the form $w=ux$, where $(x,K,C)$ is an admissible triple with $x\in\CO$, $u\in C_{\min}$, and $ux\th(\chi)=\chi$.

We first express these objects in terms of parahoric induction
using the Hodge--Newton diagram. We then show that the resulting
objects generate $\RC\RS^{\rm tame}_{\fg}(LG_{\CO},\th)$.

Recall that as in Section \ref{subsec:general-Newton-strata},
this admissible triple determines the associated standard quadruple $(J,\underline{x},\underline{K},\underline{C})$, where
\[
 \underline x=zx\th(z)^{-1},\;
 \underline C=zCz^{-1},\;
 \underline u=zuz^{-1}\in\underline C_{\min}, \; M'=Z_G(\tilde\nu_x), \; \text{and}\; M = M_J.
\]
Choose lifts $\dot x$, $\dot u$ and $\dot z$, and set $\underline{\dot x}=\dot z\dot x\th(\dot z)^{-1}, \underline{\dot u}=\dot z\dot u\dot z^{-1}, \dot w=\dot u\dot x$. By the discussion at the end of Section \ref{subsec:CS-on-arbitrary-Newton-stratum}, the category $\RC\RS^{\rm tame}_{\fg}(LG_{\CO},\th)$ is independent of the choice of $\underline{x}$ and $\underline{\dot x}$.

Choose $n$ annihilating $\chi$ and consider the commutative diagram:
\begin{equation}\label{eq: horocycle-hodge-newton}
\begin{tikzcd}[row sep=large, column sep=large]
 \iw_M^{[n]}\backslash LM_{\underline u}/\iw_M^{[n]}
   \ar[r,"\Ad_{\dot z}^{-1}","\cong"']
 &\iw_{M'}^{[n]}\backslash LM'_u/\iw_{M'}^{[n]}
   \ar[r,"h^{[n]}"]
 &\iw^{[n]}\backslash LG_w/\iw^{[n]}\\
 \frac{LM_{\underline u}}
      {\Ad_{\th_{\underline{\dot x}}}\iw_M^{[n]}}
   \ar[u,"\delta^{M,[n]}"]\ar[d,"p^M"']
   \ar[r,"\Ad_{\dot z}^{-1}","\cong"']
 &\frac{LM'_u}{\Ad_{\th_{\dot x}}\iw_{M'}^{[n]}}
   \ar[u,"\delta^{M',[n]}"]\ar[d,"p^{M'}"]
   \ar[r,"\cdot\dot x","\cong"']
 &\frac{LG_w}{\Ad_\th\iw^{[n]}}
   \ar[u,"\delta^{G,[n]}"']\ar[d,"p^G"]\\
 \left(\frac{LM_{\mathcal O_{M,\underline x}}}
      {\Ad_{\th_{\underline{\dot x}}}LM_{\mathrm{red}}}\right)_h
   \ar[r,"\Ad_{\dot z}^{-1}","\cong"']
 &\left(\frac{LM'_{\mathcal O_{M',x}}}
      {\Ad_{\th_{\dot x}}LM'_{\mathrm{red}}}\right)_h
   \ar[r,"\eta_{\dot x}","\cong"']
 &\left(\frac{LG_{\CO}}
      {\Ad_\th LG_{\mathrm{red}}}\right)_h .
\end{tikzcd}
\end{equation}

The bottom two rows come from Theorem \ref{thm: NH decomposition}. The map $h^{[n]}$ is induced by $m'\mapsto m'\dot x$ and $(a,b)\mapsto(a,\dot x^{-1}b\dot x)$ on the acting groups.
The composite of the bottom arrows is
$\eta_{M,\underline{\dot x}}$.

Set $\Ch_{\chi_M} = (\Ad_{\dot z})_*\Ch_{\chi}$ and choose $n$ annihilating $\chi$. Then $ux\th(\chi) = \chi$ is equivalent to $\underline{u}\th_{\underline{\dot x}}(\chi_M) = \chi_M$. For the chosen lift $\dot w$, write
\[
 \widetilde\nabla^G_{w,\chi}
 :=
 (\pr_{\dot w}^{[n]})^!(\Ch_\chi)[-\ell_G(w)]
 \in D\bigl(\iw^{[n]}\backslash LG_w/\iw^{[n]}\bigr),
\]
so that $\nabla^G_{w,\chi}=(i_w^G)_*\widetilde\nabla^G_{w,\chi}$ is the costandard object in $D\bigl(\iw^{[n]}\backslash LG/\iw^{[n]}\bigr)$. We use the analogous notation for $M$.

By base change for the Bruhat-cell inclusions and Lemma \ref{lem: support of Fwchi}, the right and left columns of \eqref{eq: horocycle-hodge-newton} compute:
\begin{align*}
 (\imath_{\CO})^{\ifg,!}
 CH_{G,\th}(\nabla^G_{ux,\chi})
 &\simeq
 (p^G)^{\ifg}_*(\delta^{G,[n]})^{\ifg,!} \widetilde \nabla^G_{ux,\chi},\\
 (\imath^M_{\CO_{M,\underline x}})^{\ifg,!}
 CH_{M,\th_{\underline{\dot x}}}
       (\nabla^M_{\underline u,\chi_M})
 &\simeq
 (p^M)^{\ifg}_*(\delta^{M,[n]})^{\ifg,!}\widetilde\nabla^M_{\underline u,\chi_M}.
\end{align*}

For the chosen lifts, pullback along the upper row of \eqref{eq: horocycle-hodge-newton} identifies the coefficient local systems. The normalizations in \eqref{eq: chi-equiv (co)standard} differ by the shift $\ell_M(\underline u)-\ell_G(ux)$. The isomorphisms in the middle and bottom rows thus give
\begin{equation}
    \label{eq:horocycle-hodge-newton-comparison}
    (\imath_\CO)^!CH_{G,\th}(\nabla^G_{ux,\chi}) \simeq (\eta_{M,\underline{\dot x}})_*
    (\imath^M_{\CO_{M,\underline x}})^!
    CH_{M,\th_{\underline{\dot x}}}(\nabla^M_{\underline u,\chi_M})
    [\ell_M(\underline u)-\ell_G(ux)].
\end{equation}

Since $\underline{u} \in W_{\underline{K}}$ and $\CP_{\underline{K}}$ is $\th_{\underline{\dot x}}$-stable, the right-hand side is, up to a shift, one of the generators of Corollary \ref{cor:local-CS-horocycle-generators}. Thus, we obtain $\RC\RS^{\rm tame}_{\fg}(LG,\th)_\CO
\subseteq\RC\RS^{\rm tame}_{\fg}(LG_\CO,\th)$.

For the reverse inclusion, Corollary \ref{cor:local-CS-horocycle-generators} shows that the category $\RC\RS^{\rm tame}_{\fg}(LG_{\CO},\th)$ is generated under finite colimits and retracts by
\[
 \mathcal A=(\eta_{M,\underline{\dot x}})_* (\imath^M_{\CO_{M,\underline{x}}})^!CH_{M,\th_{\underline{\dot x}}}(\nabla_{a,\psi}),
\]
where $K$ is a $\th_{\underline x}$-stable spherical subset of the affine simple roots of $LM$, $a\in W_K$, and $\psi \in \Loc(\CS_k)[n]$. By Lemma \ref{lem:cind-horocycle-comparison} and the finite analogue of Lemma \ref{lem:equivariant-sheaf-computation}, we may take $a$ to be minimal in its $\th_{\underline x}$-conjugacy class in $W_K$ and $a\th_{\underline{\dot x}}(\psi)=\psi$.

For such a generator $\mathcal A$, set $K_a=\bigcup_{n\in\mathbb Z}\th_{\underline x}^n(\operatorname{supp}_{\breve W_M}(a))$ and let $C_a$ be the $\th_{\underline x}$-conjugacy class of $a$ in $W_{K_a}$. Then $a \in (C_a)_{\rm min}$ and $C_a$ is elliptic. Thus $(J,\underline x,K_a,C_a)$ is a standard quadruple for $G$.

By \eqref{adm-to-std}, we may choose an admissible triple $(x_0,K_0,C_0)$ whose associated standard quadruple $(J,\underline x_1,K',C')$ is equivalent to $(J,\underline x,K_a,C_a)$. Let $z_0$ be the
finite Weyl-group element in that construction, so that 
\[
    \underline x_1=z_0x_0\th(z_0)^{-1}, \qquad K'=\Ad(z_0) K_0, \qquad C'=z_0C_0z_0^{-1}.
\]

By Remark \ref{rmk: standard quadruple} (2), we can choose $w\in (\breve W_J)_a$ and $\tau \in \breve\Omega_J$ such that $w\tau$ carries $(J,\underline x,K_a,C_a)$ to $(J,\underline x_1,K',C')$. In particular $\underline x_1=\tau\underline x\th(\tau)^{-1}$ and $\th_{\underline{x}_1}(w) = w$. Set $K_1=\tau K_a \tau\i$, $a_1=\tau a\tau^{-1}$, and $\psi_1 = \tau \psi$. Then $K'=w K_1 w\i$, and $a_1$ is of minimal length in its $\th_{\underline x_1}$-conjugacy class in $W_{K_1}$. Choose $\underline{\dot x}_1= \dot \tau \underline{\dot x} \th(\dot \tau)\i$. Conjugation by $\dot \tau$ identifies the corresponding horocycle objects and is compatible with the maps $\eta$ by Section \ref{subsec:CS-on-arbitrary-Newton-stratum}.

Let $v$ be the minimal length element in the double coset $W_{K'}wW_{K_1}$. Then $\th_{\underline{x}_1}(v)=v$ and $vK_1v^{-1}=K'$. Set $a'=va_1v^{-1}$ and $\psi' = v\psi_1$. Then $a'=va_1v^{-1} \in (C')_{\rm min}$,
$a'\th_{\underline{\dot x}_1}(\psi') = \psi'$, and
\[
    \ell_M(va_1)=\ell_M(v)+\ell_M(a_1)=\ell_M(a')+\ell_M(v).
\]
These length identities and Lemma \ref{lem:convolution-equivariant} give
\[
    \nabla_{v,\psi'}\star\nabla_{a_1,\psi_1} \simeq \nabla_{a',\psi'}\star (\th_{\underline{\dot x}_1})_{*}(\nabla_{v,\psi'}).
\]
Convolving the preceding identity on the left with
$\Delta_{v^{-1},\psi_1}$ and applying the character functor gives
\begin{align*}
    CH(\nabla_{a_1,\psi_1}) & \simeq CH(\Delta_{v^{-1},\psi_1} \star \nabla_{a',\psi'}\star (\th_{\underline{\dot x}_1})_{*}(\nabla_{v,\psi'})) \\
    & \simeq CH(\nabla_{a',\psi'}\star (\th_{\underline{\dot x}_1})_{*}(\nabla_{v,\psi'}) \star (\th_{\underline{\dot x}_1})_{*}(\Delta_{v^{-1},\psi_1})) \\
    & \simeq CH(\nabla_{a',\psi'}\star (\th_{\underline{\dot x}_1})_{*}(\nabla_{e,\psi'})) \\
    & \simeq CH(\nabla_{a',\psi'}),
\end{align*}
where by \eqref{eq:Hecke-costd-std-relation}, we have $\Delta_{v^{-1},\psi_1}\star\nabla_{v,\psi'}
 \simeq\nabla_{e,\psi_1}$ and $\nabla_{v,\psi'}\star\Delta_{v^{-1},\psi_1}
 \simeq\nabla_{e,\psi'}$. The last isomorphism follows from $a'\th_{\underline{\dot x}_1}(\psi')=\psi'$.

Set $u=z_0^{-1}a'z_0$ and $\Ch_{\chi_0}=(\Ad_{\dot z_0 \i})_*\Ch_{\psi'}$, and choose a compatible lift of $x_0$.  Conjugation by $z_0$ identifies the finite Coxeter systems $(W_{K_0},K_0)$ and $(W_{K'},K')$ and intertwines
$\th_{x_0}$ with $\th_{\underline x_1}$. Thus $u \in (C_0)_{\rm min}$
and $ux_0\th(\chi_0) = \chi_0$. Since $(x_0,K_0,C_0)$ is admissible, the observation following Definition \ref{def:adm triple} shows that $ux_0$ is of minimal length in its $\th$-conjugacy class in $\breve W$. Applying \eqref{eq:horocycle-hodge-newton-comparison} to this triple gives
\[
    \CA \simeq (\imath_{\CO})^!CH_{G,\th}(\nabla_{ux_0,\chi_0})[\ell_G(ux_0)-\ell_M(a')].
\]
As $x_0 \in \CO$, Proposition \ref{prop:trace-co} implies that $\CA \in \RC\RS^{\rm tame}_{\fg}(LG,\th)_\CO$. This finishes the proof of the reverse inclusion.

For the presentable categories, Proposition \ref{prop:trace-co} and Corollary \ref{cor:local-CS-horocycle-generators} give the same generators under arbitrary colimits. Hence, taking localizing closures inside of $\bigl(\frac{LG_{\CO}}{\Ad_\th LG}\bigr)$ gives
\[
    \RC\RS^{\rm tame}(LG,\th)_\CO = \langle\RC\RS^{\rm tame}_{\fg}(LG,\th)_\CO\rangle_{\loc} = \langle\RC\RS^{\rm tame}_{\fg}(LG_\CO,\th)\rangle_{\loc} =\RC\RS^{\rm tame}(LG_\CO,\th).
\]
\qedhere
\end{proof}

\subsection{Proof of Theorem \ref{thm:defn-of-CO-characters}}

We first prove that the recollement of the ambient sheaf categories restricts to tame character sheaves, in both the presentable and finitely generated settings. Write
\[
 k_{\partial\CO}:
 \frac{LG_{\partial\CO}}{\Ad_\th LG}
 \hookrightarrow
 \frac{LG_{\overline\CO}}{\Ad_\th LG}.
\]
Define the boundary categories by closed pushforward:
\begin{align*}
    \RC\RS^{\rm tame}(LG,\th)_{\partial\CO}
 :=\left\{
 \CF\in D\left(\frac{LG_{\partial\CO}}{\Ad_\th LG}\right)
 \ \middle|\
 (k_{\partial\CO})_*\CF\in
 \RC\RS^{\rm tame}(LG,\th)_{\overline\CO}
 \right\}, \\
 \RC\RS^{\rm tame}_{\fg}(LG,\th)_{\partial\CO}
 :=\left\{
 \CF\in D_{\fg}\left(\frac{LG_{\partial\CO}}{\Ad_\th LG}\right)
 \ \middle|\
 (k_{\partial\CO})^{\ifg}_*\CF\in
 \RC\RS^{\rm tame}_{\fg}(LG,\th)_{\overline\CO}
 \right\}.
\end{align*}

\begin{proposition}\label{prop:recollement-of-big-trace}
Let $\CO\in B(G,\th)$. The recollement diagram of Proposition \ref{prop:semi-orthogonal-LG} restricts to a recollement
    \[
    \begin{tikzcd}[column sep = large]
        \RC\RS^{\rm tame}(LG,\th)_{\CO}
        \arrow[bend left=40,hook]{r}[description,name=JL]{(\jmath_{\CO})_!}
        \arrow[bend right=40,hook]{r}[description,name=JR]{(\jmath_{\CO})_*}
        &
        \arrow{l}[description,name=Y]{(\jmath_{\CO})^!}
        \RC\RS^{\rm tame}(LG,\th)_{\overline{\CO}}
        \arrow[bend left=40]{r}[description,name=J]{(k_{\partial \CO})^*}
        \arrow[bend right=40]{r}[description,name=JRR]{(k_{\partial \CO})^!}
        &
        \arrow[hook']{l}[description,name=N]{(k_{\partial \CO})_*}
        \RC\RS^{\rm tame}(LG,\th)_{\partial \CO}
    \end{tikzcd}.
\]
The same diagram with $\RC\RS^{\rm tame}_{\fg}$ gives a recollement of stable idempotent-complete subcategories inside of $D\bigl(\frac{LG_{\ov{\CO}}}{\Ad_{\th}LG}\bigr)$. As in Remark \ref{rem:semi-orthogonal-decomposition-of-D-LG-mod-LG} the assignment
\[
\CO \in B(G,\th) \;\; \mapsto \;\;  \begin{tikzcd}[column sep = large]
        \RC\RS^{\rm tame}(LG,\th)_{\overline{\CO}}
        \arrow[hook]{r}[description,name=Y]{(\imath_{\overline{\CO}})_*}
        &
        \arrow[bend left=40]{l}[description,name=JL]{(\imath_{\overline{\CO}})^!}
        \arrow[bend right=40]{l}[description,name=JR]{(\imath_{\overline{\CO}})^*}
        \RC\RS^{\rm tame}(LG,\th)
    \end{tikzcd}
\]
gives a $B(G,\th)$-stratification of $\RC\RS^{\rm tame}(LG,\th)$.
\end{proposition}

\begin{proof}
    First the comparison functor $\Psi$ restricted to $\RC\RS^{\rm tame}_{\fg}(LG,\th)_{\partial \CO}$ is fully faithful. This follows from the same argument as in the proof of Proposition \ref{prop:trace-co}(3).

    We can now treat both versions inside $D\bigl(\frac{LG_{\ov{\CO}}}{\Ad_{\th}LG}\bigr)$. Write $\CC_{\ov{\CO}}, \CC_{\CO}$ and $\CC_{\partial\CO}$ for the three categories in either version. The functors $(\jmath_{\CO})^!$ and $(k_{\partial\CO})_*$ restrict by definition. For a minimal-length pair $(w,\chi)$ with $LG_w \subset LG_{\CO}$, put
    \[
        \CG^!_{w,\chi} := (\imath_{\CO})^*\CF^!_{w,\chi}, \qquad \CG^*_{w,\chi} := (\imath_{\CO})^*\CF^*_{w,\chi}.
    \]
    By Proposition \ref{prop:trace-co}, each of these families generates $\CC_{\CO}$, with finite colimits and retracts in the fg version and arbitrary colimits in the presentable version. Lemma \ref{lem: support of Fwchi} gives
    \[
        (\jmath_{\CO})_!\CG^!_{w,\chi} \simeq (\imath_{\overline{\CO}})^!\CF^!_{w,\chi}, \qquad (\jmath_{\CO})_*\CG^*_{w,\chi} \simeq (\imath_{\overline{\CO}})^!\CF^*_{w,\chi}.
    \]
    Both right-hand sides belong to $\CC_{\ov{\CO}}$, by Proposition \ref{prop:concrete-description-of-closed-stratum-in-trace-equivariant-Hecke}. Thus $(\jmath_{\CO})_!$ and $(\jmath_{\CO})_*$ restrict as well, since both are exact and continuous for the quasi-compact open immersion $\jmath_{\CO}$.

    For $\CF \in \CC_{\ov{\CO}}$, the two ambient localization triangles are:
    \begin{align*}
        (\jmath_{\CO})_! (\jmath_{\CO})^!\CF \ra \CF \ra (k_{\partial \CO})_* (k_{\partial \CO})^* \CF, \; \;\;
        (k_{\partial \CO})_* (k_{\partial \CO})^! \CF \ra \CF \ra (\jmath_{\CO})_* (\jmath_{\CO})^!\CF.
    \end{align*}
    Their open extensions lie in $\CC_{\ov{\CO}}$ and so do their boundary terms. By definition and the first paragraph we have that $(k_{\partial \CO})^* \CF$ and $(k_{\partial \CO})^! \CF$ both belong to $\CC_{\partial \CO}$. Thus, all six functors restrict. This finishes the proof.
\end{proof}

\begin{proof}[Proof of Theorem \ref{thm:defn-of-CO-characters}]
    By Proposition \ref{prop:newton-tr}, the categories on $Y_{\CO}=\frac{LG_{\CO}}{\Ad_{\th}LG}$ defined in Section \ref{subsec:CS-on-arbitrary-Newton-stratum} via Hodge--Newton reduction and parahoric induction agree with the categories $\RC\RS^{\rm tame}_{(\fg)}(LG,\th)_{\CO}$. By Proposition \ref{prop: fg char sheaves vs char sheaves}, we will use this identification inside of $D\bigl(\frac{LG_{\ov{\CO}}}{\Ad_{\th}LG}\bigr)$.

    First consider extension from a single stratum. Recall $\imath_{\CO} = \imath_{\ov{\CO}} \circ \jmath_{\CO}$ and Proposition \ref{prop:recollement-of-big-trace} shows that both $\jmath_{\CO}$ pushforwards land in $\RC\RS^{\rm tame}_{(\fg)}(LG,\th)_{\ov{\CO}}$ and closed pushforward takes these into $\RC\RS^{\rm tame}_{(\fg)}(LG,\th)$. Conversely, for each minimal pair $(w,\chi)$ with $LG_w \subset LG_{\CO}$, Lemma \ref{lem: support of Fwchi} gives
    \[
        \CF^!_{w,\chi} \simeq (\imath_{\CO})_!(\imath_{\CO})^*\CF^!_{w,\chi}, \qquad \CF^*_{w,\chi} \simeq (\imath_{\CO})_*(\imath_{\CO})^!\CF^*_{w,\chi}.
    \]
    Both coefficients on the right are local generators by Proposition \ref{prop:trace-co}. Corollary \ref{cor:CS-minimal-length-generators} now gives both generator statements, with arbitrary colimits in (1) and with finite colimits and retracts in (2).

    It remains to characterize the global categories by $!$-restriction. If $\CO' \neq \CO$ then $(\imath_{\CO'})^!(\imath_{\CO})_* = 0$. Indeed, outside $\frac{LG_{\ov{\CO}}}{\Ad_{\th}LG}$ this follows by base change and on its boundary by $(\imath_{\partial\CO})^!(\imath_{\CO})_* = 0$. On $\frac{LG_{\CO}}{\Ad_{\th}LG}$ the same composite is the identity. Thus the costandard family above has tame $!$-restrictions and each of its members has exactly one possible non-zero restriction. Exactness and continuity give the $!$-restriction condition for all objects of (1). Finite colimits and retracts preserve finiteness of the set of nonzero restrictions, giving the necessary conditions for (2).

    For the converse, let $\mathsf{S} \subset B(G,\th)$ be a finite downward-closed set. Induction on $|\mathsf{S}|$ and open-closed recollement give that for any $\CF \in D\bigl(\frac{LG}{\Ad_{\th}LG}\bigr)$, $(\imath_{\mathsf{S}})_* \imath_{\mathsf{S}}^!(\CF)$ is a finite iterated extension of objects $(\imath_{\CO})_*\imath^!_{\CO}\CF$ with $\CO \in \mathsf{S}$. This also shows that the functors $\imath^!_{\CO}$ are jointly conservative: if every $\imath^!_{\CO}\CF$ vanishes then by \eqref{eq:colimit-presentation-of-sheaves-on-LG-mod-LG} $\CF$ vanishes.

    Now assume that $\imath^!_{\CO}\CF \in \RC\RS^{\rm tame}(LG,\th)_{\CO}$ for every $\CO$. Then $\CF$ is a filtered colimit of objects in $\RC\RS^{\rm tame}(LG,\th)$ by the generation proved earlier. This proves (1). For (2), we have in addition that $\imath^!_{\CO}\CF$ vanishes for all but finitely many $\CO$. Let $\mathsf{S}$ be the smallest downward-closed subset of $B(G,\th)$ containing the $\CO$ for which $\imath^!_{\CO}\CF$ does not vanish. Thus, $(\imath_{\mathsf{S}})_*\imath_{\mathsf{S}}^!\CF \ra \CF$ is an equivalence. By the generation statements in (2), $(\imath_{\mathsf{S}})_*\imath_{\mathsf{S}}^!\CF$ is a finite iterated extension of $*$-pushforwards, all lying in $\RC\RS^{\rm tame}_{\fg}(LG,\th)$. Since this category is stable and idempotent-complete we obtain the result for (2).

    Finally, the Morita equivalence of Section \ref{subsec:equivariant-affine-Hecke-category} identifies the trace $\Tr({}_{\rm eq}\CH_{\rm eq},\Theta)$ with $\RC\RS^{\rm tame}(LG,\th)$. For (2), \eqref{eq:eq-mon-traces-agree} gives
    \[
        \Tr({}_{\rm eq}\CH_{\ifg,\rm eq},\Theta) \simeq \mathrm{Ind}(\RC\RS^{\rm tame}_{\rm fg}(LG,\th)).
    \]
    Taking compact objects recovers the small category, which is idempotent-complete by definition.
\end{proof}

\appendix

\section{Review of Sheaf Theories}\label{sec:sheaf}
In this appendix, we review the formalism of $\ell$-adic sheaves on some infinite dimensional geometric objects such as the adjoint quotient of loop groups. We will mainly follow \cite{Zhu-tame}.

\subsection{Conventions and notations}
\label{subsec:conventions}

\begin{enumerate}[label={(\alph*)}]
    \item All categories considered in this article are small or presentable $\infty$-categories, unless explicitly stated otherwise. We denote by $\PrL$ the $\infty$-category of presentable $\infty$-categories with morphisms colimit-preserving functors.
 
    \item \label{item:coefficient-ring} Let $E$ be an $E_\infty$-ring. We let $\Mod_E$ be the derived $\infty$-category of complexes of $E$-modules.

    \item The Lurie tensor product (\cite[\S 4.8.1]{HA}) endows $\PrL$ with the structure of a symmetric monoidal $\infty$-category. The stable $\infty$-category $\Mod_E$ is a commutative algebra object in $\PrL$ (\cite[Theorem 4.5.2.1 and Theorem 7.1.2.13]{HA}).
    
    \item \label{item:linear-cats} Let $\PrCatstc$ denote the $\infty$-category of $\Mod_E$-modules in $\PrL$.
    We denote by $\ProCatstrL$ the subcategory of $\PrCatstc$ whose objects are compactly generated $\infty$-categories and whose morphisms are compact object preserving functors.
    
    \item \label{item:small-lin-cats} We also need the small variant of \ref{item:linear-cats}. Let $\Catst$ denote the subcategory of $\Lincat$ of small idempotent-complete $E$-linear stable $\infty$-categories with exact functors as morphisms.

    \item \label{item:Ind-compact-objects-adjunction} The contexts \ref{item:linear-cats} and \ref{item:small-lin-cats} are related via the equivalence 
    \[
        \adjCDFG{\Lincatperf}{\Lincatcg}{\Ind}{(-)^{\omega}},
    \]
    where $\Ind$ is the construction of formally adding all filtered colimits and $(-)^{\omega}$ passes to the subcategory of compact objects.

    \item \label{item:duality-of-cg-and-perf-lincats} Recall that every compactly generated $\infty$-category is dualizable. We denote by $(-)^{\vee}:\Lincatcg \isoarrow \Lincatcg$ the auto-equivalence, where $\CC^{\vee}$ denotes the dual of $\CC$ with respect to the symmetric monoidal structure of $\PrCatstc$. Given a functor $F:\CC \ra \CD$ between compactly generated categories, we let $F^{\circ}:=(F^{\rm R})^{\vee}:\CC^{\vee} \ra \CD^{\vee}$ denote its \emph{conjugate functor}, where $F^{\rm R}:\CD \ra \CC$ is the right adjoint to $F$.
    
    \item The functor from \ref{item:duality-of-cg-and-perf-lincats} restricts to $\Lincatperf \isoarrow \Lincatperf$ sending $\CC_0$ to $\CC_0^{\rm op}$. These are related by \ref{item:Ind-compact-objects-adjunction}: given $\CC_0 \in \Lincatperf$ one has $\Ind(\CC_0)^{\vee} \isoarrow \Ind(\CC^{\rm op}_0)$. For a functor $F:\CC \ra \CD$, whose restriction preserves compact objects $F_0:\CC_0 \ra \CD_0$, we have: $F^{\circ} = \Ind(F^{\rm op}_0)$.
    
    \item Unless stated otherwise, for any pair of adjoint functors, we write the left adjoint functor above the right adjoint.

    \item \label{item:generated-subcategories} Given a (presentable) stable $\infty$-category $\CC$ and a collection $\{X_i\}_{i \in S}$ of objects in $\CC$ we let:
    \begin{itemize}
        \item $\langle X_i \mid i\in S\rangle_{\mathrm{loc}}$ denote the full presentable stable subcategory generated under all colimits by the objects $X_i$ for $i\in S$;
        \item $\langle X_i \mid i\in S\rangle^{\mathrm{ic}}$ denote the idempotent completion of the stable subcategory of $\CC$ generated by the objects $X_i$ for $i\in S$ under finite colimits.
    \end{itemize}   
    We will also simply write $\langle X_i\rangle_{\mathrm{loc}}$ and $\langle X_i\rangle^{\mathrm{ic}}$, when $S$ is clear from the context.
\end{enumerate}

\subsection{Review of geometric objects}\label{subsec:geometric objects}

\subsubsection{Prestacks}
\label{subsubsec:prestacks}

We will fix an algebraically closed field $k$ throughout this section.
Let $\Aff$ be the category of (classical) affine $k$-schemes. Let $\Sch$ denote the category of quasi-compact quasi-separated (qcqs) $k$-schemes and $\Schft$ the full subcategory of $\Sch$ of schemes of finite type over $k$. Let $\AlgSpc$ denote the category of qcqs algebraic spaces over $k$ and $\AlgSpcft$ the full subcategory of algebraic spaces of finite type over $k$.

A \emph{prestack} is an accessible functor $\sX:\Affop \ra \Spc$ from the opposite of the category of affine schemes to the $\infty$-category of anima.  We let $\PStk$ denote the category of prestacks. A \emph{stack} is a prestack that satisfies descent with respect to the \'etale topology on affine schemes.

Let $f:\sX \ra \sY$ be a morphism between prestacks. We say that $f$ is \emph{affine} (resp.\ \emph{schematic}, \emph{representable}, \emph{open}, \emph{closed}, \emph{locally closed}) if for every $S \ra \sY$, where $S$ is an affine scheme, the base change $\sX\underset{\sY}{\times}S$ is an affine scheme (resp.\ qcqs scheme, qcqs algebraic space, an open embedding, a closed embedding, a locally closed embedding)\footnote{Note that as we impose the qcqs condition, the notion of schematic (resp.\ representable) morphisms considered in this article is slightly more restrictive than the same named notion in literature.}. If in addition $\sX\underset{\sY}{\times}S \ra S$ is finitely presented,
we say that $f$ is \emph{fp-affine} (resp.\ \emph{fp-schematic}, \emph{fp-representable}, \emph{fp-open}, \emph{fp-closed}, \emph{fp-locally closed}).

\subsubsection{Ind-schemes}
\label{subsubsec:ind-schemes}

A prestack $\sX$ is said to be an \emph{ind-scheme} (resp.\ \emph{ind-algebraic space}) if it admits a \emph{presentation} $\colim_I X_i \isoarrow \sX$, where $I$ is a filtered diagram, each $X_i$ is a qcqs scheme (resp.\ qcqs algebraic space), and for each $i \ra j$ the morphism $X_i \ra X_j$ is a finitely presented closed embedding\footnote{These are known as reasonable ind-schemes (or ind-algebraic spaces) (e.g., \cite[\S 6.7]{Raskin-D-modules}) and are more restrictive than general ind-schemes (or ind-algebraic spaces), but they will be enough for our purposes.}. 

An ind-scheme (resp.\ ind-algebraic space) $\sX \simeq \colim_I X_i$ is said to be \emph{ind-fp} if each $X_i\in \Schft$ (resp.\ $\AlgSpcft$). An ind-scheme (resp.\ ind-algebraic space) $\sX \simeq \colim_I X_i$ is said to be \emph{ind-fp-proper} if each $X_i$ is proper.

Similarly to Section \ref{subsubsec:prestacks}, we say that a morphism $f:\sX \ra \sY$ between prestacks is \emph{ind-schematic} (resp.\ \emph{ind-representable}) if for every $S \ra \sY$ where $S$ is an affine scheme the base change $\sX\underset{\sY}{\times}S$ is an ind-scheme (resp.\ ind-algebraic space). Furthermore, an ind-schematic or ind-representable morphism $f:\sX \ra \sY$ is \emph{ind-fp} (resp.\ \emph{ind-fp-proper}) if every fiber $\sX\underset{\sY}{\times}S$ is ind-fp (resp.\ ind-fp-proper).

\subsubsection{Variant: Perfect geometry}

Recall the conventions of Section \ref{subsubsec:basic-notations}. In the mixed characteristic case, i.e.,\ the field $F$ has characteristic $0$ and $\charac k = p$, we have the following variation of the previous geometric objects (see \cite[\S A.1]{Zhu-mixed}).

Let $\Affperf$ denote the opposite of the category of perfect $k$-algebras. In this setting a \emph{perfect prestack} is a functor $\sX:\Affperf \ra \Spc$ and a \emph{perfect $k$-stack} is a prestack that satisfies descent with respect to the \'etale topology. The restriction along $\Affperfop \hra \Affop$ gives a functor 
\[
(-)_{\rm perf}:\Fun(\Affop,\Spc) \ra \Fun(\Affperfop,\Spc)
\]
called the \emph{perfection} functor.

Following \cite[Appendix A]{XZ-cycles}, we let $\Schperf$ denote the category of qcqs \emph{perfect $k$-schemes}, i.e., perfect $k$-spaces that satisfy Zariski descent and admit a Zariski atlas. Let $\AlgSpcperf$ denote the category of qcqs \emph{perfect algebraic spaces}, i.e., perfect $k$-spaces that satisfy \'etale descent, have (perfect) schematic diagonal and admit an \'etale surjection from a perfect scheme. Let $\Sch_{\rm perf}$ (resp.\ $\AlgSpc_{\rm perf}$) denote the subcategory of $k$-schemes (resp.\ algebraic spaces) $X$ such that the Frobenius morphism $\phi_X:X \isoarrow X$ is an isomorphism. By \cite[Lemma A.12]{Zhu-mixed} the composition $\Sch_{\rm perf} \hra \Sch \overset{(-)_{\rm perf}}{\ra} \Schperf$ (resp.\ $\AlgSpc_{\rm perf} \hra \AlgSpc \overset{(-)_{\rm perf}}{\ra} \AlgSpcperf$) is an equivalence. Implicitly using this equivalence we let
\begin{equation}
    \label{eq:inclusion-perfect-schemes}
    \imath_{\rm perf}: \Schperf \hra \Sch \qquad \imath_{\rm perf}: \AlgSpcperf \hra \AlgSpc
\end{equation}
denote the inclusion of perfect qcqs schemes (resp.\ algebraic spaces) into qcqs schemes (resp.\ algebraic spaces). The inclusion $\imath_{\rm perf}$ admits a right adjoint $(-)_{\rm perf}$ given by the perfection of a scheme (resp.\ algebraic space).

Recall that a morphism $f:S \ra T$ between perfect qcqs schemes is said to be \emph{perfectly finitely presented}, if there exists a finitely presented morphism $\tilde{f}:\tilde{S} \ra \tilde{T}$ between qcqs schemes such that $\tilde{f}_{\rm perf} = f$. Thus, we have definitions completely analogous to Section \ref{subsubsec:prestacks} and Section \ref{subsubsec:ind-schemes} by replacing finitely presented (fp) everywhere by perfectly finitely presented (pfp). 

\begin{notation}
    In the rest of this paper all our geometric arguments will apply to both usual schemes and prestacks and their perfect variants. Thus, we will use $\PStk$, $\AlgSpc$, $\AlgSpcft$, and any other further decoration introduced below to either mean the non-perfect or perfect version of these objects. For instance, \emph{fp} should be read perfectly finitely presented or finitely presented depending on the context. In the cases where an argument is different we will indicate it explicitly.
\end{notation}

\subsection{Review of sheaf formalism}
\label{subsec:six-functor-general}

The amount of data encoded by the different sheaf formalisms that we need in this article can be understood in three instances: 
\begin{enumerate}
    \item a 3-functor formalism on qcqs algebraic spaces with arbitrary $!$-pullbacks and $*$-pushforwards for finitely presented morphisms, which when restricted to placid algebraic spaces has extra adjunctions, including left adjoints forming a 6-functor formalism and continuous ``renormalized pushforward'', Verdier duality and a perverse $t$-structure (see Theorem \ref{thm:ind-constructible-on-placid-schemes});
    \item a 3-functor formalism on prestacks with arbitrary $!$-pullbacks and $*$-pushforwards for ind-finitely presented morphisms, which when restricted to sifted ind-placid stacks has extra adjunctions almost encoding a 6-functor formalism (see Theorem \ref{thm:sheaf-theory-on-sifted-placid-stacks});
    \item a 3-functor formalism on sifted ind-placid stacks Ind-extended from constructible objects, (see Theorem \ref{thm:ind-finitely-sheaves-sifted-placid-stacks}). This sheaf applied to $\frac{LG}{LG}$ is where tame character sheaves live and have the correct Hom-spaces.
\end{enumerate}

\subsubsection{3-functor formalism}
\label{subsubsec:3-functor-formalism}

We first introduce some abstract definitions to conveniently express the iterations of the sheaf formalisms and the necessary extension steps. Let $\CC$ be a category of geometric objects, such as $\CC = \Schft$ or $\CC = \PStk$.

\begin{assumption}
    \label{assumption:classes-L-and-R}
    Let $L$ and $R$ be two classes of morphisms in $\CC$ that contain all isomorphisms, are stable under compositions, and satisfy the following: whenever $f\in L$ and $g_{Y} \in R$, the following pullback diagram
    \begin{equation}
        \label{eq:abstract-base-change}
        \begin{tikzcd}
            X' \ar[r,"g_{X}"] \ar[d,"f'"'] & X \ar[d,"f"] \\
            Y' \ar[r,"g_{Y}"'] & Y
        \end{tikzcd}
    \end{equation}
    exists in $\CC$, and $f' \in L$ and $g_{X} \in R$.
\end{assumption}

\begin{definition}
    \label{defn:correspondence-category-general}
    Let $\CC$ be a category and consider two classes of morphisms $L, R$ satisfying Assumption \ref{assumption:classes-L-and-R}.
    We consider the category of correspondences $\Corr(\CC)_{L;R}$ whose
    \begin{itemize}
        \item objects are the same as objects in $\CC$;
        \item morphisms $X \rightsquigarrow Y$ are given by correspondences $X \overset{f}{\longleftarrow} Z \overset{g}{\longrightarrow} Y$, where $f \in L$ and $g \in R$.
    \end{itemize}
    The composition of morphisms is given by taking pullbacks. Notice that the conditions on $L$ and $R$ guarantee that we have identity morphisms and that compositions are well-defined. When we take $L=R$ to contain all morphisms of $\CC$ we simply write $\Corr(\CC)$.
\end{definition}

If $\CC$ admits finite products, then one has a (Cartesian) symmetric monoidal structure on $\CC$ which induces a symmetric monoidal structure on $\Corr(\CC)$.

Following \cite[Chapter 5, Introduction]{GRI}, \cite[Definition 3.1]{Scholze-six-functors}, and \cite[Definition A.5.7]{Mann-padic-six-functors}, \cite[Definition 8.16]{Zhu-tame} we consider:

\begin{definition}
    \label{defn:3-functor-formalism}
    A \emph{$3$-functor formalism} on $\CC$ is a lax symmetric monoidal functor
    \begin{equation}
        \label{eq:D-functor-on-sC}
        D: \Corr(\CC)_{L;R} \ra \PrCatstc^{?},
    \end{equation}
    where $? \in \{\emptyset,\rm cg, \rm perf\}$.

    In particular, this encodes the following data:
    \begin{itemize}
        \item for every $Y \overset{f}{\longleftarrow} X \overset{\id_X}{\longrightarrow} X$ with $f \in L$ a $\star$-pullback functor $f^{\star}:D(Y) \ra D(X)$;
        \item for every $X \overset{\id_{X}}{\longleftarrow} X \overset{g}{\longrightarrow} Y$ with $g \in R$ a $\dagger$-pushforward functor $g_{\dagger}:D(X) \ra D(Y)$;
        \item for every $X \in \CC$ an exterior tensor product $\boxtimes: D(X)\otimes D(X) \ra D(X \times X)$.
    \end{itemize}
\end{definition}

Notice that for every $X \in \CC$ such that $\Delta_X: X \ra X\times X$ belongs to $L$, we have a tensor product $(-)\otimes(-):D(X)\otimes D(X) \overset{\boxtimes}{\longrightarrow}D(X\times X) \overset{\Delta^{\star}_X}{\longrightarrow}D(X)$.

When the target of (\ref{eq:D-functor-on-sC}) is $\Lincat$ the functors $f^{\star}$ and $g_{\dagger}$ have right adjoints, however, they are not always continuous.

\subsubsection{Extra adjunctions}

The formalism encoded in Definition \ref{defn:3-functor-formalism} is neat but we need two extra kinds of structure. First, we need explicit relations between $f_{\dagger}$ and $f^{\star}$ in certain situations. This is relevant both in constructing such formalism and also in encoding the open-closed gluing exact sequences. Second, we will need extra left and (continuous) right adjoints for $f^{\star}$ and $g_{\dagger}$ with enough base change properties. The following definition is a variant of \cite[\S 8.2.2]{Zhu-tame}.

\begin{definition}
    \label{defn:nicely-left-adjointable}
    Let $D: \Corr(\CC)_{L; R} \ra \PrCatstc^{?}$ be a 3-functor formalism.
    \begin{enumerate}
        \item \label{item:left-adjoint-to-left-morphisms} Given two classes of morphisms $L^{\rm L} \subset L$ and $L^{\rm BC} \subset L$ such that $(L^{\rm L},R)$ and $(L^{\rm BC},R)$ satisfy Assumption \ref{assumption:classes-L-and-R}, we say that $L^{\rm L}$ is \emph{left-adjointable compatible with $L^{\rm BC}$ base change} if for every $f:X \ra Y \in L^{\rm L}$ the functor $f^{\star}$ admits a left adjoint $f_{\natural}$ and $(f')_{\natural} \circ g_X^{\star} \isoarrow g_Y^{\star} \circ f_{\natural}$ for every $g_Y \in L^{\rm BC}$.
        \item \label{item:left-adjoint-to-right-morphisms} Given two classes of morphisms $R^{\rm L} \subset R$ and $L^{\rm PC} \subset L$ such that $(L,R^{\rm L})$ and $(L^{\rm PC},R)$ satisfy Assumption \ref{assumption:classes-L-and-R}, we say that $R^{\rm L}$ is \emph{left-adjointable compatible with $L^{\rm PC}$-pullback} if for every $f:X \ra Y \in R^{\rm L}$ the functor $f_{\dagger}$ admits a left adjoint $f^{\natural}$ and $(f')^{\natural} \circ g^{\star}_Y \isoarrow g_X^{\star} \circ f^{\natural}$ for every $g_Y \in L^{\rm PC}$.
        \item \label{item:nicely-right-adjointable} A class $L^{\rm R} \subset L$, such that $(L^{\rm R},R)$ satisfies Assumption \ref{assumption:classes-L-and-R}, is said to be \emph{nicely right-adjointable} if for every $f:X \ra Y \in L^{\rm R}$ the functor $f^{\star}$ admits a right adjoint\footnote{In the category where the sheaf theory takes values. In particular, we require that the right adjoint is continuous if $? \in \{\emptyset, \rm cg \}$.} $f_{\star}$ and we have:
        \begin{enumerate}[label=(\roman*)]
            \item (compatible with base change) $(g_Y)^{\star}\circ f_{\star}\isoarrow (f')_{\star} \circ (g_X)^{\star}$ for every $g_Y \in L$;
            \item (compatible with pushforward) $(g_Y)_{\dagger}\circ (f')_{\star} \isoarrow f_{\star}\circ (g_X)_{\dagger}$ for every $g_Y \in R$.
            \item (satisfies projection formula) $f_{\star}(\CF)\otimes\CG\isoarrow f_{\star}(\CF\otimes f^{\star}(\CG))$ for every $\CF \in D(X)$ and $\CG \in D(Y)$.
        \end{enumerate}
        \item \label{item:E-R-nicely-right-adjointable} A class $R^{\rm R} \subset R$, such that $(L,R^{\rm R})$ satisfies Assumption \ref{assumption:classes-L-and-R}, is said to be \emph{nicely right-adjointable} if for every $f:X \ra Y \in R^{\rm R}$ the functor $f_{\dagger}$ admits a right adjoint $f^{\dagger}$ and we have:
        \begin{enumerate}[label=(\roman*)]
            \item (compatible with pushforward) $(g_X)_{\dagger}\circ (f')^{\dagger}\isoarrow f^{\dagger} \circ (g_Y)_{\dagger}$ for every $g_Y \in R$;
            \item (compatible with base change) $g_X^{\star}\circ f^{\dagger} \isoarrow (f')^{\dagger}\circ g_Y^{\star}$ for every $g_Y \in L$.
            \item (satisfies projection formula) $f^{\dagger}(\CF) \otimes f^{\star}(\CG) \isoarrow f^{\dagger}(\CF\otimes\CG)$ for every $\CF \in D(Y)$ and $\CG \in D(Y)$.
        \end{enumerate}
    \end{enumerate}
\end{definition}

\begin{remark}
\label{rem:nicely-left-adjointable}
    \begin{enumerate}
        \item In Definition \ref{defn:nicely-left-adjointable} (\ref{item:left-adjoint-to-left-morphisms}) if $L^{\rm BC} = L$ we will simply say that the left adjoint is compatible with base change. Similarly, in Definition \ref{defn:nicely-left-adjointable} (\ref{item:left-adjoint-to-right-morphisms}) if $L^{\rm PC} = L$ we will simply say that the left adjoint is compatible with pullbacks.
        \item \label{item:closed-symmetric-monoidal} Notice that when $(X \overset{\Delta_X}{\longrightarrow} X \times X) \in L \cap R$ and $(X \overset{\pi_X}{\longrightarrow} \pt) \in L \cap R$, then $X \in \Corr(\CC)_{L;R}$ is self-dual, namely the morphisms $X \times X \overset{\Delta_X}{\longleftarrow} X \overset{\pi_X}{\longrightarrow} \pt$ and $\pt \overset{\pi_X}{\longleftarrow} X \overset{\Delta_X}{\longrightarrow} X \times X$ exhibit $X \simeq X^{\vee}$. Moreover, if $\boxtimes:D(X)\otimes D(X) \isoarrow D(X\times X)$, then $D(X)$ is self-dual, with counit and unit given by the functors
        \[
            \begin{tikzcd}
            D(X) \otimes D(X) \arrow[r, "\boxtimes"] & D(X \times X) \arrow[r, "\Delta^{\star}_X"] & D(X) \arrow[r, "(\pi_X)_{\dagger}"] & D(\pt)
            \end{tikzcd}
        \]
        and 
        \[
            \begin{tikzcd}
            D(\pt) \arrow[r, "\pi^{\star}_X"] & D(X) \arrow[r, "(\Delta_X)_{\dagger}"] & D(X \times X) \ar[r,"\boxtimes^{\rm R}"] & D(X)\otimes D(X),
            \end{tikzcd}
        \]
        where $\boxtimes^{\rm R}$ is the right adjoint of $\boxtimes$. In particular, in this case $D(X)$ is a closed symmetric monoidal category.
        \item \label{item:6-functor-formalism} Given a 3-functor formalism $D: \Corr(\CC)_{L; R} \ra \PrCatstc$ such that $L^{\rm L} = L$ and $R^{\rm L} = R$ are left-adjointable, then the assignment $D: \Corr(\CC)_{L;R} \ra \Lincat$ sending $X \overset{f}{\longleftarrow} Z \overset{g}{\longrightarrow} Y$ to $D(X) \overset{g_{\dagger}\circ f^{\star}}{\longrightarrow} D(Y)$ is a \emph{6-functor formalism} in the sense of \cite[Definition 2.5]{Scholze-six-functors}.
        \item In practice, when constructing a 3-functor formalism, the functors $f_{\dagger}:D(X) \ra D(Y)$ and $f^{\star}:D(Y) \ra D(X)$ assigned to a morphism $(X \overset{f}{\ra} Y)$ are not completely independent. One often starts from a functor $f^{\star}:D(Y) \ra D(X)$ defined for all $(X \overset{f}{\ra} Y) \in L$ and checks that it is left adjointable for a certain class $L^{\rm L}$ and right adjointable for a certain class $L^{\rm R}$. That these adjoints can be combined to give a well-defined pushforward is the content of many sheaf extension results, see for example \cite[\S 8.2.5]{Zhu-tame} or \cite[Proposition A.5.10]{Mann-padic-six-functors}.
    \end{enumerate}
\end{remark}

There are two sheaf theories relevant for this paper: ind-constructible \'etale sheaves reviewed in Section \ref{subsubsec:summary-sheaves-sind-placid} and ind-finitely generated sheaves reviewed in Section \ref{subsubsec:summary-indfg-sheaves-sind-placid}. The difference is their behaviour on ind-placid stacks and sifted ind-placid stacks.

\subsection{Ind-constructible \texorpdfstring{$\ell$}{l}-adic (co-)sheaves}
\label{subsubsec:summary-sheaves-sind-placid}

In this section, following \cite{Zhu-tame}, we review the construction of the sheaf theory that gives a semi-orthogonal decomposition of conjugation equivariant sheaves on the loop group.

\subsubsection{\texorpdfstring{$*$}{*}-Sheaves on qcqs schemes and cohomological smoothness}
\label{subsubsec:coh-smoothness}

To any qcqs algebraic space $X$ of finite type over $k$ we associate the small stable $\infty$-category $D^*_{c}(X,E)$ of constructible \'etale sheaves on $X$ with values in $\Mod_E$. Concretely, we take \cite[Notation 2.2.3]{Liu-Zheng-six-functors} as a definition for $E = \BF_{\ell}$ and use \cite[\S 0.1]{Liu-Zheng-adic} to extend it to $E = \BZ_{\ell}$ and $E= \Qlbar$ (see also \cite[\S 10.2.1]{Zhu-tame}). One extends constructible sheaves to qcqs algebraic spaces not necessarily of finite type, by considering the left Kan extension of $D^*_c: \AlgSpc^{\rm op}_{\rm ft} \ra \Lincatperf$ via $\AlgSpc^{\rm op}_{\rm ft} \hra \AlgSpc^{\rm op}$. We then define ind-constructible sheaves on a qcqs algebraic space $X$ as $D^*(X) := \Ind(D^*_{\rm c}(X))$. As explained in \cite[\S 10.2.3]{Zhu-tame} one has a $3$-functor formalism:
\begin{equation}
    \label{eq:ind-constructible-on-schemes-input}
    D^*: \Corr(\AlgSpc)_{all;\, fp} \ra \Lincatcg
\end{equation}
sending $X \overset{f}{\longleftarrow} Z \overset{g}{\longrightarrow} Y$ to $D^*(X) \overset{g_!\circ f^*}{\longrightarrow} D^*(Y)$. 

Let $f:X \ra Y$ be a finitely presented morphism in $\AlgSpc$ and consider the pullback diagram:
\[
    \begin{tikzcd}
        X \underset{Y}{\times}X \ar[r,"p_2"] \ar[d,"p_1"'] & X \ar[d,"f"] \\
        X \ar[r,"f"'] & Y
    \end{tikzcd}.
\]
The condition on $f$ guarantees that one has a functor $f^!:D^*(Y) \ra D^*(X)$ and also $p^!_2$, given by the abstractly defined right adjoints of the $!$-pushforwards. However, they \emph{a priori} do not preserve compact objects. The unit of the adjunction $(f^*,f_*)$ gives a map $f^!(\underline{E}_Y) \ra f^! \circ f_* \circ f^*(\underline{E}_Y)$. By base change and using the adjunction $(p^*_2,p_{2,*})$, we obtain:
\begin{equation}
    \label{eq:ULA-condition}
    p^*_2 \circ f^!(\underline{E}_Y) \ra p^!_1 \circ f^* (\underline{E}_Y).
\end{equation}

\begin{definition}
    \label{defn:coh-smooth}
    A morphism $f:X \ra Y$ in $\AlgSpc$ is \emph{cohomologically smooth} if it satisfies:
    \begin{enumerate}[label=(\roman*)]
        \item $f$ is \emph{ULA} (universally locally acyclic), i.e.,\ $f$ is finitely presented and the canonical map (\ref{eq:ULA-condition}) is an isomorphism, and
        \item $f^!(\underline{E}_Y)$ is an invertible object of $D^*(X)$.
    \end{enumerate}
\end{definition}

\begin{remark}
    \begin{enumerate}
        \item Any \'etale morphism $f:X \ra Y$ is cohomologically smooth since $f^* \isoarrow f^!$.
        \item For any $n \geq 0$ and projection $f:\bA^n_Y \ra Y$ we have $f^!\underline{E}_Y \isoarrow \underline{E}_{\bA^n_Y}\left<n\right>:= \underline{E}_{\bA^n_Y}[2n](n)$, where $(n)$ denotes the $n$th Tate twist.
        \item By \cite[\href{https://stacks.math.columbia.edu/tag/054L}{Lemma 054L}]{stacks-project}, (1) and (2) imply that any (perfectly) smooth morphism is cohomologically smooth. 
        \item Given any field $K$ over $k$, $f:X \ra \Spec K$ is cohomologically smooth if and only if $\left.f^! \underline{E}_{\Spec K}\right|_{X_i} \simeq \underline{E}_{X_i}\left<d_i\right>$, where $d_i = \dim X_i$ and $X_i$ is an irreducible component of $X$. This condition is referred to as \emph{rational smoothness} (cf.\ \cite[\S 1.1 Definition]{Brion} in the case where $\charac k = 0$). This also shows that cohomological smoothness is strictly more general than smoothness.
        \item For $f:X \ra Y$ cohomologically smooth one has an isomorphism
        \begin{equation}
        \label{eq:coh-smooth-Grothendieck-formula}
            \underline{E}_X\left<d_f\right> \isoarrow f^!\underline{E}_Y,
        \end{equation}
        where $d_f$ is the relative cohomological dimension of $f$. Such an isomorphism is not canonical in the perfect setting. (See \cite[Proposition 10.45]{Zhu-tame} for more discussion.)
    \end{enumerate}
\end{remark}

We also need the following notion.

\begin{definition}
    \label{defn:coh-unipotent}
    A morphism $f:X \ra Y$ in $\AlgSpc$ is \emph{cohomologically unipotent} if it is cohomologically smooth and the cohomology of the fiber over every geometric point of $Y$ is acyclic.
\end{definition}

\begin{remark}
    \label{rem:properties-coh-unipotent}
    \begin{enumerate}
        \item (see \cite[Lemma 10.48]{Zhu-tame}) A morphism $f:X \ra Y$ in $\AlgSpc$ is cohomologically unipotent if and only if any of the following conditions holds:
        \begin{itemize}
            \item $f_!\circ f^!(\underline{E}_Y) \isoarrow \underline{E}_Y$;
            \item $\underline{E}_Y \isoarrow f_*\circ f^*(\underline{E}_Y)$;
            \item the functor $f^!:D^*(Y) \ra D^*(X)$ is fully faithful;
            \item the functor $f^*:D^*(Y) \ra D^*(X)$ is fully faithful.
        \end{itemize}
        \item Any cohomologically smooth morphism $f:X \ra Y$ whose geometric fiber at every point of $Y$ is isomorphic to $\bA^n$ for some $n$ is cohomologically unipotent.
    \end{enumerate}
\end{remark}

Let $f:X \ra Y$ be a morphism in $\AlgSpc$ we say that:
\begin{enumerate}[label=(\alph*)]
    \item \label{item:coh-pro-smooth} $f$ is \emph{cohomologically pro-smooth} (resp.\ \emph{pro-unipotent}) if there is a presentation $X \isoarrow \lim_{I}X_i$ as a cofiltered limit where: 
    \begin{itemize}
        \item the transition morphisms $X_i \ra X_j$ are cohomologically smooth (resp.\ unipotent) affine and
        \item each $X_i \ra Y$ is cohomologically smooth (resp.\ unipotent);
    \end{itemize}
    \item $f$ is \emph{weakly cohomologically pro-smooth} if there is a surjective cohomologically pro-smooth morphism $U \ra X$ such that the composite $U \ra Y$ is cohomologically pro-smooth;
    \item $f$ is \emph{essentially cohomologically pro-smooth} (resp.\ \emph{pro-unipotent}) if there is a factorization $X \ra X' \ra Y$ where $X \ra X'$ is cohomologically pro-smooth (resp.\ pro-unipotent) and $X' \ra Y$ is finitely presented.
\end{enumerate}

A qcqs algebraic space $X \in \AlgSpc$ is said to be \emph{placid} if the morphism $X \ra \Spec k$ is essentially cohomologically pro-smooth. We let $\AlgSpcpl \hra \AlgSpc$ denote the full subcategory of placid algebraic spaces. 

\subsubsection{\texorpdfstring{$!$}{!}-Sheaves on placid algebraic spaces}
\label{subsec:sheaves-on-sind-stacks}

Let
\begin{equation}
    \label{eq:cosheaves-on-schemes}
    D: \Corr(\AlgSpc)_{all;\, fp} \ra \Lincatcg
\end{equation}
be the sheaf theory obtained by composing (\ref{eq:ind-constructible-on-schemes-input}) with the duality $\Lincatcg \isoarrow \Lincatcg$. By Section \ref{subsec:conventions} \ref{item:duality-of-cg-and-perf-lincats}, this is concretely given by $D(X) \simeq \Ind(\Dc^*(X)^{\rm op})$. The functor (\ref{eq:cosheaves-on-schemes}) sends a correspondence $X \overset{f}{\longleftarrow} Z \overset{g}{\longrightarrow} Y$ to the conjugate functors:
\[
    f^!:=(f^*)^{\circ}:D(X,\BF_{\ell}) \ra D(Z,\BF_{\ell}) \;\;\; \mbox{and} \;\;\; g_*:=(g_!)^{\circ}:D(Z,\BF_{\ell}) \ra D(Y,\BF_{\ell}).
\]

\begin{remark}
    See \cite[\S 7.2.1]{Zhu-tame} for a definition of conjugate functor and \cite[\S 10.4.1]{Zhu-tame} for a discussion of the notation we adopted. In \cite[\S 10.4]{Zhu-tame} the theory (\ref{eq:cosheaves-on-schemes}) is referred to as cosheaves, we will simply refer to them as sheaves.
\end{remark}

By restricting (\ref{eq:cosheaves-on-schemes}) to placid algebraic spaces one obtains a well-behaved sheaf theory.

\begin{theorem}
    \label{thm:ind-constructible-on-placid-schemes}
    There is a $3$-functor formalism:
    \begin{equation}
    \label{eq:ind-constructible-on-placid-schemes}
    D: \Corr(\AlgSpcpl)_{all;\, fp} \ra \Lincatcg
    \end{equation}
    sending $X \overset{f}{\longleftarrow} Z \overset{g}{\longrightarrow} Y$ to $D(X) \overset{g_*\circ f^!}{\longrightarrow} D(Y)$. It has the following properties: 
    \begin{enumerate}
        \item (symmetric monoidal structure) for each $X \in \Schpl$ we have a $\otimes^!$-tensor product given by $(\CF,\CG) \mapsto \Delta^!_X(\CF\boxtimes\CG)$ with unit $\omega_X$\footnote{When $X$ is of finite type, this corresponds to the usual dualizing sheaf.}, here $\omega_X:=a_X^!(E)$, where $a_X:X \ra \Spec k$ is the structure morphism;
        \item (defining adjunctions) for $f:X \ra Y$ in $\Schpl$ an \'etale morphism, one has an adjunction $(f^!,f_*)$ compatible with base change and for fp proper $f$ one has an adjunction $(f_*,f^!)$ also compatible with base change;
        \item (pushforward left-adjointable) if $f:X \ra Y$ is coh.\ smooth then $f_*$ admits a left adjoint $f^*$ which preserves constructibility and is compatible with $!$-pullbacks;
        \item (pullback left-adjointable) if $f:X \ra Y$ is a coh.\ pro-unipotent morphism, then $f^!$ admits a left adjoint $f_!$, which preserves constructible objects and is compatible with base change for weakly coh.\ pro-smooth morphisms;
        \item \label{item:max-6-functors} (maximal $6$-functors) if $f:X \ra Y$ is fp, then $f^!$ and $f_*$ admit left adjoints, denoted by $f_!$ and $f^*$, respectively, which are compatible with base change and pullback for weakly coh.\ pro-smooth morphisms;
        \item (pullback right-adjointable) if $f:X \ra Y$ is a coh.\ pro-smooth morphism, then $f^!$ admits a continuous right adjoint $f_{\flat}$ which is compatible with base change, pushforward and satisfies the projection formula.
    \end{enumerate}
\end{theorem}

\begin{proof}
    Point (1) follows from the tensor product of the sheaf theory (\ref{eq:ind-constructible-on-schemes-input}). Points (2--5) are particular cases of \cite[Proposition 10.73]{Zhu-tame} and (6) is a particular case of \cite[Proposition 10.78]{Zhu-tame}.
\end{proof}

Notice that in particular Theorem \ref{thm:ind-constructible-on-placid-schemes} (\ref{item:max-6-functors}) implies that the restriction of (\ref{eq:ind-constructible-on-placid-schemes}) to $\Corr(\Schpl)_{w.c.pro-sm.;fp}$, where pullbacks are restricted to the class of weakly coh.\ pro-smooth morphisms, is a six-functor formalism. However, the restriction on pullbacks seems particularly strong and is not enough to extend the theory to placid stacks and more general objects as outlined in the next subsection.

For any placid algebraic space $X$ the category $D(X)$ has a standard $t$-structure, induced from the standard $t$-structure of $D^*(X)$. Moreover, we can endow $D(X)$ with a perverse $t$-structure and Verdier duality once we make a further choice.

\begin{definition}(cf.\ \cite[Definition 10.63]{Zhu-tame})
    For $X \in \AlgSpcpl$ a \emph{generalized constant sheaf} is an object $\underline{E}^{\eta}_X \in D_{c}(X)$ such that $\underline{E}^{\eta}_X \simeq r^!_X(\underline{E}_{X'})\otimes^! \CL$, where $r_X: X \ra X'$ is cohomologically pro-smooth, $X'$ is of finite presentation over $k$, and $\CL \in D_{c}(X)$ is an invertible object.
\end{definition}

Given a generalized constant sheaf $\underline{E}^{\eta}_X$, one obtains an equivalence (cf.\ \cite[Proposition 10.64]{Zhu-tame}):
\begin{equation}
    \label{eq:Verdier-duality}
    \id^{\eta}: D(X) \isoarrow D^*(X), \qquad \id^{\eta}: D_c(X) \isoarrow D^*_c(X).
\end{equation}
In terms of $!$-sheaves, (\ref{eq:Verdier-duality}) induces a self-duality:
\begin{equation}
    \label{eq:sheaves-on-placid-self-dual}
    \BD^{\eta}_{X}: D(X)^{\vee} \simeq D(X) \qquad (\BD^{\eta}_{X})^c: D_c(X)^{\rm op} \simeq D_c(X).
\end{equation}
The generalized constant sheaf $\underline{E}^{\eta}_X$ allows us to define the $E$-linear functor:
\begin{equation}
    \label{eq:Frobenius-on-placid-schemes}
    R\Gamma^{\eta}(X,-):= \Hom_{D(X)}(\underline{E}^{\eta}_{X},-): D(X) \ra \Mod_E,
\end{equation}
which gives a Frobenius structure on $D(X)$. Moreover, the self-duality induced by (\ref{eq:Frobenius-on-placid-schemes}) recovers (\ref{eq:sheaves-on-placid-self-dual}), i.e., on compact objects we have the following formula:
\[
    \Hom_{D_c(X)}(\CF,\CG) \simeq R\Gamma^{\eta}(X,(\BD^{\eta}_{X})^c(\CF)\otimes\CG), \qquad \mbox{for any}\; \CF,\CG \in D_c(X).
\]

Let $X \in \AlgSpcpl$ be endowed with a generalized constant sheaf $\underline{E}^{\eta}_X$. Then we can define a perverse $t$-structure on $D(X)$. Let $X \simeq \lim_{I^{\rm op}}X_i \ra X'$ be a presentation of $X$ such that each $X_i \ra X'$ is cohomologically smooth of dimension $d_i$. For each algebraic space of finite type $Y$ we let $(D(Y)^{\le 0}, D(Y)^{\ge 0})$ be Verdier dual of the usual perverse $t$-structure on $Y$ (when $E$ is a field this coincides with the usual $t$-structure). Then we consider:
\[
    (D_c(X)^{\eta})^{\le 0}:= \colim_{I}D_c(X)^{\le d_i} \subset D_c(X)^{\eta}
\]
where the transition functors are $!$-pullbacks. The Ind-extension of $(D_c(X)^{\eta})^{\le 0}$ defines $D(X)^{\eta,\le 0}$ which endows $D(X)$ with an accessible $t$-structure. We will denote by $\Perv(X)^{\eta}:=D(X)^{\eta,\heartsuit}$ the heart with respect to the $t$-structure defined by $\underline{E}^{\eta}_X$.

The following is dual to \cite[Lemma 10.76]{Zhu-tame}.

\begin{lemma}(cf.\ \cite[Proposition 10.69 and Lemma 10.76]{Zhu-tame})
    \label{lem:perverse-exact-morphisms}
    Let $f:X \ra Y$ be a morphism in $\AlgSpcpl$ and $\underline{E}^{\eta}_Y$ be a generalized constant sheaf on $Y$.
    \begin{enumerate}
        \item If $f$ is finitely presented, then $\underline{E}^{\phi}_X:=f^*\underline{E}^{\eta}_Y$ is a generalized constant sheaf on $X$. Moreover, if $f$ is fp closed, then $f_* = f_!$ is perverse $t$-exact.
        \item If $f$ is weakly coh.\ pro-smooth, then $\underline{E}^{\phi}_X:=f^!\underline{E}^{\eta}_Y$ is a generalized constant sheaf on $X$. Moreover, $f^!$ is perverse $t$-exact and if $f$ is also exact, then we have a descent statement
        \[
            \Perv(Y)^{\eta} \isoarrow \Tot(\Perv(X_{\bullet})^{\phi_{\bullet}}),
        \]
        where $\phi_{\bullet}$ is the $!$-pullback of $\underline{E}^{\eta}_Y$ to the \v{C}ech nerve of $f$.
    \end{enumerate}
\end{lemma}

\subsubsection{Sheaves on sind-placid stacks}
\label{subsubsec:sheaves-on-sind-placid-stacks}

The geometric objects we consider in this article can be understood as constructed from placid schemes or algebraic spaces, by taking different colimits in a particular order. First, we consider geometric realizations of placid algebraic spaces, which produce placid stacks, then we take filtered colimits of those, which gives ind-placid stacks, and finally we take geometric realizations of ind-placid stacks, that produces sifted ind-placid stacks.

\begin{definition}
    \label{defn:placid-stacks}
    Let $\sX \in \PStk$ be an \'etale sheaf. We say that $\sX$ is:
    \begin{enumerate}[label=(\alph*)]
        \item a \emph{placid stack}\footnote{This is referred to as a quasi-compact very placid stack in \cite[\S 10.5.1]{Zhu-tame}.} if there exists a \emph{placid atlas} $h_{\sX}:U \ra \sX$. This means that
        \begin{itemize}
            \item $U$ is a placid algebraic space;
            \item the map $h_{\sX}$ is surjective and representable essentially coh.\ pro-unipotent, i.e., for every affine scheme $S \ra \sX$ one has a factorization of the base change $U\times_{\sX}S \ra U' \ra S$, where $U\times_{\sX}S \ra U'$ is cohomologically pro-unipotent map and $U' \ra S$ is finitely presented.
        \end{itemize}
        \item an \emph{ind-placid stack} if there exists a presentation $\colim_{I}\sX_i \isoarrow \sX$, where each $\sX_i$ is a placid stack, and the morphisms $\sX_i \hra \sX_j$ are finitely presented closed embeddings.
        \item a \emph{sifted ind-placid stack} (sind-placid for short) if it admits an \emph{ind-atlas}, i.e.,\ there exist an ind-placid stack $\sY$ and a surjective ind-fp proper morphism $h_{\sX}:\sY \ra \sX$.
    \end{enumerate}
\end{definition}

\begin{remark}
    \label{rem:facts-on-placid-stacks}
    \begin{enumerate}
        \item Any Artin stack of finite presentation (or its perfection) is a placid stack over $k$.
        \item \label{item:placid-quotient-pro-smooth-is-placid} Let $I$ be a filtered diagram and $H \isoarrow \lim_{I^{\rm op}} H_i$ an affine group scheme, where each $H_i$ is a reduced (perfectly) finite type group scheme, and the morphisms $H_i \ra H_j$ are (perfectly) smooth affine. Moreover, assume that for some $k \in I$ the maps $H_i \ra H_k$ are coh.\ unipotent for all $i \ge k$. Then given $X$ a placid scheme, the \'etale quotient stack $X/H$ is a placid stack.
        \item \label{item:placid-permanence} Let $\sX \ra \sZ$ be an ind-fp (resp.\ proper) morphism of \'etale stacks such that $\sZ$ is a placid stack. Then $\sX$ is an ind-placid stack with a presentation $\colim_I \sX_i \isoarrow \sX$ such that $\sX_i \ra \sX \ra \sZ$ is fp (resp.\ proper) (see \cite[Lemma 10.155]{Zhu-tame}).
    \end{enumerate}
\end{remark}

Here is how the sheaf theory of the previous section extends to sifted ind-placid stacks. First one considers the right Kan extension of (\ref{eq:ind-constructible-on-placid-schemes}) to prestacks to obtain a 3-functor formalism:
\[
    D: \Corr(\PStk)_{all;\,fp_r} \ra \Lincat,
\]
where $fp_r$ means the class of representable and finitely presented morphisms. Then, we observe that there is extra pushforward functoriality, because we could have first considered an extension of (\ref{eq:ind-constructible-on-placid-schemes}) to ind-algebraic spaces:
\begin{equation}
    \label{eq:sheaves-on-ind-algebraic-spaces}
    D: \Corr(\IndStkpl)_{all;\,ind-fp_r} \ra \Lincat
\end{equation}
by first considering the right Kan extension via $\Corr(\Stkpl)_{all;\,fp_r} \ra \Corr(\IndStkpl)_{all;\,fp_r}$ and then the left Kan extension via $\Corr(\IndStkpl)_{all;\,fp_r} \ra \Corr(\IndStkpl)_{all;\,ind-fp_r}$. Finally, the right Kan extension of (\ref{eq:sheaves-on-ind-algebraic-spaces}) to all prestacks gives:
\begin{equation}
    D: \Corr(\PStk)_{all;\,ind-fp_r} \ra \Lincat.
\end{equation}
We refer the reader to \cite[\S 10.4.4 and 10.4.5]{Zhu-tame} for details. 

In fact, to treat the monodromic and equivariant affine Hecke categories and to define a theory of ind-finitely generated sheaves general enough for our purposes (see Section \ref{subsubsec:ind-fg-sheaves-on-sind-placid-stacks} below), we need to enlarge the class of pushforward morphisms to include non-representable morphisms.

Let $R^0:= ind-fp_r$, we define $R^1$ as morphisms $f:\sX \ra \sY$ in $\sIndStkpl$, such that there exists a map $\varphi:\sU \ra \sX$ satisfying: 
\begin{itemize}
    \item any base change of $\varphi$ satisfies descent, e.g., (\ref{eq:descent-homological}) holds;
    \item the composite $f\circ \varphi$ belongs to $R^0$.
\end{itemize}
By \cite[Corollary 8.51]{Zhu-tame} one has an extension:
\begin{equation}
    \label{eq:sheaves-on-prestacks}
    D: \Corr(\PStk)_{all;\,R^1} \ra \Lincat.
\end{equation}

\begin{example}
    \label{ex:H-gerbe}
    The main example of interest for us is the following: let $H$ be a finite group and consider any $H$-gerbe $f:\sX \ra \sY$. Then $f$ belongs to $R^{1}$, see \cite[Example 10.103]{Zhu-tame} for details. \end{example}

The sheaf theory on all prestacks has certain nice properties, for instance, ind-fp proper and representable essentially coh.\ pro-unipotent descent. However, it is its restriction to sifted ind-placid stacks that has all the properties that we will need in our applications in this paper.

\begin{theorem}
    \label{thm:sheaf-theory-on-sifted-placid-stacks} 
    The restriction of \eqref{eq:sheaves-on-prestacks} to sind-placid stacks determines a 3-functor formalism:
    \begin{equation}
    \label{eq:ind-constructible-sheaves-on-sind-placid-stacks}
    D: \Corr(\sIndStkpl)_{all;\,R^1} \ra \Lincat
    \end{equation}
    sending $\sX \overset{f}{\longleftarrow} \sZ \overset{g}{\longrightarrow} \sY$ to $D(\sX) \overset{g_*\circ f^!}{\ra} D(\sY)$. The functor (\ref{eq:ind-constructible-sheaves-on-sind-placid-stacks}) satisfies the following properties (see \cite[Theorem 10.176]{Zhu-tame}):
    \begin{enumerate}
        \item (symmetric monoidal structure) for each $\sX \in \sIndStkpl$ we have a $\otimes^{!}$-tensor product with unit $\omega_{\sX}$.
        \item \label{item:defining-adjunctions} (defining adjunctions) for a representable \'etale morphism $f:\sX \ra \sY$ one has an adjunction $(f^!,f_*)$ and for an ind-fp proper morphism $f:\sX \ra \sY$ one has an adjunction $(f_*,f^!)$, both compatible with base change.
        \item \label{item:6-functors-pushforwards} (pushforward left-adjointable) If $f$ is representable and fp, then $f_*$ admits a left adjoint $f^*$ compatible with $!$-pullbacks along weakly coh.\ pro-smooth morphisms.
        \item \label{item:6-functors-pullbacks} (pullback left-adjointable) If $f:\sX \ra \sY$ is representable essentially coh.\ pro-unipotent, i.e., for every affine scheme $S \ra \sY$, $\sX\times_{\sY}S$ is a qcqs algebraic space and $\sX\times_{\sY}S \ra S$ is essentially coh.\ pro-unipotent, then $f^!$ admits a left adjoint $f_!$ compatible with base change along weakly coh.\ pro-smooth morphisms.
        \item \label{item:pullback-right} (pullback right-adjointable) For $f$ a representable coh.\ pro-smooth morphism\footnote{Defined similarly to (\ref{item:6-functors-pullbacks}).} one has an adjunction $(f^!,f_{\flat})$ which is compatible with pullback, pushforward and the projection formula.
        \item \label{item:descent} (descent) For $f:\sX \ra \sY$ an ind-fp proper (or representable essentially coh.\ pro-unipotent) surjective morphism, one has an equivalence
        \begin{equation}
            \label{eq:descent-homological}
            D(\sY) \isoarrow \Tot(D(\sX_{\bullet})),
        \end{equation}
        where $\sX_{\bullet}$ is the \v{C}ech nerve of $f$. Moreover, its base change along any morphism $\sY' \ra \sY$ also satisfies descent.
        \item \label{item:Kunneth-sind-stacks} Let $\sX \in \sIndStkpl$ such that $D(\sX)$ is dualizable. Then for every $\sY \in \sIndStkpl$ the exterior tensor product
        \[
            \boxtimes: D(\sX)\otimes D(\sY) \ra D(\sX \times \sY)
        \]
        is fully faithful.
    \end{enumerate}
\end{theorem}

\begin{proof}
    (1) and (2) are valid for all prestacks, see \cite[Proposition 10.87 (1), Proposition 10.97 and Proposition 10.100]{Zhu-tame}. (\ref{item:6-functors-pushforwards}) and (\ref{item:6-functors-pullbacks}) are \cite[Proposition 10.175]{Zhu-tame}. For (\ref{item:pullback-right}) by descent we reduce to the case of placid stacks, which is \cite[Proposition 10.78]{Zhu-tame}. (\ref{item:descent}) is \cite[Proposition 10.106 and Proposition 10.108]{Zhu-tame}. (7) is \cite[Proposition 10.91]{Zhu-tame}.
\end{proof}

\begin{remark}
    \label{rem:on-sheaves}
    \begin{enumerate}
        \item Let $\sX \in \sIndStkpl$. For any ind-atlas $h:\sU \ra \sX$, one has $D(\sX) \isoarrow \Tot(D(\sU_{\bu}))$, where $\sU_{\bu}$ is the \v{C}ech nerve of $h$.
        \item Let $\sX \in \IndStkpl$, given any presentation $\sX \simeq \colim_I \sX_i$, where $\sX_i$ are placid stacks and the connecting morphisms are fp-closed embeddings, then by (\ref{item:defining-adjunctions})
        \begin{equation}
            \label{eq:sheaves-on-ind-placid-colimit-of-closed}
            \colim_{I}D(\sX_i) \isoarrow D(\sX),
        \end{equation}
        where the colimit is with respect to $*$-pushforwards.
        \item In particular, (\ref{item:6-functors-pushforwards}) and (\ref{item:6-functors-pullbacks}) imply that the restriction of (\ref{eq:ind-constructible-sheaves-on-sind-placid-stacks}) to
        \[
            D: \Corr(\sIndStkpl)_{L;fp_r} \ra \Lincat
        \]
        where $L$ is the intersection of the classes of essentially coh.\ pro-unipotent and weakly coh.\ pro-smooth morphisms, forms a 6-functor formalism. However, this less refined formulation is not enough for the applications below.
        \item In fact, points (1), (2), (6), and (7) hold already for the sheaf theory encoded in (\ref{eq:sheaves-on-prestacks}).
    \end{enumerate}
\end{remark}

We also have gluing results (cf.\ \cite[Proposition 10.177]{Zhu-tame}):
\begin{lemma}
    \label{lem:ind-constructible-sheaf-glueing-on-prestacks}
    Let $\sX$ be a sind-placid stack. Consider $\imath:\sZ \hra \sX$ a closed embedding and let $\jmath:\sU \hra \sX$ denote its open complement. If $\imath$ is finitely presented, or equivalently $\jmath$ is qcqs, then $\sZ$ and $\sU$ are sind-placid stacks and we have a recollement diagram, i.e., the diagram of adjunctions:
    \begin{equation}
        \label{eq:pullback-of-placid}
        \begin{tikzcd}[column sep = large]
        D(\sU)
        \arrow[bend left=40,hook]{r}[description,name=JL]{\jmath_!}
        \arrow[bend right=40,hook]{r}[description,name=JR]{\jmath_*}
        &
        \arrow{l}[description,name=Y]{\jmath^!}
        D(\sX)
        \arrow[bend left=40]{r}[description,name=J]{\imath^*}
        \arrow[bend right=40]{r}[description,name=JRR]{\imath^!}
        &
        \arrow[hook']{l}[description,name=N]{\imath_*} 
        D(\sZ),
        \end{tikzcd}
    \end{equation}
    where $\Im \jmath_! = \ker \imath^*$, $\Im \imath_* = \ker \jmath^!$, $\Im \jmath_* = \ker \imath^!$.
    In particular, for every $\CF \in D(\sX)$ we have cofiber-fiber sequences:
    \begin{equation}
        \label{eq:cofiber-fiber-sequence-!-theory}
        \imath_*\imath^!\CF \ra \CF \ra \jmath_{*}\jmath^!\CF \;\;\; \mbox{and} \;\;\;
        \jmath_!\jmath^!\CF \ra \CF \ra \imath_*\imath^*\CF.
    \end{equation}
\end{lemma}

\subsection{Ind-finitely generated \texorpdfstring{$\ell$}{l}-adic (co-)sheaves}
\label{subsubsec:summary-indfg-sheaves-sind-placid}

To correctly compute Hom-spaces between character sheaves we should define them inside a modified version of the sheaf theory from the previous Subsection (see Section \ref{sec:depth-0-CS} for a discussion, in particular Remark \ref{rmk: CS should be in Dfg}).

\subsubsection{Ind-finitely generated sheaves on placid stacks}

In fact, the problem started with the theory of ind-constructible sheaves on placid stacks. For $\sX \in \Stkpl$ we define a subcategory of constructible sheaves as
\[
    D_c(\sX):=\lim_{S \ra \sX}D_c(S),
\]
where the limit is over $S \in (\Schpl)_{/\sX}$. Equivalently, $\CF \in D(\sX)$ is constructible if and only if for some (or any) placid atlas $h_{U}:U \ra \sX$ we have $h^!_U(\CF) \in D_c(U)$. By definition it is clear that $!$-pullbacks preserve compact objects. The following is a crucial result that guarantees that constructible sheaves on placid stacks behave nicely for certain adjoints.

\begin{lemma}(\cite[Proposition 10.124]{Zhu-tame})
    \label{lem:preservation-of-constructible-objects}
    Consider a pullback diagram of prestacks
    \[
        \begin{tikzcd}
            \sX' \ar{r}{g_{\sX}} \ar{d}{f'} & \sX \ar{d}{f} \\
            \sY' \ar{r}{g_{\sY}} & \sY
        \end{tikzcd},
    \]
    where $g_{\sY}$ is weakly coh.\ pro-smooth.
    \begin{enumerate}
        \item \label{item:!-pullback-preserves-constructible} If $f:\sX \ra \sY$ in $\Stkpl$ is a representable essentially coh.\ pro-unipotent morphism, then $f_!$ sends $\Dc(\sX)$ to $\Dc(\sY)$. Moreover, it satisfies base change $f'_!\circ g_{\sX}^! \isoarrow g^!_{\sY}\circ f_!$.
        \item \label{item:*-pushforward-preserves-constructible} If $f:\sX \ra \sY$ in $\Stkpl$ is representable and fp, then $f_*$ sends $\Dc(\sX)$ to $\Dc(\sY)$ and its $*$-pullback also preserves constructible objects and is compatible with $!$-pullback.
        \item \label{item:flat-pushforward-preserves-constructible} If $f:\sX \ra \sY$ in $\Stkpl$ is representable and coh.\ smooth, then $f_{\flat}$ sends $\Dc(\sX)$ to $\Dc(\sY)$ and satisfies $f'_{\flat}\circ g^!_{\sX} \isoarrow g_{\sY}^! \circ f_{\flat}$.
    \end{enumerate}
\end{lemma}

By Lemma \ref{lem:preservation-of-constructible-objects} (\ref{item:*-pushforward-preserves-constructible}) one has a 3-functor formalism:
\begin{equation}
    \label{eq:constructible-sheaves-on-placid-stacks-input}
    \Dc:\Corr(\Stkpl)_{all;\,fp_r} \ra \Lincatperf.
\end{equation}

We now introduce a subclass of morphisms $R_c \subseteq R^1$ (the subscript $c$ stands for constructible). A morphism $f:\sX \ra \sY$ of placid stacks belongs to $R_c$ if: for every morphism $\sY' \ra \sY$, let $f':\sX' := \sX \times_{\sY}\sY' \ra \sY'$ denote its base change, we require that the restriction $f'_*$ sends $\Dc(\sX')$ to $\Dc(\sY')$. By \cite[Corollary 8.51]{Zhu-tame}, one has an extension of \eqref{eq:constructible-sheaves-on-placid-stacks-input} to:
\begin{equation}
    \label{eq:constructible-sheaves-on-placid-stacks}
    \Dc:\Corr(\Stkpl)_{all;\,R_c} \ra \Lincatperf.
\end{equation}

\begin{example}
    \label{ex:H-gerbe-prime-to-p}
    Let $H$ be a finite group of order invertible in $E$ and let $f:\sX \ra \sY$ be an $H$-gerbe. Then by \cite[Example 10.136]{Zhu-tame} $f$ belongs to $R_c$.\end{example}

The theory of \emph{ind-finitely generated} sheaves on placid stacks is defined by considering the Ind-extension of (\ref{eq:constructible-sheaves-on-placid-stacks}):
\begin{equation}
    \label{eq:ind-finitely-generated-sheaves-on-placid-stacks-input}
    D_{\ifg}: \Corr(\Stkpl)_{all;\,R_c} \ra \Lincatcg.
\end{equation}
We will denote by $g^{\ifg}_*\circ f^{\ifg,!}:D_{\ifg}(\sX) \ra \Dfg(\sY)$ the functor associated to a correspondence $\sX \overset{f}{\longleftarrow} \sZ \overset{g}{\longrightarrow} \sY$.

One has a natural functor:
\begin{equation}
    \label{eq:Psi-on-sheaves}
    \Psi: D_{\ifg}(\sX) \ra D(\sX)
\end{equation}
given by ind-extension of $D_c(\sX) \ra D(\sX)$.

\begin{lemma}(\cite[Proposition 10.144]{Zhu-tame})
    \label{lem:compact-objects-on-placid-stacks}
    Let $\sX \in \Stkpl$ and consider $h_{U}:U \ra \sX$ a placid atlas. Then 
    \begin{enumerate}
        \item $D(\sX)$ is compactly generated and $D(\sX)^{\omega}$ is the full subcategory generated by $h_{U,!}(\CF)$ for $\CF \in D_c(U)$;
        \item the functor (\ref{eq:Psi-on-sheaves}) admits a fully faithful left adjoint;
        \item if $h_U$ is representable coh.\ pro-unipotent, then $D_c(\sX) \simeq D(\sX)^{\omega}$, thus $D(\sX) \isoarrow D_{\ifg}(\sX)$.
    \end{enumerate}
\end{lemma}

For $f$ a weakly coh.\ pro-smooth morphism the functor $f^!$ might not preserve compact objects, however, it preserves constructible objects. Thus, by construction $f^{\ifg, !}$ preserves compact objects, so by general properties of compactly generated categories it admits a \emph{continuous} right adjoint that we denote $f_{\blacktriangle}$. It has the following properties.

Let $f:\sX \ra \sY$ be a weakly coh.\ pro-smooth morphism in $\Stkpl$. Consider a pullback diagram (\ref{eq:pullback-of-placid}) in $\Stkpl$.
\begin{enumerate}
    \item If $g_{\sY}$ is representable essentially coh.\ pro-unipotent, then passing to the right adjoints in Lemma \ref{lem:preservation-of-constructible-objects} (\ref{item:!-pullback-preserves-constructible}) gives an isomorphism $g^{\ifg,!}_{\sY}\circ f_{\blacktriangle}\isoarrow f'_{\blacktriangle}\circ g^{\ifg,!}_{\sX}$.
    \item If $g_{\sY}$ is representable fp, then passing to the right adjoints in Lemma \ref{lem:preservation-of-constructible-objects} (\ref{item:*-pushforward-preserves-constructible}) gives an isomorphism $g_{\sY,*}\circ f'_{\blacktriangle} \isoarrow f_{\blacktriangle}\circ g_{\sX,*}$.
    \item The natural map $f_{\blacktriangle}(\CF)\otimes^!\CG \isoarrow f_{\blacktriangle}(\CF\otimes^!f^{\ifg,!}(\CG))$ is an isomorphism for every $\CF \in \Dfg(\sX)$ and $\CG \in \Dfg(\sY)$ (see \cite[Proposition 10.138]{Zhu-tame}).
\end{enumerate}

\begin{remark}
    Notice that when restricted to stacks of finite type the sheaf theory (\ref{eq:ind-finitely-generated-sheaves-on-placid-stacks-input}) satisfies properties similar to Theorem \ref{thm:ind-constructible-on-placid-schemes}. Note that we denote by $f_{\blacktriangle}$ the continuous right adjoint to weakly coh.\ pro-smooth morphisms.
\end{remark}

\subsubsection{Ind-finitely generated sheaves on sind-placid stacks}
\label{subsubsec:ind-fg-sheaves-on-sind-placid-stacks}

For $\sX \in \IndStkpl$ we let $D_{\fg}(\sX)$ denote the full idempotent-complete subcategory of $D(\sX)$ generated by $\imath_*(\CF)$ where $\imath: \sZ \hra \sX$ is an fp closed embedding, $\sZ \in \Stkpl$, and $\CF \in D_c(\sZ) = D_{\fg}(\sZ)$. We define the category of ind-finitely generated sheaves on ind-placid stacks by $D_{\ifg}(\sX):= \Ind(D_{\fg}(\sX))$. By definition, there is a natural functor $\Psi: D_{\ifg}(\sX) \ra D(\sX)$ given by the Ind-extension of the canonical inclusion $D_{\fg}(\sX) \subset D(\sX)$.
We notice that given any presentation $\sX \simeq \colim_{I}\sX_i$ where each $\sX_i$ is a placid stack, one has (cf.\ \cite[Lemma 10.161]{Zhu-tame}):
\begin{equation}
    \label{eq:fg-sheaves-on-ind-placid-is-colimit-of-constructible}
    \colim_{I}\Dc(\sX_i) \isoarrow D_{\fg}(\sX).
\end{equation}

One extends (\ref{eq:ind-finitely-generated-sheaves-on-placid-stacks-input}) to sind-placid stacks by considering its operadic left Kan extension via
\[
    \Corr(\IndStkpl)_{all;\,R_c} \ra \Corr(\sIndStkpl)_{ind\text{-}placid;\,ind\text{-}R_c},
\]
where $ind\text{-}placid$ denotes the class of $f:\sX \ra \sY$ in $\sIndStkpl$, such that for any $\sZ \ra \sY$ with $\sZ$ an ind-placid stack, the fiber product $\sX \times_{\sY} \sZ \in \IndStkpl$ and $ind\text{-}R_c$ denotes the class of morphisms which are colimits of morphisms in $R_c$. Concretely, for any $\sX \in \sIndStkpl$ one has
\[
    D_{\ifg}(\sX) \simeq \colim_{\sY \ra \sX}D_{\ifg}(\sY),
\]
where the colimit is over ind-fp morphisms $\sY \ra \sX$ with $\sY$ a placid stack. In particular, $\Dfg(\sX)$ is compactly generated with compact objects given by $$D_{\ifg}(\sX)^{\omega}=: D_{\fg}(\sX) \cong \colim_{\sY \ra \sX}D_{c}(\sY).$$
By definition, there is a natural functor 
\begin{equation}
    \label{eq:Psi-on-ind-placid}
    \Psi: D_{\ifg}(\sX) \ra D(\sX)   
\end{equation}
Note that unlike the case when $\sX$ is an ind-placid stack, for general sind-placid stacks, the restriction of the above functor to $D_{\fg}(\sX)\to D(\sX)$ may not be fully faithful. 

Finally, we summarize the features of the theory of ind-finitely generated sheaves on sifted ind-placid stacks.

\begin{theorem}
    \label{thm:ind-finitely-sheaves-sifted-placid-stacks}
    There is a $3$-functor formalism:
    \begin{equation}
        \label{eq:ind-fg-sheaves-on-sind-placid-stacks}
        D_{\ifg}: \Corr(\sIndStkpl)_{ind\text{-}placid;\,ind\text{-}R_c} \ra \Lincat.
    \end{equation}
    For any object $(\sX \overset{f}{\la} \sZ \overset{g}{\ra} \sY) \in \Corr(\sIndStkpl)_{ind\text{-}placid;\,ind\text{-}R_c}$ we have:
    \begin{enumerate}
        \item $\Psi\circ g^{\ifg}_{*} \circ f^{\ifg,!} \simeq g_*\circ f^! \circ \Psi$.
        \item The functor $g^{\ifg}_*$ preserves finitely generated objects and if $g$ is ind-fp proper then one has an adjunction $(g^{\ifg}_*,g^{\ifg,!})$.
        \item If $f$ is representable by placid stacks, then $f^{\ifg,!}$ preserves finitely generated objects. If in addition $f$ is \'etale then one has an adjunction $(f^{\ifg,!},f^{\ifg}_*)$.
        \item If $f$ is weakly coh.\ pro-smooth and representable by placid stacks, then $f^{\ifg,!}$ admits a continuous right adjoint $f_{\blacktriangle}$ satisfying the projection formula, compatible with Ind-fg-$*$-pushforward and Ind-fg-$!$ base change.
        \item\label{thm:ind-finitely-sheaves-sifted-placid-stacks-5} Consider $\imath:\sZ \hra \sX$ a closed embedding and let $\jmath:\sU \hra \sX$ denote its open complement. Then we have a half-recollement diagram:
        \[
            \begin{tikzcd}[column sep = large]
            D_{\ifg}(\sU)
            \arrow[bend right=40,hook]{r}[description,name=JR]{\jmath^{\ifg}_*}
            &
            \arrow{l}[description,name=Y]{\jmath^{\ifg,!}}
            D_{\ifg}(\sX)
            \arrow[bend right=40]{r}[description,name=JRR]{\imath^{\ifg,!}}
            &
            \arrow[hook']{l}[description,name=N]{\imath^{\ifg}_*} 
            D_{\ifg}(\sZ).
            \end{tikzcd}
        \]
        In particular, for every $\CF \in \Dfg(\sX)$ we have a cofiber-fiber sequence:
        \begin{equation}
            \label{eq:cofiber-fiber-sequence-ind-finitely-generated-theory}
            \imath^{\ifg}_*\imath^{\ifg,!}\CF \ra \CF \ra \jmath^{\ifg}_{*}\jmath^{\ifg,!}\CF.
        \end{equation}
    \end{enumerate}
\end{theorem}

One can extend Verdier duality to ind-placid stacks as follows. Given $\sX \in \Stkpl$ a generalized constant sheaf on $\sX$ is an object $\underline{E}^{\eta}_{\sX}\in \Dc(\sX)$ such that for any placid atlas $h_{U}:U \ra \sX$ the restriction $h^!_U(\underline{E}^{\eta}_{\sX}) \in \Dc(U)$ is a generalized constant sheaf. These are well-defined and always exist by \cite[Lemma 10.67 and Proposition 10.129]{Zhu-tame}.

For $\sX \in \IndStkpl$ a generalized constant sheaf $\underline{E}^{\eta}_{\sX}$ on $\sX$ is a rule that assigns to each $\sZ \hra \sX$ an fp closed embedding where $\sZ \in \Stkpl$ a generalized constant sheaf $\underline{E}^{\eta}_{\sZ}$ and for each fp inclusion $\imath:\sZ \hra \sZ'$ an isomorphism $\imath^*(\underline{E}^{\eta}_{\sZ'}) \simeq \underline{E}^{\eta}_{\sZ}$. Notice that a generalized constant sheaf on $\sX$ is not an object of $D(\sX)$. Now fix a presentation $\sX = \colim_{I}\sX_i$ where $\sX_i$ are placid stacks. Given a generalized constant sheaf $\underline{E}^{\eta}_{\sX}$ on $\sX$ one obtains a Frobenius structure (see \cite[Proposition 10.170]{Zhu-tame}):
\[
    R\Gamma^{\eta}_{\ifg}(\sX,-): \Dfg(\sX) \ra \Mod_E
\]
as the colimit of $R\Gamma^{\eta}_{\ifg}:\Dc(\sX_i) \ra \Mod_E$, which are Frobenius structures on each $\sX_i$ (see \cite[Proposition 10.130]{Zhu-tame}). In particular, any choice of a generalized constant sheaf on an ind-placid stack $\sX$ endows $\Dfg(\sX)$ with a self-duality $\Dfg(\sX)^{\vee}\isoarrow \Dfg(\sX)$.

\subsection{Categorical and geometric traces}
\label{subsec:categorical-geometric-traces}

In this subsection we recall the definitions of categorical trace and a geometric variant. These are used in Section \ref{sec:tame-character-sheaves-on-loop-groups}.

\subsubsection{Categorical trace}

Given a monoidal presentable  $E$-linear stable $\infty$-category $(\CC,\star,1_{\CC})$, we define the \emph{categorical cocenter $\Tr(\CC)$ of $\CC$} as $\Tr(\CC):= \CC\otimes_{\CC\otimes\CC^{\rm rev}}\CC$. Here $\CC^{\rm rev}$ denotes $\CC$ with the reversed monoidal structure. The tensor product is taken in the category $\PrCatstc$. It receives a universal map $\tr: \CC \ra \Tr(\CC)$. In the literature $\Tr(\CC)$ is also referred to as the \emph{categorical trace}, \emph{categorical Hochschild homology}, or \emph{vertical trace} of $\CC$. More generally, given $\CM$ a $\CC$-bimodule, i.e., a $\CC\otimes \CC^{\rm rev}$-module, we can consider $\Tr(\CC,\CM):= \CC\otimes_{\CC\otimes\CC^{\rm rev}}\CM$ the Hochschild homology with coefficients in $\CM$.

Now we discuss the special case of the twisted cocenter. Let $\Phi:\CC \ra \CC$ be a (right-lax) monoidal endofunctor. Let $\CC\mbox{-mod}$ denote the $\infty$-category of left $\CC$-modules in presentable stable $\infty$-categories. One obtains $\Phi_*:\CC\mbox{-mod} \ra \CC\mbox{-mod}$ which is represented by ${_{\Phi}\CC} \in \CC\otimes\CC^{\rm rev}\mbox{-mod}$, i.e.,\ ${_{\Phi}\CC}=\CC$ with the left action of $\CC$ via $\Phi$ and the right action as usual. We define (following \cite[\S 3.7.1]{toy-model} or \cite[\S 7.3.4]{Zhu-tame}) the \emph{$\Phi$-twisted categorical cocenter of $\CC$} as
\begin{equation}
    \label{eq:trace-defn}
    \Tr(\CC,\Phi):= \CC \tens{\CC\otimes\CC^{\rm rev}}{_{\Phi}\CC}.
\end{equation}
We denote by $\tr:\CC \ra \Tr(\CC,\Phi)$ the canonical functor sending $c \in \CC$ to the image of $1_{\CC}\otimes c$ in $\Tr(\CC,\Phi)$.

Here is a concrete description of how to calculate the categorical (twisted) cocenter. Let $\Delta$ denote the simplex category, i.e.,\ the objects are non-empty totally ordered finite sets $[n]:=\{0<\cdots < n\}$ for $n\ge 0$ and the morphisms are order-preserving functions. To concretely calculate (\ref{eq:trace-defn}) we consider the bar resolution of $\CC$ as a right $\CC\otimes\CC^{\rm rev}$-module, given by 
\[
\BBar(\CC)_{\bu}:\Delta^{\rm op} \ra \PrCatstc, \;\;\; 
\BBar(\CC)_n := \CC^{\otimes n}\otimes \CC\otimes \CC^{\rm rev} \simeq \CC^{\otimes (n+2)}
\]
with morphisms induced by the monoidal structure. By tensoring with $(-)\tens{\CC\otimes\CC^{\rm rev}}{_{\Phi}\CC}$ one obtains
\[
    \colim_{\Delta^{\rm op}} \BBar(\CC)_{\bu}\tens{\CC\otimes\CC^{\rm rev}}{_{\Phi}\CC} \isoarrow \Tr(\CC,\Phi).
\]

One can simplify the above resolution levelwise using the isomorphism:
\begin{align*}
    \CC^{\otimes (n+2)}\tens{\CC\otimes\CC^{\rm rev}}{_{\Phi}\CC} & \isoarrow \CC^{\otimes n}\otimes{_{\Phi}\CC} \\
    (a_0,a_1,\cdots,a_n,a_{n+1},b) & \mapsto (a_1,\cdots,a_{n},\Phi(a_{n+1})ba_0).
\end{align*}
The resulting simplicial object in the $\infty$-category of presentable stable $\infty$-categories is the (twisted) \emph{cyclic bar construction}:
\begin{equation}\label{eq:cyclic-bar}
    \CC_{\Phi,\bu}: \Delta^{\rm op}  \to  \PrCatstc, \;\;\; 
    [n] \mapsto \CC^{\otimes n}\otimes{_{\Phi}\CC}, 
\end{equation}
where the face morphisms $\CC^{\otimes (n+1)}\otimes{_{\Phi}\CC} \ra \CC^{\otimes n}\otimes{_{\Phi}\CC}$ are given by
\begin{align*}
    d_{0,n} &:= \id_{\CC^{\otimes n}}\otimes\Phi(-)\star(-) \\
    d_{i,n} &:= \id_{\CC^{\otimes (i-1)}}\otimes(-)\star(-)\otimes \id_{\CC^{\otimes (n-i)}\otimes {_{\Phi}\CC}} \;\; \mbox{for}\;0< i < n+1, \\
    d_{n+1,n} &:= \id_{\CC^{\otimes n}} \otimes {_{\Phi}(-)}\star(-)_{1},
\end{align*}
where ${_{\Phi}(-)}\star(-)_{1}$ means we apply the tensor product with ${_{\Phi}\CC}$ as the left factor and the first copy of $\CC$ as the right factor. Thus, we have (cf.\ \cite[Theorem 5.5.3.11 and Remark 5.5.3.13]{HA})
\[
    \colim_{\Delta^{\rm op}}\CC_{\Phi,\bu} \isoarrow \Tr(\CC,\Phi).
\]

\subsubsection{Geometric trace}

We will need a slight variant of the construction in the previous section. Let $\CC$ be a category of geometric objects that admits finite products and consider two classes of morphisms $L,R$ satisfying Assumption \ref{assumption:classes-L-and-R}. Let $A$ be an associative algebra object in $\Corr(\CC)_{L;R}$ and $M$ an $A$-bimodule object. Consider the Yoneda embedding:
\[
    \Corr(\CC)_{L;R} \ra \CP(\Corr(\CC)_{L;R}),
\]
where $\CP(\Corr(\CC)_{L;R})$ is the category of presheaves on $\Corr(\CC)_{L;R}$. Notice that $\CP(\Corr(\CC)_{L;R})$ is equipped with a symmetric monoidal structure characterized by preserving colimits on each variable. Let
\begin{equation}
    \label{eq:trace-on-prestacks}
    \Tr(A,M) := \colim_{\Delta^{\rm op}}\BBar(A)_{\bu} \times_{A \times A^{\rm rev}} M
    \in \CP(\Corr(\CC)_{L;R})
\end{equation}
where $\BBar(A)_n := A^{\times n} \times A \times A^{\rm rev}$. Given a 3-functor formalism $D: \Corr(\CC)_{L;R} \ra \Lincat$, one has an extension $D: \CP(\Corr(\CC)_{L;R}) \ra \Lincat$ which is a continuous functor. The \emph{geometric trace} is defined as:
\[
    \Tr_{\rm geo}(D(A),D(M)) := D(\Tr(A,M)).
\]

Explicitly, one has the following formula for the geometric trace:
\[
    \Tr_{\rm geo}(D(A),D(M)) \simeq \colim_{[n] \in \Delta^{\rm op}}D(A^{\times n}\times M)
\]
in the category $\Lincat$. Since a 3-functor formalism is a lax symmetric monoidal functor, $D(A)$ is an algebra object in $\Lincat$ and $D(M)$ is a $D(A)$-bimodule object in $\Lincat$. Thus, we can consider the categorical trace $\Tr(D(A),D(M))$. One has a natural comparison functor
\begin{equation}
    \label{eq:comparison-categorical-geometric}
    \Tr(D(A),D(M)) \ra \Tr_{\rm geo}(D(A),D(M)).
\end{equation}
If for each $n$ the functor induced by the box tensor
\[
    D(A)^{\otimes n}\otimes D(M) \ra D(A^{\times n}\times M)
\]
is an equivalence, e.g., if the K\"unneth formula for the sheaf theory encoded by $D$ holds for each object in the simplicial diagram computing (\ref{eq:trace-on-prestacks}), then the morphism (\ref{eq:comparison-categorical-geometric}) is an equivalence.

\subsubsection{Computation of geometric and categorical trace}
\label{subsubsec:comparision-geometric-categorical}

Let $f:X \ra Y$ be a morphism in $\CC$ such that $\Delta_X: X \ra X\times X$ and $\pi_X: X\ra \pt$ belong to $L$ and $f$ and $\Delta_{X/Y}: X \ra X\times_Y X$ belong to $R$. Then $A:= X \times_Y X$ is an associative algebra object in $\Corr(\CC)_{L;R}$. Its multiplication correspondence is given by
\[
    \begin{tikzcd}
        & \ar{dl}[swap]{\delta} X \times_Y X \times_Y X \ar{dr}{m} & \\
        (X \times_Y X) \times (X \times_Y X) & & (X \times_Y X)
    \end{tikzcd},
\]
where $\delta$ is induced by $\id\times \Delta_X \times \id$ and $m$ is induced by $\id \times f \times \id$.

Let $f_1,f_2:Z \ra Y$ be two morphisms in $\CC$. Then $M:= X \times_Y Z \times_Y X$ becomes an $A$-bimodule in $\Corr(\CC)_{L;R}$. For instance, the right $A$-action is given by the correspondence
\[
    \begin{tikzcd}
          & X \times_Y Z \times_Y X \times_Y X \ar{dr}{\id \times \id \times f \times \id} \ar{dl}[swap]{\id \times \id \times \Delta_{X} \times \id} & \\
         (X \times_Y Z \times_Y X) \times (X \times_Y X) & & X \times_Y Z \times_Y X
    \end{tikzcd}.
\]
The left $A$-action is defined similarly. We also have a diagram:
\begin{equation}
    \label{eq:geometric-augmentation}
    \begin{tikzcd}
        & X \times_{Y \times Y}Z \ar{dl}[swap]{p} \ar{dr}{q} & \\
        (X \times X) \times_{Y \times Y} Z & & Y \times_{Y \times Y}Z,
    \end{tikzcd}
\end{equation}
where we notice that $(X \times X) \times_{Y \times Y} Z \simeq X \times_Y Z \times_Y X  = M$, and the maps are given by $q = f \times \id_Z$ and $p = \Delta_X \times \id_Z$.

\begin{proposition}\cite[Proposition 8.57]{Zhu-tame}
\label{prop:geometric-trace-computation}
    Let $D$ be a 3-functor formalism. Then one has a commutative diagram:
    \[
        \begin{tikzcd}
        D(M) \ar{d} \ar{rr}{p^{\star}} & & D(X \times_{Y\times Y}Z) \ar{d}{q_{\dagger}} \\
        \Tr(D(A),D(M)) \ar{r} & \Tr_{\rm geo}(D(A),D(M)) \ar{r}{F_{\rm geo}} & D(Y \times_{Y \times Y}Z). 
        \end{tikzcd}
    \]
    Moreover, assume that the 3-functor formalism satisfies:
    \begin{enumerate}[label=(\roman*)]
        \item $f:X \ra Y$ is pushforward nicely right-adjointable (see Definition \ref{defn:nicely-left-adjointable} (\ref{item:E-R-nicely-right-adjointable})),
        \item $\Delta_X:X \ra X\times X$ is pullback nicely right-adjointable (see Definition \ref{defn:nicely-left-adjointable} (\ref{item:nicely-right-adjointable}));
    \end{enumerate}
    then
    \begin{enumerate}
        \item the functor $F_{\rm geo}$ is fully faithful, with essential image generated by $q_{\dagger}\circ p^{\star}$, and
        \item $F_{\rm geo}$ admits a continuous right adjoint induced by $p_{\star}\circ q^{\dagger}$.
    \end{enumerate}
\end{proposition}

\section*{AI Declaration}
The work was essentially completed before summer 2026 without the use of AI. In the final stage, the authors used LLM for proofreading, English-language editing, finding specific references, and formating the bibliography. The authors take full responsibility for the content of the paper.

\printbibliography

\end{document}